\documentclass[a4paper,11pt]{amsart}
  \usepackage{amsmath, amssymb}
  \usepackage{amsopn}	 \usepackage{amstext}
  \usepackage{amsthm}	 \usepackage{amscd}
  \usepackage{amsgen}	 \usepackage{latexsym}
  \usepackage{enumerate} \usepackage{booktabs}
  \usepackage{graphicx}
\newtheorem{thm}{Theorem}[section] 
\newtheorem{crl}[thm]{Corollary}
\newtheorem{prop}[thm]{Proposition}
\newtheorem{lem}[thm]{Lemma}

\theoremstyle{definition}

\newtheorem{rem}[thm]{Remark}

\newcounter{enumthmi}
\newcounter{enumthmii}
\newcommand{\enumthmsetup}{%
  \setlength{\leftmargin}{0pt}\setlength{\rightmargin}{0pt}%
  \setlength{\labelwidth}{0pt}\setlength{\labelsep}{0.5em}\setlength{\itemindent}{\labelsep}%
  \setlength{\listparindent}{\parindent}\setlength{\parsep}{0pt}\setlength{\partopsep}{0pt}}
\newenvironment{enumthm}{%
  \begin{list}{(\roman{enumthmi})}{\usecounter{enumthmi}\enumthmsetup
    \setlength{\topsep}{\smallskipamount}\setlength{\itemsep}{\smallskipamount}}}{\end{list}}
\newenvironment{enumthmsub}{%
  \begin{list}{(\alph{enumthmii})}{\usecounter{enumthmii}\enumthmsetup
    \setlength{\topsep}{1pt plus 1pt}\setlength{\itemsep}{1pt plus 1pt}}}{\end{list}}
\newenvironment{itemthm}{%
  \begin{list}{}{\enumthmsetup\setlength{\labelsep}{0pt}\setlength{\itemindent}{0pt}%
    \setlength{\topsep}{\smallskipamount}\setlength{\itemsep}{\smallskipamount}}}{\end{list}}

\newcommand{\bpf}{\noindent{\it Proof. }}  	
\newcommand{\epf}{\hfill $\Box$}

 \newcommand{\R}{{\mathbf R}}  \newcommand{\C}{{\mathbf C}}
 \newcommand{\Q}{{\mathbf Q}}  \newcommand{\Z}{{\mathbf Z}}
   \newcommand{\A}{{\mathbf A}}
  
 \def\g{{\mathfrak{g}}}  \def\a{{\mathfrak{a}}}
 \def\k{{\mathfrak{k}}}  \def\n{{\mathfrak{n}}}
 \def\p{{\mathfrak{p}}}  \def\l{{\mathfrak{l}}}
 \def\h{{\mathfrak{h}}}

 \newcommand{\ve}{{\varepsilon}}

\newcommand{\Galg}{{\mathsf G}}
\newcommand{\Nalg}{{\mathsf N}}
\newcommand{\Palg}{{\mathsf P}}
\newcommand{\Lalg}{{\mathsf L}}
\newcommand{\Zalg}{{\mathsf Z}}

\newcommand{\la}{{\lambda}}

\newcommand{\GR}{{\Gamma_{\mathbf R}}}
\newcommand{\GC}{{\Gamma_{\mathbf\C}}}

\numberwithin{equation}{section}

\allowdisplaybreaks
\begin{document}

\title{Archimedean zeta integrals for the standard and the spinor $L$-functions on ${\rm GSp}_2$}
\author{Taku ISHII}
\address{Faculty of Global Studies and Sustainability, Seikei University,\hfill\break
3-3-1 Kichijoji-Kitamachi, Musashino, Tokyo, 180-8633, Japan}
\email{ishii@gss.seikei.ac.jp}


\subjclass[2020]{Primary 11F70; Secondary 11F46, 11F66, 22E46}
\keywords{Archimedean zeta integrals, Whittaker functions, spinor $L$-functions, standard $L$-functions}

\begin{abstract}  
Bump, Friedberg and Ginzburg discovered a zeta integral for generic cusp forms on ${\rm GSp}_2 $
which interpolates the spinor and the standard $L$-functions simultaneously.  
We explicitly compute the real archimedean parts of the zeta integrals to show the coincidence 
of the zeta integrals and the product of local $L$-factors. 
As an application, we show that the local functional equations hold for our data.
\end{abstract}

\maketitle

\section*{Introduction}
Let $ \Pi = \otimes_v' \Pi_v $ be a generic cuspidal automorphic representation of
the symplectic group with similitude $ {\rm GSp}_2(\A) $ of degree two over the adele ring $\A$ of $\Q$,
and $ \varpi_{\Pi} $ the central character of $ \Pi $.
Bump, Friedberg and Ginzburg \cite{BFG} introduced a zeta integral
$$
 Z(s_1,s_2,F,f_1,f_2) = \int_{\Zalg(\A) \Galg(\Q) \backslash \Galg(\A)} F(g) E_1(f_1;g) E_2(f_2;g) \,dg
$$
of Rankin-Selberg type, which contains two complex variables $s_1$ and $s_2$.
Here $ F $ is a cusp form belonging to $\Pi$, and $ E_1(f_1;g) $ and $ E_2(f_2;g) $ are the Eisenstein series on
$ \Galg(\A) = {\rm GSp}_2(\A) $ induced from the Klingen parabolic subgroup $\Palg_1$ and
the Siegel parabolic subgroup $ \Palg_2 $, respectively.
The sections $ f_1 $ and $ f_2 $ depend on the complex variables $ s_1 $ and $ s_2 $, and on
idele class characters $ \xi_1 $ and $ \xi_2 $, respectively.
They showed that this zeta integral is a product of local zeta integrals, and carried out the unramified computation.
That is, at an unramified place $v$, the local zeta integral is equal to
$$
 \frac{ L(s_1, \Pi_v \otimes \xi_{1,v}, {\rm spin}) L(s_2, \Pi_v \otimes \xi_{2,v}, {\rm std}) }
  { L(2s_1+1, \varpi_{\Pi,v} \xi_{1,v}^2) L(2s_2, \xi_{2,v}^2) L(s_2+1, \xi_{2,v}) }
$$
(Proposition \ref{prop:unramified_computation}).
The numerator is the product of the spinor and the standard $L$-factors, and
the denominator is the product of the normalizing factors of the Eisenstein series $ E_1 $ and $ E_2 $.
Hence their zeta integral interpolates the spinor and the standard $L$-functions for $\Pi$ simultaneously.

In order to study the analytic properties of these $L$-functions by means of the zeta integral above,
we need to understand the local zeta integrals at the archimedean place as well.
The aim of this paper is to compute the real archimedean part of the zeta integral of
Bump, Friedberg and Ginzburg explicitly.
Let $ \Pi_{\infty} $ be an irreducible generic representation of $ G = {\rm GSp}_2(\R) $, and
$ \xi_1 $, $ \xi_2 $ characters of $ \R^{\times} $.
The archimedean zeta integral is of the form
$$
 Z(s_1,s_2,W,f_1,f_2) = \int_{Z N_{12} \backslash G} W(g) f_1(w_2g) f_2(w_1g) \,dg,
$$
where $ W $ is a Whittaker function for $ \Pi_{\infty} $, and $ f_1 $ and $ f_2 $ are sections of the degenerate principal series
representations $ I_1(s_1,\chi_1) $ and $ I_2(s_2,\chi_2) $ of $G$ induced from the parabolic subgroups
$P_1 = \Palg_1(\R) $ and $ P_2 = \Palg_2(\R)$, respectively
(see Section \ref{sec:preparations} for the precise definition).
Our main results (Theorems \ref{thm:mainDS}, \ref{thm:mainP0}, \ref{thm:mainP1} and \ref{thm:mainP2}) assert that,
for every $ \Pi_{\infty} $, $\xi_1$ and $ \xi_2 $, we can choose $ K $-finite data $ (W, f_1, f_2) $ explicitly so that
$$
 Z(s_1,s_2,W,f_1,f_2) = c \cdot
  \frac{ L(s_1, \Pi_{\infty} \times \xi_1, {\rm spin}) L(s_2, \Pi_{\infty} \times \xi_2, {\rm std}) }{ d_1(s_1) d_2(s_2) }
$$
with an explicit constant $ c $.
Here the $L$-factors in the numerator are defined via the Langlands parameter of $ \Pi_{\infty} $
(\S \ref{subsec:L_and_varep}),
and $ d_1(s_1) $ and $ d_2(s_2) $ are certain products of the Gamma functions determined by the $K$-types of $f_1$ and $f_2$,
which are the archimedean counterparts of the normalizing factors of the Eisenstein series.
For class one principal series representations and $K$-invariant data, such a formula was given in \cite[Theorem 4.2]{I3}.

The factors $ d_1(s_1) $ and $ d_2(s_2) $ are justified as follows.
Following Ikeda \cite{Ik1}, \cite{Ik2}, we normalize the intertwining operators $ M_i $ $(i=1,2)$ for the degenerate principal series
representations by the gamma factors, and show that the normalized operators $ M_i^* $ send the sections
$ d_i(s) f_i $ with the parameter $ s $ to the sections of the same form with the parameter $ 1-s $,
up to explicit constants of absolute value $1$
(Propositions \ref{prop:normal_int1} and \ref{prop:normal_int2}).
Moreover, $ d_1(s_1) $ and $ d_2(s_2) $ are polynomial multiples of the archimedean $L$-factors corresponding to
the denominator in the unramified computation above (Remark \ref{rem:normalized_section}).
Hence $ d_1(s_1) f_1 $ and $ d_2(s_2) f_2 $ are normalized sections in the sense of \cite{Ik2}, and our main results tell us that
the archimedean zeta integrals for the normalized sections coincide with the products of the spinor and the standard $L$-factors
up to explicit constants.
Such formulas were obtained by Ikeda \cite{Ik1}, \cite{Ik2} for the archimedean zeta integrals of the triple product $L$-functions,
and our results are their analogues for the zeta integral of Bump, Friedberg and Ginzburg.

As an application of the main theorems, we show that the archimedean zeta integrals for our data satisfy
the local functional equations (Theorem \ref{thm:local_FE}).
Namely, for the normalized sections $ F_i = d_i(s_i) f_i $ $(i=1,2)$, we have
\begin{align*}
 \frac{ Z(1-s_1,s_2,W^{\vee},M_1^* F_1,F_2) }{ L(1-s_1, \Pi_{\infty}^{\vee} \times \xi_1^{-1}, {\rm spin}) }
 & = \ve_1 \, \frac{ Z(s_1,s_2,W,F_1,F_2) }{ L(s_1, \Pi_{\infty} \times \xi_1, {\rm spin}) },
\\
 \frac{ Z(s_1,1-s_2,W,F_1,M_2^* F_2) }{ L(1-s_2, \Pi_{\infty} \times \xi_2^{-1}, {\rm std}) }
 & = \ve_2 \, \frac{ Z(s_1,s_2,W,F_1,F_2) }{ L(s_2, \Pi_{\infty} \times \xi_2, {\rm std}) }.
\end{align*}
Here $ W^{\vee}(g) = \varpi_{\Pi_{\infty}}(\nu(g))^{-1} W(g) $ is a Whittaker function for
$ \Pi_{\infty}^{\vee} = \Pi_{\infty} \otimes (\varpi_{\Pi_{\infty}}^{-1} \circ \nu) $ with the similitude character $ \nu $ of $ G $, and
the constants $ \ve_1 $ and $ \ve_2 $ coincide with the $\ve$-factors for the spinor and the standard $L$-functions
up to the sign $ \varpi_{\Pi_{\infty}}(-1) \xi_2(-1) $.

Our computation is based on the explicit formulas for the radial parts of Whittaker functions on $ {\rm GSp}_2(\R) $.
According to the result of Vogan \cite{Vo}, an irreducible generic representation of $ {\rm GSp}_2(\R) $ is either
a (limit of) large discrete series representation, or
an irreducible (generalized) principal series representation induced from one of
the parabolic subgroups $ P_0 $, $ P_1 $ and $ P_2 $.
For these representations, the explicit formulas of Whittaker functions at particular $K$-types have been obtained by
Oda \cite{Oda}, Miyazaki and Oda \cite{MO}, \cite{MO2}, Niwa \cite{Niwa}, Moriyama \cite{Mo1},
Moriyama and the author \cite{IM}, and the author \cite{I1}, \cite{I2} (see also \cite{Ha}).
These formulas can be written in terms of the Mellin-Barnes type integrals (\S \ref{subsec:EF}).
We first carry out the integration over the maximal compact subgroup by using the representation theory of $K$
(Lemma \ref{lem:zeta-step1}), and then compute the remaining integrals by using Barnes' lemmas
(cf. \cite{HIM}, \cite{Mo3}).
The case of large discrete series representations is more involved, and we need a transformation formula for
the generalized hypergeometric series ${}_3F_2(1)$ (Lemma \ref{lem:hypergeometric}).
We do not discuss the complex place in this paper
(see \cite{Mi} for principal series Whittaker functions on $ {\rm Sp}(2,\C) $).

This paper is organized as follows.
In Section \ref{sec:global_zeta}, we recall the global zeta integral of Bump, Friedberg and Ginzburg.
In Sections \ref{sec:group_algebra} and \ref{sec:rep_max_cpt}, we fix the notation for the structure of $ {\rm GSp}_2(\R) $ and
recall the representation theory of its maximal compact subgroup $K$.
In Section \ref{sec:generic_rep}, we describe irreducible generic representations of $ {\rm GSp}_2(\R) $
and the associated $L$- and $\ve$-factors.
Section \ref{sec:deg_ps} is devoted to the study of the degenerate principal series representations: we determine their $K$-types and
the actions of the normalized intertwining operators on $K$-finite sections.
In Section \ref{sec:EF}, we recall the explicit formulas for Whittaker functions.
In Section \ref{sec:preparations}, we carry out the integration over $K$ and collect some auxiliary formulas
for the Gamma functions and the generalized hypergeometric series.
We state our main results and prove the local functional equations in Section \ref{sec:Main}.
The proofs of the main results are given in Sections \ref{sec:proof_mainDS}, \ref{sec:proof_mainP0}, \ref{sec:proof_mainP1} and \ref{sec:proof_mainP2}.

\section*{Use of AI} 

The author used ChatGPT (OpenAI) and Claude (Anthropic) to improve the English presentation of the manuscript and to assist in checking certain mathematical computations and simplifying some arguments. All mathematical results and proofs were independently verified by the authors, who take full responsibility for the entire content of this article.

\section{Global zeta integrals}
\label{sec:global_zeta}

The symbols $\Z$, $\R$, and $\C$ denote the ring of rational integers, the real number field and the complex number field, respectively.  Let $\Z_{\geq m}$ be the set of integers $n$ such that $n\geq m$, and 
$ \R_+ $ the multiplicative group of positive real numbers.
We denote by $ \C^{(1)} $ the group of complex numbers of absolute value $1$.
Let $M_n(\R)$ and $M_n(\C) $ be the space of real and complex matrices of size $n$, respectively.
Let $1_n$ be the unit matrix in $M_n(\R)$. We denote by $ E_{i,j} = E_{ij}^{(n)} $ the matrix unit in $M_n(\R) $
with $1$ at $(i,j)$-th entry and $0$ at other entries. 
Let $ \delta_{i,j} $ be the Kronecker delta. 
For $ x \in \R $, the symbol $ [x] $ means the largest integer which does not exceed $x$.

\subsection{Global Whittaker functions}
\label{subsec:global_Whittaker}
Let $\Galg ={\rm GSp}_2 $ be the symplectic group with similitude of degree two defined over $\Q$:
$$ 
\Galg ={\rm GSp}_2=\left\{g\in {\rm GL}_4 \,\vert\, {}^tg J g=\nu(g)J \ \mbox{for some } \nu(g)\in 
{\rm GL}_1 \right\}, \ \ 
J=\left(\begin{array}{cc} &1_2\\-1_2& \end{array}\right). $$ 
Let $ \Nalg_0 $ be a maximal unipotent subgroup of $\Galg $ defined by 
$$
  \Nalg_0 = \{ n(x_0,x_1,x_2,x_3) := \left(\begin{array}{cc|cc}
        1 & x_0   &  &  \\  & 1  &  &  \\ \hline
           &  &  1 & \\ &  & -x_0 &  1  \end{array} \right)
\left(\begin{array}{cc|cc}
        1 &    & x_1 & x_2 \\ & 1  & x_2 & x_3 \\ \hline
           &  &  1 & \\ &  &  &  1 \end{array} \right) \in \Galg \}. 
$$ 
Let $ \A $ be the adele ring of $\Q$. 
We fix a nontrivial additive character $ \psi: \Q \backslash \A \to \C^{(1)} $ and define a character 
$ \psi_{\Nalg_0}: \Nalg_0(\A) \to \C^{(1)}  $ by 
$ \psi_{\Nalg_0}(n(x_0,x_1,x_2,x_3)) = \psi(x_0+x_3) $.
Let $ \Pi = \otimes_v' \Pi_v$ be a cuspidal automorphic representation of $\Galg(\A)$.
For a cusp form $ F \in \Pi $, we call 
$$ 
 W_{F}(g) = \int_{\Nalg_0(\Q) \backslash \Nalg_0(\A)} 
 F(ng) \psi_{\Nalg_0} (n^{-1}) \,dn
$$
the global Whittaker function attached to $F$. 
Throughout this paper we assume that $\Pi$ is generic, that is, $ W_{F} $ does not vanish for some $ F $ in $ \Pi $.

\subsection{Global zeta integrals}
\label{subsec:global_zeta}

We recall the zeta integral discovered by Bump, Friedberg and Ginzburg \cite{BFG}. 
We take parabolic subgroups $ \Palg_i $ $(i=0,1,2) $ of $\Galg $ as follows:
\begin{align*}
 \Palg_0 &= \{ \begin{pmatrix} * & * & * & * \\ 0 & * & * & * \\ 0 & 0 & * & 0 \\ 0 & 0 & * & * \end{pmatrix}\in \Galg \}, &
 \Palg_1 &= \{ \begin{pmatrix} * & * & * & * \\ 0 & * & * & * \\ 0 & 0 & * & 0 \\ 0 & * & * & * \end{pmatrix} \in \Galg \}, & 
 \Palg_2 &= \{ \begin{pmatrix} * & * & * & * \\ * & * & * & * \\ 0 & 0 & * & * \\ 0 & 0 & * & * \end{pmatrix}\in \Galg \}.  
\end{align*}
Let $ \Palg_i =  \Nalg_i \Lalg_i  $ be the Levi decompositions where 
$$ \Lalg_0 = \{ \ell_0(m_0,m_1,m_2) := {\rm diag}(m_0m_1,m_0m_2,m_1^{-1},m_2^{-1}) \mid m_0,m_1,m_2 \in {\rm GL}_1 \}, $$
$$ 
\Lalg_1 = \{ \ell_1(m_1,m_2) := \left( \begin{array}{cc|cc} m_1 &  &  &  \\  & a &  & b \\ \hline &  & (\det m_2)/m_1 &  \\  & c &  & d \end{array} \right) \mid m_1 \in {\rm GL}_1,  m_2=\begin{pmatrix} a & b \\ c & d \end{pmatrix} \in {\rm GL}_2 \},$$
$$ 
\Lalg_2 = \{\ell_2(m_1,m_2):= \left( \begin{array}{c|c} m_1m_2 & \\ \hline & {}^tm_2^{-1} \end{array} \right) \mid
 m_1 \in {\rm GL}_1, m_2 \in {\rm GL}_2 \},
$$
and
$ \Nalg_1 = \{ n(x_0,x_1,x_2,0) \in \Galg \} $, $ \Nalg_2 = \{ n(0,x_1,x_2,x_3) \in \Galg \} $.

The modulus characters $\delta_i $ of $ \Palg_i(\A) $ $ (i=1,2)$ are given by 
\begin{align*}
  \delta_1( n_1 \ell_1(m_1,m_2) ) & = |m_1|_{\A}^4 |\det m_2|_{\A}^{-2}, &
  \delta_2( n_2 \ell_2(m_1,m_2) ) & = |m_1 \det m_2|_{\A}^3,
\end{align*}
where $ m_1 \in {\rm GL}_1(\A) $, $m_2 \in {\rm GL}_2(\A) $, $n_i \in \Nalg_i(\A) $ and
$ | \cdot |_{\A} $ is the idele norm.

For idele class characters $\chi_i' $, $\chi_i'' $ $(i=1,2)$, we define characters
$\chi_i = (\chi_i',\chi_i'') $ of $ \Palg_i(\A)$ by  
$ \chi_i( n_i \ell_i(m_1,m_2)) = \chi_i'(m_1) \chi_i''(\det m_2) $.
For $s \in \C $, let $ I_1(s,\chi_1) $ and $ I_2(s,\chi_2) $ be the spaces of 
all right $\prod_{v \le \infty} K_v $-finite functions $ f_1 $ and $ f_2 $ on $\Galg(\A)$ satisfying
\begin{align*}
 f_1(p_1g) & = \chi_1(p_1) \delta_1(p_1)^{s/2+1/4} f_1(g), &
 f_2(p_2g) & = \chi_2(p_2) \delta_2(p_2)^{(s+1)/3} f_2(g)
\end{align*}
for all $ p_i \in \Palg_i(\A) $ and $ g \in \Galg(\A) $, respectively.
Here $ K_v = \Galg(\Z_p) $ ($v=p<\infty$) and $ K_{\infty} = \Galg(\R) \cap {\rm O}(4) $ with 
${\rm O}(4)=\{g\in {\rm GL}_4(\R) \mid {}^tgg=1_4\} $.
For $ f_i \in I_i(s,\chi_i) $, we define the Eisenstein series $ E_i $ on $\Galg(\A) $ in the usual manner:
$$
 E_i(f_i;g) = \sum_{\gamma \in \Palg_i(\Q) \backslash \Galg(\Q) } f_i(\gamma g).
$$
For $ i=1,2 $, we set $ \chi_i^{-1} = ( (\chi_i')^{-1}, (\chi_i'')^{-1}) $ and
define global intertwining operators $ M_i: I_i(s,\chi_i) \to I_i(1-s, \chi_i^{-1}) $ by 
\begin{align*} 
 (M_1 f_1)(g) & = ( \chi_1')^{-1}(\nu(g)) (\chi_1'')^{-2} (\nu(g)) \int_{\Nalg_1(\A)} f_1( \omega_1^{-1} n_1g) \,dn_1,
\\
 (M_2 f_2)(g) & = ( \chi_2')^{-2}(\nu(g)) (\chi_2'')^{2} (\nu(g))\int_{\Nalg_2(\A)} f_2( \omega_2^{-1} n_2g) \,dn_2.
\end{align*}
Here 
\begin{align*}
   \omega_1 & = \left( \begin{array}{cc|cc} & & -1 & \\ & 1 & & \\ \hline 1 & & &  \\& & & 1 \end{array} \right), 
& \omega_2 & = \left( \begin{array}{cc|cc} & & & -1 \\ & & -1 & \\ \hline  & 1 & &  \\ 1 & & & \end{array} \right), 
\end{align*}
$ \nu(g) $ is the similitude factor,  and 
$ dn_i $ is the Haar measure on $\Nalg_i(\A) $ normalized such that $ {\rm vol}(\Nalg_i(\Q) \backslash \Nalg_i(\A) ) = 1$. 
Then we have the functional equations
\begin{align*}
  E_1 (M_1f_1; g) & = ( \chi_1')^{-1}(\nu(g)) (\chi_1'')^{-2} (\nu(g)) E_1(f_1;g), \\
  E_2 (M_2f_2; g) & = ( \chi_2')^{-2}(\nu(g)) (\chi_2'')^{2} (\nu(g)) E_2(f_2;g).
\end{align*}
We remark that the elements $ \omega_1 $ and $ \omega_2 $ are different from the elements $ w_1 $ and $ w_2 $
appearing in the basic identity below (Proposition \ref{prop:Basis_identity}).

Let $ \Pi = \otimes_v' \Pi_v$ be a generic cuspidal automorphic representation of $\Galg(\A)$ 
with central character $\varpi_{\Pi}: \A^{\times } \to \C^{\times} $. 
Let $ \xi_i = \otimes_v' \xi_{i,v} $ $(i=1,2)$ be idele class characters of $\A$.
We take characters $ \chi_i = (\chi_i', \chi_i'') $  $(i=1,2) $ of  $\Palg_i(\A) $ by 
\begin{align}\label{char-ass}
   \chi_1' & = \varpi_{\Pi} \xi_1^2, & 
   \chi_1'' & = \varpi_{\Pi}^{-1} \xi_1^{-1}, &  
   \chi_2' & =  \chi_2'' = \xi_2.
\end{align}
Then we can find that 
$ 
 \varpi_{\Pi} \chi_1' (\chi_1'')^2 (\chi_2')^2 (\chi_2'')^{-2} =1.
$
This implies that,  
for a cusp form $F \in \Pi$, the function 
$
  F(g) E_1(f_1;g) E_2(f_2;g )
$
is left $\Zalg(\A) $-invariant 
where $\Zalg $ is the center of $\Galg$.
We define the global zeta integral by 
$$
 Z(s_1,s_2,F , f_1,f_2) = \int_{\Zalg(\A) \Galg(\Q)\backslash \Galg(\A)}  F(g) E_1(f_1;g) E_2(f_2;g )dg.
$$
We note that, for the characters (\ref{char-ass}), the functional equations of the Eisenstein series above become
$ E_1(M_1f_1;g) = \varpi_{\Pi}(\nu(g)) E_1(f_1;g) $ and $ E_2(M_2f_2;g) = E_2(f_2;g) $.
Hence the global zeta integral satisfies
$$
 Z(s_1,s_2,F , f_1,f_2) = Z(1-s_1,s_2,F^{\vee} , M_1f_1,f_2) = Z(s_1,1-s_2,F , f_1,M_2f_2),
$$
where $ F^{\vee}(g) = \varpi_{\Pi}(\nu(g))^{-1} F(g) $ is a cusp form belonging to
$ \Pi^{\vee} = \Pi \otimes (\varpi_{\Pi}^{-1} \circ \nu) $,
and the second and the third zeta integrals are those attached to
$ (\Pi^{\vee}, \xi_1^{-1}, \xi_2) $ and $ (\Pi, \xi_1, \xi_2^{-1}) $, respectively.

Unfolding the Eisenstein series, the basic identity follows:
\begin{prop} \cite[Theorem 1.1]{BFG}  \label{prop:Basis_identity}
If $ {\rm Re}(s_1)$ and ${\rm Re}(s_2)$ are sufficiently large, we have 
\begin{align*} 
 Z(s_1,s_2, F, f_1,f_2) = \int_{\Zalg(\A) \Nalg_{12}(\A)\backslash \Galg(\A)}
  W_{F}(g) f_1(w_2 g) f_2(w_1 g) \,dg,
\end{align*}
where 
$ \Nalg_{12} = \Nalg_1 \cap \Nalg_2 = \{ n(0,x_1,x_2,0) \in \Galg \} $ 
and 
\begin{align*}
 w_1 &= \left(\begin{array}{cc|cc} 1 & & & \\ & & & -1 \\ \hline & & 1 & \\ & 1 & & \end{array} \right),
&
 w_2 &= \left(\begin{array}{cc|cc} & 1 & & \\ 1 & & & \\ \hline & & & 1 \\ & & 1 & \end{array} \right). 
\end{align*}
\end{prop}

Suppose that $ F $, $f_1$ and $f_2$ are factorizable. Then the global zeta integral is the product of local zeta integrals
$$
 Z_v(s_1,s_2,W_v,f_{1,v},f_{2,v}) = 
 \int_{\Zalg(\Q_v) \Nalg_{12}(\Q_v) \backslash \Galg(\Q_v)} W_{v}(g) f_{1,v}(w_2g)f_{2,v}(w_1g) \,dg,
$$
where the subscripts $v$ denote the local analogues. 
The unramified computation is the following:
\begin{prop} \cite[Theorem 1.2]{BFG}  \label{prop:unramified_computation}
For $ v=p<\infty $, we suppose that $\Pi_v$ is an unramified principal series representation of $\Galg(\Q_v)$
with the Satake parameter 
$ {\rm diag}(\alpha_0,\alpha_0\alpha_1,\alpha_0\alpha_1\alpha_2,\alpha_0\alpha_2) \in {\rm GSp}_2(\C) $, 
and 
$ \xi_{i,v} $ $(i=1,2)$ are unramified characters of $ \Q_v^{\times} $. 
If all data are unramified, then we have
$$
 Z_v(s_1,s_2,W_v,f_{1,v},f_{2,v}) 
= \frac{L(s_1,\Pi_v \otimes \xi_{1,v},{\rm spin}) L(s_2,\Pi_v \otimes \xi_{2,v},{\rm std})}
    {L(2s_1+1,\varpi_{\Pi,v} \xi_{1,v}^2) L(2s_2,\xi_{2,v}^2) L(s_2+1, \xi_{2,v})},
$$
where $ L(s,\xi) = (1-\xi(p) p^{-s})^{-1} $ for an unramified character $ \xi $ of $ \Q_v^{\times} $,
$ \varpi_{\Pi,v}(p) = \alpha_0^2 \alpha_1 \alpha_2 $ and  
\begin{align*}
 L(s,\Pi_v\otimes \xi_{1,v},{\rm spin}) &= \{(1-\alpha_0 \xi_{1,v}(p) p^{-s})(1-\alpha_0 \alpha_1 \xi_{1,v}(p)  p^{-s}) \\
& \times 
   (1-\alpha_0 \alpha_2 \xi_{1,v}(p)  p^{-s})(1-\alpha_0\alpha_1\alpha_2 \xi_{1,v}(p)  p^{-s}) \}^{-1},
\\
 L(s,\Pi_v \otimes \xi_{2,v} ,{\rm std}) &= 
  \{(1- \xi_{2,v}(p) p^{-s})(1-\alpha_1 \xi_{2,v}(p)  p^{-s})(1-\alpha_2 \xi_{2,v}(p) p^{-s}) \\
&  \times 
  (1-\alpha_1^{-1} \xi_{2,v}(p) p^{-s})(1-\alpha_2^{-1} \xi_{2,v}(p) p^{-s}) \}^{-1}.
\end{align*}
\end{prop}

\begin{rem} \label{rem:BFG}
In \cite{BFG} the central character $ \varpi_{\Pi} $ is assumed to be trivial, and
the complex variables $ (s,w) $ in \cite[\S 1]{BFG} are related to ours by $ s_1 = 2w-\tfrac12 $ and $ s_2 = 3s-1 $.
The unfolding argument in the proof of \cite[Theorem 1.1]{BFG} is valid for general $ \varpi_{\Pi} $ without any change.
Proposition \ref{prop:unramified_computation} for general $ \varpi_{\Pi} $ is reduced to \cite[Theorem 1.2]{BFG} as follows.
We take an unramified character $ \eta $ of $ \Q_v^{\times} $ such that $ \eta^2 = \varpi_{\Pi,v} $.
Then $ \Pi_v^{0} = \Pi_v \otimes (\eta^{-1} \circ \nu) $ is an unramified principal series representation
with trivial central character, whose Satake parameter is obtained from that of $ \Pi_v $ by replacing
$ \alpha_0 $ with $ \alpha_0 \eta(p)^{-1} $.
The function $ W_v^{0}(g) = \eta(\nu(g))^{-1} W_v(g) $ is the unramified Whittaker function for $ \Pi_v^{0} $, and
the function $ f_{1,v}^{0}(g) = \eta(\nu(g)) f_{1,v}(g) $ is the unramified section of $ I_1(s_1,\chi_1) $ with
$ \chi_1 = ( (\eta \xi_{1,v})^2, (\eta \xi_{1,v})^{-1} ) $.
Since $ \nu(w_2) = 1 $, we have $ W_v(g) f_{1,v}(w_2g) = W_v^{0}(g) f_{1,v}^{0}(w_2g) $, that is,
the local zeta integral for $ (\Pi_v, \xi_{1,v}, \xi_{2,v}) $ coincides with that for $ (\Pi_v^{0}, \eta \xi_{1,v}, \xi_{2,v}) $.
Then our claim follows from
$ L(s,\Pi_v^{0} \otimes \eta \xi_{1,v},{\rm spin}) = L(s,\Pi_v \otimes \xi_{1,v},{\rm spin}) $,
$ L(s,\Pi_v^{0} \otimes \xi_{2,v},{\rm std}) = L(s,\Pi_v \otimes \xi_{2,v},{\rm std}) $ and
$ (\eta \xi_{1,v})^2 = \varpi_{\Pi,v} \xi_{1,v}^2 $.
\end{rem}

\section{Structures of ${\rm GSp}_2(\R)$} 
\label{sec:group_algebra}

\subsection{Lie groups and Lie algebras}

Let $G=\Galg(\R)={\rm GSp}_2(\R)$ be the symplectic group with similitude of degree two and 
$ G_0 = {\rm Sp}_2(\R) = \{ g \in G \mid \nu(g) = 1\}. $
Let $ K =G\cap {\rm O}(4) $ and $ K_0 =G_0 \cap {\rm O}(4) $.
Then the groups $K$ and $K_0$ are maximal compact subgroups of $G$ and $ G_0 $, respectively. 
We know that 
$K_0$ is isomorphic to the unitary group 
${\rm U}(2) = \{ g \in {\rm GL}_2(\C) \mid {}^t\bar{g} g = 1_2 \} $ via the homomorphism 
$$ \kappa: {\rm U}(2) \ni A+\sqrt{-1}B \mapsto
k_{A,B}:=\left(\begin{array}{cc}A&B\\-B&A\end{array}\right) \in K_0, $$
and
$ K=\{ k_{A,B}, \gamma_0 k_{A,B} \mid A+\sqrt{-1}B \in {\rm U}(2) \} $ with 
$ \gamma_0:={\rm diag}(-1,-1,1,1) $.
The Lie algebras of $G$, $G_0$ and $K_0$ are denoted by $\g$, $\g_0$ and $\k$, respectively.
We have a Cartan decomposition $\g_0=\k\oplus\p $ with 
\begin{align*}
\k&=\left\{\left(\begin{array}{cc}A&B\\-B&A\end{array}\right)\,\vert\, A,B\in M_2({\R}), {}^tA=-A, {}^tB=B \right\},\\
\p&=\left\{\left(\begin{array}{cc}A&B\\B&-A\end{array}\right)\,\vert\, A,B\in M_2(\R), {}^tA=A, {}^tB=B \right\}.
\end{align*}
If we write the differential of $\kappa$ again by $\kappa$, 
then $\kappa$ gives the isomorphism between $\k$ and the unitary Lie algebra 
$\mathfrak{u}(2)=\{X\in M_2(\C)\,\vert\, X+{}^t\bar{X}=0\}$ of degree two:
$$\kappa: \mathfrak{u}(2)\ni X\mapsto\frac{1}{2}\left(\begin{array}{cc}X+\bar{X} & \sqrt{-1}(\bar{X}-X)\\ \sqrt{-1}(X-\bar{X})&X+\bar{X}\end{array}\right)\in\k.$$
For a Lie algebra $\l$, the symbol $\l_\C=\l\otimes_{\R}{\C}$ stands for the complexification of $\l$. 
We define $ E_{ij}^{(2)} \in \mathfrak{u}(2)_{\C} $ ($ 1 \le i,j \le 2) $ by 
\begin{align*}
 E_{11}^{(2)} &= \begin{pmatrix} \sqrt{-1} & \\ & 0 \end{pmatrix} \otimes (-\sqrt{-1}), \\
 E_{22}^{(2)} &= \begin{pmatrix} 0 & \\ & \sqrt{-1} \end{pmatrix} \otimes (-\sqrt{-1}), \\
 E_{12}^{(2)} & = \frac12 \left\{ \begin{pmatrix} 0 & 1\\  -1& 0 \end{pmatrix} \otimes 1 +      
         \begin{pmatrix} 0 & \sqrt{-1} \\  \sqrt{-1} & 0 \end{pmatrix} \otimes (-\sqrt{-1}) \right\}, \\
 E_{21}^{(2)} & = \frac12 \left\{ \begin{pmatrix} 0 & 1\\  -1& 0 \end{pmatrix} \otimes (-1) +      
         \begin{pmatrix} 0 & \sqrt{-1} \\  \sqrt{-1} & 0 \end{pmatrix} \otimes (-\sqrt{-1}) \right\}.
\end{align*}
If we write the extension of the isomorphism $\kappa$ to their complexifications again by $\kappa$ and set 
\begin{align*}
 K_{11} &:= \kappa (E_{11}^{(2)}) = \sqrt{-1} (-E_{13} + E_{31}),  
\\
 K_{22} &:= \kappa (E_{22}^{(2)}) = \sqrt{-1} (-E_{24} + E_{42}), 
\\ 
 K_{12} &:= \kappa (E_{12}^{(2)}) = 
 \frac12 \left( \begin{array}{cc|cc} & 1 & & -\sqrt{-1} \\ -1 & & -\sqrt{-1} & \\ \hline & \sqrt{-1} & & 1 \\ \sqrt{-1} & & -1 & \end{array} \right),
\\
 K_{21} &: =  \kappa (E_{21}^{(2)}) = 
 \frac12 \left( \begin{array}{cc|cc} & -1 & & -\sqrt{-1} \\ 1 & & -\sqrt{-1} & \\ \hline & \sqrt{-1} & & -1 \\ \sqrt{-1} & & 1 & \end{array}\right),
\end{align*}
then $ \{ K_{11}, K_{22}, K_{12}, K_{21} \} $ forms a $\C$-basis of  $\k_{\C} $.

\subsection{Root systems}

Take a compact Cartan subalgebra $\h=\R T_1 \oplus \R T_2 $ of $\g_0$, where 
\begin{align*}
 T_1 &=\kappa( \begin{pmatrix} \sqrt{-1} & \\ & 0 \end{pmatrix})   = E_{13}- E_{31},
&
 T_2&=\kappa( \begin{pmatrix} 0 & \\ & \sqrt{-1} \end{pmatrix}) = E_{24}- E_{42}.
\end{align*} 
For $i=1,2$, define a linear form $\beta_i$ on $\h_{\C}$ by $\beta_i(T_j)=\sqrt{-1}\delta_{i,j}$, $(j=1,2)$. 
Then the set $\Delta$ of roots of $({\g_0}_\C,\h_\C)$ is given by 
$ \Delta=\Delta({\g_0}_\C,\h_\C)=\bigl\{\pm 2 \beta_1, \,\pm2\beta_2,\, \pm \beta_1\pm \beta_2 \bigr\} $,
and the subset $\Delta^+=\bigl\{2\beta_1,\,2\beta_2, \, \beta_1\pm \beta_2 \bigr\}$ forms a positive root system. 
Let 
$  \Delta^+_c  = \{\beta_1-\beta_2  \} $ 
and 
$  \Delta^+_n  = \{ 2\beta_1, \, 2\beta_2, \, \beta_1+\beta_2 \} $ 
be the set of compact and non-compact positive roots, respectively. 
If we denote the root space for $\beta\in\Delta$ by $\g_{\beta}$, then $\k_{\C} \simeq \mathfrak{gl}(2,{\C})$ and $\p_{\C} $ have the decompositions 
$$\k_{\C}=\h_{\C}\oplus\left(\oplus_{\beta\in\Delta_c^+}\g_{\pm\beta}\right),\quad \p_{\C}=\p_+\oplus\p_-, \quad \p_\pm=\oplus_{\beta\in\Delta_n^+}\g_{\pm\beta}.$$
Now we take a basis of $\p_\pm$ consisting of root vectors. 
We define a map 
$$p_{\pm}:\bigl\{X\in M_2({\R})\,\vert\, X={}^tX\bigr\}\ni X\mapsto \left(\begin{array}{cc}X&\pm\sqrt{-1} X\\ \pm\sqrt{-1} X&-X\end{array}\right)\in\p_{\pm},$$
and take the root vectors $X_{\pm\beta} \in \g_{\pm \beta}$ $(\beta \in \Delta_n^+)$ as follows:
$$X_{\pm(2,0)}:=p_{\pm}(\begin{pmatrix} 1&0\\0&0 \end{pmatrix}), \ \ 
  X_{\pm(1,1)}:=p_{\pm}(\begin{pmatrix} 0&1\\1&0 \end{pmatrix}), \ \ 
  X_{\pm(0,2)}:=p_{\pm}(\begin{pmatrix} 0&0\\0&1 \end{pmatrix}). $$ 

\subsection{Iwasawa decompositions}

Put $\a=\R H_1 \oplus \R H_2 $ with 
$ H_1 ={\rm diag} (1,0,-1,0) $, $ H_2 ={\rm diag} (0,1,0,-1) $.
Then $\a$ is a maximal abelian subalgebra of $\p$. 
For $i=1,2$, we define a linear form $e_i$ on $\a $ by $e_i(H_j)=\delta_{ij}$, $ (j=1,2). $ 
The set $\Sigma$ of the restricted roots of $(\g_0,\a)$ is given by 
$ \Sigma=\Sigma(\g_0,\a)=\bigl\{\pm 2e_1,\, \pm 2e_2,\,\pm e_1\pm e_2 \bigr\} $,
and the subset $\Sigma^+=\bigl\{2e_1,\,2e_2,\,e_1\pm e_2\bigr\}$ forms a positive root system. 
For each $\alpha\in\Sigma$, we denote the restricted root space by $\g_{\alpha}$ and choose a restricted root vector $E_\alpha$ in $\g_\alpha$ as follows: 
$ E_{2e_1}= E_{13} $, $ E_{2e_2}=E_{24} $, $ E_{e_1+e_2}=E_{14}+ E_{23} $, $ E_{e_1-e_2}=E_{12}-E_{43} $,
and $E_{-\alpha}=-{}^tE_\alpha$ for $\alpha\in\Sigma^+$. 
If we put $\n=\oplus_{\alpha\in\Sigma^+}\g_\alpha$, then $\g_0$ has an Iwasawa decomposition $\g_0=\n \oplus \a\oplus \k$. 
Here is the Iwasawa decomposition of the basis of $\p_{\pm}$:
\begin{align} \label{eqn:p_Iwasawa}
\begin{split} 
X_{\pm(2,0)}& = \pm 2\sqrt{-1}E_{2e_1}+H_1\pm K_{11}, \\ 
X_{\pm(0,2)}&= \pm 2\sqrt{-1}E_{2e_2}+H_2\pm K_{22},\\
X_{+(1,1)}& = 2(E_{e_1-e_2}+\sqrt{-1}E_{e_1+e_2}) +2 K_{21}, \\
X_{-(1,1)}& = 2(E_{e_1-e_2}-\sqrt{-1}E_{e_1+e_2}) -2 K_{12}.
\end{split}
\end{align}

We  also have the Iwasawa decomposition $G=N_0A K$, 
where $A $ and $N_0$ are the analytic subgroups of $G$ with Lie algebras $\a \oplus \R 1_4 $ and $\n$, respectively:
\begin{align*}
 A  & = \{ z\,{\rm diag}(a_1,a_2,a_1^{-1},a_2^{-1}) \mid z, \,a_1,\,a_2 >0 \}, \\
 N_0 & =\{ n(x_0,x_1,x_2,x_3) \mid x_0,x_1,x_2,x_3 \in \R \}.
\end{align*}

\section{Representation theory of the maximal compact subgroup}
\label{sec:rep_max_cpt}

\subsection{Irreducible representations of $K_0$}
\label{subsec:irred_rep_K0}

The equivalence classes of irreducible representations of ${\rm U}(2) \cong K_0$ are parametrized by 
the set 
$ \Lambda = \{ \lambda =(\lambda_1,\lambda_2) \in \Z^2 \mid \lambda_1 \ge \lambda_2\} $
from the highest weight theory. 
For $ \lambda = (\lambda_1,\lambda_2) \in \Lambda $, we define the representation space $V_{\lambda}^{\rm o} $ by 
$ V_{\lambda}^{\rm o}= \{ f \in \C[x_1,x_2] \mid {\rm homogeneous}, \, {\rm deg}(f) = \lambda_1-\lambda_2 \} $
with the action  
\begin{align*}
 (\tau_{\lambda}^{\rm o}(k_0) f)(x_1,x_2) & =  (\det k_0)^{\lambda_2} f( (x_1,x_2) \cdot k_0)
&  ( k_0 \in {\rm U}(2), \, f \in V_{\lambda}^{\rm o}). 
\end{align*}
Then $ (\tau_{\lambda}^{\rm o}, V_{\lambda}^{\rm o}) $ is the irreducible representation of $ {\rm U}(2) $ 
with highest weight $\lambda $. 
Through the isomorphism 
$\kappa: {\rm U}(2) \cong K_0$, 
the irreducible representation $\tau_{\lambda}^{\rm o} \circ \kappa^{-1} $ of $K_0$
is also denoted by $\tau_{\lambda}^{\rm o} $.
We take a basis $ \{ v_{\lambda,i}^{\rm o} \equiv v_i^{\rm o} \mid  0 \le i \le \lambda_1-\lambda_2 \} $ of 
$ V_{\lambda}^{\rm o} $ by 
$ v_{\lambda,i}^{\rm o} \equiv v_i^{\rm o} := x_1^i x_2^{\lambda_1-\lambda_2-i} $.
For $ k_0=\bigl( \begin{smallmatrix}k_{11}&k_{12}\\k_{21}&k_{22}\end{smallmatrix} \bigr) \in {\rm U}(2) $,
the symbol $ s_{i,j}^{(n)}(k_0) $ $(0 \le i,j \le n)$ denotes the coefficient of $x_1^{j}x_2^{n-j}$ in the polynomial $(k_{11}x_1+k_{21}x_2)^{i}(k_{12}x_1+k_{22}x_2)^{n-i} $.
That is, 
\[
  s_{i,j}^{(n)} (k_0)
 = \sum_{p+q=j} \binom{i}{p} \binom{n-i}{q} k_{11}^p k_{12}^q k_{21}^{i-p} k_{22}^{n-i-q}.
\]
We know that 
\[
 \tau_{\lambda}^{\rm o}(k_0) v_i^{\rm o} = 
    (\det k_0)^{\lambda_2} \sum_{j=0}^{\lambda_1-\lambda_2}  
  s_{i,j}^{(\lambda_1-\lambda_2)} (k_0) v_j^{\rm o}. 
\]
If the differential of $ \tau_{\lambda}^{\rm o} $ is denoted by $ \tau_{\lambda}^{\rm o} $ again, 
then the action of $ \k_{\C} \cong \mathfrak{gl}(2,\C) $ is given by
\begin{alignat*}{2}
 \tau_{\lambda}^{\rm o} (E_{11}^{(2)}) v_i^{\rm o} & = (\lambda_2+i) v_i^{\rm o}, & \qquad &
 \tau_{\lambda}^{\rm o} (E_{22}^{(2)}) v_i^{\rm o}  = (\lambda_1-i) v_i^{\rm o}, \\
 \tau_{\lambda}^{\rm o} (E_{12}^{(2)}) v_i^{\rm o} & = (\lambda_1-\lambda_2-i) v_{i+1}^{\rm o}, &  &
 \tau_{\lambda}^{\rm o} (E_{21}^{(2)}) v_i^{\rm o}  = i v_{i-1}^{\rm o}.
\end{alignat*}
We define a $K_0$-invariant hermitian inner product $\langle \ , \ \rangle $ on $V_{\lambda}^{\rm o}$ such that 
$$
 \langle v_i^{\rm o}, v_j^{\rm o} \rangle = \delta_{i,j} \binom{\lambda_1-\lambda_2}{i}^{\!-1}.
$$
For $ k_0 = k_{A,B} \in K_0 $, we set 
\begin{align*}
 c_{i,j}^{\la}(k_0) 
:= \frac{ \langle \tau_{\la}^{\rm o}(k_0) v_{i}^{\rm o}, v_{j}^{\rm o} \rangle}{ \langle v_{j}^{\rm o}, v_{j}^{\rm o} \rangle }
 = \det(A+\sqrt{-1}B)^{\lambda_2}  s_{i,j}^{(\lambda_1-\lambda_2)}(A+\sqrt{-1}B).
\end{align*}
Then we have
\begin{align*}
  \tau_{\lambda}^{\rm o} (k_0) v_i^{\rm o} 
& =     \sum_{j=0}^{\lambda_1-\lambda_2}  c_{i, j}^{\la} (k_0) v_j^{\rm o}. 
\end{align*}
For $ \lambda = (\la_1, \la_2) \in \Lambda $, we set $ \lambda^* = (-\lambda_2,-\lambda_1)$. 
The contragredient representation of
$ \tau_{\lambda}^{\rm o} $ is isomorphic to $ \tau_{\lambda^*}^{\rm o} $
and we can see 
\begin{align} \label{eqn:K0_contra_c}
  c_{i, j}^{\la}(k_0) & = (-1)^{i+j} \, \overline{c_{\la_1-\la_2-i, \la_1-\la_2-j}^{\la^*}(k_0)}
 \qquad  (k_0 \in K_0).
\end{align}

For a finite dimensional representation $ (\tau^{\rm o}, V_{\tau^{\rm o}}) $ of $K_0 $, 
we define the complex conjugate representation $ (\overline{\tau^{\rm o}}, \overline{V_{\tau^{\rm o}}}) $ in the usual manner.
We regard the space $ \overline{V_{\tau^{\rm o}}} = \{ \overline{v} \mid v \in V_{\tau^{\rm o}} \} $ as a $\C$-vector space 
via $ \overline{v_1}+ \overline{v_2} = \overline{v_1+v_2} $ ($v_1,v_2 \in V_{\tau^{\rm o}}$)
and $ c \overline{v} = \overline{ \bar{c}  v} $ ($c \in \C, v \in V_{\tau^{\rm o}}$), 
where $ \bar{c} $ is the complex conjugate of $ c$.
The action $\overline{\tau^{\rm o}}$ is defined by $ \overline{\tau^{\rm o}}(k_0) \overline{v} = \overline{\tau^{\rm o}(k_0)v} $ 
($ k_0 \in K_0, v \in V_{\tau^{\rm o}}$).
Then (\ref{eqn:K0_contra_c}) implies that the $\C$-linear map
$ \overline{V_{\la}^{\rm o}} \ni \overline{v_{\la,i}^{\rm o}} \mapsto (-1)^i v_{\la^*,\la_1-\la_2-i}^{\rm o} \in V_{\la^*}^{\rm o} $
gives the isomorphism 
$\overline{V_{\la}^{\rm o}} \cong V_{\la^*}^{\rm o} $ as $K_0$-modules. 

\medskip 

We introduce another basis
$ \{ u_{\lambda,i}^{\rm o} \equiv u_{i}^{\rm o} \mid 0 \le i \le \lambda_1-\lambda_2 \}  $ of $ V_{\la}^{\rm o} $ by 
\begin{align*}
 u_{i}^{\rm o} 
 & = (x_1+\sqrt{-1}x_2)^i (x_1-\sqrt{-1}x_2)^{\lambda_1-\lambda_2-i}   
  = 2^{(\la_1-\la_2)/2}  (\sqrt{-1})^{\la_2}  \tau_{\la}^{\rm o} (b_0) v_{i}^{\rm o}
\end{align*}
where we write 
\begin{align*}
  b_0 = \kappa \left( \frac{1}{\sqrt{2}} \begin{pmatrix} 1 & 1 \\ \sqrt{-1} & -\sqrt{-1} \end{pmatrix} \right) \in K_0. 
\end{align*}
Then we have 
\begin{align*}
 \langle u_i^{\rm o}, u_j^{\rm o} \rangle 
   = 2^{\la_1-\la_2}  \langle v_i^{\rm o}, v_j^{\rm o} \rangle 
   =\delta_{i,j} \cdot 2^{\la_1-\la_2} \binom{\la_1-\la_2}{i}^{\!-1}.  
\end{align*}
Set
\begin{align*}
 d_{i,j}^{\la}(k_0) 
 & := \frac{ \langle \tau_{\la}^{\rm o}(k_0) u_{i}^{\rm o}, u_{j}^{\rm o} \rangle}{ \langle u_{j}^{\rm o}, u_{j}^{\rm o} \rangle } 
 \qquad (k_0 \in K_0).
\end{align*}
Because of $ d_{i,j}^{\la}(k_0) = c_{i,j}^{\la}(b_0^{-1} k_0 b_0) $ and (\ref{eqn:K0_contra_c}), we have
\begin{align} \label{eqn:K0_contra_d}
  d_{i, j}^{\la}(k_0) = (-1)^{i+j} \, \overline{d_{\la_1-\la_2-i, \la_1-\la_2-j}^{\la^*}(k_0)}
 \qquad (k_0 \in K_0). 
\end{align}

\medskip 

We also introduce another new basis  
$ \{ w_{\lambda,i}^{\rm o} \equiv w_i^{\rm o} \mid 0 \le i \le \lambda_1-\lambda_2 \} $ of $ V_{\la}^{\circ} $
as follows (\cite[Definition 1.3]{I2}):
\begin{itemize}
\item When $ \la_1-\la_2 $ is even, we set 
\begin{align*}
  w_{i}^{\rm o} & := \begin{cases} 
       (x_1^2+x_2^2)^{(\la_1-\la_2-i)/2} (x_2^2-x_1^2)^{i/2} & \text{if $ i$ is even},\\
       x_1x_2 (x_1^2+x_2^2)^{(\la_1-\la_2-i-1)/2} (x_2^2-x_1^2)^{(i-1)/2} & \text{if $ i $ is odd}. \end{cases}
\end{align*}
\item 
When $ \la_1-\la_2 $ is odd, we set 
\begin{align*}
  w_{i}^{\rm o} & := \begin{cases} 
       x_2 (x_1^2+x_2^2)^{(\la_1-\la_2-i-1)/2} (x_2^2-x_1^2)^{i/2} & \text{if $ i $ is even},\\
       x_1 (x_1^2+x_2^2)^{(\la_1-\la_2-i)/2} (x_2^2-x_1^2)^{(i-1)/2} & \text{if $ i $ is odd}. \end{cases}
\end{align*}
\end{itemize}
Let us recall the relation between $ \{w_i^{\circ} \} $ and $ \{v_i^{\circ} \} $.
For $ 0 \le i,j \le m $ we define $ \alpha_{i,j}^m \in \C $ by the identity
\begin{align*}
 (y-x)^i (x+y)^{m-i} = \sum_{j=0}^m \alpha_{i,j}^m x^j y^{m-j}, 
\end{align*}
that is, 
\begin{align*}
 \alpha_{i,j}^m := \sum_{p= \max(0,i+j-m)}^{\min(i,j)} (-1)^p \binom{i}{p} \binom{m-i}{j-p}.
\end{align*}
Then we have the following:
\begin{itemize}
\item When $ \la_1-\la_2  $ is even we set $ m = (\la_1-\la_2)/2 $. Then we have
\begin{align*}
  w_{2i+\delta}^{\rm o} & = \sum_{0 \le j \le m-\delta} \alpha_{i,j}^{m-\delta} v_{2j+\delta}^{\rm o}
\end{align*}
with $ \delta \in \{0,1\} $ and $ 0 \le i \le m-\delta $.
\item 
When $ \la_1-\la_2 $ is odd we set  $m = (\la_1-\la_2-1)/2 $. Then we have 
\begin{align*}
  w_{2i+\delta}^{\rm o} & = \sum_{0 \le j \le m} \alpha_{i,j}^m v_{2j+\delta}^{\rm o}
\end{align*}
with $ \delta \in \{0,1\} $ and $ 0 \le i \le m $.
\end{itemize}

\subsection{Irreducible representations of $K$}
\label{subsec:irred_rep_K}

Let us construct irreducible representations of $K = K_0 \bigsqcup \gamma_0 K_0 $ with 
$ \gamma_0 = {\rm diag}(-1,-1,1,1) $. 
Let $ \tau_{\lambda} = {\rm Ind}_{K_0}^K \tau_{\lambda}^{\circ} $
with the representation space $ V_{\la} $ of $\tau_{\la}$.  
In view of $ \gamma_0 k_{A,B} = k_{A,-B} \gamma_0 $, we know 
$ \tau_{\la}|_{K_0} = \tau_{\la}^{\rm o} \oplus \overline{\tau_{\la}^{\rm o}} $ and 
$ \tau_{\la} $ is irreducible if and only if $ \lambda \neq \lambda^* $.
We can define a basis  
$  \{v_{\lambda,i}\equiv v_i , \overline{v_{\lambda,i}} \equiv \overline{v_i} \mid 0 \le i \le \lambda_1-\lambda_2 \} $ of 
$ V_{\la} $,  with the following $K$-actions:
\begin{align*}
 \tau_{\lambda}(k_0) v_i^{} &= \sum_{j=0}^{\lambda_1-\lambda_2} 
 c_{i,j}^{\lambda}(k_0) v_j^{}, 
& \tau_{\lambda}(\gamma_0) v_i^{} &= \overline{v_{i}},  
\\
 \tau_{\lambda}(k_0) \overline{v_i} &= \sum_{j=0}^{\lambda_1-\lambda_2} \overline{c_{i,j}^{\lambda}(k_0)} \overline{v_j}
 = \sum_{j=0}^{\la_1-\la_2} c_{i,j}^{\la} (\gamma_0 k_0 \gamma_0) \overline{v_j}, 
& \tau_{\lambda}(\gamma_0) \overline{v_{i}} & = v_i
\end{align*}
for $ k_0 \in K_0. $
Since 
$ {\rm Ad}(\gamma_0) K_{11} = -K_{11} $, $ {\rm Ad}(\gamma_0) K_{22} = -K_{22} $, $ {\rm Ad}(\gamma_0) K_{12} = -K_{21} $, $ {\rm Ad}(\gamma_0) K_{21} = -K_{12} $,
the action of $ \k_{\C} $ on $ V_{\la} $, which is denoted by $ \tau_{\la} $ again, is given by
\begin{alignat*}{2}
 \tau_{\lambda} (K_{11}) v_i & = (\lambda_2+i) v_i, & \qquad &
 \tau_{\lambda} (K_{22}) v_i  = (\lambda_1-i) v_i, \\
 \tau_{\lambda} (K_{12}) v_i & = (\lambda_1-\lambda_2-i) v_{i+1}, &  &
 \tau_{\lambda} (K_{21}) v_i  = i v_{i-1},
\\
 \tau_{\lambda} (K_{11}) \overline{v_i} & = -(\lambda_2+i) \overline{v_i}, &  &
 \tau_{\lambda} (K_{22}) \overline{v_i}  = -(\lambda_1-i) \overline{v_i}, \\
 \tau_{\lambda} (K_{12}) \overline{v_i} & = -i \overline{v_{i-1}}, &  &
 \tau_{\lambda} (K_{21}) \overline{v_i}  = -(\lambda_1-\lambda_2-i) \overline{v_{i+1}}.
\end{alignat*}

\medskip 

When $ \lambda = \lambda^*  = (\lambda_1, -\lambda_1) $, the representation $\tau_{\lambda}$ has an irreducible decomposition
$ \tau_{\lambda} = \tau_{\lambda}^+ \oplus \tau_{\lambda}^-. $ 
A basis of the representation space $V_{\lambda}^{\pm} $ of $ \tau_{\lambda}^{\pm} $ is 
$ \{v_{\lambda,i}^{\pm} \equiv v_i^{\pm} = v_{\la,i} \pm (-1)^i \overline{v_{\la, 2\la_1-i}} \mid 0 \le i \le  2\lambda_1 \} $
where the $K$-actions are given by 
\begin{align*}
\tau_{\lambda}^{\pm}(k_0) v_i^{\pm} & = \sum_{j=0}^{2\lambda_1} c_{i,j}^{\lambda}(k_0) v_j^{\pm}, 
& \tau_{\lambda}^+(\gamma_0) v_i^{+} &= (-1)^i v_{2\lambda_1-i}^{+}, 
& \tau_{\lambda}^-(\gamma_0) v_i^{-} &= (-1)^{i+1} v_{2\lambda_1-i}^{-}
\end{align*}
for $ k_0 \in K_0. $
Note that the actions of $ K_{11} $, $ K_{22} $, $ K_{12} $ and $ K_{21} $ on $ v_i^{\pm} $ are given by
the same formulas as those on $ v_i $ in the above.

The irreducible representations of $K$ are exhausted by the set
\begin{align*}
 \{ \tau_{(\lambda_1,\lambda_2)} \mid \lambda_1 \ge \lambda_2 \ge -\lambda_1+1 \} 
  \cup \{ \tau_{(\lambda_1,-\lambda_1)}^+  \mid \lambda_1 \ge 0\} \cup  
\{ \tau_{(\lambda_1,-\lambda_1)}^-  \mid \lambda_1 \ge 0\}.
\end{align*}

Let us introduce a basis 
$\{ u_{\lambda,i} \equiv u_i , \overline{u_{\lambda,i}}  \equiv \overline{u_i} \mid 0 \le i \le \lambda_1-\lambda_2\} $ 
of $V_{\la} $ 
and
$\{ u_{\lambda,i}^{\pm} \equiv u_i^{\pm} \mid  0 \le i \le 2\lambda_1\} $ 
of $V_{\lambda}^{\pm}  $ by 
\begin{align*}
 u_{i} & := 2^{(\la_1-\la_2)/2}   (\sqrt{-1})^{\la_2}  \tau_{\la} ( b_0 )  v_{i}, 
\\
 \overline{u_{i}} & := 2^{(\la_1-\la_2)/2} (\sqrt{-1})^{\la_2}  
   \tau_{\la} ( \gamma_0 b_0 \gamma_0 ) \overline{v_{i}}, 
\\
 u_{i}^{\pm} & := (-2\sqrt{-1})^{\la_1}  \tau_{\la}^{\pm} ( b_0 ) v_{i}^{\pm}.
\end{align*}
In view of $ c_{i,j}^{\la}(b_0^{-1} k_0 b_0 ) = d_{i,j}^{\la}(k_0) $, we can see that 
\begin{align*}
 \tau_{\lambda}(k_0) u_i^{} &= \sum_{j=0}^{\lambda_1-\lambda_2}  d_{i,j}^{\lambda}(k_0) u_j^{}, 
& 
 \tau_{\lambda}(\gamma_0) u_i^{} &= \overline{u_{i}},  
\\
 \tau_{\lambda}(k_0) \overline{u_i} &= \sum_{j=0}^{\lambda_1-\lambda_2} 
    d_{i,j}^{\la} (\gamma_0 k_0 \gamma_0) \overline{u_j}  = 
   \sum_{j=0}^{\lambda_1-\lambda_2}\overline{d_{i,j}^{\lambda}(\gamma_2 k_0 \gamma_2)} \overline{u_j},
&
\tau_{\lambda}(\gamma_0) \overline{u_{i}} & = u_i
\end{align*}
and 
\begin{align*}
\tau_{\lambda}^{\pm}(k_0) u_i^{\pm} & = \sum_{j=0}^{2\lambda_1} d_{i,j}^{\lambda}(k_0) u_j^{\pm}, 
& \tau_{\lambda}^+(\gamma_0) u_i^{+} &=  (-1)^{i+\la_1}  u_{i}^{+},  
& \tau_{\lambda}^-(\gamma_0) u_i^{-} &=  (-1)^{i+\la_1+1}  u_{i}^{-} 
\end{align*}
for $ k_0 \in K_0. $
Here $ \gamma_2 = {\rm diag}(1,-1,1,-1). $

Further, we introduce a basis 
$\{ w_{\lambda,i} \equiv w_i , \overline{w_{\lambda,i}}  \equiv \overline{w_i} \mid 0 \le i \le \lambda_1-\lambda_2\} $ 
of $V_{\la} $ 
and
$\{ w_{\lambda,i}^{\pm} \equiv w_i^{\pm} \mid  0 \le i \le 2\lambda_1\} $ 
of $V_{\lambda}^{\pm}  $ by using $ \alpha_{i,j}^m \in \C $ introduced in the previous subsection.
\begin{itemize}
\item 
When $ \la_1-\la_2  $ is even, we set $ m = (\la_1-\la_2)/2 $ and
\begin{align*}
 w_{2i+\delta} & := \sum_{0 \le j \le m-\delta} \alpha_{i,j}^{m-\delta} v_{2j+\delta},  & 
 \overline{w_{2i+\delta}} & := \sum_{0 \le j \le m-\delta} \alpha_{i,j}^{m-\delta} \overline{v_{2j+\delta}}.
\end{align*}
\item 
When $ \la_1-\la_2$ is odd, we set $ m = (\la_1-\la_2-1)/2 $ and
\begin{align*}
 w_{2i+\delta} & := \sum_{0 \le j \le m} \alpha_{i,j}^{m} v_{2j+\delta}, & 
 \overline{w_{2i+\delta}} & := \sum_{0 \le j \le m} \alpha_{i,j}^{m} \overline{v_{2j+\delta}}.
\end{align*}
\item When $ \la = (\la_1, -\la_1) $, we set $ m = \la_1 $ and 
\begin{align*}
 w_{2i+\delta}^{\pm} & := \sum_{0 \le j \le m-\delta} \alpha_{i,j}^{m-\delta} v_{2j+\delta}^{\pm}.
\end{align*}
\end{itemize}

\begin{lem} \label{lem:sum_vw}
Let $ a,b,d \in \C $ be complex numbers satisfying $ d=a+b$ and $ d^{-1} = a-b $. Then we have the following.
\begin{enumthm}
\item For $ \delta \in \{0,1\} $ with $ \la_1-\delta \ge 0 $, we have 
\begin{align*}
  \sum_{0 \le j \le \la_1-\delta} \binom{\la_1-\delta}{j} d^{\la_1-2j-\delta} v_{(\la_1,-\la_1),2j+\delta}^{\pm} 
   = \sum_{0 \le i \le \la_1-\delta} \binom{\la_1-\delta}{i} a^{\la_1-i-\delta} b^i w_{(\la_1,-\la_1), 2i+\delta}^{\pm}. 
\end{align*} 
\item We have 
\begin{align*}
&  \sum_{0 \le j \le \la_1} (\la_1-2j) \binom{\la_1}{j} d^{\la_1-2j} v_{(\la_1,-\la_1),2j}^{\pm} 
\\
&  = \la_1 \sum_{0\le i \le \la_1} \biggl\{ \binom{\la_1}{i} a^{\la_1-i+1} b^{i-1} 
 - \binom{\la_1-1}{i} a^{\la_1-i-1} b^{i-1} \biggr\} w_{(\la_1,-\la_1),2i}^{\pm}. 
\end{align*}
\item For $ \delta \in \{0,1\} $, we have
\begin{align*}
   \sum_{0 \le j \le \la_1} \binom{\la_1}{j} d^{\la_1-2j} v_{(\la_1+1,-\la_1),2j+\delta}
& = \sum_{0 \le i \le \la_1} \binom{\la_1}{i} a^{\la_1-i} b^{i} w_{(\la_1+1,-\la_1),2i+\delta},
\\
   \sum_{0 \le j \le \la_1} \binom{\la_1}{j} d^{-\la_1+2j} \overline{v_{(\la_1+1,-\la_1),2j+\delta}}
& = \sum_{0 \le i \le \la_1} (-1)^i \binom{\la_1}{i} a^{\la_1-i} b^{i} \overline{w_{(\la_1+1,-\la_1),2i+\delta}}.
\end{align*}
\end{enumthm}
\end{lem}

\bpf
Use the identity
\[
 \sum_{0 \le i \le n} \binom{n}{i} a^{n-i} b^i (y-x)^i (x+y)^{n-i} = (d^{-1} x+d y)^n.
\]
\epf

\subsection{Decompositions of tensor products}
\label{subsec:CGC}
For our later use we describe decompositions of tensor products
$ V_{\lambda}^{\rm o} \otimes V_{\lambda'}^{\rm o} $ and $ \p_{\pm} \otimes V_{\lambda}^{\rm o} $.
Let  $ \lambda' = (\lambda_1', \lambda_2'),   \lambda'' = (\lambda_1'', \lambda_2'') \in \Lambda $
with $ \lambda_1'-\lambda_2' \ge \lambda_1''-\lambda_2'' $.
It is known that the tensor product $ V_{\lambda'}^{\rm o} \otimes V_{\lambda''}^{\rm o} $ has the irreducible decomposition
\begin{align} \label{tensor}
 V_{\lambda'}^{\rm o} \otimes V_{\lambda''}^{\rm o} \cong  \bigoplus_{i=0}^{\lambda_1''-\lambda_2''} 
   V_{(\lambda_1'+\lambda_1''-i, \lambda_2'+\lambda_2'' +i)}^{\rm o}.
\end{align}

Via the adjoint representation of $K_0$, both $ \p_{\pm } $ become $K_0$-modules, and we have isomorphisms
$ \p_+ \cong V_{(2,0)}^{\rm o} $ and $\p_- \cong V_{(0,-2)}^{\rm o} $. The correspondences of the basis are as follows:
\begin{align*}
   (X_{(0,2)}, X_{(1,1)}, X_{(2,0)}) & \mapsto (v_{(2,0),0}^{\rm o}, 2v_{(2,0),1}^{\rm o}, v_{(2,0),2}^{\rm o}); \\ 
   (X_{(-2,0)}, X_{(-1,-1)}, X_{(0,-2)}) & \mapsto (v_{(0,-2),0}^{\rm o}, -2v_{(0,-2),1}^{\rm o}, v_{(0,-2),2}^{\rm o}).
\end{align*} 
Here are the adjoint actions of $ \kappa(E_{ij}^{(2)}) $ on $ X_{\pm \beta} \in \p_{\pm} $.

\begin{center}
\begin{tabular}{ccccc} \toprule 
 & $ \kappa(E_{11}^{(2)}) $ & $ \kappa(E_{22}^{(2)}) $ & $ \kappa(E_{12}^{(2)}) $ & $ \kappa(E_{21}^{(2)}) $ \\ \midrule 
$ X_{(2,0)} $  &  $2X_{(2,0)}$  &  $0$  &  $0$  &  $ X_{(1,1)} $  \\ 
$ X_{(1,1)} $  &  $X_{(1,1)}$  &  $X_{(1,1)}$  &  $ 2X_{(2,0)}$  &  $ 2X_{(0,2)}$  \\  
$ X_{(0,2)} $  &  $0$  &  $2X_{(0,2)}$  &  $ X_{(1,1)} $  &  $ 0 $ \\ \bottomrule
\end{tabular}
\end{center}

\medskip 

\begin{center}

\begin{tabular}{ccccc} \toprule 
& $ \kappa(E_{11}^{(2)}) $ & $ \kappa(E_{22}^{(2)}) $ & $ \kappa(E_{12}^{(2)}) $ & $ \kappa(E_{21}^{(2)}) $ \\ \midrule 
$ X_{(-2,0)} $  &  $-2X_{(-2,0)}$  &  $0$  &  $-X_{(-1,-1)}$  &  $ 0 $
\\ 
$ X_{(-1,-1)} $  &  $-X_{(-1,-1)}$  &  $-X_{(-1,-1)}$  &  $-2X_{(0,-2)}$  &  $ -2X_{(-2,0)}$
\\ 
$ X_{(0,-2)} $  &  $0$  &  $-2X_{(0,-2)}$  &  $ 0 $  &  $ -X_{(-1,-1)} $
\\ \bottomrule
\end{tabular}
\end{center}

\medskip

For $ \lambda = (\lambda_1, \lambda_2) \in \Lambda $, the tensor products $\p_{\pm} \otimes V_{\lambda}^{\rm o} $
have the irreducible decompositions 
\begin{align*}
  \p_+ \otimes V_{\lambda}^{\rm o} \cong \bigoplus_{\beta \in \Delta_n^+} V_{\lambda + \beta}^{\rm o}
  = \begin{cases} V_{\lambda+(2,0)}^{\rm o} \oplus V_{\lambda+(1,1)}^{\rm o} \oplus 
    V_{\lambda+(0,2)}^{\rm o}  & \mbox{ if } \lambda_1>\lambda_2+1; \\
    V_{\lambda+(2,0)}^{\rm o} \oplus V_{\lambda+(1,1)}^{\rm o} & \mbox{ if } \lambda_1 =\lambda_2+1;
\\ V_{\lambda+(2,0)}^{\rm o} & \mbox{ if } \lambda_1 = \lambda_2, \end{cases}
\end{align*} 
and 
\begin{align*}
  \p_- \otimes V_{\lambda}^{\rm o} \cong \bigoplus_{\beta \in \Delta_n^+} V_{\lambda - \beta}^{\rm o}
  = \begin{cases} V_{\lambda-(0,2)}^{\rm o} \oplus V_{\lambda-(1,1)}^{\rm o} \oplus V_{\lambda-(2,0)}^{\rm o} & \mbox{ if } \lambda_1>\lambda_2+1; \\
  V_{\lambda-(0,2)}^{\rm o} \oplus V_{\lambda-(1,1)}^{\rm o}  & \mbox{ if } \lambda_1 = \lambda_2+1;
 \\ V_{\lambda-(0,2)}^{\rm o} & \mbox{ if } \lambda_1 = \lambda_2. \end{cases}
\end{align*}

\begin{lem}
\label{lem:K0_injector}
For $ \la = (\la_1,\la_2) \in \Lambda$ and $ \beta \in \{ (2,0), (1,1), (0,2)\} $ with $ \lambda \pm \beta \in \Lambda $, 
we define $\C$-linear maps 
$ I_{\la, \pm \beta}^{\rm o}: V_{\lambda \pm \beta}^{\rm o} \to \p_{\pm} \otimes V_{\lambda}^{\rm o} $ 
as follows:
\begin{enumthm} 
\item 
When $ \beta = (2,0) $, we set 
\begin{align*}
  I_{\la, \beta}^{\rm o} (v_{\la+\beta, i}^{\rm o}) 
& = a_i X_{(2,0)} \otimes v_{\la, i-2}^{\rm o} + b_i X_{(1,1)} \otimes v_{\la,i-1}^{\rm o} + c_i X_{(0,2)} \otimes v_{\la,i}^{\rm o}
\end{align*}
for $0\le i \le \la_1-\la_2+2$, and 
\begin{align*}
  I_{\la, -\beta}^{\rm o} (v_{\la-\beta, i}^{\rm o}) 
& = X_{(0,-2)} \otimes v_{\la, i}^{\rm o} + X_{(-1,-1)} \otimes v_{\la,i+1}^{\rm o} +  X_{(-2,0)} \otimes v_{\la,i+2}^{\rm o}
\end{align*}
for $0\le i \le \la_1-\la_2-2$.
\item
When $ \beta = (1,1) $, we set 
\begin{align*}
  I_{\la, \beta}^{\rm o} (v_{\la+\beta, i}^{\rm o}) 
& = a_i' X_{(2,0)} \otimes v_{\la, i-1}^{\rm o} + b_i' X_{(1,1)} \otimes v_{\la,i}^{\rm o} + c_i' X_{(0,2)} \otimes v_{\la,i+1}^{\rm o}
\end{align*}
and 
\begin{align*}
  I_{\la, -\beta}^{\rm o} (v_{\la-\beta, i}^{\rm o}) 
& = a_i' X_{(0,-2)} \otimes v_{\la, i-1}^{\rm o} - b_i' X_{(-1,-1)} \otimes v_{\la,i}^{\rm o} + c_i' X_{(-2,0)} \otimes v_{\la,i+1}^{\rm o}
\end{align*}
for $0\le i \le \la_1-\la_2$.
\item 
When $ \beta = (0,2) $, we set  
\begin{align*}
  I_{\la, \beta}^{\rm o} (v_{\la+\beta, i}^{\rm o}) 
& = X_{(2,0)} \otimes v_{\la, i}^{\rm o} - X_{(1,1)} \otimes v_{\la,i+1}^{\rm o} +  X_{(0,2)} \otimes v_{\la,i+2}^{\rm o}
\end{align*}
for $0\le i \le \la_1-\la_2-2$, and  
\begin{align*}
  I_{\la, -\beta}^{\rm o} (v_{\la-\beta, i}^{\rm o}) 
& = a_i X_{(0,-2)} \otimes v_{\la, i-2}^{\rm o} - b_i X_{(-1,-1)} \otimes v_{\la,i-1}^{\rm o} + c_i X_{(-2,0)} \otimes v_{\la,i}^{\rm o} 
\end{align*}
for  $0\le i \le \la_1-\la_2+2$.
\end{enumthm}
Here we set 
\begin{align*}
 a_i &= i(i-1), & b_i & = i(\la_1-\la_2-i+2), & c_i & = (\la_1-\la_2-i+2)(\la_1-\la_2-i+1),  \\
 a_i' &= 2i, & b_i' & = \la_1-\la_2-2i, & c_i' & = -2(\la_1-\la_2-i).
\end{align*}
Then $ I_{\la, \pm \beta}^{\rm o} $ is a $K_0$-homomorphism.
It is nonzero except for the case of $ \la_1 = \la_2 $ and $ \beta = (1,1) $, in which
$ V_{\la \pm \beta}^{\rm o} $ does not occur in $ \p_{\pm} \otimes V_{\la}^{\rm o} $ and
$ I_{\la, \pm \beta}^{\rm o} = 0 $.
If we set 
\begin{align*}
 I_{\la, \beta}^{\circ, *} = \begin{cases}  
   \{(\la_1-\la_2+1)(\la_1-\la_2+2)\}^{-1} I_{\la,\beta}^{\circ} & \text{if $ \beta = (2,0), (0,-2)$}, \\
   \{ 2(\la_1-\la_2)(\la_1-\la_2+2) \}^{-1/2} I_{\la,\beta}^{\circ} & \text{if $ \beta = (1,1), (-1,-1)$}, \\
   \{ (\la_1-\la_2-1)/ (\la_1-\la_2+1) \}^{1/2} I_{\la,\beta}^{\circ} & \text{if $ \beta = (0,2), (-2,0)$}, \end{cases}
\end{align*}
then, except for the case above, we have
$ \langle u,v \rangle = \langle  I_{\la, \beta}^{\circ, *} (u),   I_{\la, \beta}^{\circ, *}(v) \rangle $
for all  $u, v \in V_{\la+\beta}^{\circ} $.
\end{lem}

\bpf
We put $ n = \la_1-\la_2 $.
Since $ K_0 $ is connected, it suffices to show that $ I_{\la, \pm \beta}^{\rm o} $ commutes with the actions of
$ \kappa(E_{ij}^{(2)}) $ $(1 \le i,j \le 2)$, and this can be checked by a direct computation based on
the formulas for $ \tau_{\la}^{\rm o}(E_{ij}^{(2)}) v_{\la,i}^{\rm o} $ in \S \ref{subsec:irred_rep_K0} and the tables above.
For example, when $ \beta = (2,0) $, the image of $ I_{\la,\beta}^{\rm o}(v_{\la+\beta,i}^{\rm o}) $ under the action of
$ \kappa(E_{12}^{(2)}) $ is
\begin{align*}
& \{ (n-i+2) a_i + 2 b_i \} X_{(2,0)} \otimes v_{\la,i-1}^{\rm o}
 + \{ (n-i+1) b_i + c_i \} X_{(1,1)} \otimes v_{\la,i}^{\rm o}
 + (n-i) c_i X_{(0,2)} \otimes v_{\la,i+1}^{\rm o}
\\
& = (n-i+2) ( a_{i+1} X_{(2,0)} \otimes v_{\la,i-1}^{\rm o} + b_{i+1} X_{(1,1)} \otimes v_{\la,i}^{\rm o}
 + c_{i+1} X_{(0,2)} \otimes v_{\la,i+1}^{\rm o} ),
\end{align*}
which coincides with
$ I_{\la,\beta}^{\rm o}( \tau_{\la+\beta}^{\rm o}(E_{12}^{(2)}) v_{\la+\beta,i}^{\rm o} )
 = (n-i+2) I_{\la,\beta}^{\rm o}( v_{\la+\beta,i+1}^{\rm o} ) $.
The other cases are similar.

Let us show the last assertion.
Here the inner products on $ \p_{\pm} $ are those induced from $ V_{(2,0)}^{\rm o} $ and $ V_{(0,-2)}^{\rm o} $
via the isomorphisms above, that is,
$ \{ X_{\pm(2,0)}, X_{\pm(1,1)}, X_{\pm(0,2)} \} $ is an orthogonal basis of $ \p_{\pm} $ with
$ \langle X_{\pm(2,0)}, X_{\pm(2,0)} \rangle = \langle X_{\pm(0,2)}, X_{\pm(0,2)} \rangle = 1 $ and
$ \langle X_{\pm(1,1)}, X_{\pm(1,1)} \rangle = 2 $.
Since $ V_{\la \pm \beta}^{\rm o} $ is irreducible, Schur's lemma tells us that there exists a constant $ c_{\la,\pm \beta} \ge 0 $
such that
$ \langle I_{\la, \pm \beta}^{\rm o}(u), I_{\la, \pm \beta}^{\rm o}(v) \rangle = c_{\la, \pm \beta} \langle u,v \rangle $
for all $ u,v \in V_{\la \pm \beta}^{\rm o} $.
We can determine this constant by taking $ u=v=v_{\la+\beta,i}^{\rm o} $ with $ i = n+2 $, $ n $ and $ 0 $
according as $ \beta = (2,0) $, $ (1,1) $ and $ (0,2) $:
\begin{align*}
 c_{\la,(2,0)} & = a_{n+2}^2 = (n+1)^2(n+2)^2,
\\
 c_{\la,(1,1)} & = (a_n')^2 \langle v_{\la,n-1}^{\rm o}, v_{\la,n-1}^{\rm o} \rangle + 2 (b_n')^2 = 2n(n+2),
\\
 c_{\la,(0,2)} & = 1 + 2 \langle v_{\la,1}^{\rm o}, v_{\la,1}^{\rm o} \rangle
   + \langle v_{\la,2}^{\rm o}, v_{\la,2}^{\rm o} \rangle = \frac{n+1}{n-1}.
\end{align*}
In the same way we have $ c_{\la,(0,-2)} = c_{\la,(2,0)} $, $ c_{\la,(-1,-1)} = c_{\la,(1,1)} $ and
$ c_{\la,(-2,0)} = c_{\la,(0,2)} $.
When $ \la_1 = \la_2 $, we have $ c_{\la, \pm (1,1)} = 0 $, that is, $ I_{\la, \pm (1,1)}^{\rm o} = 0 $.
This is the exceptional case above.
\epf

\section{Representation theory of $G={\rm GSp}_2(\R)$}
\label{sec:generic_rep}

\subsection{Discrete series representations}
\label{subsec:DS}
For $ (\kappa_1, \kappa_2) \in \Z^2 $ with $ \kappa_1 \ge \kappa_2 $, 
let $ D_{(\kappa_1,\kappa_2)} $ be the (limit of) discrete series representation of $G_0 = {\rm Sp}_2(\R) $ 
with Blattner parameter $ (\kappa_1,\kappa_2)  $. 
See \cite{Oda}, \cite{Mo2}, \cite{Mo3} for the precise definition. 
If the Blattner parameter $ (\kappa_1,\kappa_2) $ satisfies 
$ 1- \kappa_1 \le \kappa_2 \le 0 $ or $ 1+\kappa_2 \le -\kappa_1 \le 0 $, 
the representation $ D_{(\kappa_1,\kappa_2)} $ is called large (\cite{Vo}) and has a Whittaker model.

For $ \nu_1 \in \C $,  
let $ D_{(\nu_1,\kappa_1,\kappa_2)} $ be an irreducible Hilbert representation of $G$ such that 
\begin{align*}
  D_{(\nu_1,\kappa_1,\kappa_2)} (t1_4)  & = t^{4\nu_1} \quad (t>0), \\
  D_{(\nu_1,\kappa_1,\kappa_2)}|_{G_0}  & \cong D_{(\kappa_1, \kappa_2)} \oplus D_{(-\kappa_2,-\kappa_1)}.
\end{align*}
We note that 
$ \tau_{(\kappa_1, \kappa_2)} $ is a multiplicity one $K$-type of $ D_{(\nu_1,\kappa_1,\kappa_2)} $.

\subsection{Generalized principal series representations}
\label{subsec:gen_ps}
Let us describe the building block representations of $ {\rm GL}_1(\R) $ and $ {\rm GL}_2(\R) $ as follows.
\begin{itemize}
\item
For $ \nu \in \C $ and $ \delta \in \{0,1\} $, we define a character 
$ \chi_{(\nu, \delta)} $ of ${\rm GL}_1(\R) = \R^{\times}$ by 
\begin{align*}
 \chi_{(\nu,\delta)}(t) & = |t|^{\nu} \Bigl( \frac{t}{|t|} \Bigr)^{\! \delta} 
 \quad ( t \in {\rm GL}_1(\R)  ).
\end{align*}
\item 
For $ \nu \in \C $ and $\kappa \in \Z_{\ge 1} $, let $ (D_{(\nu,\kappa)}, {\mathcal H}_{(\nu,\kappa)} )$ be 
an irreducible Hilbert representation of ${\rm GL}_2(\R) $ such that 
$ D_{(\nu,\kappa)} (t 1_2) = t^{2\nu} $ for $t>0$, and  
$ D_{(\nu,\kappa)} \cong D_{\kappa}^+ \oplus D_{\kappa}^-  $ as $ (\mathfrak{sl}_2(\R), {\rm SO}(2))$-modules.
Here $ D_{\kappa}^{\pm} $ is the (limit of) discrete series representation of $ {\rm SL}_2(\R) $ with the minimal ${\rm SO}(2)$-type
\begin{align*}
 {\rm SO}(2) \ni \begin{pmatrix} \cos \theta & \sin \theta \\ -\sin \theta & \cos \theta \end{pmatrix}
 \to e^{\pm \sqrt{-1} \kappa \theta} \in \C^{\times}.
\end{align*}
\end{itemize}

Let us define generalized principal series representations of $ G $ induced from 
parabolic subgroups $ P_i = N_i L_i $ ($i=0,1,2$) of $ G $. 
Here $ P_i = \Palg_i(\R)$, $ N_i = \Nalg_i(\R) $ and $L_i = \Lalg_i(\R) $ (see \S \ref{subsec:global_zeta}).

Let $ (\sigma_i, U_{\sigma_i}) $ be a Hilbert representation of $L_i$ of the following form.
\begin{itemize}
\item ($i=0$) 
Let 
$ \sigma_0 = \chi_{(\nu_0,\delta_0)} \boxtimes \chi_{(\nu_1,\delta_1)} \boxtimes \chi_{(\nu_2,\delta_2)} $ with 
$ \nu_0,\nu_1,\nu_2 \in \C $, $ \delta_0, \delta_1, \delta_2 \in \{0,1\} $, that is, $ U_{\sigma_0} = \C $ and 
$ \sigma_0( \ell_0(m_0,m_1,m_2) ) = \chi_{(\nu_0,\delta_0)}(m_0) \chi_{(\nu_1,\delta_1)} (m_1) \chi_{(\nu_2,\delta_2)}(m_2) $.
\item ($i=1,2$)
Let 
$ \sigma_i = \chi_{(\nu_1,\delta_1)} \boxtimes D_{(\nu_2,\kappa_2)} $ with 
$ \nu_1, \nu_2 \in \C $, $\delta_1 \in \{0,1\} $, $ \kappa_2 \in \Z_{\ge 1} $, 
that is, $ U_{\sigma_i} = \mathcal{H}_{(\nu_2,\kappa_2)} $ and 
$ \sigma_i( \ell_i (m_1,m_2) ) = \chi_{(\nu_1,\delta_1)} (m_1) D_{(\nu_2,\kappa_2)}(m_2) $.
\end{itemize}
Moreover, we extend the representation $\sigma_i $ to $ P_i = N_i L_i$ by
$ \sigma_i(nm) = \sigma_i(m) $ ($n \in N_i$, $m \in L_i$), and define the function $\rho_i $ on $P_i$ by 
$ \rho_i (p) = | \det ({\rm Ad}_{N_i}(p)) |^{1/2}$ ($p\in P_i$), 
where $ {\rm Ad}_{N_i} $ means the adjoint action on the Lie algebra $\mathfrak{n}_i $ of $ N_i $. 

\medskip

Let $ H(\sigma_i)^0 $ be the space of $U_{\sigma_i} $-valued continuous functions $f$ on $K$ satisfying 
$ f(mk) = \sigma_i(m) f(k) $ $ (m \in K \cap L_i, k \in K ) $,
on which $ G$ acts by 
\begin{align*}
 ( \Pi_{\sigma_i}(g)f)(k) & = \rho_i ( {\bf p}_i(kg)) \sigma_i ( {\bf p}_i(kg) ) f( {\bf k}(kg)) 
& (g \in  G, k \in K, f \in H(\sigma_i)^0).
\end{align*}
Here $ kg = {\bf p}_i(kg) {\bf k}(kg) $ is the decomposition of $ kg$ with respect to the 
decomposition $ G = P_i K $. 
We define a representation $ (\Pi_{\sigma_i}, H(\sigma_i)) $ of $G$ as the completion of 
$ (\Pi_{\sigma_i}, H(\sigma_i)^0) $ with respect to the inner product 
\begin{align*}
 \langle f_1, f_2 \rangle_{H(\sigma_i)} & = \int_{K} \langle f_1(k),  \, f_2(k) \rangle_{\sigma_i} \,dk
& (f_1, f_2 \in H(\sigma_i)^0),
\end{align*}
where $ dk$ is the Haar measure on $K$, and 
$ \langle \ ,\  \rangle_{\sigma_i} $ is the inner product on the Hilbert space $ U_{\sigma_i} $.
We call $ (\Pi_{\sigma_i}, H(\sigma_i)) $ a generalized principal series representation or 
$ P_i $-principal series representation. 
The symbol $ H(\sigma_i)_K$ denotes the subspace of  $H(\sigma_i) $ consisting of all $K$-finite vectors.

According to the result of Vogan \cite[Theorem 6.2 (f)]{Vo},
any irreducible admissible large representation of $G$ is infinitesimally equivalent to
one of the following representations:
\begin{itemize}
\item $ \Pi_{\sigma_0} $ with
$ \sigma_0 = \chi_{(\nu_0,\delta_0)} \boxtimes \chi_{(\nu_1,\delta_1)} \boxtimes \chi_{(\nu_2,\delta_2)} $
such that $ \Pi_{\sigma_0} $ is irreducible;
\item $ \Pi_{\sigma_1} $ with
$ \sigma_1 = \chi_{(\nu_1,\delta_1)} \boxtimes D_{(\nu_2,\kappa_2)} $
such that $ \Pi_{\sigma_1} $ is irreducible;
\item $ \Pi_{\sigma_2} $ with
$ \sigma_2 = \chi_{(\nu_1,\delta_1)} \boxtimes D_{(\nu_2,\kappa_2)} $
such that $ \Pi_{\sigma_2} $ is irreducible;
\item $ D_{(\nu_1, \kappa_1, \kappa_2) } $ with $ 1 - \kappa_1 \le \kappa_2 \le 0 $.
\end{itemize}
Here we note that, although we use the same symbol $ \chi_{(\nu_1,\delta_1)} \boxtimes D_{(\nu_2,\kappa_2)} $
for $ \sigma_1 $ and $ \sigma_2 $, they are representations of the different groups $ L_1 $ and $ L_2 $, respectively.

\subsection{$L$- and $\varepsilon$-factors for generic representations of $G$}
\label{subsec:L_and_varep}

We describe $L$- and $\varepsilon$-factors of the (twisted) spinor and standard $L$-functions on ${\rm GSp}_2(\R)$ 
via the Langlands parameters. 
We refer to \cite[Section 4]{Mo3} for details. 
The Weil group $W_{\R}$ of $\R$ is defined by $ W_{\R}  = \C^{\times} \sqcup (\C^{\times} j) $ 
where $j^2 = -1$ and $ j z j^{-1} = \bar{z} $ for $ z \in \C^{\times} $. 
Here $ \bar{z} $ means the complex conjugate of $z$. 
We define a character $ \phi_{\nu}^{\delta} $ $(\nu \in \C, \delta \in\{0,1\})$ and a two dimensional 
representation $ \phi_{\nu,N} $ $(\nu \in \C, N \in \Z_{>0} )$ of $W_{\R}$ by 
$ \phi_{\nu}^{\delta} (z) = |z|^{2\nu} $, $ \phi_{\nu}^{\delta}(j) = (-1)^{\delta} $
and 
$$
 \phi_{\nu,N}(r e^{\sqrt{-1}\theta}) = \begin{pmatrix} r^{2\nu-N}e^{-\sqrt{-1}N\theta} & \\ & r^{2\nu-N}e^{\sqrt{-1}N\theta} \end{pmatrix},  \ \ \
 \phi_{\nu,N}(j) = \begin{pmatrix} & (-1)^N \\ 1 & \end{pmatrix}, 
$$
respectively.
Then the set of equivalence classes of irreducible continuous representations of $ W_{\R} $ is 
$ \Sigma := \{ \phi_{\nu}^{\delta} \mid \nu \in \C, \delta \in\{0,1\} \} \cup \{ \phi_{\nu,N} \mid \nu \in \C, N \in \Z_{>0} \} $.
For $ \phi \in \Sigma $, 
we attach the $L$-factor $ L(s,\phi) $ and 
$\varepsilon$-factor $ \varepsilon(s,\phi, \psi_1) $ by 
\begin{align*}
 L(s, \phi_{\nu}^{\delta}) & = \Gamma_{\R}(s+\nu+\delta), & 
  \varepsilon(s,\phi_{\nu}^{\delta}, \psi_{1}) & = (\sqrt{-1})^{\delta}, 
\\
 L(s, \phi_{\nu,N}) & = \Gamma_{\C}(s+\nu) , & 
\varepsilon(s,\phi_{\nu,N}, \psi_{1}) & = (\sqrt{-1})^{N+1}.
\end{align*}
Here $\psi_{1} $ is the character of $ \R $ defined by $ \psi_{1} (x) = \exp (2\pi \sqrt{-1} x) $ $ (x \in \R) $. 
We use the notation $ \GR(s) = \pi^{-s/2} \Gamma(s/2) $ and $ \GC(s)= 2(2\pi)^{-s} \Gamma(s) $.
For a finite dimensional semisimple representation $\phi \cong \oplus_{i=1}^m \phi_i $ $ (\phi_i \in \Sigma) $ of $ W_{\R} $,  
we define its $L$- and $\varepsilon$-factors by 
\begin{align*}
  L(s, \phi) & = \prod_{i=1}^{m} L(s,\phi_i), &
 \varepsilon(s,\phi, \psi_1) & = \prod_{i=1}^m \varepsilon(s,\phi_i, \psi_1).
\end{align*}
We also use the symbol $ \phi_{\nu,0} $ $(\nu \in \C)$ for the two dimensional representation of $ W_{\R} $
defined by the same formula as $ \phi_{\nu,N} $ with $ N=0 $.
It is reducible, $ \phi_{\nu,0} \cong \phi_{\nu}^0 \oplus \phi_{\nu}^1 $, and the formulas
$ L(s,\phi_{\nu,N}) = \GC(s+\nu) $ and $ \varepsilon(s,\phi_{\nu,N},\psi_1) = (\sqrt{-1})^{N+1} $
are valid also for $ N=0 $ because of $ \GC(s) = \GR(s) \GR(s+1) $.
This convention is used for the parameters of the limits of discrete series in Lemma \ref{lem:L_and_epsilon} below.

For an irreducible representation $ \Pi $ of $ {\rm GSp}_2(\R) $, 
let $ \phi[\Pi]: W_{\R} \to {\rm GSp}_2(\C) $ be the  Langlands parameter of $ \Pi $. 
Let $ \iota: {\rm GSp}_2(\C) \to {\rm GL}_4(\C) $ be the natural injection.
Let $ \xi = \chi_{(\nu',\delta')} $ be a character of $ \R^{\times} $ (\S \ref{subsec:gen_ps}), and
$ \phi[\xi] = \phi_{\nu'}^{\delta'} $ the corresponding character of $ W_{\R} $.
In view of the decomposition 
\begin{align} \label{phi_tensor}
 \phi_{\nu}^{\delta} \otimes \phi_{\nu'}^{\delta'} & \cong \phi_{\nu+\nu'}^{|\delta-\delta'|}, \\
 \phi_{\nu,N} \otimes \phi_{\nu'}^{\delta'}& \cong \phi_{\nu+\nu',N}, 
\end{align}
we have the 4-dimensional representation 
$ (\iota \circ \phi[\Pi]) \otimes \phi[\xi]: W_{\R} \to {\rm GL}_4(\C) $.
We can define the corresponding $L$-factor $  L(s, \Pi \times \xi, {\rm spin}) $ and $\ve$-factor 
$\ve(s, \Pi \times \xi, {\rm spin}, \psi_{1}) $.

\medskip

To illustrate the standard $L$-functions, we describe a homomorphism $ \rho_5: {\rm GSp}_2(\C) \to {\rm GL}_5(\C) $
(see \cite[A.7]{RS}).
Let $ \{e_1, e_2, e_3, e_4\} $ be the standard basis of the space of column vectors $\C^4$ on which the group 
${\rm GSp}_2(\C)$ acts from the left. 
Set $ \widetilde{V} = \wedge^2 \C^4 $ and $ x_0 = e_1 \wedge e_3 + e_2 \wedge e_4 \in \widetilde{V}. $ 
We define a nondegenerate symmetric bilinear form $ (\ , \ ) $ on $\widetilde{V}$ by 
$ x \wedge y = (x,y) e_1 \wedge e_2 \wedge e_3 \wedge e_4 $ $(x,y \in \widetilde{V})$. 
We set 
$ V = \{ x \in \widetilde{V} \mid (x,x_0) = 0 \} $,
and take a $ \C$-basis of $V$ as follows:
$$ \{ x_1 = e_1 \wedge e_2, \, x_2 = e_1 \wedge e_4,  \, x_3=\tfrac{1}{\sqrt{2}} (e_1 \wedge e_3- e_2 \wedge e_4), 
   \,x_4 = e_2 \wedge e_3,  \, x_5 = e_3 \wedge e_4 \}.
$$ 
We note that $ (x_i,x_j) = \delta_{i,6-j} $.
For $ g \in {\rm GSp}_2(\C)$, we define an action $\rho(g) $ on $\widetilde{V}$ by 
$ \rho(g)( e_i \wedge e_j) = \nu(g)^{-1} (g e_i \wedge g e_j) $,
with the similitude factor $\nu(g) \in \C^{\times} $. 
Then we can see that $ \rho(g) x_0 = x_0 $ and
$ (\rho(g) x, \rho(g)y) = (x,y) $ for $ x,y \in V $ and $ g \in {\rm GSp}_2(\C) $.  
Thus, if we define $ \rho_5(g)\in {\rm GL}_5(\C) $ by 
$ ( \rho(g)x_1, \dotsc, \rho(g)x_5) = (x_1,\dotsc, x_5) \cdot \rho_5(g) $,
then we know that $ \rho_5(g) \in {\rm SO}_5(\C)  = \{ g \in {\rm GL}_5(\C) \mid  {}^t g J_5 g = J_5 \} $ with 
$ J_5 = (\delta_{i,6-j})_{1\le i,j \le 5}  $, and $ \rho_5 $ gives the isomorphism
$ {\rm PGSp}_2(\C) \cong {\rm SO}_5(\C) $.
Through the 5-dimensional representation 
$ (\rho_5 \circ \phi[\Pi]) \otimes \phi[\xi]: W_{\R} \to {\rm GL}_5(\C) $,
we can define the $L$-factor $  L(s, \Pi \times \xi, {\rm std}) $ and $\ve$-factor 
$\ve(s, \Pi \times \xi, {\rm std}, \psi_1) $.

For our later use we explicitly give $ \rho_5(g) $ for some $ g \in {\rm GSp}_2(\C)$:
\begin{align} \label{rho5}
\begin{split}
  \rho_5( \left(\begin{array}{cc|cc}
         &  & \varepsilon &  \\  & &  & \varepsilon \\ \hline
         1  &  &   & \\ &  1 &  &    \end{array} \right) ) 
 & = \begin{pmatrix} & & & & -\varepsilon \\ & & & 1 & \\ & & 1 & & \\
 & 1 & & & \\ -\varepsilon & & & & \end{pmatrix} \ \ (\varepsilon \in \{ \pm 1 \}),  
\\
 \rho_5( \left(\begin{array}{cc|cc}
         & a & &  \\ b & &  & \\ \hline
         &  &   & c \\ &  & d &    \end{array} \right)) & =
 \begin{pmatrix} -b/c& & & & \\ & & & d/c & \\ & &  -1 & & \\ & b/a & & &  \\ &  & & & -d/a \end{pmatrix},
\\
 \rho_5({\rm diag}(a_0a_1,a_0a_2,a_1^{-1},a_2^{-1})) & = {\rm diag}(a_0a_1a_2, a_1a_2^{-1},1,a_1^{-1}a_2, (a_0a_1a_2)^{-1}) \  \
 (a_i \in \C^{\times}).
\end{split}
\end{align}

\begin{lem}  \label{lem:L_and_epsilon}
Let $ \iota $, $ \rho_5 $ be as above.
Let $ \xi = \chi_{(\nu', \delta')} $ with $ \nu' \in \C $ and $ \delta' \in \{0,1\} $.
Then we have the following.
\begin{enumthm}
\item
When $ \Pi \cong D_{(\nu_1, \kappa_1, \kappa_2)} $ $( 1-\kappa_1 \le \kappa_2 \le 0) $, we set $ c = 4\nu_1 $. 
Then we have 
\begin{align*}
 \iota \circ \phi[\Pi] & \cong 
\phi_{(c+\kappa_1-\kappa_2-1)/2, \kappa_1-\kappa_2-1} \oplus 
\phi_{(c+\kappa_1+\kappa_2-1)/2, \kappa_1+\kappa_2-1},  \\
 \rho_5 \circ \phi[\Pi] & \cong
  \phi_0^0 \oplus \phi_{-\kappa_2,-2\kappa_2} \oplus \phi_{\kappa_1-1,2\kappa_1-2}
\end{align*}
and 
\begin{align*}
 L(s,\Pi \times \xi, {\rm spin})
& = \GC(s+\tfrac{c}{2}+\nu' + \tfrac{\kappa_1-\kappa_2-1}{2}) \GC(s+\tfrac{c}{2}+\nu' + \tfrac{\kappa_1+\kappa_2-1}{2}),
\\
 L(s,\Pi \times \xi, {\rm std})
& = \GR(s+\nu'+\delta') \GC(s+\nu'-\kappa_2) \GC(s+\nu'+\kappa_1-1),
\\
 \ve(s,\Pi \times \xi, {\rm spin}, \psi_{1})
& = (-1)^{\kappa_1}, 
\\
 \ve(s,\Pi \times \xi, {\rm std}, \psi_{1})
& = (-1)^{\kappa_1+\kappa_2} (\sqrt{-1})^{\delta'}. 
\end{align*}
\item
When $ \Pi \cong \Pi_{\sigma_0} $ with $ \sigma_0 = \chi_{(\nu_0,\delta_0)} \boxtimes \chi_{(\nu_1,\delta_1)} 
 \boxtimes \chi_{(\nu_2,\delta_2)}$, we set $ c = 2\nu_0-\nu_1-\nu_2 $, 
and define $ \delta_{0,1}, \delta_{0,2}, \delta_{0,1,2} \in \{0,1 \} $ by
$ \delta_{0,1} \equiv \delta_0 + \delta_1 $, $ \delta_{0,2} \equiv \delta_0 + \delta_2 $,
$ \delta_{0,1,2} \equiv \delta_0 + \delta_1 + \delta_2 \pmod{2}$. 
Then we have
\begin{align*}
 \iota \circ \phi[\Pi] & \cong
 \phi_{(c+\nu_1+\nu_2)/2}^{\delta_0} \oplus \phi_{(c-\nu_1+\nu_2)/2}^{\delta_{0,1} } \oplus 
 \phi_{(c+\nu_1-\nu_2)/2}^{\delta_{0,2} } \oplus \phi_{(c-\nu_1-\nu_2)/2}^{\delta_{0,1,2} },
\\ 
 \rho_5 \circ \phi[\Pi] & \cong 
  \phi_0^0 \oplus \phi_{\nu_1}^{\delta_1} \oplus \phi_{\nu_2}^{\delta_2} \oplus \phi_{-\nu_1}^{\delta_1} \oplus \phi_{-\nu_2}^{\delta_2},
\end{align*}
and 
\begin{align*}
  L(s,\Pi \times \xi, {\rm spin}) 
& =
   \GR(s+\tfrac{c}{2}+\nu' + \tfrac{\nu_1+\nu_2}{2} + |\delta_0-\delta'|) \\
& \times    \GR(s+\tfrac{c}{2}+\nu' + \tfrac{-\nu_1+\nu_2}{2} + |\delta_{0,1}-\delta'|) \\
&   \times \GR(s+\tfrac{c}{2}+\nu' + \tfrac{\nu_1-\nu_2}{2} + |\delta_{0,2}-\delta'|) \\
& \times   \GR(s+\tfrac{c}{2}+\nu' - \tfrac{\nu_1+\nu_2}{2} + |\delta_{0,1,2}-\delta'|),
\\
 L(s,\Pi \times \xi, {\rm std}) 
& =  \GR(s+\nu'+\delta')\GR(s+\nu'+\nu_1+|\delta_1-\delta'|) \GR(s+\nu'-\nu_1+|\delta_1-\delta'|) 
\\
& \times \GR(s+\nu'+\nu_2+|\delta_2-\delta'|) \GR(s+\nu'-\nu_2+|\delta_2-\delta'|),
\\
\ve(s,\Pi \times \xi, {\rm spin}, \psi_{1}) & = 
   \begin{cases} 1 & \text{if $ \delta_1 = \delta_2 = 0$}, \\ 
    -1 & \text{otherwise}, 
 \end{cases}
\\
 \ve(s, \Pi \times \xi, {\rm std}, \psi_{1}) &= (-1)^{\delta_1+\delta_2} (\sqrt{-1})^{\delta'}.
\end{align*}
\item
When $ \Pi \cong \Pi_{\sigma_1} $ with $ \sigma_1 = \chi_{(\nu_1,\delta_1)} \boxtimes D_{(\nu_2,\kappa_2)} $, 
we set $ c = \nu_1+2\nu_2 $. Then we have 
\begin{align*}
 \iota \circ \phi[\Pi] & \cong
 \phi_{(c+\nu_1+\kappa_2-1)/2, \kappa_2-1} \oplus \phi_{(c-\nu_1+\kappa_2-1)/2,\kappa_2-1},
\\ 
 \rho_5 \circ \phi[\Pi] & \cong 
  \phi_0^1 \oplus \phi_{\nu_1}^{\delta_1} \oplus \phi_{-\nu_1}^{\delta_1} \oplus \phi_{\kappa_2-1,2(\kappa_2-1)},
\end{align*}
and 
\begin{align*}
  L(s,\Pi \times \xi, {\rm spin}) 
& = \GC(s+\tfrac{c}{2} +\nu' + \tfrac{\nu_1+\kappa_2-1}{2})  \GC(s+\tfrac{c}{2} +\nu' + \tfrac{-\nu_1+\kappa_2-1}{2}),
\\
  L(s,\Pi \times \xi, {\rm std}) 
& = \GR(s+\nu' + 1-\delta') \GR(s+\nu'+ \nu_1 + |\delta_1-\delta'|)  \\
& \times \GR(s+\nu'- \nu_1 +|\delta_1-\delta'|)  \GC(s+\nu' + \kappa_2-1), 
\\
  \ve(s,\Pi \times \xi, {\rm spin}, \psi_{1}) & = (-1)^{\kappa_2}, 
\\
  \ve(s,\Pi \times \xi, {\rm std}, \psi_{1}) & = (-1)^{\delta_1+\kappa_2} (\sqrt{-1})^{\delta'}.
\end{align*}
\item
When $ \Pi \cong \Pi_{\sigma_2} $ with $ \sigma_2 = \chi_{(\nu_1,\delta_1)} \boxtimes D_{(\nu_2,\kappa_2)} $, 
we set $ c = 2\nu_1-2\nu_2 $. Then we have 
\begin{align*}
 \iota \circ \phi[\Pi] & \cong
 \begin{cases}
 \phi_{c/2+ \nu_2}^{\delta_1} \oplus \phi_{c/2-\nu_2}^{\delta_1} \oplus \phi_{(c+\kappa_2-1)/2, \kappa_2-1}
 & \text{if $ \kappa_2 $ is even}, \\
  \phi_{c/2+ \nu_2}^{\delta_1} \oplus \phi_{c/2-\nu_2}^{1-\delta_1} \oplus \phi_{(c+\kappa_2-1)/2, \kappa_2-1}
 & \text{if $ \kappa_2 $ is odd}, \end{cases}
\\  
 \rho_5 \circ \phi[\Pi] & \cong 
  \phi_0^0 \oplus \phi_{\nu_2+(\kappa_2-1)/2, \kappa_2-1} \oplus \phi_{-\nu_2+(\kappa_2-1)/2, \kappa_2-1},
\end{align*}
and 
\begin{align*}
 L(s, \Pi \times \xi, {\rm spin}) 
& = \GC(s+\tfrac{c}{2}+\nu'+\tfrac{\kappa_2-1}{2})  \GR(s+\tfrac{c}{2}+\nu'+ \nu_2 +|\delta_1-\delta'| )\\
& \times \begin{cases}
    \GR(s+\tfrac{c}{2}+\nu'-\nu_2 +|\delta_1-\delta'|) 
     & \text{if $ \kappa_2 $ is even,}
\\
    \GR(s+\tfrac{c}{2}+\nu'-\nu_2 +1-|\delta_1-\delta'|) 
    & \text{if $ \kappa_2 $ is odd},
   \end{cases} 
\\
 L(s, \Pi \times \xi, {\rm std}) 
& = \GR(s+\nu'+\delta')\GC(s+\nu'+\nu_2+ \tfrac{\kappa_2-1}{2})  \GC(s+\nu'-\nu_2 + \tfrac{\kappa_2-1}{2}),
\\
 \ve(s, \Pi \times \xi, {\rm spin}, \psi_{1}) 
 & = \begin{cases} (-1)^{\delta_1+\delta'} (\sqrt{-1})^{\kappa_2} & \text{if $ \kappa_2 $ is even}, \\
   (\sqrt{-1})^{\kappa_2+1} & \text{if $\kappa_2 $ is odd}, \end{cases} 
\\
 \ve(s, \Pi \times \xi, {\rm std}, \psi_{1}) 
 & = (-1)^{\kappa_2} (\sqrt{-1})^{\delta'}.   
\end{align*}
\end{enumthm}
\end{lem}

\bpf
Moriyama \cite[Section 4.1]{Mo3} described the Langlands parameter $ \phi[\Pi] $ and 
the irreducible decomposition of $ \iota \circ \phi[\Pi] $.
\begin{itemize}
\item $ \Pi = D_{(\nu_1,\kappa_1,\kappa_2)} $: 
For $ w \in W_{\R} $ we have
\begin{align*}
 \phi[ D_{(\nu_1,\kappa_1,\kappa_2)} ] (w) 
  = \begin{pmatrix} a_1 & & b_1 & \\ & a_2 & & b_2 \\ c_1 & & d_1 & \\ & c_2 & & d_2 \end{pmatrix}
\end{align*}
with 
\begin{align*}
 \begin{pmatrix} a_1 & b_1 \\ c_1 & d_1 \end{pmatrix} = \phi_{(c+\kappa_1-\kappa_2-1)/2, \kappa_1-\kappa_2-1}(w) , \ \  
\begin{pmatrix} a_2 & b_2 \\ c_2 & d_2 \end{pmatrix} = \phi_{(c+\kappa_1+\kappa_2-1)/2, \kappa_1+\kappa_2-1}(w).
\end{align*}
\item $ \Pi = \Pi_{\sigma_0} $: 
For $ w \in W_{\R} $ we have
\begin{align*}
 \phi[ \Pi_{\sigma_0}](w) = \phi_{\nu_0}^{\delta_0}(w) \, {\rm diag} 
  (1, \phi_{-\nu_2}^{\delta_2}(w), \phi_{-\nu_1-\nu_2}^{\delta_1+\delta_2}(w), \phi_{-\nu_1}^{\delta_1}(w) ). 
\end{align*}
\item $ \Pi = \Pi_{\sigma_1}$:
For $ w \in W_{\R} $ we have
\begin{align*}
 \phi[ \Pi_{\sigma_1} ](w) = \begin{pmatrix} A(w) & \\
    & \phi_{-\nu_1}^{\delta_1}(w) \det ( A(w) ) \, {}^t ( A(w) )^{-1}  \end{pmatrix}
\end{align*}
with $ A(w) = \phi_{(c+\nu_1+\kappa_2-1)/2, \kappa_2-1}(w). $
\item $ \Pi = \Pi_{\sigma_2} $: 
For $ w \in W_{\R} $ we have
\begin{align*}
 \phi[ \Pi_{\sigma_2} ](w) = \begin{pmatrix} \phi_{ \nu_1 }^{\delta_1}(w) & & & \\ & a_2 & & b_2 \\ 
     & & \phi_{ \nu_1-2\nu_2}^{ \tilde{\delta}_1} (w) & \\ & c_2 & & d_2  \end{pmatrix} 
\end{align*}
with 
$ \tilde{\delta}_1 = \begin{cases} \delta_1 & \text{if $ \kappa_2 $ is even}, \\ 1-\delta_1 & \text{if $ \kappa_2 $ is odd}
\end{cases} $ and $
 \begin{pmatrix} a_2 & b_2 \\ c_2 & d_2 \end{pmatrix} 
 = \phi_{\nu_1}^{\delta_1}(w) \, {}^t ( \phi_{\nu_2+(\kappa_2-1)/2, \kappa_2-1}(w))^{-1}. $
\end{itemize}
By using (\ref{rho5}), we know the irreducible decompositions of $ \rho_5 \circ \phi[\Pi] $.
$ L$- and $ \ve$-factors follow from the irreducible decompositions of 
$ \iota \circ \phi[\Pi] $ and $ \rho_5 \circ \phi[\Pi] $, and the decompositions (\ref{phi_tensor}).
\epf

\section{Degenerate principal series representations of $ G $} 
\label{sec:deg_ps}

\subsection{$ K$-structure of degenerate principal series}
\label{subsec:K_str_degps}

For $ i=1,2$, let $ \chi_i = (\chi_i',\chi_i'') $, where $ \chi_i' $ and $\chi_i''$ are characters of $\R^{\times}$.
In this subsection we describe the $ K$-structure of degenerate principal series $ I_i(s,\chi_i) $.
For $ \theta \in \R $, we set
\begin{align*}
 \kappa_{\theta} = \begin{pmatrix} \cos \theta & \sin \theta \\ -\sin \theta & \cos \theta \end{pmatrix} \in {\rm SO}(2)
\end{align*}
and
$ \gamma_1 = {\rm diag}(-1,1,-1,1) $, $ \gamma_2 = {\rm diag}(1,-1,1,-1) $.
Then the group $ L_1 \cap K $ is generated by $ \gamma_0 = \ell_1(-1, {\rm diag}(-1,1)) $, $ \gamma_1 = \ell_1(-1, 1_2) $ and
$ \ell_1(1,\kappa_{\theta}) = \kappa({\rm diag}(1, e^{\sqrt{-1}\theta})) $ $(\theta \in \R)$, and
the group $ L_2 \cap K $ is generated by $ \gamma_0 = \ell_2(-1, 1_2) $, $ \gamma_2 = \ell_2(1, {\rm diag}(1,-1)) $ and
$ \ell_2(1,\kappa_{\theta}) = \kappa(\kappa_{\theta}) $ $(\theta \in \R)$.


\begin{lem} \label{lem:K-type_of_deg_ps1}
For characters $ \chi_1' $ and $\chi_1'' $ of $\R^{\times} $, 
let $ I_1(s,\chi_1=(\chi_1', \chi_1'')) $ be the space of smooth functions $f:G\to \C$ satisfying 
\begin{align*}
 f( n_1 \ell_1(m_1, m_2) g ) = \chi_1'(m_1) \chi_1''(\det m_2) \Bigl( \frac{ m_1^2 }{|\det m_2|} \Bigr)^{\!s+1/2} f(g)  
\end{align*}
for all $ (n_1, m_1, m_2, g) \in N_1 \times  \R^{\times} \times {\rm GL}_2(\R) \times G $.  
The group $G$ acts on $ I_1(s,\chi_1) $ by right translation and we denote by $ I_1(s,\chi_1)_K $ the subspace of 
$ I_1(s,\chi_1) $ consisting of $K$-finite vectors.
\begin{enumthm}
\item
When $ \la= (\la_1,\la_2) \in \Lambda $ with $ \la_1 \ge \la_2 \ge -\la_1+1 $, we have
\begin{align*}
 {\rm Hom}_K( V_{\la}, I_1(s,\chi_1)_K ) 
 = \begin{cases}
  \C \, \hat{\eta}_{1,\la}  & \text{if $ \lambda_2 \le 0 $ and $ \chi_1'(-1) = (-1)^{\lambda_1+ \lambda_2}$}, \\
  \{ 0 \} & \text{otherwise,} \\
 \end{cases}
\end{align*}
where $ \hat{\eta}_{1,\la}(v)(k) = \eta_{1,\la}(\tau_{\lambda}(k) v) $
$(v \in V_{\lambda}, \, k \in K). $
Here $ \eta_{1,\la} : V_{\lambda} \to \C $ is a $\C$-linear map defined by
\begin{align*}
 \eta_{1,\la} (v_{\la,i}) & = \delta_{i,\la_1}, \\
 \eta_{1,\la} (\overline{v_{\la,i}}) & = \chi_1'(-1) \chi_1''(-1) \delta_{i,\la_1}  
\end{align*}
for $ 0 \le i \le \la_1-\la_2. $
\item
When $ \lambda = (\lambda_1,-\lambda_1) \in \Lambda $, we have
\begin{align*}
 {\rm Hom}_K( V_{\lambda}^+, I_1(s,\chi_1)_K ) 
& = \begin{cases}
  \C \, \hat{\eta}_{1,\la}^{+}  & \text{if $\chi_1'(-1) = 1 $ and  $\chi_1''(-1) = (-1)^{\lambda_1}$}, \\
  \{ 0 \} & \text{otherwise,} \\
 \end{cases}
\\
 {\rm Hom}_K( V_{\la}^-, I_1(s,\chi_1)_K ) 
& = \begin{cases}
  \C \hat{\eta}_{1,\la}^{-}  & \text{if $\chi_1'(-1) = 1$ and $ \chi_1''(-1) = (-1)^{\lambda_1+1}$} , \\
  \{ 0 \} & \text{otherwise,} \\
 \end{cases}
\end{align*}
where $ \hat{\eta}_{1,\la}^{\pm} (v)(k) = \eta_{1,\la}^{\pm} (\tau_{\lambda}(k) v) $
$(v \in V_{\lambda}^{\pm}, \, k \in K). $
Here $ \eta_{1,\la}^{\pm} : V_{\lambda}^{\pm} \to \C $ is a $\C$-linear map defined by 
$ \eta_{1,\la}^{\pm} (v_{\lambda,i}^{\pm}) = \delta_{i,\lambda_1} $ $ (0 \le i \le 2\lambda_1) $.
\end{enumthm}
\end{lem}

\bpf 
Let us show (i). 
Let $ \eta \in {\rm Hom}_{L_1 \cap K}(V_{\la}, \C) $, where $ L_1 \cap K $ acts on $ \C $ by the character
$ \ell_1(m_1,m_2) \mapsto \chi_1'(m_1) \chi_1''(\det m_2) $. 
Since the group $ L_1 \cap K $ is generated by $ \gamma_0$, $\gamma_1 $ and  
$\ell_1(1, \kappa_{\theta}) $ $(\theta \in \R)$, we have 
\begin{align} 
 \eta( \tau_{\la} (\gamma_0) v )  & = \chi_1'(-1) \chi_1''(-1) \eta(v),  \label{eta1condition1}\\
 \eta( \tau_{\la} (\gamma_1) v )  & = \chi_1'(-1)  \eta(v),  \label{eta1condition2} \\ 
 \eta( \tau_{\la} ( \ell_1(1 , \kappa_{\theta})) v) & = \eta(v) \label{eta1condition3} 
\end{align}
for all $ v \in V_{\la} $. In view of
\begin{align*}
 \tau_{\la}(\ell_1(1,\kappa_{\theta})) v_{\la,i} & = e^{\sqrt{-1}(\la_1-i)\theta} v_{\la,i}, &
 \tau_{\la}(\ell_1(1,\kappa_{\theta})) \overline{v_{\la,i}} & = e^{-\sqrt{-1}(\la_1-i)\theta} \overline{v_{\la,i}},
\end{align*}
we know from the condition (\ref{eta1condition3}) that
$ \eta(v_i) =\eta(\overline{v_i}) = 0 $ unless $ i = \la_1 $. 
Then we have $ {\rm Hom}_{L_1 \cap K} (V_{\la}, \C) = \{ 0 \} $ unless $ \la_2 \le 0 $. 
By using $ \tau_{\la}(\gamma_1) v_{\la, \la_1} = (-1)^{\la_1+\la_2} v_{\la, \la_1} $ and   
$ \tau_{\la}(\gamma_1) \overline{v_{\la, \la_1}} = (-1)^{\la_1+\la_2} \overline{v_{\la, \la_1}} $, and the condition (\ref{eta1condition2}), 
we know that if $ \chi_1'(-1) \neq (-1)^{\la_1+\la_2} $ then $ \eta = 0 $.
Then, in view of  the condition (\ref{eta1condition1})  we find  
\begin{align*}
 {\rm Hom}_{L_1 \cap K} (V_{(\la_1,\la_2)}, \C)  = \begin{cases} \C \eta_{1,\la} & \text{if $ \la_2 \le 0 $ and $ \chi_1'(-1) = (-1)^{\la_1+\la_2} $}, \\ \{ 0 \} & \text{otherwise}.  \end{cases} 
\end{align*}
Since the map $ \eta \mapsto \hat{\eta} $ with $ \hat{\eta}(v)(k) = \eta(\tau_{\la}(k)v) $ gives the isomorphism
$ {\rm Hom}_{L_1 \cap K}(V_{\la}, \C) \cong {\rm Hom}_K(V_{\la}, I_1(s,\chi_1)_K) $
by the Frobenius reciprocity law, we get our assertion. 
The claim (ii) can be shown similarly.
\epf

\begin{lem} \label{lem:K-type_of_deg_ps2}
For characters $ \chi_2' $ and $\chi_2'' $ of $\R^{\times} $, 
let $ I_2(s,\chi_2=(\chi_2',\chi_2'')) $ be the space of smooth functions $f:G\to \C$ satisfying 
\begin{align*}
 f( n_2 \ell_2(m_1, m_2) g ) = \chi_2'(m_1) \chi_2''(\det m_2) ( |m_1 \det m_2|)^{s+1} f(g)  
\end{align*}
for all $ (n_2, m_1, m_2, g) \in N_2 \times \R^{\times} \times {\rm GL}_2(\R) \times G $.  
The group $G$ acts on $ I_2(s,\chi_2) $ by right translation and we denote by $ I_2(s,\chi_2)_K $ the subspace of 
$ I_2(s,\chi_2) $ consisting of $K$-finite vectors.
\begin{enumthm}
\item
When $ \lambda = (\lambda_1,\lambda_2) \in \Lambda $ with $ \lambda_1 \ge \lambda_2 \ge -\lambda_1+1 $, we have
\begin{align*}
 {\rm Hom}_K( V_{\lambda}, I_2(s,\chi_2)_K ) 
 = \begin{cases}
  \C \hat{\eta}_{2,\la}  & \text{if $\la_1- \la_2  $ is even and $ \chi_2''(-1) = (-1)^{\la_1}$}, \\
  \{ 0 \} & \text{otherwise,} \\
 \end{cases}
\end{align*}
where $ \hat{\eta}_{2,\la} (v)(k) = \eta_{2,\la} (\tau_{\la}(k) v) $
$(v \in V_{\la}, \, k \in K). $
Here $ \eta_{2,\la}: V_{\lambda} \to \C $ is a $\C$-linear map defined by
\begin{align*}
 \eta_{2,\la}(u_{\la,i}) & = \delta_{i,(\la_1-\la_2)/2}, &
 \eta_{2,\la} (\overline{u_{\la,i}}) & =  \chi_2'(-1) \delta_{i,(\la_1-\la_2)/2}  
\end{align*}
for $ 0 \le i \le \la_1-\la_2. $
\item
When $ \lambda = (\lambda_1,-\lambda_1) \in \Lambda $, we have
\begin{align*}
 {\rm Hom}_K( V_{\la}^+, I_2(s,\chi_2)_K ) 
 = \begin{cases}
  \C \hat{\eta}_{2,\la}^+  & \text{if $ \chi_2'(-1) = 1 $ and $ \chi_2''(-1) = (-1)^{\lambda_1}$}, \\
  \{ 0 \} & \text{otherwise,} 
 \end{cases}
\end{align*}
and 
\begin{align*}
 {\rm Hom}_K( V_{\la}^-, I_2(s,\chi_2)_K ) 
 = \begin{cases}
  \C \hat{\eta}_{2,\la}^{-}  & \text{if $ \chi_2'(-1) = -1 $ and $ \chi_2''(-1) = (-1)^{\lambda_1} $}, \\
  \{ 0 \} & \text{otherwise,}  \\
 \end{cases}
\end{align*}
where $ \hat{\eta}_{2,\la}^{\pm} (v)(k) = \eta_{2,\la}^{\pm} (\tau_{\lambda}(k) v) $
$(v \in V_{\lambda}^{\pm}, \, k \in K). $
Here $ \eta_{2,\la}^{\pm}: V_{\lambda}^{\pm} \to \C $ is a $\C$-linear map defined by 
$ \eta_{2,\la}^{\pm}(u_{\lambda,i}^{\pm}) = \delta_{i,\lambda_1} $ $ (0 \le i \le 2\lambda_1) $.
\end{enumthm}
\end{lem}

\bpf 
Note that the group $ L_2 \cap K $ is generated by $ \gamma_0 $, $\gamma_2 $ 
and $ \ell_2(1, \kappa_{\theta} ) $ $(\theta \in \R) $.
In view of 
\begin{align*}
 \tau_{(\la_1,\la_2)} ( \ell_2 (1,\kappa_{\theta})) u_{(\la_1,\la_2),i} & = e^{\sqrt{-1}(-\la_1+\la_2+2i)\theta} u_{(\la_1,\la_2),i}, 
\\ 
 \tau_{(\la_1,\la_2)} ( \ell_2 (1,\kappa_{\theta})) \overline{u_{(\la_1,\la_2),i}} &= e^{\sqrt{-1}(\la_1-\la_2-2i)\theta} 
  \overline{u_{(\la_1,\la_2),i}},
\end{align*}
and $ \tau_{\la}(\gamma_2) u_{\la,i} = (-1)^{\la_2} u_{\la,\la_1-\la_2-i} $,
we can confirm our claim in the same way as in Lemma \ref{lem:K-type_of_deg_ps1}.
Here we use $ \tau_{\la}^{\pm}(\gamma_2) u_{\la,i}^{\pm} = (-1)^{\la_1} u_{\la,2\la_1-i}^{\pm} $ for (ii).
\epf

In Lemmas \ref{lem:gK_str_of_deg_ps1}, \ref{lem:gK_str_of_deg_ps2} and
Corollaries \ref{crl:deg_ps1}, \ref{crl:deg_ps2} below,
we assume that the characters $ \chi_i' $ and $ \chi_i'' $ $(i=1,2)$ are trivial on $ \R_+ $ for simplicity.
For general characters with $ \chi_1'(t) = t^{a_1} $ and $ \chi_2''(t) = t^{b_2} $ $(t \in \R_+)$,
the parameter $ s $ in the formulas there should be replaced with
$ s+a_1/2 $ for $ I_1(s,\chi_1) $ and with $ s+b_2 $ for $ I_2(s,\chi_2) $
(see Remark \ref{rem:general_char}).

\begin{lem} \label{lem:gK_str_of_deg_ps1}
Retain the notation in Lemma \ref{lem:K-type_of_deg_ps1} and put $  \Pi_1 := I_1(s,\chi_1)$. 
Let $ \zeta_{\la, i} = \hat{\eta}_{1,\la}( v_{\la,i}  ) $,
$ \overline{\zeta_{\la, i}} = \hat{\eta}_{1,\la}( \overline{v_{\la,i}}  ) $
and  $ \zeta_{\la,i}^{\pm} = \hat{\eta}_{1,\la}^{\pm} (v_{\la,i}^{\pm}) $.
Then we have the following.
\begin{enumthm}
\item
For $ \la_1 \ge 1 $ and $ 0 \le i \le \la_1+2 $, we have
\begin{align}
\begin{split} \label{eqn:gK_str_of_deg_ps1_1}
& i(i-1) \Pi_1( X_{(2,0)} ) \zeta_{(\la_1,0), i-2} + i(\la_1-i+2) \Pi_1(X_{(1,1)}) \zeta_{(\la_1,0), i-1} \\
&   + (\la_1-i+2)(\la_1-i+1) \Pi_1(X_{(0,2)}) \zeta_{(\la_1,0),i} \\
&   =  (\la_1+1)(\la_1+2)(2s+\la_1+1) \zeta_{(\la_1+2,0),i},  
\end{split}
\\
\begin{split} \label{eqn:gK_str_of_deg_ps1_2}
&  i(i-1)  \Pi_1( X_{(-2,0)} ) \overline{\zeta_{(\la_1,0), i-2}} +i(\la_1-i+2) \Pi_1(X_{(-1,-1)}) \overline{\zeta_{(\la_1,0), i-1}} \\
&  + (\la_1-i+2)(\la_1-i+1) \Pi_1(X_{(0,-2)}) \overline{\zeta_{(\la_1,0),i}} \\
&  =  (\la_1+1)(\la_1+2)(2s+\la_1+1) \overline{\zeta_{(\la_1+2,0),i}}.
\end{split}
\end{align}
For $ 0 \le i \le 2 $, we have 
\begin{align}
\begin{split} \label{eqn:gK_str_of_deg_ps1_3}
& i(i-1) \Pi_1( X_{(2,0)} ) \zeta_{(0,0), i-2}^{\pm} + i(2-i) \Pi_1(X_{(1,1)}) \zeta_{(0,0), i-1}^{\pm} \\
&  + (2-i)(1-i) \Pi_1(X_{(0,2)}) \zeta_{(0,0),i}^{\pm}
  =  2(2s+1) \zeta_{(2,0),i},  
\end{split}
\\
\begin{split} \label{eqn:gK_str_of_deg_ps1_4}
& i(i-1) \Pi_1( X_{(-2,0)} ) \zeta_{(0,0), i-2}^{\pm} + i(2-i) \Pi_1(X_{(-1,-1)}) \zeta_{(0,0), i-1}^{\pm} \\
&  + (2-i)(1-i) \Pi_1(X_{(0,-2)}) \zeta_{(0,0),i}^{\pm}
  = \pm 2(2s+1) \overline{\zeta_{(2,0),i}}.
\end{split}
\end{align}
\item
For $ \la_1 \ge \la_2 \ge -\la_1+3 $ and $ 0 \le i \le \la_1-\la_2 $, we have 
\begin{align} 
\begin{split}\label{eqn:gK_str_of_deg_ps1_5}
& 2i \Pi_1( X_{(0,-2)}) \zeta_{(\la_1,\la_2), i-1} - (\la_1-\la_2-2i) \Pi_1(X_{(-1,-1)}) \zeta_{(\la_1,\la_2),i}  \\
&  -2(\la_1-\la_2-i)  \Pi_1(X_{(-2,0)}) \zeta_{(\la_1,\la_2),i+1} = 2(\la_2-1)(2s-1) \zeta_{(\la_1-1,\la_2-1),i},
\end{split}
\\
\begin{split} \label{eqn:gK_str_of_deg_ps1_6}
& 2i \Pi_1( X_{(0,2)}) \overline{\zeta_{(\la_1,\la_2), i-1}} - (\la_1-\la_2-2i) \Pi_1(X_{(1,1)}) \overline{\zeta_{(\la_1,\la_2),i}}  \\
&  -2(\la_1-\la_2-i)  \Pi_1(X_{(2,0)}) \overline{\zeta_{(\la_1,\la_2),i+1}} = 2(\la_2-1)(2s-1) \overline{\zeta_{(\la_1-1,\la_2-1),i}}.
\end{split}
\end{align}
For $ \la_1 \ge 2 $ and $0\le i \le 2\la_1-2$, we have
\begin{align}
\begin{split}\label{eqn:gK_str_of_deg_ps1_7}
& i \, \Pi_1(X_{(0,-2)}) \zeta_{(\la_1, -\la_1+2), i-1}
 - (\la_1-1-i) \Pi_1(X_{(-1,-1)}) \zeta_{(\la_1,-\la_1+2),i} \\
& -(2\la_1-2-i) \Pi_1(X_{(-2,0)}) \zeta_{(\la_1,-\la_1+2),i+1}
 = -(\la_1-1)(2s-1) \zeta_{(\la_1-1, -\la_1+1),i}^{\pm}.
\end{split}
\end{align}
Here $ \pm $ is the sign such that $ \tau_{(\la_1-1,-\la_1+1)}^{\pm} $ is a $K$-type of $ \Pi_1 $, that is,
$ \chi_1''(-1) = \pm (-1)^{\la_1-1} $.
\end{enumthm}
\end{lem}

\bpf
For $\zeta = \zeta_{\la,i}, \overline{\zeta_{\la,i}}, \zeta_{\la,i}^{\pm} $ and $ X \in \p_{\C} $,
let us compute $ (\Pi_1(X)\zeta)(1) $.  Since
$ (\Pi_1(X) \zeta)(1) = 0 $ $ (X = E_{2e_1}, E_{2e_2}, E_{e_1 \pm e_2}, H_2) $ and
$ (\Pi_1(H_1) \zeta) (1) = (2s+1) \zeta(1) $, we know from (\ref{eqn:p_Iwasawa}) that
\begin{align*}
 (\Pi_1( X_{ \pm (2,0)}) \zeta)(1)
&  = \begin{cases} \{ (2s+1) \pm (\la_2+i)\} \delta_{\la_1,i} & \text{if $ \zeta = \zeta_{\la,i}, \zeta_{\la,i}^{\pm} $}, \\
         \chi_1'(-1) \chi_1''(-1) \{ 2s+1 \mp (\la_2+i) \} \delta_{\la_1,i} & \text{if $\zeta = \overline{\zeta_{\la,i}} $}, \end{cases}
\\
 (\Pi_1( X_{  (1,1)}) \zeta)(1)
&  = \begin{cases} 2i  \delta_{\la_1,i-1} & \text{if $ \zeta = \zeta_{\la,i}, \zeta_{\la,i}^{\pm} $}, \\
         \chi_1'(-1) \chi_1''(-1) \cdot (-2)(\la_1-\la_2-i) \delta_{\la_1,i+1} & \text{if $\zeta = \overline{\zeta_{\la,i}} $}, \end{cases}
\\
 (\Pi_1( X_{ (-1,-1)}) \zeta)(1)
&  = \begin{cases} -2(\la_1-\la_2-i)  \delta_{\la_1,i+1} & \text{if $ \zeta = \zeta_{\la,i}, \zeta_{\la,i}^{\pm} $}, \\
         \chi_1'(-1) \chi_1''(-1) \cdot 2i \delta_{\la_1,i-1} & \text{if $\zeta = \overline{\zeta_{\la,i}} $}, \end{cases}
\\
 (\Pi_1( X_{ \pm (0,2)}) \zeta)(1) &= 0.
\end{align*}

Let us confirm (\ref{eqn:gK_str_of_deg_ps1_1}).
Since the map
$ \p_{\C} \otimes V_{(\la_1,0)} \ni X \otimes v \mapsto \Pi_1(X) \hat{\eta}_{1,(\la_1,0)}(v) \in I_1(s,\chi_1)_K $
is a $K$-homomorphism, Lemma \ref{lem:K0_injector} implies that
the left hand side of (\ref{eqn:gK_str_of_deg_ps1_1}) is the image of $ v_{(\la_1+2,0),i}^{\rm o} $ under
a $K_0$-homomorphism from $ V_{(\la_1+2,0)}^{\rm o} $ to $ I_1(s,\chi_1)_K $, and so is the right hand side.
Because of $ \gamma_0 \in L_1 $, an element of $ I_1(s,\chi_1) $ is determined by its restriction to $ K_0 $, and thus
a $K_0$-homomorphism $ T $ from a $K_0$-module $ (\tau^{\rm o},V) $ to $ I_1(s,\chi_1)_K $ is determined by
the values $ T(v)(1) = T(\tau^{\rm o}(k_0)^{-1} v)(k_0) $ $(v \in V, \, k_0 \in K_0)$ at $ 1 \in K $.
Hence it suffices to compare the values at $ 1 \in K $ of both sides.
By using the values $ (\Pi_1(X) \zeta)(1) $ in the above, the value of the left hand side is
\begin{align*}
 & i(i-1) (2s+i-1) \delta_{\la_1,i-2} + i(\la_1-i+2) \cdot 2(i-1) \delta_{\la_1,i-2} \\
 & = (\la_1+2)(\la_1+1)(2s+\la_1+1) \delta_{\la_1+2,i},
\end{align*}
which coincides with that of the right hand side.
The equations (\ref{eqn:gK_str_of_deg_ps1_3}), (\ref{eqn:gK_str_of_deg_ps1_5}) and (\ref{eqn:gK_str_of_deg_ps1_7})
can be shown similarly. Here we note that $ V_{\la}^{\pm} \cong V_{\la}^{\rm o} $ as $K_0$-modules
for $ \la = (\la_1,-\la_1) $.
The equations (\ref{eqn:gK_str_of_deg_ps1_2}), (\ref{eqn:gK_str_of_deg_ps1_4}) and (\ref{eqn:gK_str_of_deg_ps1_6})
follow from (\ref{eqn:gK_str_of_deg_ps1_1}), (\ref{eqn:gK_str_of_deg_ps1_3}) and (\ref{eqn:gK_str_of_deg_ps1_5}),
respectively, by applying $ \Pi_1(\gamma_0) $, since we have
$ \Pi_1(\gamma_0) \Pi_1(X_{\beta}) \Pi_1(\gamma_0)^{-1} = \Pi_1(X_{-\beta}) $,
$ \Pi_1(\gamma_0) \zeta_{\la,i} = \overline{\zeta_{\la,i}} $ and
$ \Pi_1(\gamma_0) \zeta_{(0,0),0}^{\pm} = \pm \zeta_{(0,0),0}^{\pm} $.
\epf

\begin{lem} \label{lem:gK_str_of_deg_ps2}
Retain the notation in Lemma \ref{lem:K-type_of_deg_ps2} and put $  \Pi_2 := I_2(s,\chi_2)$. 
Let $ \zeta_{\la, i} = \hat{\eta}_{2,\la}( v_{\la,i}  ) $,
$ \overline{\zeta_{\la, i}} = \hat{\eta}_{2,\la}( \overline{v_{\la,i}}  ) $
and  $ \zeta_{\la,i}^{\pm} = \hat{\eta}_{2,\la}^{\pm} (v_{\la,i}^{\pm}) $.
Then we have the following.
\begin{enumthm}
\item
For $ \la_1 \ge \la_2 \ge -\la_1+3 $  and $ 0 \le i \le \la_1-\la_2+2 $, we have
\begin{align}
\begin{split} \label{eqn:gK_str_of_deg_ps2_1}
& i(i-1) \Pi_2( X_{(0,-2)} ) \zeta_{(\la_1,\la_2), i-2} - i(\la_1-\la_2-i+2) \Pi_2(X_{(-1,-1)}) \zeta_{(\la_1,\la_2), i-1} \\
&   + (\la_1-\la_2-i+2)(\la_1-\la_2-i+1) \Pi_2(X_{(-2,0)}) \zeta_{(\la_1,\la_2),i} \\
&   =  (\la_1-\la_2+2)^2 (s-\la_2+1) \zeta_{(\la_1, \la_2-2),i},  
\end{split}
\\
\begin{split}
& i(i-1) \Pi_2( X_{(0,2)} ) \overline{\zeta_{(\la_1,\la_2), i-2}} - i(\la_1-\la_2-i+2) \Pi_2(X_{(1,1)}) \overline{\zeta_{(\la_1,\la_2), i-1}} \\
&   + (\la_1-\la_2-i+2)(\la_1-\la_2-i+1) \Pi_2(X_{(2,0)}) \overline{\zeta_{(\la_1,\la_2),i}} \\
&   =  (\la_1-\la_2+2)^2 (s-\la_2+1) \overline{\zeta_{(\la_1, \la_2-2),i}}.
\end{split}
\end{align}
\item
For $ \la_1 \ge 1 $ and $ 0 \le i \le 2\la_1 $, we have
\begin{align*}
&  i(i-1) \Pi_2(X_{(0,-2)}) \zeta_{(\la_1, -\la_1+2),i-2} - i(2\la_1-i) \Pi_2(X_{(-1,-1)}) \zeta_{(\la_1, -\la_1+2),i-1} \\
& + (2\la_1-i)(2\la_1-i-1) \Pi_2(X_{(-2,0)}) \zeta_{(\la_1,-\la_1+2),i}
 = (2\la_1)^2 (s+\la_1-1) \zeta_{(\la_1,-\la_1),i}^{\pm}.
\end{align*}
Here $ \pm $ is the sign such that $ \tau_{(\la_1,-\la_1)}^{\pm} $ is a $K$-type of $ \Pi_2 $, that is,
$ \chi_2'(-1) = \pm 1 $.
\end{enumthm}
\end{lem} 

\bpf
For $\zeta_i = \zeta_{\la,i}, \overline{\zeta_{\la,i}}, \zeta_{\la,i}^{\pm} $ we have
\begin{align*}
 (\Pi_2(X) \zeta_i)(1) & = 0 \ \ \ (X \in \mathfrak{n}), &
 (\Pi_2(H_j) \zeta_i) (1) & = (s+1) \zeta_i(1) \ \ \ (j=1,2).
\end{align*}
Then we know from (\ref{eqn:p_Iwasawa}) that
\begin{align*}
 (\Pi_2( X_{ \pm (2,0)}) \zeta_i)(1)
&  = \begin{cases} \{ (s+1) \pm (\la_2+i)\} \zeta_i(1)  & \text{if $ \zeta_i = \zeta_{\la,i}, \zeta_{\la,i}^{\pm} $}, \\
     \{ (s+1) \mp (\la_2+i)\} \zeta_i(1)     & \text{if $\zeta_i = \overline{\zeta_{\la,i}} $}, \end{cases}
\\
 (\Pi_2( X_{ \pm (0,2)}) \zeta_i)(1)
&  = \begin{cases} \{ (s+1) \pm (\la_1-i)\} \zeta_i(1)  & \text{if $ \zeta_i = \zeta_{\la,i}, \zeta_{\la,i}^{\pm} $}, \\
     \{ (s+1) \mp (\la_1-i)\} \zeta_i(1)     & \text{if $\zeta_i = \overline{\zeta_{\la,i}} $}, \end{cases}
\\
 (\Pi_2(X_{(1,1)})\zeta_i)(1)
& = \begin{cases} 2i \zeta_{i-1}(1) & \text{if $ \zeta_i = \zeta_{\la,i}, \zeta_{\la,i}^{\pm} $}, \\
 -2(\la_1-\la_2-i) \zeta_{i+1}(1) & \text{if $ \zeta_i = \overline{\zeta_{\la,i}} $}, \end{cases}
\\
 (\Pi_2(X_{(-1,-1)})\zeta_i)(1)
& = \begin{cases} -2(\la_1-\la_2-i) \zeta_{i+1}(1) & \text{if $ \zeta_i = \zeta_{\la,i}, \zeta_{\la,i}^{\pm} $}, \\
   2i \zeta_{i-1}(1) & \text{if $ \zeta_i = \overline{\zeta_{\la,i}} $}. \end{cases}
\end{align*}

Let us show (\ref{eqn:gK_str_of_deg_ps2_1}).
As in the proof of Lemma \ref{lem:gK_str_of_deg_ps1}, by Lemma \ref{lem:K0_injector} and $ \gamma_0 \in L_2 $,
it suffices to compare the values at $ 1 \in K $ of both sides of (\ref{eqn:gK_str_of_deg_ps2_1}).
By using the values in the above, the value of the left hand side is
\begin{align*}
 & i(i-1) (s-\la_1+i-1) \zeta_{(\la_1,\la_2),i-2}(1) \\
 & + 2i(\la_1-\la_2-i+2)(\la_1-\la_2-i+1) \zeta_{(\la_1,\la_2),i}(1) \\
 & + (\la_1-\la_2-i+2)(\la_1-\la_2-i+1)(s+1-\la_2-i) \zeta_{(\la_1, \la_2),i} (1).
\end{align*}
Let us compute $ \zeta_{\la,i}(1) = \eta_{2,\la}(v_{\la,i}) $.
We write $ z_{\pm} = x_1 \pm \sqrt{-1} x_2 $. Since $ u_{\la,j} = z_+^j z_-^{\la_1-\la_2-j} $ and 
\begin{align*}
 v_{\la,i} = x_1^i x_2^{\la_1-\la_2-i} 
 = 2^{-(\la_1-\la_2)} (\sqrt{-1})^{-(\la_1-\la_2-i)} (z_+ + z_-)^i (z_+ - z_-)^{\la_1-\la_2-i}, 
\end{align*}
the value $ \zeta_{\la,i}(1) $ is the coefficient of $ u_{\la, (\la_1-\la_2)/2} $ in the expansion of the right hand side 
with respect to the basis $ \{ u_{\la,j} \} $, 
and we can see that
\begin{align*}
 \zeta_{\la,i}(1) = \begin{cases} (-1)^{\frac{i}{2}}  \bigl\{ \bigl(\frac{\la_1-\la_2}{2}\bigr) ! \bigr\}^{-1} \bigl(\frac{-i+1}{2} \bigr)_{(\la_1-\la_2)/2}
 & \text{if $i$ is even}, \\ 0 & \text{if $i$ is odd}. \end{cases}
\end{align*}
Hence both sides of (\ref{eqn:gK_str_of_deg_ps2_1}) vanish at $ 1 \in K $ when $i$ is odd.
When $i$ is even, we know
\begin{align*}
  \frac{ \zeta_{(\la_1,\la_2),i-2}(1) }{ \zeta_{(\la_1,\la_2-2),i}(1) } & = \frac{\la_1-\la_2+2}{i-1}, &
  \frac{ \zeta_{(\la_1,\la_2),i}(1) }{ \zeta_{(\la_1,\la_2-2),i}(1)} & = \frac{\la_1-\la_2+2}{\la_1-\la_2-i+1},
\end{align*}
and therefore the value of the left hand side is equal to $ c \, \zeta_{(\la_1,\la_2-2),i}(1) $ with
\begin{align*}
 c & = (\la_1-\la_2+2) \{ i(s-\la_1+i-1) + (\la_1-\la_2-i+2)(s-\la_2+i+1) \} \\
   & = (\la_1-\la_2+2)^2(s-\la_2+1)
\end{align*}
as desired.
The second equation in (i) follows from (\ref{eqn:gK_str_of_deg_ps2_1}) by applying $ \Pi_2(\gamma_0) $, since we have
$ \Pi_2(\gamma_0) \Pi_2(X_{\beta}) \Pi_2(\gamma_0)^{-1} = \Pi_2(X_{-\beta}) $ and
$ \Pi_2(\gamma_0) \zeta_{\la,i} = \overline{\zeta_{\la,i}} $.

Let us show (ii). We set $ \mu = (\la_1,-\la_1) $.
Since $ V_{\mu}^{\pm} \cong V_{\mu}^{\rm o} $ as $K_0$-modules,
both sides of the equation in (ii) are the images of $ v_{\mu,i}^{\rm o} $ under
$K_0$-homomorphisms from $ V_{\mu}^{\rm o} $ to $ I_2(s,\chi_2)_K $, and
it suffices to compare their values at $ 1 \in K $ again.
Because of $ u_{\mu,j}^{\pm} = (-2\sqrt{-1})^{\la_1} \tau_{\mu}^{\pm}(b_0) v_{\mu,j}^{\pm} $,
the vector $ v_{\mu,i}^{\pm} $ is expressed by $ \{ u_{\mu,j}^{\pm} \} $ in the same way as
$ v_{\la,i} $ by $ \{ u_{\la,j} \} $, and thus the value
$ \zeta_{\mu,i}^{\pm}(1) = \eta_{2,\mu}^{\pm}(v_{\mu,i}^{\pm}) $ is given by the same formula as $ \zeta_{\la,i}(1) $ in the above
with $ \la_1-\la_2 $ replaced by $ 2\la_1 $.
Hence the proof of (\ref{eqn:gK_str_of_deg_ps2_1}) is valid also for $ \la = (\la_1,-\la_1+2) $
if we replace $ \zeta_{(\la_1,\la_2-2),i} $ with $ \zeta_{\mu,i}^{\pm} $, and we get the assertion.
\epf

\medskip 

The following corollaries are immediate from Lemmas \ref{lem:gK_str_of_deg_ps1} and \ref{lem:gK_str_of_deg_ps2}.

\begin{crl} \label{crl:deg_ps1}
Let $ (\tau, V_{\tau}) $ be a $K$-type of $ \Pi_1 = I_1(s,\chi_1) $.
Fix $ \hat{\eta}_{\tau} \in {\rm Hom}_K(V_{\tau}, \Pi_1) $.
For
$ v =  v_{(\la_1,\la_2),i},  \overline{v_{(\la_1,\la_2),i}},  v_{(\la_1,\la_2)=(\la_1, -\la_1),i }^{\pm}  \in V_{\tau} $,
we put
\begin{align*}
 (\tilde{\tau}, \tilde{v})
& = \begin{cases}
   (\tau_{(0,0)}^{+}, v_{(0,0),0}^{+}) & \text{if $\la_1-\la_2$ is even and $ \chi_1''(-1) = 1 $, } \\
   (\tau_{(0,0)}^{-}, v_{(0,0),0}^{-}) & \text{if $\la_1-\la_2$ is even and $ \chi_1''(-1) = -1 $, } \\
   (\tau_{(1,0)}, a v_{(1,0),0} + b v_{(1,0),1}) & \text{if $ \la_1-\la_2$ is odd and $ v = v_{(\la_1,\la_2),i} $}, \\
   (\tau_{(1,0)}, a \overline{ v_{(1,0),0} } + b \overline{ v_{(1,0), 1}} ) &
      \text{if $ \la_1-\la_2$ is odd and $ v = \overline{v_{(\la_1,\la_2),i}} $}.
   \end{cases}
\end{align*}
Then there exist $ \hat{\eta}_{\tilde{\tau}} \in {\rm Hom}_K(V_{\tilde{\tau}},  \Pi_1) $,
$ X \in U({\g_0}_{\C}) $, $a, b \in \C $ and a nonzero constant $c$, which are independent of $s$, such that
\begin{align*}
  \Pi_1(X) \hat{\eta}_{\tilde{\tau}} (\tilde{v})   = c P_1(s) \hat{\eta}_{\tau} (v).
\end{align*}
Here
\begin{align*}
 P_1(s) & = (2s-1)^{|\la_2|} \prod_{i=0}^{ [(\la_1-\la_2-2)/2]}  (2s+ \la_1-\la_2 -2i-1).
\end{align*}
\end{crl}

\begin{crl} \label{crl:deg_ps2}
Let $ (\tau, V_{\tau}) $ be a $K$-type of $ \Pi_2 = I_2(s,\chi_2) $.
Fix $ \hat{\eta}_{\tau} \in {\rm Hom}_K(V_{\tau}, \Pi_2) $.
For
$ v =  v_{(\la_1,\la_2),i},  \overline{v_{(\la_1,\la_2),i}},  v_{(\la_1,\la_2)=(\la_1, -\la_1),i }^{\pm}  \in V_{\tau} $,
we put
\begin{align*}
 (\tilde{\tau}, \tilde{v})
& = \begin{cases}
   (\tau_{(0,0)}^{+}, v_{(0,0),0}^{+}) & \text{if $ \la_1=\la_2=0 $ and $ \chi_2'(-1) = 1 $, } \\
   (\tau_{(0,0)}^{-}, v_{(0,0),0}^{-}) & \text{if $ \la_1=\la_2=0 $ and $ \chi_2'(-1) = -1 $, } \\
   (\tau_{(\la_1,\la_1)}, v_{(\la_1,\la_1),0} )  & \text{if $ \la_1>0 $}.
   \end{cases}
\end{align*}
Then there exist $ \hat{\eta}_{\tilde{\tau}} \in {\rm Hom}_K(V_{\tilde{\tau}}, \Pi_2) $,
$ X, X' \in U({\g_0}_{\C}) $ and a nonzero constant $c$, which are independent of $s$, such that
\begin{align*}
  \Pi_2(X) \hat{\eta}_{\tilde{\tau}} (\tilde{v}) + \Pi_2(X') \hat{\eta}_{\tilde{\tau}} (\tilde{\tau}(\gamma_0) \tilde{v})
  = c P_2(s) \hat{\eta}_{\tau} (v).
\end{align*}
Here
\begin{align*}
 P_2(s) & =  \prod_{i=0}^{ (\la_1-\la_2-2)/2}  (s-\la_1+2i+1).
\end{align*}
\end{crl}

\subsection{Normalizing factors of Eisenstein series}
\label{subsec:normalizing}

For $ \chi_i = (\chi_i' , \chi_i'') $ $(i=1,2)$, we set $ \chi_i^{-1} = ( (\chi_i')^{-1}, (\chi_i'')^{-1}) $,
and define the (local) intertwining operators
$ M_i: I_i(s,\chi_i) \to I_i(1-s, \chi_i^{-1} ) $ $ (i=1,2) $
by
\begin{align*}
 (M_1 f_1)(g) & = ( \chi_1')^{-1}(\nu(g)) (\chi_1'')^{-2} (\nu(g)) \int_{N_1} f_1( \omega_1^{-1} n_1g) \,dn_1,
\\
 (M_2 f_2)(g) & = ( \chi_2')^{-2}(\nu(g)) (\chi_2'')^{2} (\nu(g))\int_{N_2} f_2( \omega_2^{-1} n_2g) \,dn_2.
\end{align*}
Here $ \omega_1 $ and $ \omega_2 $ are the elements given in \S \ref{subsec:global_zeta},
$ \nu(g) $ is the similitude factor, and the Haar measures $ dn_i $ on $ N_i $ are given by
$ dn_1 = dx_0 dx_1 dx_2 $ for $ n_1 = n(x_0,x_1,x_2,0) $ and
$ dn_2 = dx_1 dx_2 dx_3 $ for $ n_2 = n(0,x_1,x_2,x_3) $.
These integrals converge absolutely if $ {\rm Re}(s) $ is sufficiently large, and
are continued meromorphically to the whole $s$-plane.

In this subsection, we assume that the characters $ \chi_i' $ and $ \chi_i'' $ $(i=1,2)$ are trivial on $ \R_+ $ for simplicity.
The general case is reduced to this case by a shift of the parameter $s$ and
a twist by a character of the form $ g \mapsto |\nu(g)|^{t} $ $(t \in \C)$,
as we explain in Remark \ref{rem:general_char} below.

For a $ K $-type $(\tau, V_{\tau}) $ of the degenerate principal series representation $ I_i(s,\chi_i) $ and
$ v \in V_{\tau} $, we define $ f_{i,\tau,v}^{s,\chi_i} \in I_i(s,\chi_i) $ by
\begin{align*}
  f_{1,\tau,v}^{s,\chi_1}  ( n_1 \ell_1(m_1, m_2) k) &= \chi_1' (m_1) \chi_1'' (\det m_2)
        \Bigl( \frac{m_1^2}{ |\det m_2| }\Bigr)^{s+1/2} \hat{\eta}_1(v) (k),
\\
 f_{2,\tau,v}^{s,\chi_2}  ( n_2 \ell_2(m_1, m_2) k) &= \chi_2' (m_1) \chi_2'' (\det m_2) ( |m_1 \det m_2| )^{s+1}
  \hat{\eta}_2(v) (k)
\end{align*}
for $ (n_i,m_1,m_2,k) \in N_i \times {\rm GL}_1(\R) \times {\rm GL}_2(\R) \times K $.
Here $ \hat{\eta}_i: V_{\tau} \to I_i(s,\chi_i)_K $ is the $K$-homomorphism given in
Lemmas \ref{lem:K-type_of_deg_ps1} and \ref{lem:K-type_of_deg_ps2}.
Note that $ \tau $ is also a $K$-type of $ I_i(1-s,\chi_i^{-1}) $.

\begin{lem} \label{lem:Mf_minimal}
\begin{enumthm}
\item 
For $ \tau = \tau_{(0,0)}^{\pm}  $ or $ \tau_{(1,0)} $, 
we have
\begin{align*}
 M_1 f_{1,\tau,v}^{s,\chi_1}(g) = 
 f_{1,\tau,v}^{1-s,\chi_1^{-1}}(g) \times 
\begin{cases}
 \GR(2s-2)/\GR(2s+1)   & \text{if $ (\tau,v) = (\tau_{(0,0)}^{\pm}, v_{(0,0),0}^{\pm}) $}, \\
 (\sqrt{-1}) \GR(2s-1) / \GR(2s+2) & \text{if $ (\tau,v) = (\tau_{(1,0)}, v_{(1,0),i}) $}, \\
 (-\sqrt{-1}) \GR(2s-1) / \GR(2s+2) & \text{if $ (\tau,v) = (\tau_{(1,0)}, \overline{v_{(1,0),i}}) $} 
\end{cases}
\end{align*}
for $ i=0,1$.
\item
For $ \tau  = \tau_{(\la_1,\la_1)} $ or $ \tau_{(\la_1, \la_1) = (0,0)}^{\pm} $ and $ v \in V_{\tau} $, we have 
\begin{align*}
 M_2 f_{2,\tau,v}^{s,\chi_2}(g) = 
  \frac{ 2^{3-2s}  \GR(2s-1) \GR(2s-2) }{\GR(s+\la_1+1) \GR(s-\la_1+1) \GR(s+\la_1) \GR(s-\la_1)} 
  f_{2,\tau,v}^{1-s,\chi_2^{-1}}(g). 
\end{align*}
\end{enumthm}
\end{lem}

\bpf
For $ x \in \R $, we set
\begin{align*}
 r(x) & = \frac{1}{\sqrt{x^2+1}} \begin{pmatrix} 1 & x \\ -x & 1 \end{pmatrix}, &
 e(x) & = \frac{-x+\sqrt{-1}}{\sqrt{x^2+1}}.
\end{align*}
Let us show (i).
For $ g = n_1 \ell_1(m_1, m_2) k_0 $ with $ k_0 \in K_0 $, we have
\begin{align*}
 M_1 f_{1,\tau,v}^{s,\chi_1}(g)
& = (\chi_1')^{-1}(m_1) (\chi_{1}'')^{-1} (\det m_2) \cdot  (m_1^2 / |\det m_2|)^{3/2-s}
   \int_{N_1}  f_{1,\tau,v}^{s,\chi_1}( \omega_1^{-1} n_1 k_0) \, dn_1.
\end{align*}
For $ (x_0,x_1,x_2) \in \R^3 $, we put $ \Delta_i = x_i^2+1 $,
$ x_1' = x_1 - x_0x_2\sqrt{\Delta_1} $ and $ x_2' = x_0x_1 + x_2 \sqrt{\Delta_1} $.
Then the map $ (x_0,x_1,x_2) \mapsto (x_0, x_1'-x_0x_2', x_2') $ is a bijection of $ \R^3 $
whose Jacobian is $ \Delta_0 \Delta_1^{1/2} $, and a direct computation shows that
\begin{align*}
 \omega_1^{-1} n(x_0, x_1'-x_0x_2', x_2', 0) & \in N_1 \, \ell_1 \bigl( (\Delta_0\Delta_1\Delta_2)^{-1/2}, h \bigr) \kappa(u), &
 u & = r(-x_2) \begin{pmatrix} e(x_1) & \\ & 1 \end{pmatrix} r(x_0)
\end{align*}
with some $ h \in {\rm SL}_2(\R) $. Hence we have
\begin{align*}
 \int_{N_1}  f_{1,\tau,v}^{s,\chi_1}( \omega_1^{-1} n_1 k_0) \, dn_1
& = \int_{\R^3} \Delta_0^{-s+1/2} \Delta_1^{-s} \Delta_2^{-s-1/2} \, \eta_1( \tau(\kappa(u)) \tau(k_0) v ) \,dx_0dx_1dx_2.
\end{align*}
When $ \tau = \tau_{(0,0)}^{\pm} $, we have $ \eta_1( \tau(\kappa(u)) \tau(k_0) v ) = \eta_1(\tau(k_0)v) $.
When $ \tau = \tau_{(1,0)} $, we have
\begin{align*}
 \eta_1(\tau(\kappa(u)) v_{(1,0),1}) & = \frac{e(x_1)+x_0x_2}{\sqrt{\Delta_0\Delta_2}}, &
 \eta_1(\tau(\kappa(u)) v_{(1,0),0}) & = \frac{x_0e(x_1)-x_2}{\sqrt{\Delta_0\Delta_2}},
\end{align*}
and the values at $ \overline{v_{(1,0),i}} $ are obtained from these by taking the complex conjugates and
multiplying by $ \chi_1'(-1) \chi_1''(-1) $.
Since $ \int_{\R} x(x^2+1)^{\rho} \,dx = 0 $, the terms which are odd in some $ x_i $ do not contribute to the integral.
Hence we may replace $ \eta_1( \tau(\kappa(u)) \tau(k_0) v ) $ in the integral with
$ \pm \sqrt{-1} (\Delta_0\Delta_1\Delta_2)^{-1/2} \eta_1(\tau(k_0)v) $, where the sign is $ + $ for $ v = v_{(1,0),i} $ and
$ - $ for $ v = \overline{v_{(1,0),i}} $.
Since $ \eta_1(\tau(k_0)v) = f_{1,\tau,v}^{1-s,\chi_1^{-1}}(k_0) $ and
$ \int_{\R} (x^2+1)^{-s} \,dx = \GR(2s-1)/\GR(2s) $, we get the claim (i).

\medskip

Let us show (ii).
For $ g = n_2 \ell_2(m_1, m_2) k_0 $ with $ k_0 \in K_0 $, we have
\begin{align*}
 M_2 f_{2,\tau,v}^{s,\chi_2}(g)
& = (\chi_2')^{-1}(m_1) (\chi_{2}'')^{-1} (\det m_2) \cdot  (|m_1 \det m_2|)^{2-s}
   \int_{N_2}  f_{2,\tau,v}^{s,\chi_2}( \omega_2^{-1} n_2 k_0) \, dn_2.
\end{align*}
For $ (x_1,x_2,x_3) \in \R^3 $, we put $ \Delta_i = x_i^2+1 $.
Then the map $ (x_1,x_2,x_3) \mapsto ( \Delta_2 x_1+x_2^2 x_3, x_2\sqrt{\Delta_3}, x_3) $ is a bijection of $ \R^3 $
whose Jacobian is $ \Delta_2 \Delta_3^{1/2} $, and a direct computation shows that
\begin{gather*}
 \omega_2^{-1} n(0, \Delta_2 x_1+x_2^2 x_3, x_2\sqrt{\Delta_3}, x_3)  \in N_2 \, \ell_2 (1, h) \kappa(u), \\
 u  = \begin{pmatrix} 1 & \\ & e(x_1) \end{pmatrix} \begin{pmatrix} 0 & 1 \\ 1 & 0 \end{pmatrix} r(x_2)
     \begin{pmatrix} 1 & \\ & e(x_3) \end{pmatrix}
\end{gather*}
with some $ h \in {\rm GL}_2(\R) $ such that $ \det h = (\Delta_1 \Delta_2^2 \Delta_3)^{-1/2} $.
The element $ \kappa(u_0) \in K_0 $ acts on $ v_{(\la_1,\la_1),0} $ and $ v_{(0,0),0}^{\pm} $ by the scalar $ (\det u_0)^{\la_1} $,
and on $ \overline{v_{(\la_1,\la_1),0}} $ by $ (\det u_0)^{-\la_1} $.
Since $ \det u = -e(x_1)e(x_3) = (1+\sqrt{-1} x_1)(1+\sqrt{-1} x_3) / \sqrt{\Delta_1 \Delta_3} $, we have
\begin{align*}
& \int_{N_2}  f_{2,\tau,v}^{s,\chi_2}( \omega_2^{-1} n_2 k_0) \, dn_2 \\
& = \eta_2(\tau(k_0)v) \int_{\R^3} \Delta_1^{-(s+1)/2} \Delta_2^{-s} \Delta_3^{-s/2}
   \Bigl( \frac{(1+\sqrt{-1} x_1)(1+\sqrt{-1} x_3)}{ \sqrt{\Delta_1 \Delta_3}} \Bigr)^{\pm \la_1} dx_1 dx_2 dx_3
\end{align*}
for these vectors $ v $, where the sign is $ - $ only for $ v = \overline{v_{(\la_1,\la_1),0}} $.
In view of 
$$ 
 \int_{\R} (1+\sqrt{-1}x)^{-\alpha} (1-\sqrt{-1}x)^{-\beta} \,dx = 2^{2-\alpha-\beta} \frac{ \GR(2\alpha+2\beta-2)}
 {\GR(2\alpha) \GR(2\beta)} \ \ \ ({\rm Re}(\alpha+\beta) > 1), 
$$
the integral on the right hand side does not depend on the sign, and we get the assertion.
\epf

We define normalized intertwining operators $ M_1^* $ and $M_2^* $ by (cf. \cite{Ik1}, \cite{Ik2})
\begin{align*}
 M_1^* & = \gamma(2s-2, \chi_1', \psi_1) M_1,
&
 M_2^* & = \chi_2''(-1) \cdot \gamma(s-1, \chi_2'', \psi_1) \gamma(2s-1, (\chi_2'')^2, \psi_1) M_2.
\end{align*}
Here $ \gamma(s, \chi, \psi_1) = \ve(s,\chi,\psi_1) L(1-s, \chi^{-1})/ L(s,\chi) $ where
$ L(s,\chi) $ and $ \ve(s,\chi,\psi_1) $ are the $L$- and $\ve$-factors for the character $ \chi $ of $\R^{\times} $
defined in \S \ref{subsec:L_and_varep} via the identification of $ \chi_{(\nu,\delta)} $ with the character
$ \phi_{\nu}^{\delta} $ of $ W_{\R} $, that is,
$ L(s,\chi_{(\nu,\delta)}) = \GR(s+\nu+\delta) $ and $ \ve(s,\chi_{(\nu,\delta)},\psi_1) = (\sqrt{-1})^{\delta} $.

\begin{prop} \label{prop:normal_int1}
Let $ \tau = \tau_{(\la_1,\la_2)} $ or $ \tau_{(\la_1,\la_2) = (\la_1,-\la_1)}^{\pm} $ be a $K$-type of 
$ I_1(s, \chi_1) $. We set 
\begin{align*}
  d_{1,\tau}(s) = \GR(2s+\la_1-\la_2+1).
\end{align*} 
For $ v  = v_i \in V_{\tau} $, we set 
\begin{align*}
  \ve_{1,\tau, v}& = \begin{cases} 
  (-1)^{\la_1} & \text{if $ v = v_{(\la_1,\la_2),i} $ or $ v_{(\la_1, -\la_1),i}^{\pm} $}, \\
  (-1)^{\la_2} & \text{if $ v = \overline{v_{(\la_1,\la_2),i}} $}.
 \end{cases}  
\end{align*} 
Then we have 
\begin{align*}
  M_1^* (d_{1,\tau} (s) f_{1,\tau,v}^{s,\chi_1}) = \ve_{1,\tau,v} d_{1,\tau}(1-s) f_{1,\tau,v}^{1-s,\chi_1^{-1}}.
\end{align*}
\end{prop}

\bpf
We first confirm our claim for $ \tau = \tau_{(0,0)}^{\pm}, \tau_{(1,0)} $.
Note that $ \tau_{(0,0)}^{\pm} $ (resp. $ \tau_{(1,0)} $) appears in $ I_1(s, (\chi_1', \chi_1'')) $ only when
$ \chi_1' (-1) = 1 $ (resp. $\chi_1'(-1) = -1 $). Since
\begin{align*}
 \gamma(2s-2, \chi_1', \psi_1)
& =\begin{cases}  \GR(3-2s) / \GR(2s-2) & \text{if $ \chi_1'(-1)= 1 $}, \\
    (\sqrt{-1}) \GR(4-2s) / \GR(2s-1) & \text{if $ \chi_1'(-1) = -1 $}, \end{cases}
\end{align*}
Lemma \ref{lem:Mf_minimal} (i) implies our claim for the above $\tau $.

As in the proof of \cite[Proposition 1.3]{Ik2}, we can reduce the proof for general $ \tau $ to the above cases.
Retain the notation in Corollary \ref{crl:deg_ps1}, and
let $ R(X) $ be the right differentiation by $ X \in U({\g_0}_{\C}) $.
Since $ X $, $ c $ and $ \tilde{v} $ in Corollary \ref{crl:deg_ps1} do not depend on $ s $,
and $ I_1(s,\chi_1) $ and $ I_1(1-s, \chi_1^{-1}) $ have the same $K$-types, we have
\begin{align*}
 R(X) f_{1,\tilde{\tau},\tilde{v}}^{s,\chi_1} & = c P_1(s) f_{1,\tau,v}^{s, \chi_1}, &
 R(X) f_{1,\tilde{\tau},\tilde{v}}^{1-s,\chi_1^{-1}} & = c P_1(1-s) f_{1,\tau,v}^{1-s, \chi_1^{-1}}.
\end{align*}
Since $ M_1^* $ commutes with $ R(X) $, our claim for $ \tilde{\tau} $ implies that
\begin{align*}
 c P_1(s) M_1^* ( f_{1,\tau,v}^{s,\chi_1} )
 = R(X) M_1^* ( f_{1,\tilde{\tau},\tilde{v}}^{s,\chi_1} )
 = \ve_{1,\tilde{\tau},\tilde{v}} \, \frac{ d_{1,\tilde{\tau}}(1-s) }{ d_{1,\tilde{\tau}}(s) }
   \cdot c P_1(1-s) f_{1,\tau,v}^{1-s,\chi_1^{-1}}.
\end{align*}
Thus it is enough to confirm
\begin{align*}
 \frac{ d_{1, \tilde{\tau}}(1-s) }{ d_{1,\tilde{\tau}}(s) } \cdot \ve_{1,\tilde{\tau}, \tilde{v}} \cdot \frac{P_1(1-s)}{P_1(s)}
 = \frac{ d_{1, \tau}(1-s)}{ d_{1,\tau}(s) } \cdot \ve_{1, \tau,v} .
\end{align*}
By the relation $ \GR(s+2) = (2\pi)^{-1} s \GR(s) $, we have
\begin{align*}
 \frac{ d_{1,\tau}(s) }{ d_{1,\tilde{\tau}}(s) }
 = (2\pi)^{-[(\la_1-\la_2)/2]} \prod_{i=0}^{[(\la_1-\la_2-2)/2]} (2s+\la_1-\la_2-2i-1)
 = (2\pi)^{-[(\la_1-\la_2)/2]} \frac{ P_1(s) }{ (2s-1)^{|\la_2|} },
\end{align*}
and thus
\begin{align*}
 \frac{ d_{1, \tilde{\tau}}(1-s) }{ d_{1,\tilde{\tau}}(s) } \cdot \frac{P_1(1-s)}{P_1(s)}
 = (-1)^{\la_2} \frac{ d_{1, \tau}(1-s)}{ d_{1,\tau}(s) }.
\end{align*}
Since $ \ve_{1,\tilde{\tau},\tilde{v}} = 1 $ if $ \la_1-\la_2 $ is even, and
$ \ve_{1,\tilde{\tau},\tilde{v}} = -1 $ (resp. $ 1 $) if $ \la_1-\la_2 $ is odd and $ v = v_{\la,i} $
(resp. $ v = \overline{v_{\la,i}} $),
we have $ (-1)^{\la_2} \ve_{1,\tilde{\tau},\tilde{v}} = \ve_{1,\tau,v} $ in all cases. This completes the proof.
\epf

\begin{prop} \label{prop:normal_int2}
Let $ \tau = \tau_{(\la_1,\la_2)} $ or $ \tau_{(\la_1,\la_2) = (\la_1,-\la_1)}^{\pm} $ be a $K$-type of 
$ I_2(s, \chi_2) $. We set 
\begin{align*}
  d_{2,\tau}(s) = \begin{cases}
  2^s \GR(s+1) \GR(s+\la_1+1) \GR(s+\la_2)  & \text{if $ \la_1 $ is even and $ \la_2 \ge 0$,} \\ 
  2^s \GR(s) \GR(s+\la_1+1) \GR(s+\la_2) & \text{if $ \la_1 $ is odd and $ \la_2 \ge 0 $,} \\
  2^s \GR(s) \GR(s+\la_1+1) \GR(s+|\la_2-1|) & \text{if $ \la_1 $ is even and $ \la_2 < 0$, } \\
  2^s \GR(s+1) \GR(s+\la_1+1) \GR(s+|\la_2-1|) & \text{if $ \la_1 $ is odd and $ \la_2 < 0 $} 
 \end{cases}
\end{align*} 
and
\begin{align*}
  \ve_{2, \tau}& = \begin{cases} 
  1 & \text{if $\la_1 $ is even}, \\
  -\sqrt{-1}  & \text{if $ \la_1 $ is odd}.
 \end{cases}  
\end{align*} 
Then we have 
\begin{align*}
  M_2^* (d_{2,\tau} (s) f_{2,\tau,v}^{s,\chi_2}) = \ve_{2,\tau} d_{2, \tau}(1-s) f_{2,\tau,v}^{1-s,\chi_2^{-1}}.
\end{align*}
\end{prop}

\bpf
We first consider the case of $ \tau = \tau_{(\la_1,\la_1)} $ $(\la_1 \ge 1)$ or $ \tau = \tau_{(0,0)}^{\pm} $ $(\la_1 = 0)$.
Note that these $K$-types appear in $ I_2(s,(\chi_2', \chi_2'')) $ only when $ \chi_2''(-1) = (-1)^{\la_1} $.
We define $ \delta \in \{0,1\} $ by $ \delta \equiv \la_1 \pmod{2} $. Then we have
\begin{align*}
 \gamma(s-1, \chi_2'', \psi_1) & = (\sqrt{-1})^{\delta} \frac{ \GR(2-s+\delta) }{ \GR(s-1+\delta) }, &
 \gamma(2s-1, (\chi_2'')^2, \psi_1) & = \frac{ \GR(2-2s) }{ \GR(2s-1) },
\end{align*}
and Lemma \ref{lem:Mf_minimal} (ii) implies that
\begin{align*}
 M_2^* ( f_{2,\tau,v}^{s,\chi_2} )
 = \frac{ (-\sqrt{-1})^{\delta} \, 2^{3-2s} \GR(2-s+\delta) \GR(2-2s) \GR(2s-2) }
  { \GR(s-1+\delta) \GR(s+\la_1+1) \GR(s-\la_1+1) \GR(s+\la_1) \GR(s-\la_1) } f_{2,\tau,v}^{1-s,\chi_2^{-1}}.
\end{align*}
On the other hand, since $ d_{2,\tau}(s) = 2^s \GR(s+1-\delta) \GR(s+\la_1+1) \GR(s+\la_1) $, we have
\begin{align*}
 \frac{ d_{2,\tau}(1-s) }{ d_{2,\tau}(s) }
 = \frac{ 2^{1-2s} \GR(2-s-\delta) \GR(2-s+\la_1) \GR(1-s+\la_1) }{ \GR(s+1-\delta) \GR(s+\la_1+1) \GR(s+\la_1) }.
\end{align*}
By the formulas $ \Gamma(z+1) = z \Gamma(z) $ and $ \Gamma(z) \Gamma(1-z) = \pi / \sin (\pi z) $, we know
\begin{align*}
 & \GR(s-\la_1) \GR(s-\la_1+1) \GR(1-s+\la_1) \GR(2-s+\la_1) = \frac{ 2 (-1)^{\la_1} }{ \sin (\pi s) }, \\
 & \GR(2-2s) \GR(2s-2) = \frac{ \pi }{ (s-1) \sin (\pi s) }, \qquad
  \frac{ \GR(2-s+\delta) \GR(s+1-\delta) }{ \GR(s-1+\delta) \GR(2-s-\delta) } = (-1)^{\delta} \frac{s-1}{2\pi}.
\end{align*}
Hence we get
$ M_2^* ( d_{2,\tau}(s) f_{2,\tau,v}^{s,\chi_2} ) = (-\sqrt{-1})^{\delta} d_{2,\tau}(1-s) f_{2,\tau,v}^{1-s,\chi_2^{-1}} $
as desired.

Let us consider the general case.
For $ \tau = \tau_{(\la_1,\la_2)} $ or $ \tau_{(\la_1,-\la_1)}^{\pm} $ with $ \la_1 > 0 $,
we take $ \tilde{\tau} = \tau_{(\la_1,\la_1)} $ as in Corollary \ref{crl:deg_ps2}.
Since the claim for $ \tilde{\tau} $ holds for all vectors in $ V_{\tilde{\tau}} $ and $ \ve_{2,\tilde{\tau}} = \ve_{2,\tau} $,
the same argument as in the proof of Proposition \ref{prop:normal_int1} tells us that it is enough to confirm
\begin{align*}
 \frac{ d_{2, \tilde{\tau}}(1-s) }{ d_{2,\tilde{\tau}}(s) } \cdot \frac{P_2(1-s)}{P_2(s)}
 = \frac{ d_{2, \tau}(1-s)}{ d_{2,\tau}(s) }.
\end{align*}
We set $ S = \{ \la_2, \la_2+2, \dotsc, \la_1-2 \} $. Then we have
$$
 \frac{P_2(1-s)}{P_2(s)} = \prod_{\mu \in S} \frac{ s+\mu }{ 1-s+\mu },
$$
and the relation $ \GR(s+2) = (2\pi)^{-1} s \GR(s) $ implies that
$$
 \frac{ d_{2,\tau}(s) }{ d_{2,\tilde{\tau}}(s) }
 = c_{\tau} \prod_{\mu \in S, \, \mu <0} (1-s+\mu) \prod_{\mu \in S, \, \mu \ge 0} (s+\mu)^{-1}
$$
with a nonzero constant $ c_{\tau} $ independent of $s$. Thus we get the identity above.
\epf

\begin{rem} \label{rem:normalized_section}
A $K$-type $ \tau = \tau_{(\la_1,\la_2)} $ or $ \tau_{(\la_1,-\la_1)}^{\pm} $ occurs in $ I_1(s,\chi_1) $
(resp. $ I_2(s,\chi_2) $) only when $ \chi_1'(-1) = (-1)^{\la_1-\la_2} $
(resp. $ \chi_2''(-1) = (-1)^{\la_1} $ and $ \la_1-\la_2 $ is even)
by Lemma \ref{lem:K-type_of_deg_ps1} (resp. Lemma \ref{lem:K-type_of_deg_ps2}).
Then the relations $ \GR(s+2) = (2\pi)^{-1} s \GR(s) $ and $ \GR(2s) = 2^{s-1} \GR(s) \GR(s+1) $ tell us that
\begin{align*}
 & \frac{ d_{1,\tau}(s) }{ L(2s+1, \chi_1') }, &
 & \frac{ d_{2,\tau}(s) }{ L(2s, (\chi_2'')^2) L(s+1, \chi_2'') }
\end{align*}
are polynomials in $ s $.
Hence $ d_{1,\tau}(s) $ and $ d_{2,\tau}(s) $ are the archimedean counterparts of the factors
$ L(2s_1+1,\varpi_{\Pi,v} \xi_{1,v}^2) $ and $ L(2s_2,\xi_{2,v}^2) L(s_2+1, \xi_{2,v}) $
in Proposition \ref{prop:unramified_computation}, and
$ d_{i,\tau}(s) f_{i,\tau,v}^{s,\chi_i} $ $(i=1,2)$ are normalized sections in the sense of Ikeda \cite{Ik2}.
\end{rem}

\begin{rem} \label{rem:general_char}
Let us explain how Propositions \ref{prop:normal_int1} and \ref{prop:normal_int2} are extended to general characters.
For $ i=1,2 $, let $ a_i, b_i $ be the complex numbers such that
$ \chi_i'(t) = t^{a_i} $ and $ \chi_i''(t) = t^{b_i} $ for $ t \in \R_+ $, and define
the character $ \chi_i^{0} = ( \chi_i' |\cdot|^{-a_i}, \chi_i'' |\cdot|^{-b_i} ) $, which satisfies the assumption above.
Since $ |\nu(\ell_1(m_1,m_2))| = |\det m_2| $ and $ |\nu(\ell_2(m_1,m_2))| = |m_1| $, we have
\begin{align*}
 f_{1,\tau,v}^{s,\chi_1}(g) & = |\nu(g)|^{a_1/2+b_1} f_{1,\tau,v}^{s+a_1/2,\chi_1^{0}}(g), &
 f_{2,\tau,v}^{s,\chi_2}(g) & = |\nu(g)|^{a_2-b_2} f_{2,\tau,v}^{s+b_2,\chi_2^{0}}(g)
\end{align*}
for $ g \in G $.
Moreover, the factors $ \gamma(2s-2, \chi_1', \psi_1) $, $ \gamma(s-1, \chi_2'', \psi_1) $ and
$ \gamma(2s-1, (\chi_2'')^2, \psi_1) $ do not change
if we replace $ (s,\chi_1) $ and $ (s,\chi_2) $ with $ (s+a_1/2,\chi_1^{0}) $ and $ (s+b_2,\chi_2^{0}) $, respectively.
Hence, in view of the definition of $ M_i $ and $ \nu(\omega_i) = 1 $,
Propositions \ref{prop:normal_int1} and \ref{prop:normal_int2} for $ \chi_i^{0} $ imply that
\begin{align*}
  M_1^* ( d_{1,\tau} (s+\tfrac{a_1}{2}) f_{1,\tau,v}^{s,\chi_1})
  & = \ve_{1,\tau,v} \, d_{1,\tau}(1-s-\tfrac{a_1}{2}) f_{1,\tau,v}^{1-s,\chi_1^{-1}},
\\
  M_2^* ( d_{2,\tau} (s+b_2) f_{2,\tau,v}^{s,\chi_2})
  & = \ve_{2,\tau} \, d_{2, \tau}(1-s-b_2) f_{2,\tau,v}^{1-s,\chi_2^{-1}}.
\end{align*}
In particular, for the characters
$ \chi_1 = (\varpi_{\Pi} \xi_1^2, \varpi_{\Pi}^{-1} \xi_1^{-1}) $ and $ \chi_2 = (\xi_2,\xi_2) $
appearing in the archimedean zeta integrals (\S \ref{subsec:reduction}), the normalizing factors are
$ d_{1,\tau}(s_1+c/2+\nu_1') $ and $ d_{2,\tau}(s_2+\nu_2') $ in the notation there.
\end{rem}

\section{Explicit formulas for Whittaker functions} 
\label{sec:EF}

In this section we recall explicit formulas of Whittaker functions.

\subsection{Whittaker functions}

A unitary character of the maximal unipotent subgroup $N_0$ of $G $ is of the form
$$
\psi_{(c_0,c_3)}(n(x_0,x_1,x_2,x_3) ) = \exp \{2\pi \sqrt{-1} (c_0x_0+c_3x_3) \}
$$
with real numbers $c_0$ and $c_3$.
In this paper we assume that $\psi_{(c_0,c_3)}$ is nondegenerate, that is, $ c_0c_3 \neq 0.$
For a nondegenerate unitary character $\psi$ of $N_0$,
we denote by $ C^{\infty}(N_0\backslash G, \psi) $ the space of smooth functions $f$ on $G$ satisfying
\[
f(ng) = \psi(n)f(g), \ \ \ \forall (n,g) \in N_0 \times G,
\]
on which $ G $ and $ \g_{\C} $ act by the right translation.
We denote by $ C_{\rm mg}^{\infty}(N_0\backslash G,\psi) $ the subspace of
$ C^{\infty}(N_0\backslash G,\psi) $ consisting of moderate growth functions on $G$.
Let $(\pi,H_{\pi}) $ be an irreducible admissible representation of $G$, and set
$$
 {\mathcal I}_{\pi,\psi}^{\rm mg}
 = {\rm Hom}_{(\g_{\C},K)}(H_{\pi,K}, C^{\infty}_{\rm mg}(N_0\backslash G,\psi)).
$$
We call the space
$$
{\rm Wh}(\pi,\psi)^{\rm mg}
= \{ \Phi(f) \mid \Phi \in {\mathcal I}_{\pi,\psi}^{\rm mg}, \ f \in H_{\pi,K} \}
$$
the Whittaker model of $\pi$, and the functions in ${\rm Wh}(\pi,\psi)^{\rm mg}$ the Whittaker functions for $ \pi $.
Wallach's multiplicity one theorem \cite{Wa} asserts that
$ \dim_{\C} {\mathcal I}_{\pi,\psi}^{\rm mg} \le 1 $.
For a nonzero intertwining operator $\Phi \in {\mathcal I}_{\pi,\psi}^{\rm mg}$ and $ f \in H_{\pi,K} $, we call the image
$$W(f;*) = \Phi(f) \in  {\rm Wh}(\pi,\psi)^{\rm mg} $$
the (moderate growth) {\it Whittaker function corresponding to $f$}.
Let $ (\tau, V_{\tau}) $ be a $K$-type of $ (\pi, H_{\pi}) $ and we denote by $\iota: V_{\tau} \to H_{\pi} $ a $K$-injection.
Since we have
$$
  W(\iota(v); ngk) = \psi(n) W(\iota(\tau(k)v); g), \ \ \ \forall (n,g,k) \in N_0 \times G \times K,
$$
the Iwasawa decomposition $G=N_0AK $ implies that $ W(\iota(v); *) $ is determined by its restriction
$ W(\iota(v); *)|_A $ to $A$. We call $ W(\iota(v);*)|_A $ the {\it radial part} of $W(\iota(v);*)$.

\subsection{Explicit formulas of radial parts of Whittaker functions}
\label{subsec:EF}

For $ z,y_1,y_2 > 0 $, we set
$ a(z; y_1,y_2) = z \,{\rm diag}(y_1 \sqrt{y_2} , \sqrt{y_2} , 1/(y_1 \sqrt{y_2}) , 1/\sqrt{y_2} ) \in A $.
Since any nondegenerate unitary character $ \psi_{(c_0,c_3)} $ of $ N_0 $ is conjugate to $ \psi_{(1,1)} $
by a diagonal matrix in $ G $, we may assume $ c_0= c_3= 1 $.
We shall describe Mellin-Barnes integral representations of the radial parts of Whittaker functions.
In the following propositions, the path of integration $ \int_{p_i} $ is the vertical line from
$ {\rm Re}(p_i) - \sqrt{-1} \infty $ to
$ {\rm Re}(p_i) + \sqrt{-1} \infty $ with sufficiently large real part to keep the poles of the integrand on its left.
The path $ \int_{q_i} $ is the vertical line from
$ {\rm Re}(q_i) - \sqrt{-1} \infty $ to $ {\rm Re}(q_i) + \sqrt{-1} \infty $, whose real part is taken so that
the poles of the Gamma factors of the form $ \Gamma_F(q_i+a) $ are on its left, and
the poles of the Gamma factors of the form $ \Gamma_F(-q_i+a) $ are on its right
$(F=\R, \C)$.
We use the notation
$ \GR(s) = \pi^{-s/2} \Gamma(s/2) $, $ \GC(s)= 2(2\pi)^{-s} \Gamma(s) $ and
the Pochhammer symbol
$ (a)_n = \Gamma(a+n) / \Gamma(a) $.


\begin{prop} {\rm (}\cite{Oda}, \cite{Mo1}{\rm )} \label{prop:EF_DS}
Let $ \Pi = D_{(\nu_1, \kappa_1, \kappa_2)} $ with $ 1-\kappa_1 \le \kappa_2 \le 0 $.
There exists a $K$-homomorphism
$ \varphi_{}: V_{(\kappa_1,\kappa_2)} \to {\rm Wh}(\Pi, \psi_{(1,1)})^{\rm mg} $,
whose radial part is given by
\begin{align*}
 \varphi(v_{(\kappa_1,\kappa_2),i} ) ( a(z; y_1,y_2) ) 
& =  (2\pi \sqrt{-1})^i z^{4\nu_1} y_1^{\kappa_2+i+1} y_2^{(\kappa_1+\kappa_2+1)/2 } \exp(-2\pi y_2) 
\\
& 
 \times \frac{1}{(2\pi \sqrt{-1})^2} \int_{p_2} \int_{p_1}
  (p_1)_{\kappa_1-\kappa_2-i} \GR(p_1)\GR(p_1-2p_2) \\
& \times 
   \GC(p_2+\tfrac12) \GC(p_2-\kappa_2+\tfrac12) \,y_1^{-p_1} y_2^{-p_2} \,dp_1dp_2,
\\
 \varphi(\overline{v_{(\kappa_1,\kappa_2),i}}) ( a(z; y_1,y_2) ) & = 0 
\end{align*}
for $ 0 \le i \le \kappa_1-\kappa_2 $.
\end{prop}


\begin{prop}  {\rm (}\cite{IM}{\rm )}  \label{prop:EF_P0}
Let $ \sigma_0 = \chi_{(\nu_0,\delta_0)} \boxtimes \chi_{(\nu_1,\delta_1)} \boxtimes \chi_{(\nu_2,\delta_2)} $ 
with $ \nu_0, \nu_1,\nu_2 \in \C $, $ \delta_0,\delta_1,\delta_2 \in \{0,1\} $ 
such that the $P_0$-principal series representation $ \Pi_{\sigma_0} $ is irreducible.
Let $ \epsilon_0 = + $ if $ \delta_0 = 0 $ and $ \epsilon_0 = - $ if $ \delta_0 = 1 $, and let
$ (\tau, V_{\tau}) $ be the minimal $K$-type of $\Pi_{\sigma_0} $:
\begin{align*}
\tau 
= \begin{cases} 
  \tau_{(0,0)}^{\epsilon_0}  & \text{if $ (\delta_1, \delta_2 ) =(0,0)$},  \\
  \tau_{(1,1)}     & \text{if $ (\delta_1,\delta_2) = (1,1)$},  \\
  \tau_{(1,0)}     & \text{if $ (\delta_1, \delta_2) = (1,0), (0,1)$}.
\end{cases}
\end{align*}
For $ \alpha_i, \beta_j \in \R $ $(1\le i,j\le 4)$, we set 
\begin{align*} 
&  V^{(\alpha_1,\alpha_2,\alpha_3,\alpha_4)}_{(\beta_1,\beta_2,\beta_3,\beta_4)} (p_1,p_2)  \\
& =  \frac{1}{ (4\pi \sqrt{-1})^2} \int_{q_2} \int_{q_1} \Gamma_{\R}(p_1+\alpha_1)\Gamma_{\R}(p_1-q_1-q_2+\alpha_2) 
 \Gamma_{\R}(p_2-q_1+\alpha_3) \Gamma_{\R} (p_2-q_2+\alpha_4) \\
& \times \Gamma_{\R}(q_1+\tfrac{\nu_1-\nu_2}{2}+\beta_1)  \Gamma_{\R}(q_1-\tfrac{\nu_1-\nu_2}{2}+\beta_2)
   \Gamma_{\R}(q_2+\tfrac{\nu_1+\nu_2}{2}+\beta_3)  \Gamma_{\R}(q_2-\tfrac{\nu_1+\nu_2}{2}+\beta_4) \,dq_1dq_2.
\end{align*}
Then there exists a $K$-homomorphism 
$ \varphi: V_{\tau} \to {\rm Wh}(\Pi_{\sigma_0}, \psi_{(1,1)})^{\rm mg} $,
whose radial part is of the form 
\begin{align*}
 \varphi_{} (v)( a(z;y_1,y_2) ) 
& = z^{2\nu_0-\nu_1-\nu_2} y_1^2 y_2^{3/2} \cdot \frac{1 }{(2\pi \sqrt{-1})^2} \int_{p_2} \int_{p_1} V(v; p_1,p_2) 
 y_1^{-p_1} y_2^{-p_2} \,dp_1 dp_2.
\end{align*}
Here $ V(v; p_1,p_2)  $ is given as follows.
\begin{enumthm}
\item 
When $ (\delta_1,\delta_2) = (0,0) $, we have
$ V(v_{(0,0),0}^{\epsilon_0}; p_1,p_2) = V^{(0,0,0,0)}_{(0,0,0,0)}(p_1,p_2) $.
\item 
When $ (\delta_1,\delta_2) = (1,1) $, we have
\begin{align*}
     V(v_{(1,1),0} + (-1)^{\delta_0}  \overline{v_{(1,1),0}}; p_1,p_2) & =  V^{(1,0,1,0)}_{(0,0,0,0)}(p_1,p_2), \\
     V(v_{(1,1),0} -  (-1)^{\delta_0}  \overline{v_{(1,1),0}}; p_1,p_2) & = V^{(1,0,0,1)}_{(0,0,0,0)}(p_1,p_2).
\end{align*}
\item 
When $ (\delta_1,\delta_2) = (1,0), (0,1)$, we have
\begin{align*}
& V(v_{(1,0),0} + (-1)^{\delta_0} \overline{ v_{(1,0),0}} ; p_1,p_2) \\
& = V^{(0,1,0,0)}_{(\delta_2, \delta_1, 0,1)} (p_1,p_2) + V^{(0,-1,0,0)}_{(1+\delta_1, 1+\delta_2, 0,1)}  (p_1,p_2) +  V^{(0,-1,0,0)}_{(\delta_2,\delta_1,2,1)}  (p_1,p_2),  
\\
& V(v_{(1,0),0} - (-1)^{\delta_0} \overline{ v_{(1,0),0} }; p_1,p_2) \\
& = 
   V^{(0,1,0,0)}_{(\delta_1,\delta_2,1,0)} (p_1,p_2) + V^{(0,-1,0,0)}_{(1+\delta_2,1+\delta_1,1,0)} (p_1,p_2) + V^{(0,-1,0,0)}_{(\delta_1,\delta_2,1,2)} (p_1,p_2), 
\\
& V( v_{(1,0),1} - (-1)^{\delta_0} \overline{ v_{(1,0),1} }; p_1,p_2 )  = (\sqrt{-1}) V^{(1,0,0,0)}_{(\delta_1,\delta_2,1,0)} (p_1,p_2), \\
& V(v_{(1,0),1} + (-1)^{\delta_0} \overline{v_{(1,0),1}}; p_1,p_2)  = (\sqrt{-1}) V^{(1,0,0,0)}_{(\delta_2,\delta_1,0,1)} (p_1,p_2).
\end{align*}
\end{enumthm}
\end{prop}


\begin{prop} {\rm (}\cite{Mo1}, \cite{MO2}, \cite{Mo3}{\rm )} \label{prop:EF_P1} 
Let $ \sigma_1 = \chi_{(\nu_1,\delta_1)} \boxtimes D_{(\nu_2,\kappa_2)} $ with 
$ \nu_1,\nu_2 \in \C $, $ \delta_1 \in \{0,1\} $ and $ \kappa_2 \in \Z_{\ge 1} $ 
such that the $P_1$-principal series representation $ \Pi_{\sigma_1} $ is irreducible. 
We define $ \delta_2 \in \{0,1\} $ by $\kappa_2 \equiv \delta_2 \pmod{2}. $
For $\alpha_1,\alpha_2 \in \R$, we set 
\begin{align*}
 V_{(\alpha_1,\alpha_2)}(p_1,p_2) 
  & = \GR(p_1+\kappa_2-1+\alpha_1)\GR(p_1-2p_2+\alpha_2)\GC(p_2+\tfrac{\nu_1}{2}) \GC(p_2-\tfrac{\nu_1}{2}).
\end{align*}
Then there exists a $K$-homomorphism
$ \varphi: V_{(\kappa_2, \kappa_2-|\delta_1-\delta_2|)} \to {\rm Wh}(\Pi_{\sigma_1}, \psi_{(1,1)})^{\rm mg} $,
whose radial part is of the form 
\begin{align*}
 \varphi(v) ( a(z;y_1,y_2) )  
& = z^{\nu_1+2\nu_2} y_1^2 y_2^{\kappa_2/2+1}  \exp(-2\pi y_2) \\
& \times  \frac{ 1 }{ (2\pi \sqrt{-1})^2 } 
    \int_{p_2} \int_{p_1} V(v; p_1,p_2) y_1^{-p_1} y_2^{-p_2} \,dp_1dp_2.
\end{align*}
Here $ V(v; p_1,p_2)  $ is given as follows.
\begin{enumthm}
\item 
When $ \delta_1 = \delta_2 $, we have 
\begin{align*}
 V(v_{(\kappa_2,\kappa_2),0}; p_1,p_2)  & = V_{(0,0)}(p_1,p_2), & 
 V(\overline{ v_{(\kappa_2,\kappa_2),0}}; p_1,p_2) & = 0.
\end{align*}
\item 
When $ \delta_1 \neq \delta_2 $, we have  
\begin{align*}
 V(v_{(\kappa_2,\kappa_2-1),i}; p_1,p_2)  & = (\sqrt{-1})^i V_{(1-i, i )}(p_1,p_2), &
 V(\overline{ v_{(\kappa_2,\kappa_2-1),i} }; p_1,p_2) & = 0
\end{align*}
for $ i=0,1 $.
\end{enumthm}
\end{prop}

\medskip

Let us add some comments on Proposition \ref{prop:EF_P1}.
The formula (i) is given in \cite[Theorem 3]{Mo1} for $ \kappa_2 \ge 2 $, and
the formulas (ii) are deduced from the results of Miyazaki and Oda \cite{MO2}.
Both of them are stated in \cite[(5.14), (5.15)]{Mo3} for $ \kappa_2 \ge 1 $.
There the Whittaker functions are taken with respect to the character $ \psi_{(-1,-1)} $ and
are expressed in the coordinates $ {\rm diag}(y_1y_2,y_1,y_2^{-1},1) $, that is,
the roles of $ y_1 $ and $ y_2 $ are exchanged.
They are translated into our setting by the left translation $ W(g) \mapsto W(tg) $ with
$ t = {\rm diag}(-1,1,1,-1) \in K $, which maps $ {\rm Wh}(\Pi,\psi_{(-1,-1)})^{\rm mg} $ onto
$ {\rm Wh}(\Pi,\psi_{(1,1)})^{\rm mg} $ and satisfies $ W(ta) = W(at) $ for $ a \in A $.
Since $ \tau_{\la}(t) v_{\la,i} = (-1)^{\la_1-i} \overline{v_{\la,i}} $, the roles of $ v_{\la,i} $ and
$ \overline{v_{\la,i}} $ are exchanged.


\begin{prop} {\rm(}\cite{I2}{\rm)}
\label{prop:EF_P2}
Let $ \sigma_2 = \chi_{(\nu_1,\delta_1)} \boxtimes D_{(\nu_2,\kappa_2)} $ with 
$ \nu_1,\nu_2 \in \C $, $ \delta_1 \in \{0,1\} $ and $ \kappa_2 \in \Z_{\ge 1} $ 
such that the $P_2$-principal series representation $ \Pi_{\sigma_2} $ is irreducible.
We set $ k := [\kappa_2/2] $ and define $ \delta_2 \in \{0,1\} $ by $ k \equiv \delta_2 \pmod{2}$.
Let $ \epsilon_0 = + $ if $ \delta_1 = \delta_2 $ and $ \epsilon_0 = - $ if $ \delta_1 \neq \delta_2 $, and let
$ (\tau, V_{\tau}) $ be the following $K$-type of $ \Pi_{\sigma_2} $:
\begin{align*}
 \tau = \begin{cases} 
  \tau_{(k,-k)}^{\epsilon_0} & \text{if $ \kappa_2 $ is even}, \\ 
  \tau_{(k+1, -k)} & \text{if $ \kappa_2 $ is odd}.
 \end{cases}
\end{align*}
For $ \alpha_i, \beta_j \in \R $ $(1\le i \le 2, 1 \le j \le 3)$, we set
\begin{align*}
 V_{(\beta_1,\beta_2,\beta_3)}^{(\alpha_1,\alpha_2)} (p_1,p_2)
& = \frac{1}{ (4\pi \sqrt{-1})^2} \int_{q_2} \int_{q_1} \GR(p_1+\alpha_1) \GR( p_1-q_1-q_2+\alpha_2) \GR( p_2-q_1) 
\\
& \times  \GR(p_2-q_2)
    \GR(q_1+\nu_2+\beta_1) \GR(q_1-\nu_2+\beta_2) \GC(q_2+\beta_3) \,dq_1dq_2.
\end{align*}
Then there exists a $K$-homomorphism
$ \varphi: V_{\tau} \to {\rm Wh}(\Pi_{\sigma_2}, \psi_{(1,1)})^{\rm mg} $,
whose radial part is of the form
\begin{align*}
 \varphi_{} (v)( a(z;y_1,y_2) ) 
& = z^{2\nu_1-2\nu_2} y_1^2 y_2^{3/2} (y_1 y_2)^k \cdot \frac{1 }{(2\pi \sqrt{-1})^2} \int_{p_2} \int_{p_1} V(v; p_1,p_2) 
 y_1^{-p_1} y_2^{-p_2} \,dp_1 dp_2.
\end{align*}
Here $ V(v; p_1,p_2)  $ is given as follows.
\begin{enumthm}
\item 
When $ \kappa_2 $ is even, we have
\begin{align*}
 V(w_{2i}^{\epsilon_0}; p_1,p_2) & = (\tfrac{ 1}{2\pi})^i (p_2-i-\tfrac12)_i V_{(0,0,-\frac12)}^{(0,0)} (p_1,p_2-i),
\\
\intertext{for $ 0 \le i \le k$ and }
 V(w_{2i+1}^{\epsilon_0}; p_1,p_2) & = \tfrac{\sqrt{-1}}{2} (\tfrac{ 1}{2\pi})^i (p_2-i-\tfrac12)_i V_{(-1,-1,-\frac12)}^{(1,1)} (p_1,p_2-i)
\end{align*}
for $ 0 \le i \le k-1 $.
\item
When $ \kappa_2 $ is odd, we have
\begin{align*}
& V(w_{2i} + (-1)^{\delta_1+\delta_2+i} \overline{w_{2i}}; p_1, p_2) \\
& = -\sqrt{-1} (\tfrac{ 1 }{2\pi} )^{i} (p_2-i)_i \{ V_{(0,1,0)}^{(0,1)} (p_1,p_2-i) + V_{(2,1,0)}^{(0,-1)} (p_1,p_2-i) + V_{(0,1,1)}^{(0,-1)} (p_1,p_2-i) \},
\\
& V(w_{2i} - (-1)^{\delta_1+\delta_2+i} \overline{w_{2i}}; p_1, p_2) \\
& = -\sqrt{-1} (\tfrac{ 1 }{2\pi} )^{i} (p_2-i)_i \{ V_{(1,0,0)}^{(0,1)} (p_1,p_2-i) + V_{(1,2,0)}^{(0,-1)} (p_1,p_2-i) + V_{(1,0,1)}^{(0,-1)} (p_1,p_2-i) \}
\end{align*}
and 
\begin{align*}
 V(w_{2i+1} +(-1)^{\delta_1+\delta_2+i} \overline{w_{2i+1}}; p_1, p_2)
& =  (\tfrac{ 1}{2\pi} )^{i} (p_2-i)_i V_{(0,1,0)}^{(1,0)} (p_1,p_2-i), 
\\
 V(w_{2i+1} - (-1)^{\delta_1+\delta_2+i} \overline{w_{2i+1}}; p_1, p_2)
& = (\tfrac{ 1 }{2\pi} )^{i} (p_2-i)_i V_{(1,0,0)}^{(1,0)} (p_1,p_2-i)
\end{align*}
for $ 0 \le i \le k $.
\end{enumthm}
\end{prop}

\section{Preparations for the archimedean zeta integrals}
\label{sec:preparations}

\subsection{Reduction of archimedean zeta integrals}
\label{subsec:reduction}
Let $ \Pi $ be an irreducible generic representation of $ G $ with central character $ \varpi_{\Pi} $.
Let $ c $ be the complex number defined in Lemma \ref{lem:L_and_epsilon}. 
Then we have $ \varpi_{\Pi}(t) = t^{c} $ for $ t> 0 $. 
Let $ \xi_1 $ and $\xi_2 $ be characters of $\R^{\times}  $ such that 
$$
  \xi_i(t) = \chi_{(\nu_i', \delta_i') }(t) = \Bigl(\frac{t}{|t|} \Bigr)^{\!\delta_i'} |t|^{\nu_i'},  \quad (t \in \R^{\times}) 
$$
with 
$ \delta_i' \in \{0,1\} $ and $ \nu_i' \in \C. $
Hereafter we consider the archimedean zeta integral 
\begin{align*}
 Z(s_1,s_2,W,f_1,f_2)
& = 
 \int_{Z  N_{12} \backslash G} W(g) f_{1}(s_1,w_2g)f_{2}(s_2,w_1g) \,dg,
\end{align*}
for $ W \in {\rm Wh}(\Pi, \psi_{(1, 1)})^{\rm mg} $,
$ f_1 \in I_1(s_1, (\varpi_{\Pi} \xi_1^2, \varpi_{\Pi}^{-1} \xi_1^{-1}))  $ and 
$ f_2 \in I_2(s_2, (\xi_2,\xi_2)). $
This integral converges absolutely if $ {\rm Re}(s_1) $ and $ {\rm Re}(s_2) $ are sufficiently large.
Here $ Z $ is the center of  $G$,
$ N_{12} = \Nalg_{12}(\R) = \{ n(0,x_1,x_2,0) \mid x_1, x_2 \in \R\} $, 
and the right $G$-invariant measure $dg$ on $ Z  N_{12} \backslash G $ is normalized so that,
for any compactly supported continuous function $ f $ on $ Z  N_{12} \backslash G $,
\begin{align*}
& \int_{Z  N_{12} \backslash G} f(g) \,dg
\\
& = \int_{\R^{\times}} \int_{0}^{\infty} \! \int_{\R^2} \int_{K_0}
  f( n(x_0,0,0,x_3) \, {\rm diag}(y_1y_2,y_2,y_1^{-1},1) k_0 ) 
 |y_1^4 y_2^3|^{-1}  dk_0 dx_0dx_3 \frac{dy_1}{y_1} \frac{dy_2}{|y_2|}.
\end{align*}
Note that the Haar measure $dk_0$ on $K_0$ is chosen such that $ \int_{K_0} dk_0  =1. $

By Lemmas \ref{lem:K-type_of_deg_ps1} and \ref{lem:K-type_of_deg_ps2}, the representation
$ \tau_{(\la_1,\la_2)} $ (resp. $ \tau_{(\la_1,-\la_1)}^{\pm} $) is a $K$-type of
$ I_1(s, \allowbreak (\varpi_{\Pi} \xi_1^2, \varpi_{\Pi}^{-1} \xi_1^{-1}) ) $ if and only if
$ \varpi_{\Pi}(-1) = (-1)^{\la_1+\la_2} $ and $ \la_2 \le 0 $
(resp. $ \varpi_{\Pi}(-1) = 1 $ and $ \xi_1(-1) = \pm (-1)^{\la_1} $), and
it is a $K$-type of $ I_2(s, (\xi_2,\xi_2) ) $ if and only if
$ \xi_2(-1) = (-1)^{\la_1} $ and $ \la_1-\la_2 $ is even
(resp. $ \xi_2(-1) = \pm 1 = (-1)^{\la_1} $).
These $K$-types occur with multiplicity one.

Let us consider the integration over $K_0$.

\begin{lem} \label{lem:zeta-step1}
Let $ (\tau_0, V_{\tau_0}) $, $  (\tau_1, V_{\tau_1}) $ and $  (\tau_2, V_{\tau_2}) $ be 
$K$-types of $\Pi$, $ I_1(s_1, (\varpi_{\Pi} \xi_1^2, \varpi_{\Pi}^{-1} \xi_1^{-1}) ) $ and 
$ I_2(s_2, (\xi_2,\xi_2)) $, respectively.
We define a set of vectors $ (v_0,v_1,v_2) \in V_{\tau_0} \times V_{\tau_1} \times V_{\tau_2} $ by 
\begin{align*}
 v_0 &= \begin{cases} v_{\la,p} \mbox{ or \ } \overline{v_{\la, p}} & \mbox{ if } \tau_0 = \tau_{\la}, \\ 
      v_{\la, p}^{\pm}   & \mbox{ if } \tau_0 = \tau_{\la}^{\pm},
  \end{cases} 
\\
 v_1 & = \begin{cases} 
   v_{\la', q} \mbox{ or \ } \overline{v_{\la',q}} & \mbox{ if } \tau_1 = \tau_{\la'} , \\
   v_{\la', q}^{\pm} & \mbox{ if } \tau_1 = \tau_{\la'}^{\pm}, 
   \end{cases}
\\
 v_2 & = \begin{cases} 
   u_{\la'', r} \mbox{ or \ } \overline{u_{\la'', r}} & \mbox{ if } \tau_2 = \tau_{\la''} , \\
   u_{\la'', r}^{\pm} & \mbox{ if } \tau_2 = \tau_{\la''}^{\pm}
   \end{cases}
\end{align*}
for $0 \le p \le \la_1-\la_2, $
$ 0 \le q \le \la_1'-\la_2' $ and  $ 0 \le r \le \la_1''-\la_2'' $
where $ \la = (\la_1,\la_2) $, $ \la' = (\la_1',\la_2') $, $ \la''=(\la_1'', \la_2'') $.
For $ 0 \le i \le \la_1-\la_2 $ and the vector $v_0$ in the above, we set
\begin{align*}
 v_{0,i} = \begin{cases} 
  v_{\la,i} & \mbox{ if }  v_0 = v_{\la,p}, \\
  \overline{v_{\la,i}} & \mbox{ if  } v_0 = \overline{v_{\la,p}}, \\
  v_{\la,i}^{\pm} & \mbox{ if } v_0 = v_{\la,p}^{\pm}.
 \end{cases}
\end{align*}
We define representations 
$ (\tau_j^{\circ}, V_{\tau_j^{\circ} })  $ $(j=0,1,2)$ of $K_0$, 
and a set of vectors $ (v_{0,i}^{\circ}, v_{1,i}^{\circ}, v_{2,i}^{\circ} ) 
  \in V_{\tau_0^{\circ}} \times V_{\tau_1^{\circ}} \times V_{\tau_2^{\circ} } $ by 
\begin{align*}
 (\tau_0^{\circ}, v_{0,i}^{\circ}) & = 
 \begin{cases}
   (\tau_{\la}^{\circ}, v_{\la,i}^{\circ} ) & \mbox{ if } (\tau_0, v_0) 
     = (\tau_{\la}, v_{\la,p}) \mbox{ or } (\tau_{\la}^{\pm}, v_{\la,p}^{\pm}), \\
   (\tau_{\la^*}^{\circ}, (-1)^i v_{\la^*, \la_1-\la_2-i}^{\circ} ) & \mbox{ if } (\tau_0, v_0) = (\tau_{\la}, \overline{v_{\la,p}}), 
  \end{cases} 
\\
  (\tau_1^{\circ}, v_{1,i}^{\circ}) & = 
 \begin{cases}
   (\tau_{(\la')^*}^{\circ}, (-1)^i v_{(\la')^*, \la_1'-\la_2'-i}^{\circ} ) & \mbox{ if } (\tau_1, v_1) = (\tau_{\la'}, v_{\la',q}) \mbox{ or } (\tau_{\la'}^{\pm}, v_{\la',q}^{\pm}), \\
   (\tau_{\la'}^{\circ}, v_{\la', i}^{\circ} ) & \mbox{ if } (\tau_1, v_1) = (\tau_{\la'}, \overline{v_{\la',q}}), 
  \end{cases}
\\
  (\tau_2^{\circ}, v_{2,i}^{\circ}) & = 
 \begin{cases}
   (\tau_{(\la'')^*}^{\circ}, (-1)^i u_{(\la'')^*, \la_1''-\la_2''-i}^{\circ} ) & \mbox{ if } (\tau_2, v_2) = (\tau_{\la''}, u_{\la'',r}) \mbox{ or } (\tau_{\la''}^{\pm}, u_{\la'',r}^{\pm}), \\
   (\tau_{\la''}^{\circ}, u_{\la'', \la_1''-\la_2''-i}^{\circ} ) & \mbox{ if } (\tau_2, v_2) = (\tau_{\la''}, \overline{u_{\la'',r}}).
  \end{cases}
\end{align*}
Let $ \varphi: V_{\tau_0} \to {\rm Wh}(\Pi,\psi_{(1,1)})^{\rm mg} $, 
$ \hat{\eta}_1: V_{\tau_1} \to  I_1(s_1, (\varpi_{\Pi} \xi_1^2, \varpi_{\Pi}^{-1} \xi_1^{-1}) ) $
and 
$ \hat{\eta}_2: V_{\tau_2} \to  I_2(s_2, (\xi_2,\xi_2) ) $
be $K$-homomorphisms. 
Here $\hat{\eta}_i(v)(k) = \eta_i(\tau_i(k)v) $ $ (v \in V_{\tau_i}, k \in K) $ and 
$ \eta_i: V_{\tau_{i}} \to \C $ is the $\C$-linear map given in 
Lemmas \ref{lem:K-type_of_deg_ps1} and \ref{lem:K-type_of_deg_ps2}:
\begin{enumthm}
\item 
If  $ \tau_1 = \tau_{\la'} $ then $ \eta_1(v_{\la',i}) = \delta_{i, \la'_1} $ and 
$\eta_1(\overline{v_{\la', i}}) = \xi_1(-1) \delta_{i, \la'_1}. $
\item 
If $ \tau_1 = \tau_{\la'}^{\pm} $ then $ \eta_1(v_{\la',i}^{\pm}) = \delta_{i,\la_1'} $.
\item
If $ \tau_2 = \tau_{\la''} $ then  $\eta_2(u_{\la'',i}) = \delta_{i, (\la_1''-\la_2'')/2} $ and  
$\eta_2(\overline{u_{\la'',i}}) = \xi_2(-1) \delta_{i, (\la_1''-\la_2'')/2}. $
\item
If $ \tau_2 = \tau_{\la''}^{\pm} $ then  $\eta_2(u_{\la'',i}^{\pm}) = \delta_{i, \la_1''}. $ 
 \end{enumthm}
We set 
\begin{align*}
 c_1(v_1) &= 
 \begin{cases}
  \eta_1(v_{\la', \la_1'})               & \mbox{ if } v_1 = v_{\la', q}, \\
  \eta_1(\overline{v_{\la', \la_1'}}) & \mbox{ if } v_1 = \overline{v_{\la', q}}, \\
  \eta_1(v_{\la', \la_1'}^{\pm})      & \mbox{ if } v_1 = v_{\la', q}^{\pm}, 
 \end{cases}
&
  c_2(v_2) & = 
 \begin{cases}
  \eta_2(u_{\la'', (\la_1''-\la_2'')/2})               & \mbox{ if } v_2 = u_{\la'', r}, \\
  \eta_2(\overline{u_{\la'', (\la_1''-\la_2'')/2}}) & \mbox{ if } v_2 = \overline{u_{\la'', r}}, \\
  \eta_2(u_{\la'', (\la_1''-\la_2'')/2}^{\pm})      & \mbox{ if } v_2 = u_{\la'', r}^{\pm}.
 \end{cases}
\end{align*}
Let $ I : V_{\tau_0^{\circ}} \to V_{\tau_1^{\circ}} \otimes V_{\tau_2^{\circ}} $ be a $K_0$-homomorphism 
satisfying 
$ \langle u, v \rangle = \langle I(u), I(v) \rangle $ for all $ u,v \in V_{\tau_0^{\circ}}. $ 
Then, for $ {\rm Re}(s_1) $ and $ {\rm Re}(s_2) $ sufficiently large, we have 
\begin{align*}
&  Z(s_1,s_2, \varphi(v_0) , \hat{\eta}_1(v_1), \hat{\eta}_2(v_2) ) 
\\
& = C(v_0,v_1,v_2)
   \int_{(\R_+)^2} \int_{\R^2} 
    \exp \{2\pi \sqrt{-1}  (x_0y_1+x_3y_2)\}  \\
& \times
   \sum_{i=0}^{\la_1-\la_2} \binom{\la_1-\la_2}{i}
   \Bigl\{  \langle \tau_1^{\circ} (\kappa_1(x_0)) v_{1,\la_1'}^{\circ}  \otimes 
     \tau_2^{\circ} (\kappa_2^{+}(x_3)) v_{2,(\la_1''-\la_2'')/2}^{\circ},  I(v_{0,i}^{\circ} ) \rangle
       \varphi(v_{0,i}) ( a(y_1,y_2)) 
\\
& \quad +\xi_1(-1) \xi_2(-1) \langle \tau_1^{\circ}(\kappa_1(x_0)) v_{1,\la_1'}^{\circ}  \otimes \tau_2^{\circ} (\kappa_2^{-}(x_3)) v_{2,(\la_1''-\la_2'')/2}^{\circ}, 
    I(v_{0,i}^{\circ}) \rangle
       \varphi(\tau_0(\gamma_0)v_{0,i}) ( a(y_1,y_2)) \Bigr\} \\
& \times 
 (x_0^2+1)^{-(2s_1+c + 2\nu_1' +1)/2} (x_3^2+1)^{-(s_2+\nu_2'+1)/2} y_1^{s_2+\nu_2'-2} y_2^{s_1+c/2+\nu_1'-3/2}  
 \,dx_0dx_3 \frac{dy_1}{y_1} \frac{dy_2}{y_2}.
\end{align*}
Here  we denote by
\begin{gather*} 
 a(y_1,y_2) = {\rm diag}\left(y_1 \sqrt{y_2}, \sqrt{y_2}, 1/(y_1 \sqrt{y_2}), 1/\sqrt{y_2}\right), 
\\
 \kappa_1(x) = \kappa \left( \frac{1}{\sqrt{1+x^2}} \begin{pmatrix} -x &1 \\1 & x \end{pmatrix} \right) , \ \ \ \ 
     \kappa_2^{\pm} (x) = \kappa \left( \begin{pmatrix} 1 & 0 \\ 0 & \frac{x \pm \sqrt{-1}}{\sqrt{1+x^2}} \end{pmatrix} \right)
\end{gather*}
and
$$
 C(v_0,v_1,v_2)
 = \frac{\langle I(v_{0,p}^{\circ} ), v_{1,q}^{\circ} \otimes v_{2,r}^{\circ} \rangle c_1(v_1) c_2(v_2) }{
    (\dim V_{\tau_0^{\circ}}) \langle v_{1,\la_1'}^{\circ}, v_{1,\la'_1}^{\circ} \rangle
    \langle v_{2, (\la_1''-\la_2'')/2}^{\circ}, v_{2,(\la''_1-\la_2'')/2}^{\circ} \rangle }.
$$
We note that the $K_0$-homomorphism $ I $ is unique up to scalar multiples of absolute value $1$
because of (\ref{tensor}), and that the right hand side of the formula above does not depend on the choice of $ I $.
If $ \tau_0^{\circ} $ does not occur in $ \tau_1^{\circ} \otimes \tau_2^{\circ} $, we understand $ I=0 $.
\end{lem}

\bpf 
For $ g = n(x_0,0,0,x_3) \, {\rm diag}(y_1y_2,y_2,y_1^{-1},1) k_0$ with $ x_0, x_3 \in \R $, $ y_1>0 $, $y_2 \in \R^{\times}  $ and $ k_0 \in K_0$,   
let us compute $ \hat{\eta}_1(v_1)(w_2g) $ and $ \hat{\eta}_2(v_2) (w_1g) $. 
By the relation
$ n(x_0,0,0,x_3) = n(0,x_0^2x_3,x_0x_3,x_3) \, n(x_0,0,0,0) $,
we have
\begin{align*}
 w_2g
&= w_2 n(0,x_0^2x_3,x_0x_3,x_3) w_2^{-1} \cdot w_2 n(x_0,0,0,0) \,  {\rm diag}(y_1y_2,y_2,y_1^{-1},1) k_0 \\
&= n(0,x_3,x_0x_3,x_0^2x_3) \cdot n\Bigl( \frac{x_0}{\Delta_1},0,0,0\Bigr) \cdot
    {\rm diag} \Bigl(\frac{y_1y_2}{\sqrt{\Delta_1}}, y_2\sqrt{\Delta_1},\frac{\sqrt{\Delta_1}}{y_1},\frac{1}{\sqrt{\Delta_1}} \Bigr)
    \cdot \kappa_1(x_0,y_1) k_0,
\end{align*}
where 
\begin{align*}
 \Delta_1 & = x_0^2 + y_1^2, &  
 \kappa_1(x_0,y_1) &= \kappa\left( \frac{1}{\sqrt{\Delta_1}} \begin{pmatrix} -x_0 & y_1 \\ y_1 & x_0 \end{pmatrix} \right).
\end{align*}
Since
$$
 n(0,x_3,x_0x_3,x_0^2x_3) = n(0,x_3,x_0x_3,0) \,
 \ell_1 \Bigl( 1, \begin{pmatrix} 1 & x_0^2x_3 \\ 0 & 1 \end{pmatrix} \Bigr) \in N_1 L_1
$$
and $ \hat{\eta}_1(v_1) \in I_1(s_1, (\varpi_{\Pi} \xi_1^2, \varpi_{\Pi}^{-1} \xi_1^{-1})) $,
we have
\begin{align*}
 \hat{\eta}_1(v_1)(w_2g) 
& = \varpi_{\Pi} \Bigl( \frac{y_1}{\sqrt{\Delta_1}} \Bigr) \xi_1  \Bigl( \frac{y_1^2y_2}{\Delta_1} \Bigr)  
     \left| \frac{y_1^2y_2}{\Delta_1} \right|^{s_1+1/2}
      \hat{\eta}_1(v_1) (\kappa_1(x_0,y_1) k_0 ).
\end{align*}
Similarly 
\begin{align*}
 w_1g 
&= w_1 n(x_0,0,0,0) w_1^{-1} \cdot w_1 n(0,0,0,x_3) \, {\rm diag}(y_1y_2,y_2,y_1^{-1},1)  k_0 \\
&= n(0,0,x_0,0) \cdot n\Bigl(0,0,0,- \frac{x_3}{\Delta_2}\Bigr) \cdot
    {\rm diag} \Bigl(y_1y_2, \frac{y_2}{\sqrt{\Delta_2}},\frac{1}{y_1},\sqrt{\Delta_2} \Bigr) 
   \cdot \kappa_2^-(x_3,y_2) k_0 
\end{align*}
with 
\begin{align*}
 \Delta_2 & = x_3^2 + y_2^2,  & 
 \kappa_2^{\pm}(x_3,y_2)
 & = \kappa\left( \begin{pmatrix} 1 & 0 \\ 0 & \frac{x_3 \pm \sqrt{-1}y_2}{\sqrt{\Delta_2}} \end{pmatrix} \right)
\end{align*}
and 
$ \hat{\eta}_2(v_2) \in I_2(s_2, (\xi_2,\xi_2)) $ 
imply that 
\begin{align*}
 \hat{\eta}_2(v_2)(w_1g) 
& = \xi_2 \Bigl(\frac{y_1 y_2}{\sqrt{\Delta_2}}\Bigr)  
     \left| \frac{y_1 y_2}{\sqrt{\Delta_2}} \right|^{s_2+1}
      \hat{\eta}_2(v_2) (\kappa_2^-(x_3,y_2) k_0 ).
\end{align*}
In view of 
$ \varphi(v_0) (g) = \exp\{2\pi\sqrt{-1} (x_0+x_3)\} \varphi(v_0) ( {\rm diag}(y_1y_2,y_2,y_1^{-1},1) k_0), $
we know that  
\begin{align*}
& Z(s_1,s_2, \varphi(v_0) , \hat{\eta}_1(v_1), \hat{\eta}_2(v_2) )
\\
& = \int_{\R^{\times}} \int_{\R_+} \!\int_{\R^2} \int_{K_0} 
    \exp \{2\pi \sqrt{-1} (x_0+x_3)\}  \varphi(v_0) (  {\rm diag}(y_1y_2,y_2,y_1^{-1},1) k_0) \\
& \times \varpi_{\Pi} \Bigl( \frac{y_1}{\sqrt{\Delta_1}} \Bigr) \xi_1 \Bigl( \frac{y_1^2 y_2}{\Delta_1} \Bigr)
   \xi_2 \Bigl( \frac{y_1 y_2}{\sqrt{\Delta_2}} \Bigr) 
  \left| \frac{y_1^2y_2}{\Delta_1} \right|^{s_1+1/2} 
  \left| \frac{y_1 y_2}{\sqrt{\Delta_2}} \right|^{s_2+1} \\
& \times 
  \hat{\eta}_1(v_1) (\kappa_1(x_0,y_1) k_0 ) \, 
  \hat{\eta}_2(v_2) (\kappa_2^- (x_3,y_2)  k_0 )
 \cdot
|y_1^4 y_2^3|^{-1} dk_0 dx_0dx_3 \frac{dy_1}{y_1} \frac{dy_2}{|y_2|}.
\end{align*}
We divide the integration over $ y_2 $ into $ y_2>0$ and $ y_2 < 0$.
Because of the property $ \varphi(v_0)(gk) = \varphi(\tau_0(k)v_0)(g)$ $(k \in K) $ we know that 
\begin{align*}
  \varphi(v_0) (  {\rm diag}(-y_1y_2,-y_2,y_1^{-1},1)k_0) 
& = \varphi(v_0) ( {\rm diag}(y_1y_2,y_2,y_1^{-1},1) \gamma_0 k_0)  \\
& = \varphi(\tau_0(\gamma_0 k_0)v_0) (  {\rm diag}(y_1y_2,y_2,y_1^{-1},1)).
\end{align*}
Since $ \xi_i(t) = t^{\nu_i'} $ for $ t>0$ and 
$ \varphi(v)( {\rm diag}(y_1y_2,y_2,y_1^{-1},1)) = y_2^{c/2} \varphi(v)( a(y_1,y_2)) $ for $ v \in V_{\tau_0} $ and $ y_1,y_2>0 $,  
we find that $ Z(s_1,s_2, \varphi(v_0) , \hat{\eta}_1(v_1), \hat{\eta}_2(v_2) )$ becomes
\begin{align*}
&  \int_{(\R_+)^2}  \int_{\R^2} \int_{K_0} 
    \exp \{2\pi \sqrt{-1}  (x_0+x_3)\}  \cdot \hat{\eta}_1(v_1)(\kappa_1(x_0, y_1)k_0) \\
& \times
  \{ \varphi(\tau_0(k_0)v_0) (a(y_1,y_2))
  \,  \hat{\eta}_2 (v_2)( \kappa_2^-(x_3,y_2) k_0) \\
& + \xi_1(-1) \xi_2(-1) \cdot 
    \varphi (\tau_0(\gamma_0 k_0)v_0) ( a(y_1,y_2) )
   \, \hat{\eta}_2 (v_2)(\kappa_2^+(x_3,y_2) k_0) \} 
\\
& \times 
  \Bigl(\frac{y_1^2y_2}{\Delta_1} \Bigr)^{\! s_1+\frac{c}{2} +\nu_1' + \frac12} 
  \Bigl( \frac{y_1 y_2}{\sqrt{\Delta_2}} \Bigr)^{\! s_2+\nu_2'+1} 
\cdot  (y_1^4 y_2^3)^{-1} dk_0 dx_0dx_3 \frac{dy_1}{y_1} \frac{dy_2}{y_2}.
\end{align*}
Then the substitution $ (x_0,x_3) \to (x_0y_1,x_3y_2)$ implies that 
\begin{align} \label{zeta-firststep}
\begin{split}
&  Z(s_1,s_2, \varphi(v_0) , \hat{\eta}_1(v_1), \hat{\eta}_2(v_2) ) \\
& 
 = \int_{(\R_+)^2}  \int_{\R^2} \int_{K_0} 
    \exp \{2\pi \sqrt{-1} (x_0y_1+x_3y_2)\}   \cdot
    \hat{\eta}_1(v_1) (\kappa_1(x_0)k_0) \\
& \times\{ \varphi (\tau_0(k_0)v_0) ( a(y_1,y_2))  \,  \hat{\eta}_2(v_2)  (\kappa_2^-(x_3) k_0) \\
& 
 + \xi_1(-1) \xi_2(-1) \cdot
    \varphi(\tau_0(\gamma_0 k_0)v_0)( a(y_1,y_2) ) \, \hat{\eta}_2(v_2)  (\kappa_2^+(x_3) k_0) \} 
\\
& \times 
       (x_0^2+1)^{-(s_1+c/2+\nu_1'+1/2) } (x_3^2+1)^{-(s_2+\nu_2'+1)/2} \cdot 
     y_1^{s_2+\nu_2'-2} y_2^{s_1+c/2+\nu_1'-3/2} dk_0 dx_0dx_3 \frac{dy_1}{y_1} \frac{dy_2}{y_2}.
\end{split}
\end{align}

Let us consider the integration over $K_0$. 
Since 
\begin{align*}
 \tau_0(k_0) v_0 
& = \begin{cases}
  \sum_i c_{p,i}^{\la}(k_0) v_{\la,i} & \mbox{ if } v_0 = v_{\la,p}, \\
  \sum_i \overline{c_{p,i}^{\la}(k_0)} \overline{v_{\la,i}} = \sum_i (-1)^{p+i} c_{\la_1-\la_2-p, \la_1-\la_2-i}^{\la^*}(k_0) \overline{v_{\la,i}}
  & \mbox{ if } v_0 = \overline{v_{\la,p}}, \\
  \sum_i c_{p,i}^{\la}(k_0) v_{\la,i}^{\pm} & \mbox{ if } v_0 = v_{\la,p}^{\pm},
\end{cases}
\end{align*}
we have $ \tau_0(k_0) v_0 
 = \sum_i \tbinom{\la_1-\la_2}{i} \langle \tau_{0}^{\circ}(k_0) v_{0,p}^{\circ}, v_{0,i}^{\circ} \rangle v_{0,i}.
$
As for $ \hat{\eta}_1(v_1) (\kappa_1(x_0)k_0)  $, we have
\begin{align*}
 \hat{\eta}_1( v_{\la',q}) (\kappa_1(x_0)k_0)  
  & = \eta_1( \tau_1( \kappa_1(x_0) k_0)   v_{\la',q}) \\
  & = \sum_i c_{q,i}^{\la'} (\kappa_1(x_0)k_0) \eta_1(v_{\la',i})  \\
  & = c_{q,\la_1'}^{\la'}   (\kappa_1(x_0)k_0) \eta_1(v_{\la',\la_1'}) \\
  & = (-1)^{q+\la_1'} \overline{ c_{\la_1'-\la_2'-q, -\la_2'}^{(\la')^*} (\kappa_1(x_0)k_0) } \eta_1(v_{\la',\la_1'})  \\
  & = (-1)^{q+\la_1'} \frac{ \overline{\langle \tau_{(\la')^*}^{\circ}(\kappa_1(x_0)k_0) v_{(\la')^*, \la_1'-\la_2'-q}^{\circ}, 
         v_{(\la')^*, -\la_2'}^{\circ} \rangle} }
     { \langle v_{(\la')^*,-\la_2'}^{\circ}, v_{(\la')^*, -\la_2'}^{\circ}  \rangle } \eta_1(v_{\la',\la_1'}) \\
 & =  
     \frac{ \overline{\langle \tau_{1}^{\circ}(k_0) v_{1,q}^{\circ}, \tau_1^{\circ}(\kappa_1(x_0)) v_{1, \la_1'}^{\circ} \rangle } }
    { \langle v_{1, \la_1'}^{\circ}, v_{1,\la_1'}^{\circ} \rangle} \eta_1(v_{\la',\la_1'}) .
\end{align*}
Here we used $ \kappa_1(x_0)^{-1} = \kappa_1(x_0). $
Similarly we know 
\begin{align*}
 \hat{\eta}_1(v_1) (\kappa_1(x_0)k_0)
& = c_1(v_1) \cdot \frac{ \overline{\langle \tau_{1}^{\circ} (k_0) v_{1,q}^{\circ}, \tau_1^{\circ} (\kappa_1(x_0)) v_{1, \la_1'}^{\circ}  \rangle } }{  \langle v_{1, \la_1'}^{\circ}, v_{1,\la_1'}^{\circ} \rangle},
\\
 \hat{\eta}_2(v_2) (\kappa_2^{\pm} (x_3) k_0)
& = c_2(v_2) \cdot  \frac{ \overline{\langle \tau_{2}^{\circ} (k_0) v_{2,r}^{\circ} , \tau_2^{\circ}(\kappa_2^{\mp}(x_3) )
    v_{2, (\la_1''-\la_2'')/2}^{\circ}  \rangle }}{
    \langle v_{2, (\la_1''-\la_2'')/2} ^{\circ}, v_{2, (\la_1''-\la_2'')/2}^{\circ} \rangle }.
 \end{align*}
Here, in the case of $ v_2 = \overline{u_{\la'',r}} $, we used the formula
$$ \tau_{\la''}(k_0) \overline{u_{\la'',r}} = \sum_{j=0}^{\la_1''-\la_2''} \overline{d^{\la''}_{\la_1''-\la_2''-r, \, \la_1''-\la_2''-j}(k_0)} \, \overline{u_{\la'',j}}, $$
which follows from $ \tau_{\la''}^{\circ}(\gamma_2) u_{\la'',i}^{\circ} = (-1)^{\la_2''} u_{\la'',\la_1''-\la_2''-i}^{\circ} $.
By Schur's orthogonality relations, we know that 
\begin{align*}
&  \int_{K_0} 
  \langle \tau_{0}^{\circ} (k_0) v_{0,p}^{\circ} , v_{0,i}^{\circ}  \rangle \, 
  \overline{\langle \tau_{1}^{\circ} (k_0) v_{1,q}^{\circ} , \tau_1^{\circ} (\kappa_1(x_0)) v_{1, \la_1'}^{\circ}  \rangle } \, 
  \overline{\langle \tau_{2}^{\circ} (k_0) v_{2,r}^{\circ} , \tau_2^{\circ} (\kappa_2^{\mp}(x_3) ) v_{2, (\la_1''-\la_2'')/2}^{\circ}  \rangle }\,dk_0
\\
& = \frac{ \langle I(v_{0,p}^{\circ} ), v_{1,q}^{\circ}  \otimes v_{2,r}^{\circ}  \rangle  
     \langle \tau_1^{\circ} (\kappa_1(x_0)) v_{1, \la_1'}^{\circ}  \otimes 
      \tau_2^{\circ} (\kappa_2^{\mp}(x_3) ) v_{2, (\la_1''-\la_2'')/2}^{\circ} , I(v_{0,i}^{\circ} ) \rangle }{ 
   \dim V_{\tau_0^{\circ}} }.
\end{align*}
Therefore we get the assertion. 
\epf

\subsection{Auxiliary formulas}
We collect several formulas which will be used to evaluate the archimedean zeta integrals.

For $ \GR(s) = \pi^{-s/2} \Gamma(s/2) $ and $ \GC(s) = 2(2\pi)^{-s} \Gamma(s) $, we have the following.
\begin{itemize}
\item The functional equation $ \Gamma(s+1) = s \Gamma(s) $ implies that 
\begin{align}
\label{eqn:Gamma1}
&  \GR(s+2) = (2\pi)^{-1} s\GR(s),  \quad \GC(s+1) = (2\pi)^{-1} s \GC(s)
\end{align}
and
\begin{align}
\label{eqn:Gamma2}
\begin{split}
& \frac{ \GR(s+2) \GR(t) + \GR(s) \GR(t+2)}{ \GR(s+t+2)} = \frac{ \GR(s) \GR(t) }{ \GR(s+t)}, \\
& \frac{ \GC(s+1) \GC(t) + \GC(s) \GC(t+1)}{ \GC(s+t+1)} = \frac{ \GC(s) \GC(t) }{ \GC(s+t)}.
\end{split}
\end{align}
\item 
The duplication formula $ \Gamma(2s) = 2^{2s-1} \pi^{-1/2} \Gamma(s) \Gamma(s+\frac12) $ implies that
\begin{align} 
\label{eqn:Gamma3}
& \GC(s) = \GR(s) \GR(s+1), \quad \GR(2s) =2^{s-1} \GR(s) \GR(s+1). 
\end{align}
\end{itemize}

\begin{lem} \label{lem:aux_I}
For $ k \in \Z_{\ge 0} $ and $ s, \rho \in \C $ with $ {\rm Re}(s)>k $ and $ 2\,{\rm Re}(\rho)>k+1 $, we set
\begin{align*}
I(s; k, \rho) = \int_0^{\infty} \biggl\{ \int_{\R} (x^2+1)^{-\rho} \exp(2\pi \sqrt{-1}xy) \,x^k \,dx \biggr\} y^s \, \frac{dy}{y}.
\end{align*}
Then the integral over $ x $ and the integral over $ y $ converge absolutely, and we have 
\begin{align*}
 I(s; k, \rho) 
& = \frac{ (-s+1)_k}{(2\pi \sqrt{-1})^k} \cdot \frac{ \GR(s-k) \GR(s+2\rho-k-1)}{2 \GR(2\rho)}.
\end{align*}
In particular, for $\delta \in \{0,1\} $ we have
\begin{align*}
 I(s; \delta,\rho) = (\sqrt{-1})^{\delta}  \frac{ \GR(s+\delta) \GR(s+2\rho-\delta-1)}{2\GR(2\rho)}.
\end{align*}
\end{lem}

\bpf
Our claim for $ k=0 $ is immediate from the formulas 
\begin{gather*}
 \int_{\R} (x^2+1)^{-\rho} \exp(2\pi \sqrt{-1} xy) \,dx = \frac{ 2 \pi^{\rho} }{\Gamma(\rho)} \cdot y^{\rho-1/2} 
   K_{\rho-\frac12}(2\pi y) \qquad  ({\rm Re}(\rho)>0, y>0), 
\\
 \int_{0}^{\infty} K_{\nu}(ax) x^{s} \frac{dx}{x} = 2^{s-2} a^{-s} \Gamma\Bigl(\frac{s+\nu}{2} \Bigr) 
  \Gamma \Bigl(\frac{s-\nu}{2}\Bigr) 
 \qquad ({\rm Re}(s\pm \nu)>0, a>0).
\end{gather*}
Then we know 
\begin{align*}
 \int_{\R} (x^2+1)^{-\rho} \exp(2\pi \sqrt{-1}xy) \,dx = \frac{1}{2\pi \sqrt{-1}} \int_s
   \frac{ \GR(s) \GR(s+2\rho-1) }{ 2\GR(2\rho) } y^{-s} \,ds.
\end{align*}
Since $ x^k (x^2+1)^{-\rho} $ is absolutely integrable on $ \R $ by $ 2\,{\rm Re}(\rho)>k+1 $,
we can apply the operator $ (\frac{1}{2\pi \sqrt{-1}} \frac{\partial}{\partial y})^k $
under the integral sign on the left hand side.
The resulting function of $ y $ is bounded and decays exponentially as $ y \to \infty $.
Hence its Mellin transform converges absolutely for $ {\rm Re}(s)>0 $, and
the assertion follows from the Mellin inversion formula.
\epf

\begin{lem} \label{lem:aux_J}
For $ s, \rho_1,\rho_2 \in \C $, we set  
\begin{align*}
J (s; \rho_1, \rho_2) =  \int_0^{\infty}  \!\! \int_{\R} (x+\sqrt{-1})^{-\rho_1} (x-\sqrt{-1})^{-\rho_2} 
    \exp(2\pi \sqrt{-1}xy) \exp(-2\pi y) y^s \,dx \frac{dy}{y}.
\end{align*}
For $ {\rm Re}(s)>0 $, $ {\rm Re}(\rho_1+\rho_2) > 1 $ and $ \rho_1-\rho_2 \in \R $, we have 
\begin{align*}
 J(s; \rho_1, \rho_2) 
& = (\sqrt{-1})^{\rho_2-\rho_1} \frac{\GC(s)\GC(s+\rho_1+\rho_2-1)}{ 2 \GR(2\rho_2)\GR(2s+2\rho_1)} .  
\end{align*}
\end{lem}

\bpf
By \cite[3.384.9]{GR}, we know
\begin{align*}& \int_{\R} (x+\sqrt{-1})^{-\rho_1} (x-\sqrt{-1})^{-\rho_2} \exp(2\pi \sqrt{-1} xy) \,dx \\
& = \frac{ (\sqrt{-1})^{\rho_2-\rho_1} \pi^{(\rho_1+\rho_2)/2}}{ \Gamma(\rho_2)} \cdot 
 y^{(\rho_1+\rho_2)/2 -1} W_{\frac{\rho_2-\rho_1}{2}, \frac{ 1-\rho_1-\rho_2}{2}} (4\pi y) 
\end{align*}
for $ {\rm Re}(\rho_1+\rho_2) > 1 $ and $ \rho_1-\rho_2 \in \R $.
Here $ W_{\kappa,\mu} $ is the classical Whittaker function. 
By the formula \cite[7.621.11]{GR}:
\begin{align*}
 \int_0^{\infty} e^{-x/2} x^{\nu} W_{\kappa, \mu}(x) \frac{dx} x 
 = \frac{\Gamma(\nu-\mu+\frac12) \Gamma(\nu+\mu+\frac12)}{ \Gamma(\nu-\kappa+1)} 
\end{align*}
for $ {\rm Re}(\nu \pm \mu + \tfrac12)>0 $, we have
\begin{align*}
 J(s; \rho_1, \rho_2) 
& =\frac{ (\sqrt{-1})^{\rho_2-\rho_1} \pi^{(\rho_1+\rho_2)/2}}{ \Gamma(\rho_2)} \cdot (4\pi)^{-s-(\rho_1+\rho_2)/2+1} 
   \cdot \frac{ \Gamma(s) \Gamma(s+\rho_1+\rho_2-1) }{ \Gamma(s+\rho_1) }.
\end{align*}
\epf

\begin{lem} Let $ F =\R $ or $ \C $.
\label{lem:Barnes}
\begin{enumthm} 
\item
For $ a_1,a_2, b_1,b_2 \in \C $ such that  ${\rm Re}(a_i+b_j) > 0 $ $ (1 \le i,j \le 2) $, it holds that 
\begin{align*}
& \frac{1}{4\pi \sqrt{-1}} \int_z 
 \Gamma_F(z+a_1)\Gamma_F(z+a_2)\Gamma_F(-z+b_1)\Gamma_F(-z+b_2) \,dz
\\
& = \frac{\Gamma_F(a_1+b_1)\Gamma_F(a_1+b_2)\Gamma_F(a_2+b_1)\Gamma_F(a_2+b_2)}{\Gamma_F(a_1+a_2+b_1+b_2)}. 
\end{align*}
Here the path of integration $ \int_z $ is the vertical line from
$ {\rm Re}(z) - \sqrt{-1} \infty $ to $ {\rm Re}(z) + \sqrt{-1} \infty $ with the real part
$ \max \{ -{\rm Re}(a_1), -{\rm Re}(a_2) \} < {\rm Re}(z) < \min \{ {\rm Re}(b_1), {\rm Re}(b_2) \}. $
\smallskip 
\item 
For $ a_1,a_2, b_1,b_2,b_3 \in \C $ such that  ${\rm Re}(a_i+b_j) > 0 $ $ (1 \le i \le 2, 1 \le j \le 3) $, it holds that 
\begin{align*}
& \frac{1}{4\pi \sqrt{-1}} \int_z 
 \frac{\Gamma_F(z+a_1)\Gamma_F(z+a_2)\Gamma_F(-z+b_1)\Gamma_F(-z+b_2)\Gamma_F(-z+b_3)}
  { \Gamma_F(-z+a_1+a_2+b_1+b_2+b_3)} \,dz
\\
& = \frac{\Gamma_F(a_1+b_1)\Gamma_F(a_1+b_2)\Gamma_F(a_1+b_3) 
   \Gamma_F(a_2+b_1)\Gamma_F(a_2+b_2)\Gamma_F(a_2+b_3)}
  {\Gamma_F(a_1+a_2+b_1+b_2) \Gamma_F(a_1+a_2+b_1+b_3) \Gamma_F(a_1+a_2+b_2+b_3)}. 
\end{align*}
Here the path of integration $ \int_z $ is the vertical line from
$ {\rm Re}(z) - \sqrt{-1} \infty $ to $ {\rm Re}(z) + \sqrt{-1} \infty $ with the real part
$
\max \{ -{\rm Re}(a_1), -{\rm Re}(a_2) \} < {\rm Re}(z) < \min \{ {\rm Re}(b_1), {\rm Re}(b_2), {\rm Re}(b_3) \}. $
\end{enumthm} 
\end{lem}

\bpf
For $ F = \C $, these are Barnes' first lemma and Barnes' second lemma (\cite[\S 1.7, \S 6.2]{Ba}).
The case of $ F = \R $ follows from them by the substitution $ z \to 2z $.
\epf

Finally we give transformation formulas for the generalized hypergeometric series
\begin{align*}
   {}_{p+1}F_{p} \left( \begin{array}{c} a_1, \dotsc, a_{p+1} \\ b_1, \dotsc, b_p \end{array} \biggl| \, z \right)
 = \sum_{i=0}^{\infty} \frac{ (a_1)_i \cdots (a_{p+1})_i}{i! (b_1)_i \cdots (b_p)_i} z^i
\end{align*}
(cf. \cite{Ba}, \cite{Sl}), which will be used in the proof of Theorem \ref{thm:mainDS}.

\begin{lem} \label{lem:hypergeometric}
For $ n \in \Z_{\ge 0} $, we have the following identities of rational functions in $ a,b,c,d $.
\begin{enumthm}
\item
$ \displaystyle
 \, {}_3F_2 \left( \begin{array}{c} -n, \ a, \ b \\ c, \ d \end{array} \biggl| \, 1 \right)
 = \frac{(c-a)_n}{(c)_n}  \, {}_3F_2 \left( \begin{array}{c} -n, \ a, \ d-b \\ d, \ a-c-n+1 \end{array} \biggl| \, 1 \right).
$
\smallskip
\item
$ \displaystyle
 \, {}_3F_2 \left( \begin{array}{c} -n, \ a, \ b \\ 2b, \ a-c-n+1 \end{array} \biggl| \, 1 \right)
  = \frac{(c-\frac{a}{2})_n}{(c-a)_n}\, {}_4F_3
   \left( \begin{array}{c} -\frac{n}{2},  \  \frac{1-n}{2}, \ \frac{a}{2}, \ b-\frac{a}{2} \\
     b+ \frac12, \ c-\frac{a}{2}, \ \frac{a}{2}-c-n+1 \end{array} \biggl| \, 1 \right).
$
\smallskip
\item
We have
\begin{align}
\label{eqn:gen_hyper}
 \, {}_3F_2 \left( \begin{array}{c} -n, \ a, \ b \\ c, \ 2b \end{array} \biggl| \, 1 \right)
 = \frac{(c-\frac{a}{2})_n}{(c)_n}  \, {}_4F_3
   \left( \begin{array}{c} -\frac{n}{2},  \  \frac{1-n}{2}, \ \frac{a}{2}, \ b-\frac{a}{2} \\
     b+ \frac12, \ c-\frac{a}{2}, \ \frac{a}{2}-c-n+1 \end{array} \biggl| \, 1 \right).
\end{align}
\end{enumthm}
\end{lem}

\bpf
We use the Chu-Vandermonde formula and the Pfaff-Saalsch\"utz formula (\cite[\S 1.3, \S 2.2]{Ba}):
\begin{align}
\label{eqn:Vandermonde}
 \, {}_2F_1 \left( \begin{array}{c} -k, \ x \\ y \end{array} \biggl| \, 1 \right) & = \frac{(y-x)_k}{(y)_k},
\\
\label{eqn:Saalschutz}
 \, {}_3F_2 \left( \begin{array}{c} -k, \ x, \ y \\ z, \ x+y-z-k+1 \end{array} \biggl| \, 1 \right)
 & = \frac{(z-x)_k (z-y)_k}{(z)_k (z-x-y)_k}
\end{align}
for $ k \in \Z_{\ge 0} $.

Let us show (i).
Since $ (b)_k/(d)_k = \sum_{j=0}^{k} (-k)_j (d-b)_j / \{ j! (d)_j \} $ by (\ref{eqn:Vandermonde}) and
$ (-k)_j/k! = (-1)^j/(k-j)! $, the left hand side of (i) is equal to
\begin{align*}
 \sum_{j=0}^{n} \frac{ (-1)^j (d-b)_j}{ j! (d)_j} \sum_{k=j}^{n} \frac{ (-n)_k (a)_k }{ (k-j)! (c)_k }
 = \sum_{j=0}^{n} \frac{ (-1)^j (-n)_j (a)_j (d-b)_j}{ j! (c)_j (d)_j}
  \, {}_2F_1 \left( \begin{array}{c} -n+j, \ a+j \\ c+j \end{array} \biggl| \, 1 \right).
\end{align*}
By (\ref{eqn:Vandermonde}), we have
\begin{align*}
 \, {}_2F_1 \left( \begin{array}{c} -n+j, \ a+j \\ c+j \end{array} \biggl| \, 1 \right)
 = \frac{ (c-a)_{n-j} }{ (c+j)_{n-j} }
 = \frac{ (-1)^j (c)_j (c-a)_n }{ (c)_n (a-c-n+1)_j },
\end{align*}
and thus we get (i).

Let us show (ii). We first claim that
\begin{align}
\label{eqn:quadratic}
 \frac{ (a)_k (b)_k }{ k! (2b)_k }
 = \sum_{0 \le j \le k/2} \frac{ (-1)^j (\frac{a}{2})_{k-j} (b-\frac{a}{2})_j }{ 4^j j! (k-2j)! (b+\frac12)_j }
 \qquad (k \in \Z_{\ge 0}).
\end{align}
Because of $ (\frac{a}{2})_{k-j} = (-1)^j (\frac{a}{2})_k / (1-\frac{a}{2}-k)_j $ and
$ k!/(k-2j)! = (-k)_{2j} = 4^j (-\frac{k}{2})_j (\frac{1-k}{2})_j $,
the right hand side of (\ref{eqn:quadratic}) is
\begin{align*}
& \frac{ (\frac{a}{2})_k }{ k! }
  \, {}_3F_2 \left( \begin{array}{c} -\frac{k}{2}, \ \frac{1-k}{2}, \ b-\frac{a}{2} \\
     b+ \frac12, \ 1-\frac{a}{2}-k \end{array} \biggl| \, 1 \right)
\\
& = \frac{ (\frac{a}{2})_k }{ k! } \cdot \frac{ (b+k-m)_m (\frac{a+1}{2})_m }{ (b+\frac12)_m (\frac{a}{2}+k-m)_m }
 = \frac{ (\frac{a}{2})_{k-m} (\frac{a+1}{2})_m (b+k-m)_m }{ k! \, (b+\frac12)_m }
\end{align*}
with $ m = [k/2] $.
Here we used (\ref{eqn:Saalschutz}) with $ (k,x,y,z) $ replaced by $ (m, \frac12-k+m, b-\frac{a}{2}, b+\frac12) $.
Since $ (a)_k = 2^k (\frac{a}{2})_{k-m} (\frac{a+1}{2})_m $ and $ (2b)_k = 2^k (b)_{k-m} (b+\frac12)_m $,
we get (\ref{eqn:quadratic}).
By (\ref{eqn:quadratic}), the left hand side of (ii) is equal to
\begin{align*}
& \sum_{0 \le j \le n/2} \frac{ (-1)^j (b-\frac{a}{2})_j }{ 4^j j! (b+\frac12)_j }
  \sum_{k=2j}^{n} \frac{ (-n)_k (\frac{a}{2})_{k-j} }{ (k-2j)! (a-c-n+1)_k }
\\
& = \sum_{0 \le j \le n/2} \frac{ (-1)^j (-n)_{2j} (\frac{a}{2})_j (b-\frac{a}{2})_j }{ 4^j j! (b+\frac12)_j (a-c-n+1)_{2j} }
  \, {}_2F_1 \left( \begin{array}{c} -n+2j, \ \frac{a}{2}+j \\ a-c-n+2j+1 \end{array} \biggl| \, 1 \right).
\end{align*}
By (\ref{eqn:Vandermonde}), we have
\begin{align*}
  \, {}_2F_1 \left( \begin{array}{c} -n+2j, \ \frac{a}{2}+j \\ a-c-n+2j+1 \end{array} \biggl| \, 1 \right)
 = \frac{ (\frac{a}{2}-c-n+j+1)_{n-2j} }{ (a-c-n+2j+1)_{n-2j} }
 = \frac{ (-1)^j (a-c-n+1)_{2j} (c-\frac{a}{2})_n }{ (c-a)_n (c-\frac{a}{2})_j (\frac{a}{2}-c-n+1)_j }.
\end{align*}
Hence we get (ii) by $ (-n)_{2j} = 4^j (-\frac{n}{2})_j (\frac{1-n}{2})_j $.
The formula (iii) follows from (i) with $ d=2b $ and (ii).
\epf

\section{Main results}
\label{sec:Main}

In the following, for $i=1,2$, let $ \xi_i = \chi_{(\nu_i', \delta_i')} $ with $ \nu_i' \in \C $, $\delta_i' \in \{0,1\} $ be the
characters of $\R^{\times} $.
For $ i=1,2 $, we set $ (\epsilon_i', -\epsilon_i') = (+,-) $ if $ \delta_i' = 0 $, and
$ (\epsilon_i', -\epsilon_i') = (-,+) $ if $ \delta_i' = 1 $.
In the theorems below, $ \varphi: V_{\tau_0} \to {\rm Wh}(\Pi, \psi_{(1,1)})^{\rm mg} $ is the $K$-homomorphism
given in \S \ref{subsec:EF},
$ \hat{\eta}_i $ $(i=1,2)$ are the $K$-homomorphisms in Lemma \ref{lem:zeta-step1}, and
$ C(v_0,v_1,v_2) $ is the constant defined in Lemma \ref{lem:zeta-step1} with respect to the
$K_0$-homomorphism $ I: V_{\tau_0^{\circ}} \to V_{\tau_1^{\circ}} \otimes V_{\tau_2^{\circ}} $ specified in the proof of each theorem.
The formulas in the theorems are proved for sufficiently large $ {\rm Re}(s_1) $ and $ {\rm Re}(s_2) $,
and they give the meromorphic continuations of the archimedean zeta integrals to the whole $ (s_1,s_2) \in \C^2 $.

By Lemma \ref{lem:zeta-step1} and the explicit formulas in \S \ref{subsec:EF}, 
the archimedean zeta integrals in the theorems below depend on 
$ s_1 $, $ s_2 $, $ c $, $ \nu_1' $ and $ \nu_2' $ only through $ s_1+c/2+\nu_1' $ and $ s_2+\nu_2' $. 
Since the same is true for the spinor and the standard $L$-factors in the right hand sides (Lemma \ref{lem:L_and_epsilon}), 
we assume that $ c = \nu_1' = \nu_2' = 0 $ in the statements and the proofs of
Theorems \ref{thm:mainDS}, \ref{thm:mainP0}, \ref{thm:mainP1} and \ref{thm:mainP2} below,
to simplify the description of the factors $ d_{1,\tau_1}(s_1) $ and $ d_{2,\tau_2}(s_2) $
defined in Propositions \ref{prop:normal_int1} and \ref{prop:normal_int2}.
In general, $ d_{1,\tau_1}(s_1) $ and $ d_{2,\tau_2}(s_2) $ should be replaced with
$ d_{1,\tau_1}(s_1+c/2+\nu_1') $ and $ d_{2,\tau_2}(s_2+\nu_2') $, respectively
(Remark \ref{rem:general_char}).

We also remark that, for special parameters, the representation $ \tau_{\la} $ with $ \la = \la^* $ appears as
$ \tau_1 $ or $ \tau_2 $ in the theorems below
(for example, $ \tau_1 $ in Theorem \ref{thm:mainDS} with $ \kappa_1+\kappa_2 = 2 $ and $ \delta_2' = 1 $,
and $ \tau_2 $ in Theorem \ref{thm:mainP1} (ii)(a) with $ \kappa_2 = 1 $).
In such a case $ \tau_{\la} = \tau_{\la}^+ \oplus \tau_{\la}^- $ is reducible, and we understand $ \hat{\eta}_i $ as the
$K$-homomorphism on $ V_{\la} = V_{\la}^+ \oplus V_{\la}^- $ defined by the same formula as in Lemma \ref{lem:zeta-step1}.
It vanishes on the irreducible component which does not occur in $ I_i $, and
Lemma \ref{lem:zeta-step1} is valid without any change.

Similarly, in Theorem \ref{thm:mainDS} with $ \kappa_1+\kappa_2 = 1 $ and $ \delta_2' = 1 $,
the weight $ \la' = (\kappa_1-1,\kappa_2-1) $ of $ \tau_1 $ does not satisfy $ \la_1' \ge \la_2' \ge -\la_1'+1 $.
In this case we understand $ \tau_1 = \tau_{\la'} = {\rm Ind}_{K_0}^K \tau_{\la'}^{\circ} $ as in
\S \ref{subsec:irred_rep_K}, which is isomorphic to $ \tau_{(\la')^*} = \tau_{(\kappa_1,\kappa_2)} $,
and define $ \hat{\eta}_1 $ by the same formula as in Lemma \ref{lem:zeta-step1}.
Since $ d_{1,\tau}(s) $ depends only on $ \la_1-\la_2 $, and the isomorphism
$ V_{\la'} \cong V_{(\la')^*} $ sends $ \overline{v_{\la',i}} $ into the span of $ \{ v_{(\la')^*,j} \} $,
Lemma \ref{lem:K-type_of_deg_ps1} (i), Proposition \ref{prop:normal_int1} and Lemma \ref{lem:zeta-step1}
hold for this $ \tau_1 $ without any change.

Finally we remark that the theorems below give nonzero archimedean zeta integrals.
In fact, in each of them, $ \tau_0^{\circ} $ occurs in $ \tau_1^{\circ} \otimes \tau_2^{\circ} $, and hence
the $K_0$-homomorphism $ I $ in Lemma \ref{lem:zeta-step1} is injective.
Since the vectors $ v_{1,q}^{\circ} \otimes v_{2,r}^{\circ} $ form a basis of
$ V_{\tau_1^{\circ}} \otimes V_{\tau_2^{\circ}} $, for each $ p $, there exist $ q $ and $ r $ such that
$ \langle I(v_{0,p}^{\circ} ), v_{1,q}^{\circ} \otimes v_{2,r}^{\circ} \rangle \neq 0 $, and then
$ C(v_0,v_1,v_2) \neq 0 $ for the corresponding vectors $ v_0, v_1, v_2 $, because of $ c_1(v_1), c_2(v_2) \in \{ \pm 1 \} $.

\subsection{The case of large discrete series representations}
\label{subsec:mainDS}

\begin{thm} \label{thm:mainDS}
Let $ \Pi = D_{(\nu_1, \kappa_1, \kappa_2)} $ with $ 1-\kappa_1 \le \kappa_2 \le 0 $.
We take $ (\tau_i, v_i) $ $(i=0,1,2)$ as follows:
\begin{align*}
 (\tau_0,v_0) & = (\tau_{(\kappa_1, \kappa_2)}, v_{(\kappa_1,\kappa_2),p}), \\
 (\tau_1,v_1) & = (\tau_{(\kappa_1-\delta_2', \kappa_2-\delta_2')},  \overline{v_{(\kappa_1-\delta_2', \kappa_2-\delta_2'),q}}), \\
 (\tau_2,v_2) & =\begin{cases} 
                        (\tau_{(0,0)}^+,  u_{(0,0),0}^+) & \mbox{ if } \delta_2'= 0, \\
                        (\tau_{(1,1)}, \overline{u_{(1,1),0}}) & \mbox{ if } \delta_2' = 1 \end{cases}
\end{align*}
with $ 0 \le p,q \le \kappa_1-\kappa_2 $.
If we set $ \gamma = 2(-2\pi \sqrt{-1})^{-\kappa_2} (2\pi)^{\kappa_1}  $, then we have
\begin{align*}
 Z(s_1,s_2, \varphi(v_0), \hat{\eta}_1(v_1), \hat{\eta}_2(v_2) )= 
 \gamma \cdot C(v_0,v_1,v_2) \cdot 
   \frac{ L(s_1, \Pi \times \xi_1, {\rm spin}) L(s_2, \Pi \times \xi_2, {\rm std}) }
  { d_{1,\tau_1}(s_1) d_{2, \tau_2}(s_2) }.
\end{align*}
\end{thm}

\subsection{The case of $P_0$-principal series representations}
\label{subsec:mainP0}
\begin{thm} \label{thm:mainP0} 
Let $ \sigma_0 = \chi_{(\nu_0,\delta_0)} \boxtimes \chi_{(\nu_1,\delta_1)} \boxtimes \chi_{(\nu_2,\delta_2)} $ 
with $ \nu_0, \nu_1,\nu_2 \in \C $, $ \delta_0,\delta_1,\delta_2 \in \{0,1\} $ 
such that the $P_0$-principal series representation $ \Pi_{\sigma_0} $ is irreducible.
Let 
$$ \epsilon_0 = \begin{cases} + & \mbox{ if } \delta_0 = 0, \\ - & \mbox{ if } \delta_0 = 1. \end{cases} $$
We take $ \gamma \in \C $ and $ (\tau_i, v_i) $ $(i=0,1,2)$ as follows:
\begin{enumthm}
\item
The case $ \delta_1 = \delta_2 = 0$:
$$ (\tau_0, v_0) = (\tau_{(0,0)}^{\epsilon_0}, v_{(0,0),0}^{\epsilon_0}). $$
\begin{enumthmsub}
\item
$ (\delta_1', \delta_2') = (\delta_0, 0) $:  
We take $ \gamma = 4 $ and
\begin{align*}
 (\tau_1, v_1)  & = ( \tau_{(0,0)}^{\epsilon_1'}, v_{(0,0),0}^{\epsilon_1'}), & 
 (\tau_2, v_2)  & = ( \tau_{(0,0)}^+ ,  u_{(0,0),0}^+).
\end{align*}  
\item 
$ (\delta_1', \delta_2') = (\delta_0, 1)$: 
We take $\gamma = -4/\sqrt{3} $ and, for $ 0 \le q,r \le 2 $,  
\begin{align*}
 (\tau_1, v_1)  & = ( \tau_{(1,-1)}^{-\epsilon_1'} , v_{(1,-1),q}^{-\epsilon_1'}), & 
 (\tau_2, v_2)  & = ( \tau_{(1,-1)}^{-}  ,  u_{(1,-1),r}^{-}).
\end{align*}  
\item 
$(\delta_1', \delta_2') = (1-\delta_0, 0)$:
We take $ \gamma = -8/\sqrt{3} $ and, for $ 0 \le q,r \le 2 $, 
\begin{align*}
 (\tau_1, v_1)  & = ( \tau_{(2,0)},  v_{(2,0),q}), & 
 (\tau_2, v_2)  & = ( \tau_{(2,0)} , \overline{u_{(2,0),r}}).
\end{align*}  
\item
$(\delta_1', \delta_2') = (1-\delta_0, 1)$: 
We take $ \gamma = -8/\sqrt{5} $ and, for $ 0 \le q,r \le 4 $, 
\begin{align*}
 (\tau_1, v_1)  & = ( \tau_{(3,-1)},  v_{(3,-1),q}), & 
 (\tau_2, v_2)  & = ( \tau_{(3,-1)},  \overline{u_{(3,-1),r}}).
\end{align*}  
\end{enumthmsub}
\item 
The case $ \delta_1 = \delta_2 = 1 $:
$$ (\tau_0, v_0)  = (\tau_{(1,1)} , v_{(1,1),0} ). $$
\begin{enumthmsub}
\item 
$ \delta_2' = 0  $: We take $ \gamma= 2\sqrt{-1}/\sqrt{3} $ and, for $ 0 \le q,r \le 2 $, 
\begin{align*}
(\tau_1,v_1) & = (\tau_{(1,-1)}^{-\epsilon_1'}, v_{(1,-1),q}^{-\epsilon_1'}),  & 
(\tau_2,v_2) & = (\tau_{(2,0)}, \overline{u_{(2,0),r}}).
\end{align*}
\item 
$ \delta_2' = 1 $: We take $ \gamma = 2\sqrt{-1} $ and 
\begin{align*}
(\tau_1,v_1) & = (\tau_{(0,0)}^{\epsilon_1'}, v_{(0,0),0}^{\epsilon_1'}) , & 
(\tau_2,v_2) & = (\tau_{(1,1)}, \overline{u_{(1,1),0}}).
\end{align*}
\end{enumthmsub}
\item 
The case $ \delta_1 \neq \delta_2 $:
$$ (\tau_0,v_0) = (\tau_{(1,0)}, v_{(1,0), p}) \quad (0 \le p \le 1). $$ 
\begin{enumthmsub}
\item 
$ \delta_2' = 0 $: We take $ \gamma = 2$ and, for $ 0 \le q \le 1 $, 
\begin{align*}
(\tau_1,v_1) & = (\tau_{(1,0)}, \overline{v_{(1,0),q}}), &
(\tau_2,v_2) & = (\tau_{(0,0)}^+, {u_{(0,0),0}^+}).
\end{align*}
\item
$ \delta_2' = 1 $: We take $ \gamma = -2$ and, for $ 0 \le q \le 1$, 
\begin{align*}
(\tau_1,v_1) & = (\tau_{(1,0)}, v_{(1,0),q}), &
(\tau_2,v_2) & = (\tau_{(1,1)}, \overline{u_{(1,1),0}}).
\end{align*}
\end{enumthmsub}
\end{enumthm}
Then we have 
\begin{align*}
 Z(s_1,s_2, \varphi(v_0), \hat{\eta}_1(v_1), \hat{\eta}_2(v_2) )= 
 \gamma \cdot C(v_0,v_1,v_2) \cdot 
   \frac{ L(s_1, \Pi_{\sigma_0} \times \xi_1, {\rm spin}) L(s_2, \Pi_{\sigma_0} \times \xi_2, {\rm std}) }
  { d_{1,\tau_1}(s_1) d_{2, \tau_2}(s_2) }.
\end{align*}
\end{thm}

\subsection{The case of $P_1$-principal series representations} 

\begin{thm} \label{thm:mainP1}
Let $ \sigma_1 = \chi_{(\nu_1,\delta_1)} \boxtimes D_{(\nu_2,\kappa_2)} $ with 
$ \nu_1,\nu_2 \in \C $, $ \delta_1 \in \{0,1\} $ and $ \kappa_2 \in \Z_{\ge 1} $ 
such that the $P_1$-principal series representation $ \Pi_{\sigma_1} $ is irreducible. 
We define $ \delta_2 \in \{0,1\} $ by $\kappa_2 \equiv \delta_2 \pmod{2}. $
We take $ \gamma \in \C $ and $ (\tau_i, v_i) $ $(i=0,1,2)$ as follows:
\begin{enumthm}
\item 
The case $ \delta_1 = \delta_2 $: 
$$ (\tau_0, v_0) = (\tau_{(\kappa_2,\kappa_2)}, v_{(\kappa_2,\kappa_2), 0}). $$
\begin{enumthmsub}
\item
$ \delta_1 = \delta_2' $: We set $ \gamma  = 2(\sqrt{-1})^{\kappa_2} $ and 
\begin{align*}
  (\tau_1,v_1) & =
   (\tau_{(0,0)}^{\epsilon_1'}, v_{(0,0),0}^{\epsilon_1'}), & 
  (\tau_2,v_2) & = (\tau_{(\kappa_2,\kappa_2)} , \overline{u_{(\kappa_2,\kappa_2),0}}).   
\end{align*}
\item 
$ \delta_1 \neq \delta_2' $: We set $\gamma = 2(\sqrt{-1})^{\kappa_2}/ \sqrt{3} $ and, for $ 0 \le q,r \le 2 $,  
\begin{align*}
  (\tau_1,v_1) & = (\tau_{(1,-1)}^{-\epsilon_1' }, v_{(1,-1),q}^{-\epsilon_1'}), & 
  (\tau_2,v_2) & = (\tau_{(\kappa_2+1,\kappa_2-1)} , \overline{u_{(\kappa_2+1,\kappa_2-1),r}}).   
\end{align*}
\end{enumthmsub}
\item 
The case $ \delta_1 \neq \delta_2 $:
$$ (\tau_0, v_0) = (\tau_{(\kappa_2,\kappa_2-1)}, v_{(\kappa_2,\kappa_2-1), p}) \quad  (0 \le p \le 1). $$
\begin{enumthmsub}
\item
$ \delta_1 = \delta_2' $: We set $ \gamma = 2(\sqrt{-1})^{\kappa_2-1} $ and, for $ 0 \le q \le 1 $, 
\begin{align*}
  (\tau_1,v_1) & = (\tau_{(1,0)}, \overline{v_{(1,0), q}}), & 
  (\tau_2,v_2) & = (\tau_{(\kappa_2-1,\kappa_2-1)} , \overline{u_{(\kappa_2-1,\kappa_2-1),0}}).   
\end{align*}
\item
$ \delta_1 \neq \delta_2' $: We set $ \gamma = 2(\sqrt{-1})^{\kappa_2+1} $ and, for $ 0 \le q \le 1 $, 
\begin{align*}
  (\tau_1,v_1) & = (\tau_{(1,0)}, {v_{(1,0), q}}), & 
  (\tau_2,v_2) & = (\tau_{(\kappa_2,\kappa_2)} , \overline{u_{(\kappa_2,\kappa_2),0}}).   
\end{align*}
\end{enumthmsub}
\end{enumthm}
Then we have 
\begin{align*}
 Z(s_1,s_2, \varphi(v_0), \hat{\eta}_1(v_1), \hat{\eta}_2(v_2) )= 
 \gamma \cdot C(v_0,v_1,v_2) \cdot 
   \frac{ L(s_1, \Pi_{\sigma_1} \times \xi_1, {\rm spin}) L(s_2, \Pi_{\sigma_1} \times \xi_2, {\rm std}) }
  { d_{1,\tau_1}(s_1) d_{2, \tau_2}(s_2) }.
\end{align*}
\end{thm}

\subsection{The case of $P_2$-principal series representations} 

\begin{thm} \label{thm:mainP2}
Let $ \sigma_2 = \chi_{(\nu_1,\delta_1)} \boxtimes D_{(\nu_2,\kappa_2)} $ with 
$ \nu_1,\nu_2 \in \C $, $ \delta_1 \in \{0,1\} $ and $ \kappa_2 \in \Z_{\ge 1} $ 
such that the $P_2$-principal series representation $ \Pi_{\sigma_2} $ is irreducible.
We set $ k := [\kappa_2/2] $ and define $ \delta_2 \in \{0,1\} $ by $ k \equiv \delta_2 \pmod{2}$.
Let 
\begin{align*} \epsilon_0 := \begin{cases} + & \mbox{ if } \delta_1 = \delta_2, \\ - & \mbox{ if } \delta_1 \neq \delta_2. \end{cases}
\end{align*}
We take $ \gamma \in \C $ and $ (\tau_i, v_i) $ $(i=0,1,2)$ as follows:
\begin{enumthm}
\item The case $ \kappa_2 $ is even:
\begin{align*}
  (\tau_0, v_0) 
& =
   (\tau_{(k,-k)}^{\epsilon_0} , v_{(k,-k),p}^{\epsilon_0}) \quad (0 \le p \le 2k).
\end{align*} 
\begin{enumthmsub}
\item 
$\delta_1 = \delta_1' $ and $ \delta_2 = \delta_2' $:  We take $ \gamma = 2^{2-k} (-\sqrt{-1})^k $ and, 
for  $ 0 \le r \le 2k $,
\begin{align*}
 (\tau_1, v_1) &=  (\tau_{(0,0)}^{\epsilon_1'}, v_{(0,0),0}^{\epsilon_1'}),
& 
 (\tau_2, v_2) & = (\tau_{(k,-k)}^{\epsilon_2'}, u_{(k,-k),r}^{\epsilon_2'}).
\end{align*}
\item 
$\delta_1 \neq \delta_1' $ and $ \delta_2 = \delta_2' $:
We set $ \gamma = 2^{2-k} \sqrt{2k} (- \sqrt{-1})^{k} / \sqrt{k+1} $ and, for $ 0 \le q \le 2 $, $ 0 \le r \le 2k $, 
\begin{align*}
 (\tau_1, v_1) &=  (\tau_{(1,-1)}^{-\epsilon_1'}, v_{(1,-1),q}^{-\epsilon_1'}), 
& 
 (\tau_2, v_2) & =  (\tau_{(k,-k)}^{\epsilon_2'}, u_{(k,-k),r}^{\epsilon_2'} ).
\end{align*}
\item 
$\delta_1 = \delta_1' $ and $ \delta_2 \neq \delta_2' $:
We set $ \gamma = -2^{2-k} (-\sqrt{-1})^k $ and, for $ 0 \le q \le 2 $, $ 0 \le r \le 2k-2 $, 
\begin{align*}
 (\tau_1, v_1) &=(\tau_{(1,-1)}^{-\epsilon_1'}, v_{(1,-1),q}^{-\epsilon_1'} ),
& 
 (\tau_2, v_2) & =  (\tau_{(k-1,-k+1)}^{\epsilon_2'}, u_{(k-1,-k+1),r}^{\epsilon_2'} ).
\end{align*}
\item 
$\delta_1 \neq \delta_1' $ and $ \delta_2 \neq \delta_2' $:
We set $ \gamma = - 2^{2-k} \sqrt{2k} ( \sqrt{-1})^{k} / \sqrt{k+1} $ and, for 
$ 0 \le q \le 2 $, $ 0 \le r \le 2k $, 
\begin{align*}
 (\tau_1, v_1) &= (\tau_{(2,0)}, v_{(2,0),q}),  &
 (\tau_2, v_2) & = (\tau_{(k+1,-k+1)}, \overline{u_{(k+1,-k+1),r}}).
\end{align*}
\end{enumthmsub}
\item 
The case $ \kappa_2 $ is odd:
\begin{align*}
  (\tau_0, v_0) 
& = (\tau_{(k+1,-k)}, v_{(k+1,-k),p}) \quad (0 \le p \le 2k+1).
\end{align*}
\begin{enumthmsub}
\item 
$ \delta_2 = \delta_2' $: 
We set $ \gamma = 2^{1-k} (-\sqrt{-1})^{k+1} $ and, for $ 0 \le q \le 1 $, $ 0 \le r \le 2k $, 
\begin{align*}
 (\tau_1,v_1) & = (\tau_{(1,0)}, \overline{ v_{(1,0), q}}), 
&
 (\tau_2, v_2) & =(\tau_{(k,-k)}^{\epsilon_2'}, u_{(k,-k),r}^{\epsilon_2'}).
\end{align*}
\item
$ \delta_2 \neq \delta_2' $: 
We set $ \gamma = 2^{1-k} (\sqrt{-1})^{k+1} $ and, for  $ 0 \le q \le 1 $, $ 0 \le r \le 2k $, 
\begin{align*}
 (\tau_1,v_1) & = (\tau_{(1,0)}, v_{(1,0), q}), 
&
 (\tau_2, v_2) & = (\tau_{(k+1, -k+1)}, \overline{u_{(k+1, -k+1), r}}).
\end{align*}
\end{enumthmsub}
\end{enumthm}
Then we have 
\begin{align*}
 Z(s_1,s_2, \varphi(v_0), \hat{\eta}_1(v_1), \hat{\eta}_2(v_2) )= 
 \gamma \cdot C(v_0,v_1,v_2) \cdot 
   \frac{ L(s_1, \Pi_{\sigma_2} \times \xi_1, {\rm spin}) L(s_2, \Pi_{\sigma_2} \times \xi_2, {\rm std}) }
  { d_{1,\tau_1}(s_1) d_{2, \tau_2}(s_2) }.
\end{align*}
\end{thm}

\subsection{Local functional equations}
\label{subsec:local_FE}

As an application of the theorems above, we show that the archimedean zeta integrals for our data satisfy
the local functional equations.
In this subsection we do not assume $ c = \nu_1' = \nu_2' = 0 $.

Let $ \Pi $ be an irreducible generic representation of $ G $, and put
$ \Pi^{\vee} = \Pi \otimes (\varpi_{\Pi}^{-1} \circ \nu) $.
For $ W \in {\rm Wh}(\Pi, \psi_{(1, 1)})^{\rm mg} $, the function
$$
 W^{\vee}(g) = \varpi_{\Pi}(\nu(g))^{-1} W(g) \qquad (g \in G)
$$
belongs to $ {\rm Wh}(\Pi^{\vee}, \psi_{(1, 1)})^{\rm mg} $.
Since the central character of $ \Pi^{\vee} $ is $ \varpi_{\Pi}^{-1} $, the intertwining operator $ M_1 $ sends
$ I_1(s_1, (\varpi_{\Pi} \xi_1^2, \varpi_{\Pi}^{-1} \xi_1^{-1})) $ to
$ I_1(1-s_1, (\varpi_{\Pi}^{-1} \xi_1^{-2}, \varpi_{\Pi} \xi_1)) $,
which is the space of the sections for the pair $ (\Pi^{\vee}, \xi_1^{-1}) $.
Similarly, $ M_2 $ sends $ I_2(s_2, (\xi_2,\xi_2)) $ to $ I_2(1-s_2, (\xi_2^{-1},\xi_2^{-1})) $.
Hence we can consider the zeta integrals
$ Z(1-s_1,s_2,W^{\vee},M_1^* f_1,f_2) $ and $ Z(s_1,1-s_2,W,f_1,M_2^* f_2) $.
We note that the Langlands parameter of $ \Pi^{\vee} $ is the twist of $ \phi[\Pi] $ by $ \varpi_{\Pi}^{-1} $, and thus
\begin{align}
\label{eqn:L_dual}
 L(s,\Pi^{\vee} \times \xi, {\rm spin}) = L(s,\Pi \times \varpi_{\Pi}^{-1} \xi, {\rm spin})
\end{align}
for a character $ \xi $ of $ \R^{\times} $.

\begin{thm} \label{thm:local_FE}
Let $ \Pi $, $ \gamma $ and $ (\tau_i,v_i) $ $(i=0,1,2)$ be as in one of
Theorems \ref{thm:mainDS}, \ref{thm:mainP0}, \ref{thm:mainP1} and \ref{thm:mainP2}.
We set $ W = \varphi(v_0) $,
\begin{align*}
 F_1 & = d_{1,\tau_1}(s_1+\tfrac{c}{2}+\nu_1') \, \hat{\eta}_1(v_1), &
 F_2 & = d_{2,\tau_2}(s_2+\nu_2') \, \hat{\eta}_2(v_2),
\end{align*}
and $ A = \gamma \cdot C(v_0,v_1,v_2) $.
Then we have
\begin{align}
\label{eqn:FE1}
 \frac{ Z(1-s_1,s_2,W^{\vee},M_1^* F_1,F_2) }{ L(1-s_1, \Pi^{\vee} \times \xi_1^{-1}, {\rm spin}) }
 & = \ve_1 \, \frac{ Z(s_1,s_2,W,F_1,F_2) }{ L(s_1, \Pi \times \xi_1, {\rm spin}) },
\\
\label{eqn:FE2}
 \frac{ Z(s_1,1-s_2,W,F_1,M_2^* F_2) }{ L(1-s_2, \Pi \times \xi_2^{-1}, {\rm std}) }
 & = \ve_2 \, \frac{ Z(s_1,s_2,W,F_1,F_2) }{ L(s_2, \Pi \times \xi_2, {\rm std}) }
\end{align}
with
\begin{align*}
 \ve_1 & = \varpi_{\Pi}(-1) \xi_2(-1) \, \ve(s_1,\Pi \times \xi_1, {\rm spin}, \psi_{1}), &
 \ve_2 & = \varpi_{\Pi}(-1) \xi_2(-1) \, \ve(s_2,\Pi \times \xi_2, {\rm std}, \psi_{1}).
\end{align*}
Moreover, both sides of {\rm (\ref{eqn:FE1})} are equal to $ \ve_1 A \, L(s_2, \Pi \times \xi_2, {\rm std}) $, and
both sides of {\rm (\ref{eqn:FE2})} are equal to $ \ve_2 A \, L(s_1, \Pi \times \xi_1, {\rm spin}) $.
\end{thm}

\bpf
Let $ \tau_0 = \tau_{\la} $ or $ \tau_{\la}^{\pm} $, $ \tau_1 = \tau_{\la'} $ or $ \tau_{\la'}^{\pm} $ and
$ \tau_2 = \tau_{\la''} $ or $ \tau_{\la''}^{\pm} $ with
$ \la = (\la_1,\la_2) $, $ \la' = (\la_1',\la_2') $ and $ \la'' = (\la_1'',\la_2'') $.
We put $ \chi_1 = (\varpi_{\Pi} \xi_1^2, \varpi_{\Pi}^{-1} \xi_1^{-1}) $ and $ \chi_2 = (\xi_2,\xi_2) $.
The theorems above assert that
\begin{align}
\label{eqn:main_general}
 Z(s_1,s_2, W, \hat{\eta}_1(v_1), \hat{\eta}_2(v_2) )
 = A \cdot \frac{ L(s_1, \Pi \times \xi_1, {\rm spin}) L(s_2, \Pi \times \xi_2, {\rm std}) }
  { d_{1,\tau_1}(s_1+\frac{c}{2}+\nu_1') d_{2, \tau_2}(s_2+\nu_2') },
\end{align}
that is, $ Z(s_1,s_2,W,F_1,F_2) = A \, L(s_1, \Pi \times \xi_1, {\rm spin}) L(s_2, \Pi \times \xi_2, {\rm std}) $.
Since $ \hat{\eta}_i(v_i) = f_{i,\tau_i,v_i}^{s_i,\chi_i} $,
Propositions \ref{prop:normal_int1}, \ref{prop:normal_int2} and Remark \ref{rem:general_char} imply that
\begin{align}
\label{eqn:MF1}
 M_1^* F_1 & = \ve_{1,\tau_1,v_1} \, d_{1,\tau_1}(1-s_1-\tfrac{c}{2}-\nu_1') f_{1,\tau_1,v_1}^{1-s_1,\chi_1^{-1}},
\\
\label{eqn:MF2}
 M_2^* F_2 & = \ve_{2,\tau_2} \, d_{2,\tau_2}(1-s_2-\nu_2') f_{2,\tau_2,v_2}^{1-s_2,\chi_2^{-1}}.
\end{align}
We also note that $ \varpi_{\Pi}(-1) = (-1)^{\la_1+\la_2} $, since $ -1_4 \in K_0 $ acts on $ V_{\tau_0} $ by the scalar
$ (-1)^{\la_1+\la_2} $.

Let us show (\ref{eqn:FE2}).
In the theorems above, $ \gamma $, $ (\tau_i,v_i) $ $(i=0,1,2)$ and $ C(v_0,v_1,v_2) $ depend on $ \xi_2 $ only through
$ \xi_2(-1) $.
Hence we can apply (\ref{eqn:main_general}) to the characters $ (\xi_1, \xi_2^{-1}) $ with the same data,
and (\ref{eqn:MF2}) implies that
\begin{align*}
 Z(s_1,1-s_2,W,F_1,M_2^* F_2)
 = \ve_{2,\tau_2} A \, L(s_1, \Pi \times \xi_1, {\rm spin}) L(1-s_2, \Pi \times \xi_2^{-1}, {\rm std}).
\end{align*}
Thus (\ref{eqn:FE2}) holds with $ \ve_{2,\tau_2} $ in place of $ \ve_2 $.
Since $ \xi_2(-1) = (-1)^{\la_1''} $ by Lemma \ref{lem:K-type_of_deg_ps2}, we have
$ \ve_{2,\tau_2} = (-\sqrt{-1})^{\delta_2'} = \xi_2(-1) (\sqrt{-1})^{\delta_2'} $.
On the other hand, Lemma \ref{lem:L_and_epsilon} and $ \varpi_{\Pi}(-1) = (-1)^{\la_1+\la_2} $ tell us that
$ \ve(s,\Pi \times \xi_2, {\rm std}, \psi_{1}) = \varpi_{\Pi}(-1) (\sqrt{-1})^{\delta_2'} $ in all cases.
Hence we get $ \ve_{2,\tau_2} = \ve_2 $.

Let us show (\ref{eqn:FE1}).
We set $ \widetilde{\xi}_1 = \varpi_{\Pi}^{-1} \xi_1^{-1} $ and
$ \widetilde{\chi}_1 = (\varpi_{\Pi} \widetilde{\xi}_1^{\,2}, \varpi_{\Pi}^{-1} \widetilde{\xi}_1^{\,-1} )
 = (\varpi_{\Pi}^{-1} \xi_1^{-2}, \xi_1) $.
For $ f \in I_1(1-s_1,\chi_1^{-1}) $, the function $ \widetilde{f}(g) = \varpi_{\Pi}(\nu(g))^{-1} f(g) $ belongs to
$ I_1(1-s_1, \widetilde{\chi}_1) $, and we have
$ W^{\vee}(g) f(w_2g) = W(g) \widetilde{f}(w_2g) $ because of $ \nu(w_2) = 1 $.
Hence we have
\begin{align}
\label{eqn:twist_zeta}
 Z(1-s_1,s_2,W^{\vee},f,f_2) = Z(1-s_1,s_2,W,\widetilde{f},f_2)
\end{align}
for $ f_2 \in I_2(s_2,\chi_2) $, where the right hand side is the zeta integral for $ (\Pi, \widetilde{\xi}_1, \xi_2) $.
We claim that, for $ f = f_{1,\tau_1,v_1}^{1-s_1,\chi_1^{-1}} $,
\begin{align}
\label{eqn:twist_section}
 \widetilde{f} = \begin{cases}
  \varpi_{\Pi}(-1) f_{1,\tau_1,v_1}^{1-s_1,\widetilde{\chi}_1} & \text{if $ v_1 = \overline{v_{\la',q}} $}, \\
  f_{1,\tau_1,v_1}^{1-s_1,\widetilde{\chi}_1} & \text{otherwise}.
  \end{cases}
\end{align}
Since both sides belong to $ I_1(1-s_1, \widetilde{\chi}_1) $, it suffices to compare them on $ K $.
Let $ \eta_1 $ and $ \widetilde{\eta}_1 $ be the linear forms on $ V_{\tau_1} $ in Lemma \ref{lem:K-type_of_deg_ps1}
for the characters $ \chi_1^{-1} $ and $ \widetilde{\chi}_1 $, respectively.
They coincide on $ v_{\la',i} $ and $ v_{\la',i}^{\pm} $, and we have
$ \widetilde{\eta}_1(\overline{v_{\la',i}}) = \varpi_{\Pi}(-1) \eta_1(\overline{v_{\la',i}}) $.
If $ \varpi_{\Pi}(-1) = 1 $, there is nothing to prove.
Assume that $ \varpi_{\Pi}(-1) = -1 $. Then we have $ \tau_1 = \tau_{\la'} $ with $ \la_1'+\la_2' $ odd.
We define a linear map $ T $ on $ V_{\la'} $ by $ T v_{\la',i} = v_{\la',i} $ and
$ T \overline{v_{\la',i}} = - \overline{v_{\la',i}} $ $ (0 \le i \le \la_1'-\la_2') $.
Since $ \tau_{\la'}(k_0) $ $(k_0 \in K_0) $ preserves the subspaces spanned by $ \{ v_{\la',i} \} $ and
$ \{ \overline{v_{\la',i}} \} $, and $ \tau_{\la'}(\gamma_0) $ interchanges them (\S \ref{subsec:irred_rep_K}), we have
$ T \tau_{\la'}(k) = \varpi_{\Pi}(\nu(k)) \tau_{\la'}(k) T $ for $ k \in K $.
Together with $ \widetilde{\eta}_1 = \eta_1 \circ T $, we get
\begin{align*}
 f_{1,\tau_1,v}^{1-s_1,\widetilde{\chi}_1}(k) = \eta_1( T \tau_{\la'}(k) v)
 = \varpi_{\Pi}(\nu(k)) \eta_1( \tau_{\la'}(k) T v)
 = \varpi_{\Pi}(\nu(k))^{-1} f_{1,\tau_1,Tv}^{1-s_1,\chi_1^{-1}}(k)
\end{align*}
for $ v \in V_{\la'} $ and $ k \in K $, which implies (\ref{eqn:twist_section}).

Now we apply (\ref{eqn:main_general}) to the characters $ (\widetilde{\xi}_1, \xi_2) $.
If $ \varpi_{\Pi}(-1) = 1 $, we have $ \widetilde{\xi}_1(-1) = \xi_1(-1) $, and hence
$ \gamma $ and $ (\tau_i,v_i) $ for $ (\widetilde{\xi}_1, \xi_2) $ are the same as those for $ (\xi_1,\xi_2) $.
If $ \varpi_{\Pi}(-1) = -1 $, we are in one of the cases of
Theorem \ref{thm:mainDS} with $ \kappa_1+\kappa_2 $ odd,
Theorem \ref{thm:mainP0} (iii), Theorem \ref{thm:mainP1} (ii) and Theorem \ref{thm:mainP2} (ii),
where $ \gamma $ and $ (\tau_i,v_i) $ do not depend on $ \xi_1 $.
In view of $ c_1(v_1) = \xi_1(-1) $ if $ v_1 = \overline{v_{\la',q}} $ and $ c_1(v_1) = 1 $ otherwise,
the constant $ C(v_0,v_1,v_2) $ for $ (\widetilde{\xi}_1, \xi_2) $ is
$ \varpi_{\Pi}(-1) C(v_0,v_1,v_2) $ if $ v_1 = \overline{v_{\la',q}} $, and $ C(v_0,v_1,v_2) $ otherwise.
Since $ \widetilde{\xi}_1(t) = t^{-c-\nu_1'} $ for $ t>0 $,
(\ref{eqn:main_general}), (\ref{eqn:twist_zeta}) and (\ref{eqn:twist_section}) imply that
\begin{align*}
 Z(1-s_1,s_2, W^{\vee}, f_{1,\tau_1,v_1}^{1-s_1,\chi_1^{-1}}, \hat{\eta}_2(v_2) )
 = A \cdot \frac{ L(1-s_1, \Pi \times \widetilde{\xi}_1, {\rm spin}) L(s_2, \Pi \times \xi_2, {\rm std}) }
  { d_{1,\tau_1}(1-s_1-\frac{c}{2}-\nu_1') d_{2, \tau_2}(s_2+\nu_2') }
\end{align*}
in all cases.
By (\ref{eqn:L_dual}) and (\ref{eqn:MF1}), we get
\begin{align*}
 Z(1-s_1,s_2,W^{\vee},M_1^* F_1,F_2)
 = \ve_{1,\tau_1,v_1} A \, L(1-s_1, \Pi^{\vee} \times \xi_1^{-1}, {\rm spin}) L(s_2, \Pi \times \xi_2, {\rm std}).
\end{align*}
Thus (\ref{eqn:FE1}) holds with $ \ve_{1,\tau_1,v_1} $ in place of $ \ve_1 $.
By the definition of $ \ve_{1,\tau_1,v_1} $ in Proposition \ref{prop:normal_int1}, we have
\begin{align*}
 \ve_{1,\tau_1,v_1} = \begin{cases}
  (-1)^{\kappa_2+\delta_2'} & \text{in Theorem \ref{thm:mainDS}}, \\
  (-1)^{\delta_2'} & \text{in Theorem \ref{thm:mainP0} (i), (iii)}, \\
  (-1)^{\delta_2'+1} & \text{in Theorem \ref{thm:mainP0} (ii)}, \\
  (-1)^{\delta_1+\delta_2'} & \text{in Theorem \ref{thm:mainP1}}, \\
  (-1)^{\delta_1+\delta_1'+\delta_2+\delta_2'} & \text{in Theorem \ref{thm:mainP2} (i)}, \\
  (-1)^{\delta_2+\delta_2'} & \text{in Theorem \ref{thm:mainP2} (ii)}.
 \end{cases}
\end{align*}
Comparing these values with $ \ve(s,\Pi \times \xi_1, {\rm spin}, \psi_{1}) $ in Lemma \ref{lem:L_and_epsilon},
and using $ \varpi_{\Pi}(-1) = (-1)^{\la_1+\la_2} $ and $ \xi_2(-1) = (-1)^{\delta_2'} $,
we get $ \ve_{1,\tau_1,v_1} = \ve_1 $ in all cases.
\epf

\begin{rem}
\label{rem:local_FE}
Theorem \ref{thm:local_FE} is an analogue of \cite[Theorem 1]{Ik2} for the triple product $L$-functions.
When $ \Pi $ and $ \xi_2 $ are the archimedean components of a cuspidal automorphic representation and
an idele class character as in Section \ref{sec:global_zeta}, the product of the signs
$ \varpi_{\Pi,v}(-1) \xi_{2,v}(-1) $ over all places $ v $ is equal to $ 1 $.
Hence the signs $ \varpi_{\Pi}(-1) \xi_2(-1) $ in $ \ve_1 $ and $ \ve_2 $ do not appear in the global functional equations.
\end{rem}

\section{Proof of  Theorem \ref{thm:mainDS}}
\label{sec:proof_mainDS}
For simplicity we assume that $ \nu_1 = \nu_1' = \nu_2' = 0 $. 
Since $ \varphi (\tau_0(\gamma_0) v_{0,i}) ({a}(y_1,y_2)) = 0 $ for $ 0 \le i \le \kappa_1-\kappa_2 $ 
by Proposition \ref{prop:EF_DS}, Lemma \ref{lem:zeta-step1} implies that 
\begin{align*}
Z(s_1,s_2) & \equiv Z(s_1,s_2, \varphi(v_0) , \hat{\eta}_1(v_1), \hat{\eta}_2(v_2) ) \\
& = C(v_0,v_1,v_2)
   \int_0^{\infty} \! \int_0^{\infty} \!  \int_{\R^2} 
    \exp \{2\pi \sqrt{-1}  (x_0y_1+x_3y_2)\}  \\
& \times
   \sum_{i=0}^{\kappa_1-\kappa_2} \binom{\kappa_1-\kappa_2}{i}
    \langle \tau_{\la'}^{\circ} (\kappa_1(x_0)) 
              v_{\la', \kappa_1-\delta_2' }^{\circ}  
       \otimes \tau_{\la''}^{\circ}  (\kappa_2^{+}(x_3)) v_{\la'',0}^{\circ} , 
    I(v_{\la ,i}^{\circ} ) \rangle
       \varphi(v_{\la,i}) ( a(y_1,y_2)) 
\\
& \times 
 (x_0^2+1)^{-(s_1+ 1/2)} (x_3^2+1)^{-(s_2+1)/2} y_1^{s_2-2} y_2^{s_1-3/2}
 \,dx_0dx_3 \frac{dy_1}{y_1} \frac{dy_2}{y_2}.
\end{align*}
Here
$ \la = (\kappa_1,\kappa_2) $,  $ \la' = (\kappa_1-\delta_2', \kappa_2-\delta_2') $ and 
$ \la'' = (\delta_2', \delta_2') $.
Since 
\begin{align*}
 \tau_{\la'}^{\circ}  (\kappa_1(x_0))  v_{\la', \kappa_1-\delta_2' }^{\circ}  
& = \frac{ (-1)^{\kappa_2+\delta_2'}}{ (x_0^2+1)^{(\kappa_1-\kappa_2)/2}} 
\\
& \times
    \sum_{\substack{0 \le i \le \kappa_1-\delta_2' \\ 0 \le j \le -\kappa_2+\delta_2'}} 
      (-1)^i \binom{\kappa_1-\delta_2'}{i} \binom{-\kappa_2+\delta_2'}{j} 
     x_0^{i+j} v_{\la', -\kappa_2+\delta_2'+i-j}^{\circ} , 
\\
 \tau_{\la''}^{\circ}  (\kappa_2^{+}(x_3)) v_{\la'',0}^{\circ} 
& = \biggl( \frac{x_3+\sqrt{-1}}{ \sqrt{x_3^2+1}} \biggr)^{\!\delta_2'} v_{\la'',0}^{\circ} 
\end{align*}
and 
the injector 
$ I: V_{(\kappa_1,\kappa_2)}^{\circ}  \to V_{(\kappa_1-\delta_2', \kappa_2-\delta_2')}^{\circ}  
   \otimes V_{(\delta_2', \delta_2')}^{\circ}  $ satisfying $ \langle u,v \rangle = \langle I(u), I(v) \rangle $ is given by 
$ I ( v_{\la, i}^{\circ}  ) = v_{\la',i}^{\circ}  \otimes v_{\la'', 0}^{\circ}  $, we have
\begin{align*}
  Z(s_1,s_2) 
& = C(v_0,v_1,v_2) \cdot (-1)^{\kappa_2+\delta_2'} 
   \int_0^{\infty} \!  \int_0^{\infty}  \! \int_{\R^2} 
    \exp \{2\pi \sqrt{-1}  (x_0y_1+x_3y_2)\}  \\
& \times
   \sum_{i,j} 
      (-1)^i \binom{\kappa_1-\delta_2'}{i} \binom{-\kappa_2+\delta_2'}{j} 
       \varphi(v_{\la, -\kappa_2+\delta_2'+i-j}) ( a(y_1,y_2)) 
\\
& \times x_0^{i+j}
 (x_0^2+1)^{-(2s_1+ \kappa_1-\kappa_2+1)/2} 
  (x_3^2+1)^{-(s_2+\delta_2'+1)/2} (x_3+\sqrt{-1})^{\delta_2'} \\
& \times y_1^{s_2-2} y_2^{s_1-3/2}
 \,dx_0dx_3 \frac{dy_1}{y_1} \frac{dy_2}{y_2}.
\end{align*}
By Proposition \ref{prop:EF_DS} and Mellin inversion, we have
\begin{align*}
 Z(s_1,s_2)  
& = C(v_0,v_1,v_2) \cdot (-1)^{\kappa_2+\delta_2'} \sum_{i,j} 
     (-1)^i \binom{\kappa_1-\delta_2'}{i} \binom{-\kappa_2+\delta_2'}{j}
  \cdot (2\pi \sqrt{-1})^{-\kappa_2+\delta_2'+i-j}
\\
& \times \frac{1}{ (2\pi \sqrt{-1})^2} \int_{p_2} \int_{p_1}
    (p_1)_{\kappa_1-\delta_2'-i+j} \GR(p_1)\GR(p_1-2p_2) \GC(p_2+\tfrac12) \GC(p_2-\kappa_2+\tfrac12) 
\\
& \times 
   I(s_2-p_1+i-j+\delta_2'-1; i+j,  s_1+ \tfrac{\kappa_1-\kappa_2+1}{2}) \\
& \times 
   J( s_1-p_2 + \tfrac{\kappa_1+\kappa_2}{2} -1;  \tfrac{s_2-\delta_2'+1}{2}, \tfrac{s_2+\delta_2'+1}{2}) 
 \, dp_1 dp_2.
\end{align*}
We write 
\begin{align*}
 (m,n) & = (\kappa_1-\delta_2', -\kappa_2+\delta_2'), 
& 
 (x,y) & = (s_2+\delta_2'-1,2s_1+s_2+\kappa_1-\kappa_2+\delta_2'-1).  
\end{align*}
In view of Lemmas \ref{lem:aux_I} and \ref{lem:aux_J}, we find that 
\begin{align*}
 Z(s_1,s_2) 
& = C(v_0,v_1,v_2) \cdot \frac{ (-2\pi \sqrt{-1})^{-\kappa_2} \cdot (2\pi)^{\delta_2'}  }{  
     \GR(2s_1+\kappa_1-\kappa_2+1) \GR(s_2+\delta_2'+1)}
   \sum_{i,j} 
    \frac{ (-1)^{i+j}}{ (2\pi)^{2j} }  \binom{m}{i} \binom{n}{j}
\\
& \times \frac{1}{(4\pi \sqrt{-1})^2} \int_{p_2} \int_{p_1}
  (p_1)_{m-i+j} \GR(p_1)\GR(p_1-2p_2) \GC(p_2+\tfrac12) \GC(p_2-\kappa_2+\tfrac12) 
\\
& \times 
  (p_1-x-i+j+1)_{i+j} \GR(x-p_1-2j)  \GR(y-p_1-2j)
\\
& \times \frac{\GC(\frac{-x+y}{2} -p_2 + \kappa_2-1) \GC( \frac{x+y}{2} -p_2-n)}
  {\GR(y-2p_2-2n)} \,dp_1 dp_2.
\end{align*}

Let us consider the summation over $ i $. 
Since 
\begin{align*}
 \sum_{0 \le i \le m} (-1)^i  \binom{m}{i} \frac{\Gamma(a-i)}{\Gamma(b-i)} 
  = \frac{\Gamma(a-m) \Gamma(a-b+1)}{\Gamma(b) \Gamma(a-b-m+1)}
\end{align*}
(cf. \cite[Lemma 8.10]{HIM}), 
we have 
\begin{align*}
 & \sum_{0 \le i \le m} (-1)^i \binom{m}{i}  (p_1)_{m-i+j} (p_1-x-i+j+1)_{i+j}
\\
& = \frac{ \Gamma(p_1-x+2j+1)  \Gamma(p_1+j) \Gamma(x+m) }{ \Gamma(p_1) \Gamma(p_1-x+j+1) \Gamma(x)} 
\\
& = (2\pi)^m \pi^{2j} \cdot \frac{  \GR(2p_1-2x+4j+2) \GR(2p_1+2j) \GC(x+m) }{ \GR(2p_1) \GR(2p_1-2x+2j+2) \GC(x)} 
\end{align*}
to get 
\begin{align*}
 Z(s_1,s_2) 
& = C(v_0,v_1,v_2) \cdot \frac{ (-2\pi \sqrt{-1})^{-\kappa_2} \cdot (2\pi)^{m+\delta_2'}  }{  
     \GR(2s_1+\kappa_1-\kappa_2+1) \GR(s_2+\delta_2'+1)}
\\
& \times \frac{1}{(4\pi \sqrt{-1})^2} \int_{p_2} \int_{p_1}
   \GR(p_1)\GR(p_1-2p_2) \GC(p_2+\tfrac12) \GC(p_2-\kappa_2+\tfrac12) 
\\
& \times  \sum_{j} 
    \frac{ (-1)^{j}}{ 2^{2j} }  \binom{n}{j}
  \frac{  \GR(2p_1-2x+4j+2) \GR(2p_1+2j) \GR(x-p_1-2j)  \GR(y-p_1-2j)  }{ \GR(2p_1) \GR(2p_1-2x+2j+2) }
\\
& \times \frac{\GC(x+m) \GC(\frac{-x+y}{2} -p_2 + \kappa_2-1) \GC( \frac{x+y}{2} -p_2-n)}
  { \GC(x) \GR(y-2p_2-2n)} \,dp_1 dp_2.
\end{align*}
To arrange the summation over $j$, we use the formula (\ref{eqn:gen_hyper}) in Lemma \ref{lem:hypergeometric},
which is equivalent to
\begin{align*}
& \sum_{0 \le j \le n} (-1)^j \binom{n}{j} \frac{\Gamma(a+j)}{ \Gamma(a) }
   \cdot \frac{ \Gamma(b+j) \Gamma(2b) \Gamma(\frac12-b)}{ \Gamma(b) \Gamma(2b+j)} \cdot 
 \frac{ \Gamma(c) \Gamma(1-c) }{ \Gamma(c+j) } 
\\
& =  
  \sum_{0 \le j \le [n/2]} \frac{ (-\frac{n}{2})_j (\frac{1-n}{2})_j}{j!} \cdot \frac{ \Gamma(\frac{a}{2}+j) }{\Gamma(\frac{a}{2}) }
  \cdot \frac{ \Gamma(b+\frac12) \Gamma(\frac12-b)}{ \Gamma(b+j+ \frac12) } 
  \cdot \frac{\Gamma(c) \Gamma(1-c)}{ \Gamma(c+n) } \\
& \times  
   \frac{ \Gamma( b-\frac{a}{2}+j) }{ \Gamma(b-\frac{a}{2}) } \cdot 
   \frac{ \Gamma(c-\frac{a}{2}+n) \Gamma(\frac{a}{2}-c-n+1)}{ \Gamma(c-\frac{a}{2}+j)  \Gamma(\frac{a}{2}-c-n+j+1)}.
\end{align*}
The relation
\begin{align*} 
\frac{ \Gamma(z+j) \Gamma(1-z-j)}{\Gamma(z) \Gamma(1-z)} = (-1)^j \ \ \ (j \in \Z)
\end{align*}
and the duplication formula of Gamma functions tell us that (\ref{eqn:gen_hyper}) is equivalent to 
\begin{align} \label{eqn:trans_sum_j}
\begin{split} 
&  \sum_j \frac{(-1)^j}{ 2^{2j} } \binom{n}{j}
    \frac{\GR(2a+2j) \GR(4b+4j) \GR(1-2b-2j) \GR(2-2c-2j)}{ \GR(2a) \GR(4b+2j)} 
\\
& =\sum_j \frac{2^{b-c}  (-1)^j (-\frac{n}{2})_j (\frac{1-n}{2})_j }{  \pi^j j! } 
   \cdot \frac{\GR(a+2j) \GR(1-2b-2j)  \GR(2-2c-2n) }{ \GR(a)} 
\\
& \times \frac{ \GR(a-2b+2)  \GC(\frac{a}{2}-c-j+1) }{ \GC(\frac{a}{2}-b-j+1) \GR(a-2c-2n+2j+2)}.
\end{split}
\end{align}
We apply (\ref{eqn:trans_sum_j}) with $ (a,b,c) = (p_1, \frac{p_1-x+1}{2}, \frac{p_1-y+2}{2}) $ to get 
\begin{align*}
 Z(s_1,s_2) 
& = C(v_0,v_1,v_2) \cdot \frac{ (-2\pi \sqrt{-1})^{-\kappa_2} \cdot (2\pi)^{m+\delta_2'}  \cdot 2^{(-x+y-1)/2}  }{  
     \GR(2s_1+\kappa_1-\kappa_2+1) \GR(s_2+\delta_2'+1)}
   \sum_j \frac{  (-1)^j (-\frac{n}{2})_j (\frac{1-n}{2})_j }{   \pi^j j!}
\\
& \times \frac{1}{(4\pi \sqrt{-1})^2} \int_{p_2} \int_{p_1}
   \GR(p_1)\GR(p_1-2p_2) \GC(p_2+\tfrac12) \GC(p_2-\kappa_2+\tfrac12) 
\\
& \times 
  \frac{\GR(p_1+2j) \GR(x-p_1-2j) \GR(y-p_1-2n) \GR(x+1) \GC(\frac{y}{2}-j) }
 { \GR(p_1) \GC(\frac{x+1}{2}-j) \GR(y-2n+2j)} 
\\
& \times \frac{\GC(x+m) \GC(\frac{-x+y}{2} -p_2 + \kappa_2-1) \GC( \frac{x+y}{2} -p_2-n)}
  { \GC(x) \GR(y-2p_2-2n)} \,dp_1 dp_2.
\end{align*}
We perform the integrations over $ p_1 $ and  $p_2 $  by Lemma \ref{lem:Barnes} (i):
\begin{align*}
& \frac{1}{(4\pi \sqrt{-1})^2 } \int_{p_2}  \int_{p_1} \GR(p_1+2j) \GR(p_1-2p_2) \GR(x-p_1-2j) \GR(y-p_1-2n) \\
& \times
   \frac{ \GC(p_2+\frac12) \GC(p_2-\kappa_2+\frac12) \GC(\frac{-x+y}{2} -p_2 + \kappa_2-1) \GC( \frac{x+y}{2} -p_2-n)}
 {\GR(y-2p_2-2n)} \,dp_1 dp_2
\\
& = \frac{1}{4\pi \sqrt{-1}} \int_{p_2} \frac{ \GR(x) \GR(x-2p_2-2j) \GR(y-2p_2-2n) \GR(y-2n+2j)}{ \GR(x+y-2p_2-2n)} 
\\
& \times
   \frac{ \GC(p_2+\frac12) \GC(p_2-\kappa_2+\frac12) \GC(\frac{-x+y}{2} -p_2 + \kappa_2-1) \GC( \frac{x+y}{2} -p_2-n)}
 {\GR(y-2p_2-2n)} \, dp_2
\\
& = 2^{-y/2-j+n}  \GR(x) \GR(y-2n+2j)  \\
& \times \frac{1}{4\pi \sqrt{-1}} \int_{p_2} 
  \GC(p_2+\tfrac12) \GC(p_2-\kappa_2+\tfrac12)  \GC(\tfrac{x}{2}-p_2-j)  
   \GC(\tfrac{-x+y}{2} -p_2 + \kappa_2-1) \,dp_2
\\
& = 2^{-y/2-j+n}  \GR(x) \GR(y-2n+2j)
\\
& \times
  \frac{\GC(\frac{-x+y-1}{2}+\kappa_2)  \GC(\frac{-x+y-1}{2}) \GC(\frac{x+1}{2}-j) \GC(\frac{x+1}{2}-j-\kappa_2)}
 { \GC(\frac{y}{2}-j)}.
\end{align*}
In view of (\ref{eqn:Gamma3}) we have 
\begin{align*}
  Z(s_1,s_2) 
& = C(v_0,v_1,v_2) \cdot \frac{ (-2\pi \sqrt{-1})^{-\kappa_2} \cdot (2\pi)^{m+\delta_2'} \cdot 2^{(-x-1)/2+n}  }{  
     \GR(2s_1+\kappa_1-\kappa_2+1) \GR(s_2+\delta_2'+1)}
\\
& \times \GC(x+m)  \GC(\tfrac{-x+y-1}{2}+\kappa_2)  \GC(\tfrac{-x+y-1}{2})  
\\
& \times 
  \sum_j \frac{  (-1)^j (-\frac{n}{2})_j (\frac{1-n}{2})_j }{ {(2\pi)}^j j!} \cdot  \GC(\tfrac{x+1}{2}-j-\kappa_2).
\end{align*}
From Gauss's formula $ {}_2F_1(\begin{smallmatrix} a, \, b \\ c \end{smallmatrix} | 1) = \Gamma(c-a-b) \Gamma(c) / \{ \Gamma(c-a) \Gamma(c-b) \} $, 
we know  
\begin{align*}
 \sum_{i=0}^{[n/2]} \frac{ (-1)^i (-\frac{n}{2})_i (\frac{1-n}{2})_i \GC(a-i)}{ (2\pi)^i  i!} 
 & = 
  2(2\pi)^{-a} \Gamma(a) \,  {}_2F_1 \biggl( \begin{array}{c} -\frac{n}{2}, \, \frac{1-n}{2} \\ 1-a \end{array} \bigg| \, 1 \biggr)
\\
  & = 
  \frac{ 2^{1-a} \GC(2a-n) }{ \GR(2a-2n+1)}.
\end{align*}
Therefore we arrive at 
\begin{align*}
 Z(s_1,s_2 ) 
& = C(v_0,v_1,v_2) \cdot \frac{ 2(-2\pi \sqrt{-1})^{-\kappa_2} (2\pi)^{\kappa_1} 
     }{   \GR(2s_1+\kappa_1-\kappa_2+1) \cdot 2^{s_2}  \GR(s_2+\delta_2'+1) \GR(s_2-\delta_2' +1)}
\\
& \times  \GC(s_1+\tfrac{\kappa_1+\kappa_2-1}{2}) \GC(s_1+\tfrac{\kappa_1-\kappa_2-1}{2})
  \GC(s_2+\kappa_1-1)  \GC(s_2-\kappa_2)
\end{align*}
as desired.

\section{Proof of  Theorem \ref{thm:mainP0}}
\label{sec:proof_mainP0}
Retain the notation in Proposition \ref{prop:EF_P0} and Theorem \ref{thm:mainP0}.

\begin{lem} \label{lem:mainP0}
For $ k_1,k_2 \in \Z_{\ge 0} $, $ l_1, l_2 \in \R $ and   
a continuous function $ f(y_1,y_2;V) $ on $ (\R_+)^2 $ of the form  
\begin{align*}
 f(y_1, y_2; V) = \frac{ y_1^2 y_2^{3/2}}{ (2\pi \sqrt{-1})^2} \int_{p_2} \int_{p_1}
       V (p_1, p_2) \, y_1^{-p_1} y_2^{-p_2} \, dp_1 dp_2, 
\end{align*}
let $ Z(k_1,k_2, l_1,l_2; V) $ be the integral 
\begin{align*} 
& \int_{(\R_+)^2}  \int_{\R^2} 
     f(y_1,y_2; V)  \exp \{2\pi \sqrt{-1}  (x_0y_1+x_3y_2)\} 
\\
& \times 
   x_0^{k_1} x_3^{k_2} (x_0^2+1)^{-(2s_1+l_1+1)/2} (x_3^2+1)^{-(s_2+l_2+1)/2} 
   y_1^{s_2-2} y_2^{s_1-3/2}  \,dx_0dx_3 \frac{dy_1}{y_1} \frac{dy_2}{y_2}.
\end{align*}
For $ a_i, b_j , c_k , d_l   \in \R $ $ (1\le i,j,l \le 2, 1\le k \le 6) $ and 
$\beta_i \in \C $ $(1 \le i \le 4) $, 
let 
\begin{align*}
& I_{(\beta_1,\beta_2,\beta_3,\beta_4)} \left( \begin{array}{c|c}
  a_1, \, a_2 & c_1, \, c_2, \, c_3, \, c_4, \, c_5, \, c_6 \\
  b_1, \, b_2 & d_1, \, d_2  \end{array} \right)
\end{align*}
be the integral 
\begin{align*}
&  \frac{ \GR(s_2+a_1) \GR(2s_1+s_2+a_2) }{ \GR(2s_1+b_1+1) \GR(s_2+b_2+1) } \cdot \frac{1}{ (4\pi \sqrt{-1} )^2} 
   \int_{q_2} \int_{q_1} 
\\
& \times 
  \frac{ \GR(s_1-q_1+c_1) \GR(s_1-q_2+c_2) \GR(s_1+s_2-q_1+c_3) \GR(s_1+s_2-q_2+c_4)} 
  { \GR(2s_1+2s_2-q_1-q_2+d_1) \GR(2s_1+s_2-q_1-q_2+d_2) } 
\\
& \times \GR(s_2-q_1-q_2+c_5) \GR(2s_1+s_2-q_1-q_2+c_6) 
\\
& \times \GR(q_1+\tfrac{\nu_1-\nu_2}{2}+\beta_1) \GR(q_1-\tfrac{\nu_1-\nu_2}{2}+\beta_2)
   \GR(q_2+\tfrac{\nu_1+\nu_2}{2}+\beta_3) \GR(q_2-\tfrac{\nu_1+\nu_2}{2}+\beta_4) \,dq_1 dq_2. 
\end{align*}
For $ a_i, b_j,c_k,d \in \R $ $(1\le i \le 5, 1\le j \le 2, 1 \le k \le 3) $ and $ \beta_i \in \C$ $ (1\le i \le 2) $,
let
\begin{align*}
& J_{(\beta_1,\beta_2)} \left( \begin{array}{c|c} 
  a_1, \, a_2, \, a_3, \, a_4, \, a_5 & c_1, \, c_2, \, c_3   \\ 
  b_1, \, b_2 & d  \end{array} \right)
\end{align*}
be the integral
\begin{align*}
& \frac{ \GR(s_2+a_1) \GR(s_1+\tfrac{\nu_1+\nu_2}{2}+a_2) \GR(s_1-\frac{\nu_1+\nu_2}{2}+a_3)  }
  { \GR(2s_1+b_1+1) \GR(s_2+b_2+1) } 
\\
& \times    \GR(s_1+s_2+\tfrac{\nu_1+\nu_2}{2}+a_4) \GR(s_1+s_2-\tfrac{\nu_1+\nu_2}{2}+a_5)
\\
& \times \frac{1}{ 4\pi \sqrt{-1}} \int_{q_1}
  \frac{ \GR(s_1-q_1+c_1) \GR(s_2-q_1+\tfrac{\nu_1+\nu_2}{2}+c_2) \GR(s_2-q_1-\tfrac{\nu_1+\nu_2}{2}+c_3)}  
  {\GR(s_1+2s_2-q_1+d) }
\\
& \times \GR(q_1+\tfrac{\nu_1-\nu_2}{2}+\beta_1) \GR(q_1-\tfrac{\nu_1-\nu_2}{2}+\beta_2) \,dq_1.
\end{align*}
For $ \alpha_i,\beta_j, \gamma_k \in \R $ $(1\le i \le 4, 1\le j \le 5, 1\le k \le 3) $, we set
\begin{align*}
 L_1(s_1; \alpha_1,\alpha_2,\alpha_3,\alpha_4) 
& = \GR(s_1+\tfrac{\nu_1-\nu_2}{2}+\alpha_1) \GR(s_1- \tfrac{\nu_1-\nu_2}{2}+\alpha_2)
\\
& \times 
     \GR(s_1+\tfrac{\nu_1+\nu_2}{2}+\alpha_3) \GR(s_1 - \tfrac{\nu_1+\nu_2}{2}+\alpha_4), 
\\
 L_2(s_2; \beta_1,\beta_2,\beta_3,\beta_4,\beta_5)
& = \GR(s_2+\beta_1) \GR(s_2+\nu_1+\beta_2) \GR(s_2+\nu_2+\beta_3) 
\\
& \times \GR(s_2-\nu_1+\beta_4) \GR(s_2-\nu_2+\beta_5),
\\
 d(s_2; \gamma_1,\gamma_2,\gamma_3)
& = 2^{s_2} \GR(s_2+\gamma_1) \GR(s_2+\gamma_2) \GR(s_2+\gamma_3).
\end{align*}
Then we have the following.
\begin{enumthm}
\item 
Assume that $k_1, k_2 \in \{0,1\} $.
For $ V^{(\alpha_1,\alpha_2,\alpha_3,\alpha_4)}_{(\beta_1,\beta_2,\beta_3,\beta_4)} $ defined in Proposition \ref{prop:EF_P0}, we have
\begin{align*}
&  Z(k_1,k_2,l_1,l_2; V^{(\alpha_1,\alpha_2,\alpha_3,\alpha_4)}_{(\beta_1,\beta_2,\beta_3,\beta_4)} )
\\
& = (\sqrt{-1})^{k_1+k_2}  
   I_{(\beta_1,\beta_2,\beta_3,\beta_4)} \left( \begin{array}{c|c} 
  k_1+\alpha_1, \, l_1-k_1+\alpha_1 & c_1,\,c_2,\,c_3,\,c_4,\,c_5,\,c_6  \\ 
  l_1, \, l_2 & l_1+\alpha_1+\alpha_2, \, l_2+\alpha_3+\alpha_4  \end{array} \right)
\end{align*}
with 
$ (c_1,c_2,c_3,c_4,c_5,c_6) 
= (k_2+\alpha_3, \, k_2+\alpha_4, \, l_2-k_2+\alpha_3, \, l_2-k_2+\alpha_4, \, k_1+\alpha_2, \, l_1-k_1+\alpha_2). $
\item 
If $ c_2+c_4+c_5+\beta_3+\beta_4= a_2+c_5 = c_3 + c_4 = d_1 $ and  $c_6 =d_2 $, then we have 
\begin{align*}
& I_{(\beta_1,\beta_2,\beta_3,\beta_4)} \left( \begin{array}{c|c} 
  a_1, \, a_2 & c_1, \, c_2, \, c_3, \, c_4, \, c_5, \, c_6  \\ 
  b_1, \, b_2 & d_1, \, d_2 \end{array} \right)
\\
& = J_{(\beta_1,\beta_2)} \left( \begin{array}{c|c} 
  a_1, \, c_2+\beta_3, \, c_2+\beta_4, \, c_4+\beta_3, \, c_4+\beta_4 & c_1, \, c_5+\beta_3, \, c_5+\beta_4   \\ 
  b_1, \, b_2 & d_1-c_2  \end{array} \right).
\end{align*}
\item 
If $ c_1+c_2+c_3+\beta_1+\beta_2 =a_4+c_3 = a_5+c_2 = d $, then we have
\begin{align*}
& J_{(\beta_1,\beta_2)} \left( \begin{array}{c|c}
  a_1, \, a_2, \, a_3, \, a_4, \, a_5 & c_1, \, c_2, \, c_3  \\ 
  b_1, \, b_2 & d  \end{array} \right)
\\
& = \frac{L_1(s_1; c_1+\beta_1, c_1+\beta_2, a_2,a_3) L_2(s_2; a_1,c_2+\beta_1, c_2+\beta_2, c_3+\beta_2, c_3+\beta_1) }
  {\GR(2s_1+b_1+1) \cdot 2^{(d-c_1)/2-1} d(s_2; b_2+1, \frac{d-c_1}{2}, \frac{d-c_1}{2}+1) }.  
\end{align*}
\item
If $ c_2+c_4+c_5+\beta_3+\beta_4= a_2+c_5 = c_3 + c_4 = d_1 $, $c_6 =d_2 $ and $ c_1-c_4+c_5+\beta_1+\beta_2 = 0 $, then we have 
\begin{align*}
& I_{(\beta_1,\beta_2,\beta_3,\beta_4)} \left( \begin{array}{c|c} 
  a_1, \, a_2 & c_1, \, c_2, \, c_3, \, c_4, \, c_5, \, c_6  \\ 
  b_1, \, b_2 & d_1, \, d_2  \end{array} \right)
\\
& = \frac{L_1(s_1; c_1+\beta_1, c_1+\beta_2, c_2+\beta_3 , c_2+\beta_4) }
  {\GR(2s_1+b_1+1) \cdot 2^{(d_1-c_1-c_2)/2-1} d(s_2; b_2+1, \frac{d_1-c_1-c_2}{2}, \frac{d_1-c_1-c_2}{2}+1)}
\\
& \times  L_2(s_2; a_1, c_5+\beta_1+\beta_3, c_5+\beta_2+\beta_3, c_5+\beta_2+\beta_4, c_5+\beta_1+\beta_4).
\end{align*}
\end{enumthm}
\end{lem}

\bpf
By Mellin inversion and Lemma \ref{lem:aux_I}, we know 
\begin{align*}
& Z(k_1,k_2,l_1,l_2; V^{(\alpha_1,\alpha_2,\alpha_3,\alpha_4)}_{(\beta_1,\beta_2,\beta_3,\beta_4)} )
\\
& = \frac{1}{(2 \pi \sqrt{-1})^2} \int_{p_2} \int_{p_1} 
     I(s_2-p_1; k_1, \tfrac{2s_1+l_1+1}{2})  I(s_1-p_2; k_2, \tfrac{s_2+l_2+1}{2}) 
     V^{(\alpha_1,\alpha_2,\alpha_3,\alpha_4)}_{(\beta_1,\beta_2,\beta_3,\beta_4)} (p_1,p_2) \,dp_1dp_2
\\
& = (\sqrt{-1})^{k_1+k_2}  \cdot \frac{1}{(4 \pi \sqrt{-1})^4} \int_{q_2} \int_{q_1} \int_{p_2} \int_{p_1} 
      \frac{ \GR(s_2-p_1+k_1) \GR(2s_1+s_2-p_1+l_1-k_1)}{ \GR(2s_1+l_1+1) }
\\
& \times 
   \frac{ \GR(s_1-p_2+k_2) \GR(s_1+s_2-p_2+l_2-k_2)}{ \GR(s_2+l_2+1)} 
   \cdot \Gamma_{\R}(p_1+\alpha_1)\Gamma_{\R}(p_1-q_1-q_2+\alpha_2)  \\
& \times  \Gamma_{\R}(p_2-q_1+\alpha_3) \Gamma_{\R} (p_2-q_2+\alpha_4)
   \Gamma_{\R}(q_1+\tfrac{\nu_1-\nu_2}{2}+\beta_1)  \Gamma_{\R}(q_1-\tfrac{\nu_1-\nu_2}{2}+\beta_2) \\
& \times 
   \Gamma_{\R}(q_2+\tfrac{\nu_1+\nu_2}{2}+\beta_3)  \Gamma_{\R}(q_2-\tfrac{\nu_1+\nu_2}{2}+\beta_4)
  \,dp_1dp_2 dq_1 dq_2.
\end{align*}
Then Lemma \ref{lem:Barnes} (i) implies our claim (i). 
The formulas in (ii) and (iii) follow from Lemma \ref{lem:Barnes} (ii) and (\ref{eqn:Gamma3}).  
The claim (iv) is an immediate consequence of (ii) and (iii). 
\epf

\medskip 

Let us compute the integral $ Z(s_1,s_2)  \equiv Z(s_1,s_2,\varphi(v_0), \hat{\eta}_1(v_1), \hat{\eta}_2(v_2) ) $.
We define $ \delta_{0,1}' \in \{0,1\} $ by
$ \delta_{0,1}' \equiv \delta_0 + \delta_1' \pmod{2} $.
The injective homomorphism $ I: V_{\tau_0^{\circ}} \to V_{\tau_1^{\circ}} \otimes V_{\tau_2^{\circ}} $  
preserving $ \langle \ , \ \rangle $ is given as follows (cf. Lemma \ref{lem:K0_injector}):
\begin{align*}
 I( v_{(0,0),0}^{\circ} ) 
& = \begin{cases} 
   v_{(0,0),0}^{\circ}  \otimes v_{(0,0),0}^{\circ}  & \text{case (i)-(a)}, \\
   \tfrac{1}{\sqrt{3}} ( v_{(1,-1),0}^{\circ}  \otimes v_{(1,-1),2}^{\circ} - 2v_{(1,-1),1}^{\circ}  \otimes v_{(1,-1),1}^{\circ}
  + v_{(1,-1),2}^{\circ}  \otimes v_{(1,-1),0}^{\circ} ) & \text{case (i)-(b)}, \\
  \tfrac{1}{\sqrt{3}} ( v_{(0,-2),0}^{\circ}  \otimes v_{(2,0),2}^{\circ} - 2v_{(0,-2),1}^{\circ}  \otimes v_{(2,0),1}^{\circ}
  + v_{(0,-2),2}^{\circ}  \otimes v_{(2,0),0}^{\circ} ) & \text{case (i)-(c)}, \\
  \frac{1}{\sqrt{5}} ( v_{(1,-3),0}^{\circ} \otimes v_{(3,-1),4}^{\circ} - 4 v_{(1,-3),1}^{\circ} \otimes v_{(3,-1),3}^{\circ}
     + 6v_{(1,-3),2}^{\circ} \otimes v_{(3,-1),2}^{\circ} \\ 
   \quad -4v_{(1,-3),3}^{\circ} \otimes v_{(3,-1),1}^{\circ} 
     + v_{(1,-3),4}^{\circ} \otimes v_{(3,-1),0}^{\circ} )  & \text{case (i)-(d)},
 \end{cases} 
\\
 I( v_{(1,1),0}^{\circ} ) 
& = \begin{cases} 
 \tfrac{1}{\sqrt{3}} ( v_{(1,-1),0}^{\circ}  \otimes v_{(2,0),2}^{\circ} - 2v_{(1,-1),1}^{\circ}  \otimes v_{(2,0),1}^{\circ}
  + v_{(1,-1),2}^{\circ}  \otimes v_{(2,0),0}^{\circ} ) & \text{case (ii)-(a)}, \\
  v_{(0,0),0}^{\circ}  \otimes v_{(1,1),0}^{\circ}  & \text{case (ii)-(b)},
\end{cases} 
\\
 I( v_{(1,0),i}^{\circ} ) 
& = \begin{cases}
  v_{(1,0),i}^{\circ} \otimes v_{(0,0),0}^{\circ} & \text{case (iii)-(a)}, \\
  v_{(0,-1),i}^{\circ} \otimes v_{(1,1),0}^{\circ} & \text{case (iii)-(b)},
  \end{cases} 
\end{align*} 
for $ i=0,1 $.
Then we can find that 
\begin{align} \label{X_P0}
\begin{split}
& \sum_{0 \le i \le \la_1-\la_2} \tbinom{\la_1-\la_2}{i}
   \Bigl\{  \langle \tau_1^{\circ} (\kappa_1(x_0)) v_{1,\la_1'}^{\circ}  \otimes 
     \tau_2^{\circ} (\kappa_2^{+}(x_3)) v_{2,(\la_1''-\la_2'')/2}^{\circ},  I(v_{0,i}^{\circ} ) \rangle
      v_{0,i}  
\\
& + (-1)^{\delta_1'+\delta_2'} 
 \langle \tau_1^{\circ}(\kappa_1(x_0)) v_{1,\la_1'}^{\circ}  \otimes \tau_2^{\circ} (\kappa_2^{-}(x_3)) v_{2,(\la_1''-\la_2'')/2}^{\circ}, 
    I(v_{0,i}^{\circ}) \rangle
     \tau_0(\gamma_0)v_{0,i} \Bigr\}
\end{split}
\end{align}
is the following:
\begin{itemize}
\item Case (i)-(a):
$ 2v_{(0,0),0}^{\epsilon_0}. $
\item Case (i)-(b):
$ \frac{4\sqrt{-1} }{\sqrt{3}} x_0 (x_0^2+1)^{-1} (x_3^2+1)^{-1/2} v_{(0,0),0}^{\epsilon_0}. $
\item Case (i)-(c): 
$ \frac{4\sqrt{-1} }{\sqrt{3}} x_3(x_0^2+1)^{-1} (x_3^2+1)^{-1} v_{(0,0),0}^{\epsilon_0}. $  
\item Case (i)-(d):
$ \frac{8  }{\sqrt{5}} x_0 x_3 (x_0^2+1)^{-2} (x_3^2+1)^{-3/2} v_{(0,0),0}^{\epsilon_0}. $ 
\item Case (ii)-(a):
$ \frac{2}{\sqrt{3}} x_0 (x_0^2+1)^{-1} ( x_3^2+1 )^{-1} (   v_{(1,1),0}^+   -\sqrt{-1} x_3   v_{(1,1),0}^- ). $
\item Case (ii)-(b):
$ (x_3^2+1)^{-1/2}  ( x_3  v_{(1,1),0}^-   + \sqrt{-1}  v_{(1,1),0}^+ ). $
\item Case (iii)-(a):
$ (x_0^2+1)^{-1/2}  (v_{(1,0),0}^+ - x_0  v_{(1,0),1}^+ ).$ 
\item Case (iii)-(b):
\begin{align*}
& (x_0^2+1)^{-1/2} (x_3^2+1)^{-1/2}
  ( x_0 x_3   v_{(1,0),0}^- + \sqrt{-1} x_0  v_{(1,0),0}^+ + x_3 v_{(1,0),1}^-  + \sqrt{-1}  v_{(1,0),1}^+   ).
\end{align*} 
\end{itemize}
Here we write $ v_{(\la_1, \la_2),i}^{\pm} := v_{(\la_1, \la_2),i} \pm (-1)^{\delta_1'} \overline{v_{(\la_1, \la_2),i}} $ 
in cases (ii) and (iii).

\bigskip 

\noindent
\underline{Case (i)}
In view of  
$$ 
 (\ref{X_P0}) =   \gamma \cdot 2^{\delta_2'-1} (\sqrt{-1})^{-\delta_{0,1}'-\delta_2'} x_0^{\delta_2'} x_3^{\delta_{0,1}'} 
  (x_0^2+1)^{-\delta_{0,1}'-\delta_2'} (x_3^2+1)^{-\delta_{0,1}'-\delta_2'/2} \, v_{(0,0),0}^{\epsilon_0},
$$
we know that 
\begin{align*}
Z(s_1,s_2) &  = \gamma \cdot C(v_0,v_1,v_2) \cdot 2^{\delta_2'-1} (\sqrt{-1})^{-\delta_{0,1}'-\delta_2'} 
Z(\delta_2', \delta_{0,1}', 2 \delta_{0,1}' + 2\delta_2' , 2\delta_{0,1}' + \delta_2';
   V_{(0,0,0,0)}^{(0,0,0,0)} ).
\end{align*} 
By Lemma \ref{lem:mainP0} (i) we have
\begin{align*}
Z(s_1,s_2) &  = \gamma \cdot C(v_0,v_1,v_2) \cdot 2^{\delta_2'-1}
\\
& \times  I_{(0,0,0,0)} \left( \begin{array}{c|c}
  \delta_2', \, 2\delta_{0,1}' + \delta_2' & 
  \delta_{0,1}', \, \delta_{0,1}', \, \delta_{0,1}'+\delta_2', \, \delta_{0,1}'+\delta_2', \, \delta_2', \, 2\delta_{0,1}'+\delta_2' \\
  2\delta_{0,1}'+2\delta_2',\, 2\delta_{0,1}'+\delta_2' & 2\delta_{0,1}'+2\delta_2', \, 2\delta_{0,1}'+\delta_2' \end{array} 
\right).
\end{align*}
We can use Lemma \ref{lem:mainP0} (iv) to get 
\begin{align*}
&  Z(s_1,s_2)    
= \gamma \cdot C(v_0,v_1,v_2) \cdot  
 \frac{L_1(s_1; \delta_{0,1}', \delta_{0,1}' , \delta_{0,1}' , \delta_{0,1}' ) L_2(s_2; \delta_2',  \delta_2',  \delta_2',  \delta_2',  \delta_2')}
 {\GR(2s_1+2\delta_{0,1}'+2\delta_2' + 1)  d(s_2; 2\delta_{0,1}'+\delta_2'+1, \delta_2', \delta_2'+1)}.
\end{align*}

\bigskip 

\noindent
\underline{Case (ii)-(a)} 
By Proposition \ref{prop:EF_P0} (ii) and Lemma \ref{lem:mainP0} (i), we have 
\begin{align*}
 Z(s_1,s_2) & = \gamma \cdot C(v_0,v_1,v_2) \cdot (-\sqrt{-1})  
\\
 & \times \{ Z(1,0,2,2; V_{(0,0,0,0)}^{(1,0,1-\delta_{0,1}',\delta_{0,1}')} ) 
  -\sqrt{-1} Z(1,1,2,2; V_{(0,0,0,0)}^{(1,0, \delta_{0,1}',1-\delta_{0,1}')} ) \}
\\
 & =\gamma \cdot C(v_0,v_1,v_2) 
 \cdot  \biggl\{  I_{(0,0,0,0)} \left( \begin{array}{c|c}
  2, \, 2 & 
  1-\delta_{0,1}', \, \delta_{0,1}', \, 3-\delta_{0,1}', \, 2+\delta_{0,1}', \, 1, \, 1 \\
  2,\, 2 & 3, \, 3 \end{array}  \right) 
\\
& \quad +  I_{(0,0,0,0)} \left( \begin{array}{c|c}
  2, \, 2 & 
  1+\delta_{0,1}', \, 2-\delta_{0,1}', \, 1+\delta_{0,1}', \, 2-\delta_{0,1}', \, 1, \, 1 \\
  2,\, 2 & 3, \, 3 \end{array}  \right) \biggr\}.
\end{align*}
In view of the relation (\ref{eqn:Gamma2})
we know 
\begin{align*}
Z(s_1,s_2) & = \gamma \cdot C(v_0,v_1,v_2) \cdot 
 I_{(0,0,0,0)} \left( \begin{array}{c|c}
  2, \, 2 & 
  1-\delta_{0,1}', \, \delta_{0,1}', \, 1+\delta_{0,1}', \, 2-\delta_{0,1}', \, 1, \, 1 \\
  2,\, 2 & 3, \, 1 \end{array}  \right).
\end{align*}
Then we can apply Lemma \ref{lem:mainP0} (iv) to get 
\begin{align*}
 Z(s_1,s_2) & = \gamma \cdot C(v_0,v_1,v_2) \cdot 
  \frac{ L_1(s_1; 1-\delta_{0,1}', 1-\delta_{0,1}', \delta_{0,1}', \delta_{0,1}') 
   L_2(s_2; 2,1,1,1,1) }{ \GR(2s_1+3) d(s_2; 3, 1,2) }
\\
 & = \gamma \cdot C(v_0,v_1,v_2) \cdot 
  \frac{ L_1(s_1; 1-\delta_{0,1}', 1-\delta_{0,1}', \delta_{0,1}', \delta_{0,1}') 
   L_2(s_2; 0,1,1,1,1) }{ \GR(2s_1+3)  d(s_2; 3, 1,0)}. 
\end{align*}

\bigskip

\noindent
\underline{Case (ii)-(b)} 
By Proposition \ref{prop:EF_P0} (ii) and Lemma \ref{lem:mainP0} (i), we have 
\begin{align*}
 Z(s_1,s_2) & = \gamma \cdot C(v_0,v_1,v_2) \cdot (2\sqrt{-1})^{-1}  
\\
& \times \{ Z(0,1,0,1; V_{(0,0,0,0)}^{(1,0,\delta_{0,1}',1-\delta_{0,1}')} ) 
   + \sqrt{-1} Z(0,0,0,1; V_{(0,0,0,0)}^{(1,0, 1-\delta_{0,1}',\delta_{0,1}')} ) \}
\\
& = \gamma \cdot C(v_0,v_1,v_2) \cdot 2^{-1} 
 \biggl\{ I_{(0,0,0,0)} \left( \begin{array}{c|c}
  1, \, 1 & 
  1+\delta_{0,1}', \, 2-\delta_{0,1}', \, \delta_{0,1}', \, 1-\delta_{0,1}', \, 0, \, 0 \\
  0,\, 1 & 1, \, 2 \end{array}  \right) 
\\
& \quad +  I_{(0,0,0,0)} \left( \begin{array}{c|c}
  1, \, 1 & 
  1-\delta_{0,1}', \, \delta_{0,1}', \, 2-\delta_{0,1}', \, 1+\delta_{0,1}', \, 0, \, 0 \\
  0,\, 1 & 1, \, 2 \end{array}  \right) \biggr\}.
\end{align*}
In the same way as in the case (ii)-(a), we get
\begin{align*}
Z(s_1,s_2) & = \gamma \cdot C(v_0,v_1,v_2) \cdot 2^{-1} 
 I_{(0,0,0,0)} \left( \begin{array}{c|c}
  1, \, 1 & 
  1-\delta_{0,1}', \, \delta_{0,1}', \, \delta_{0,1}', \, 1-\delta_{0,1}', \, 0, \, 0 \\
  0,\, 1 & 1, \, 0 \end{array}  \right)
\\
& = \gamma \cdot C(v_0,v_1,v_2) \cdot 
    \frac{ L_1(s_1; 1-\delta_{0,1}', 1-\delta_{0,1}', \delta_{0,1}', \delta_{0,1}') L_2(s_2; 1,0,0,0,0) }{ \GR(2s_1+1)  d(s_2; 2,0,1)}.
\end{align*}

\bigskip 

\noindent
\underline{Case (iii)-(a)} 
By Proposition \ref{prop:EF_P0} (iii),   
the zeta integral $ Z(s_1, s_2) $ in the case of  $\delta_{0,1}' =1 $ 
is obtained by $ Z(s_1,s_2) $ in the case of $\delta_{0,1}' = 0 $ with the replacement $ (\nu_1, \nu_2) \to (-\nu_1,-\nu_2) $. 
Thus we treat only the case of $ \delta_{0,1}' = 0 $. 
By Lemma \ref{lem:mainP0} (i), we have 
\begin{align*}
 Z(s_1,s_2) & = \gamma \cdot C(v_0,v_1,v_2) \cdot 2^{-1} 
\\
& 
 \times \{ Z (0,0,1,0; V_{({\delta}_2, {\delta}_1, 0,1)}^{(0,1,0,0)} + 
     V_{(1+ {\delta}_1, 1+{\delta}_2, 0,1)}^{(0,-1,0,0)} + 
    V_{({\delta}_2, {\delta}_1, 2, 1)}^{(0,-1,0,0)} ) 
 -\sqrt{-1} Z(1,0,1,0; V_{({\delta}_2, {\delta}_1, 0,1)}^{(1,0,0,0)} ) \}
\\
& = \gamma \cdot C(v_0,v_1,v_2) \cdot 2^{-1} (I_1+ I_2+I_3+I_4) 
\end{align*}
with 
\begin{align*}
 I_1 & = I_{({\delta}_2, {\delta}_1, 0, 1)} \left( \begin{array}{c|c}
             0, \, 1 & 0, \, 0, \, 0, \, 0, \, 1, \, 2 \\
             1, \, 0 & 2, \, 0 \end{array}  \right),
&
 I_2 & = I_{(1+ {\delta}_1, 1+{\delta}_2, 0, 1)} \left( \begin{array}{c|c}
             0, \, 1 & 0, \, 0, \, 0, \, 0, \, -1, \, 0 \\
             1, \, 0 & 0, \, 0 \end{array}  \right),
\\
 I_3 & = I_{({\delta}_2, {\delta}_1, 2, 1)}  \left( \begin{array}{c|c}
             0, \, 1 & 0, \, 0, \, 0, \, 0, \, -1, \, 0 \\
             1, \, 0 & 0, \, 0 \end{array}  \right),
&
 I_4 & = I_{({\delta}_2, {\delta}_1, 0, 1)}  \left( \begin{array}{c|c}
             2, \, 1 & 0, \, 0, \, 0, \, 0, \, 1, \, 0 \\
             1, \, 0 & 2, \, 0 \end{array}  \right).
\end{align*}
By using (\ref{eqn:Gamma2}) we know
\begin{align*}
 I_1+ I_4 & = I_{({\delta}_2, {\delta}_1, 0, 1)}  \left( \begin{array}{c|c}
             0, \, 1 & 0, \, 0, \, 0, \, 0, \, 1, \, 0 \\
             1, \, 0 & 0, \, 0 \end{array}  \right).
\end{align*}
Then we can find that 
\begin{align*}
 Z(s_1,s_2)
& = \gamma \cdot C(v_0,v_1,v_2) \cdot 2^{-1} \cdot (2\pi)^{-1} (s_2+\delta_1 \nu_1+\delta_2 \nu_2 -1) \\
& \times 
   I_{({\delta}_2, {\delta}_1, 0, 1)}  \left( \begin{array}{c|c}
             0, \, 1 & 0, \, 0, \, 0, \, 0, \, -1, \, 0 \\
             1, \, 0 & 0, \, 0 \end{array}  \right).
\end{align*}
By Lemma \ref{lem:mainP0} (iv) and (\ref{eqn:Gamma1}), we get 
\begin{align*}
Z(s_1,s_2)
& = \gamma \cdot C(v_0,v_1,v_2) 
\cdot \frac{ s_2+\delta_1 \nu_1+\delta_2 \nu_2 -1}{2\pi } 
\\
& \times \frac{ L_1(s_1; {\delta}_2, {\delta}_1, 0, 1) 
  L_2(s_2; 0, {\delta}_2-1,  {\delta}_1-1, {\delta}_1, {\delta}_2)}
 { \GR(2s_1+2) d(s_2; 1,0,1) }
\\
& = \gamma \cdot C(v_0,v_1,v_2) \cdot \frac{ L_1(s_1; {\delta}_2, {\delta}_1,0, 1)
   L_2(s_2; 0, \delta_1, \delta_2, \delta_1,\delta_2)}{ \GR(2s_1+2) d(s_2; 1,0,1) }.
\end{align*}

\bigskip 

\noindent
\underline{Case (iii)-(b)}
As in the case (iii)-(a), we may assume $ \delta_{0,1}' = 0 $. 
By Proposition \ref{prop:EF_P0} (iii) and Lemma \ref{lem:mainP0} (i), we have
\begin{align*}
 Z(s_1,s_2) 
& = \gamma \cdot C(v_0,v_1,v_2) \cdot (-2)^{-1} \\
& \times  
   \{ Z(1,1,1,1;  V_{({\delta}_1+1, {\delta}_2+1, 0, -1)}^{(0,1,-1,1)} + 
     V_{({\delta}_2,  {\delta}_1, 2, 1)}^{(0,-1,1,-1)} + 
     V_{({\delta}_1+1, {\delta}_2+1, 0, 1)}^{(0,-1,-1,1)} ) 
\\
& + \sqrt{-1} 
  Z(1,0,1,1;  V_{({\delta}_2, {\delta}_1, 0, 1)}^{(0,1,0,0)} + 
     V_{({\delta}_1+1, {\delta}_2+1, 0, 1)}^{(0,-1,0,0)} + 
     V_{({\delta}_2, {\delta}_1, 2, 1)}^{(0,-1,0,0)} ) 
\\
& + \sqrt{-1} Z(0,1,1,1; V_{({\delta}_1+1, {\delta}_2+1, 0, -1)}^{(1,0,-1,1)} ) 
  + (\sqrt{-1})^2 Z(0,0,1,1; V_{({\delta_2}, {\delta_1}, 0, 1)}^{(1,0,0,0)} ) \}.
\end{align*}
Here we used $ V_{(\beta_1,\beta_2,\beta_3,\beta_4)}^{(\alpha_1,\alpha_2,\alpha_3,\alpha_4)} (p_1,p_2) =
 V_{(\beta_1 + \ve ,\beta_2 + \ve ,\beta_3 -\ve ,\beta_4-\ve )}^{(\alpha_1,\alpha_2,\alpha_3-\ve,\alpha_4+\ve)}  (p_1,p_2) $ 
($ \ve \in \{ \pm 1\} $) by shifting the path $ (q_1,q_2) \to (q_1+\ve, q_2-\ve) $.
Then we have 
\begin{align*}
 Z(s_1,s_2) = \gamma \cdot C(v_0,v_1,v_2) \cdot 2^{-1} \sum_{i=1}^8 I_i
\end{align*}
where
\begin{align*}
 I_1 & = I_{({\delta}_1+1, {\delta}_2+1, 0, -1)}  \left( \begin{array}{c|c}
             1, \, 0 & 0, \, 2, \, -1, \, 1, \, 2, \, 1 \\   1, \, 1 & 2, \, 1 \end{array}  \right),  &
 I_2 & =  I_{({\delta}_2, {\delta}_1, 2, 1)}  \left( \begin{array}{c|c}
             1, \, 0 & 2, \, 0, \, 1, \, -1, \, 0, \, -1 \\   1, \, 1 & 0, \, 1 \end{array}  \right),  \\
 I_3 & =  I_{({\delta}_1+1, {\delta}_2+1, 0, 1)}  \left( \begin{array}{c|c}
             1, \, 0 & 0, \, 2, \, -1, \, 1, \, 0, \, -1 \\   1, \, 1 & 0, \, 1 \end{array}  \right),  &
 I_4 & =  I_{({\delta}_2, {\delta}_1, 0, 1)}  \left( \begin{array}{c|c}
             1, \, 0 & 0, \, 0, \, 1, \, 1, \, 2, \, 1 \\   1, \, 1 & 2, \, 1 \end{array}  \right),  \\
 I_5 & =  I_{({\delta}_1+1, {\delta}_2+1, 0, 1)}  \left( \begin{array}{c|c}
             1, \, 0 & 0, \, 0, \, 1, \, 1, \, 0, \, -1 \\   1, \, 1 & 0, \, 1 \end{array}  \right),  &
 I_6 & =  I_{({\delta}_2,  {\delta}_1, 2, 1)}  \left( \begin{array}{c|c}
             1, \, 0 & 0, \, 0, \, 1, \, 1, \, 0, \, -1 \\   1, \, 1 & 0, \, 1 \end{array}  \right),  \\
 I_7 & = I_{({\delta}_1+1, {\delta}_2+1, 0, -1)}  \left( \begin{array}{c|c}
             1, \, 2 & 0, \, 2, \, -1, \, 1, \, 0, \, 1 \\   1, \, 1 & 2, \, 1 \end{array}  \right),  &
 I_8 & =  I_{({\delta}_2, {\delta}_1, 0, 1)}  \left( \begin{array}{c|c}
             1, \, 2 & 0, \, 0, \, 1, \, 1, \, 0, \, 1 \\   1, \, 1 & 2, \, 1 \end{array}  \right).
\end{align*}
Using (\ref{eqn:Gamma2}), we first compute $I_1+I_7$, $ I_2+I_6 $, $I_3+I_5$ and $ I_4+I_8 $. Then we can get 
\begin{align*}
 (I_1+I_7) + (I_3+I_5) 
& =\frac{ s_1- \frac{\nu_1+\nu_2}{2}-1}{2\pi }
 \cdot  I_{({\delta}_1+1, {\delta}_2+1, 0,-1)}  \left( \begin{array}{c|c}
             1, \, 0 & 0, \, 0, \, -1, \, 1, \, 0, \, 1 \\   1, \, 1 & 0, \, 1 \end{array}  \right), 
\\
(I_2+I_6) + (I_4+I_8) 
& = \frac{ s_1+s_2 + \frac{\nu_1+\nu_2}{2}-1 }{2\pi}  \cdot 
    I_{({\delta}_2, {\delta}_1, 0, 1)}  \left( \begin{array}{c|c}
             1, \, 0 & 0, \, 0, \, 1, \, -1, \, 0, \, 1 \\   1, \, 1 & 0, \, 1 \end{array}  \right).
\end{align*}
From Lemma \ref{lem:mainP0} (ii), we know
\begin{align*}
 I_1+I_3+I_5+I_7 
& = \frac{ s_1- \frac{\nu_1+\nu_2}{2}-1}{2\pi} \cdot J_{({\delta}_1+1, {\delta}_2+1)} 
   \left( \begin{array}{c|c}
     1, \, 0, \,  -1, \, 1, \, 0  & 0, \, 0, \, -1 \\   1, \, 1 & 0    
\end{array}  \right)
\\
& = J_{({\delta}_1+1, {\delta}_2+1)} 
   \left( \begin{array}{c|c}
     1, \, 0, \,  1, \, 1, \, 0  & 0, \, 0, \, -1 \\   1, \, 1 & 0    
\end{array}  \right),
\\
 I_2+I_4+I_6+I_8
& = \frac{ s_1+s_2 + \frac{\nu_1+\nu_2}{2}-1 }{2\pi}  \cdot  
   J_{({\delta}_2, {\delta}_1)} 
   \left( \begin{array}{c|c}
     1, \, 0, \,  1, \, -1, \, 0  & 0, \, 0, \, 1 \\   1, \, 1 & 0    
\end{array}  \right)
\\
& = J_{({\delta}_2, {\delta}_1)} 
   \left( \begin{array}{c|c}
     1, \, 0, \,  1, \, 1, \, 0  & 0, \, 0, \, 1 \\   1, \, 1 & 0    
\end{array}  \right).
\end{align*}
Then we have
\begin{align*}
 \sum_{i=1}^8 I_i 
= \frac{ s_2- {\delta}_2 \nu_1 - {\delta}_1 \nu_2-1 }{2\pi} \cdot  
J_{({\delta}_2, {\delta}_1)} 
   \left( \begin{array}{c|c}
     1, \, 0, \,  1, \, 1, \, 0  & 0, \, 0, \, -1 \\   1, \, 1 & 0    
\end{array}  \right).
\end{align*}
Thus Lemma \ref{lem:mainP0} (iii) and (\ref{eqn:Gamma1}) imply
\begin{align*}
 Z(s_1,s_2)
& = \gamma \cdot C(v_0,v_1,v_2) \cdot 
    \frac{ s_2- {\delta}_2 \nu_1 - {\delta}_1 \nu_2-1 }{2\pi} 
\\
& \times \frac{ L_1(s_1; {\delta}_2, {\delta}_1, 0,1) 
  L_2(s_2; 1, {\delta}_2, {\delta}_1, {\delta}_1-1, {\delta}_2-1)}
 { \GR(2s_1+2) d(s_2; 2,0,1) } 
\\
& = \gamma \cdot C(v_0,v_1,v_2) \cdot  
   \frac{ L_1(s_1; {\delta}_2, {\delta}_1, 0, 1) 
  L_2(s_2; 1, \delta_2, \delta_1, \delta_2, \delta_1)}
 { \GR(2s_1+2) d(s_2; 2,0,1) }
\end{align*}
to get the assertion.

\section{Proof of  Theorem \ref{thm:mainP1}}
\label{sec:proof_mainP1}
Retain the notation in Proposition \ref{prop:EF_P1} and Theorem \ref{thm:mainP1}.

\begin{lem} \label{lem:mainP1}
For $k_1, k_2 \in \Z_{\ge 0} $ and $ l_1,l_2 \in \R $ and     
a continuous function $ f(y_1,y_2;V) $ on $ (\R_+)^2 $ of the form  
\begin{align*}
 f(y_1, y_2; V) = \frac{ e^{-2\pi y_2} y_1^2 y_2^{\kappa_2/2+1}}{ (2\pi \sqrt{-1})^2} \int_{p_2} \int_{p_1}
      V (p_1, p_2) \, y_1^{-p_1} y_2^{-p_2} \, dp_1 dp_2, 
\end{align*}
let $ Z(k_1,k_2, l_1,l_2; V)  $ be the integral 
\begin{align*} 
& \int_{(\R_+)^2}  \int_{\R^2} f(y_1,y_2; V)    \exp \{2\pi \sqrt{-1} (x_0y_1+x_3y_2)\} 
  \cdot  x_0^{k_1} \biggl( \frac{x_3+\sqrt{-1}}{\sqrt{x_3^2+1}} \biggr)^{\kappa_2-k_2} 
\\
& \times 
   (x_0^2+1)^{-(2s_1+l_1+1)/2} (x_3^2+1)^{-(s_2+l_2+1)/2}  
   y_1^{s_2-2} y_2^{s_1-3/2}  
      \,dx_0dx_3 \frac{dy_1}{y_1} \frac{dy_2}{y_2}.
\end{align*}
For $ a_i, b_j ,c_k, d_l \in \R $ $(1\le i,j,l \le 2, 1 \le k \le 3) $, let 
\begin{align*}
& I \left( \begin{array}{c|c} a_1, \, a_2 & c_1, \, c_2, \, c_3 \\ b_1, \, b_2 & d_1, \, d_2 \end{array} \right) 
\end{align*}
be the integral
\begin{align*}
&  \frac{ \GR(s_2+\kappa_2-1+ a_1) \GC(s_1+\frac{s_2}{2}+\frac{\kappa_2-1}{2}+a_2) }
    {2 \GR(2s_1+b_1+1) \GR(s_2+\kappa_2 + b_2+1) } 
\\
& \times \frac{  1}{ 4\pi \sqrt{-1}} \int_{p_2} 
   \GC(s_1-p_2+\tfrac{\kappa_2-1}{2}) \GC(\tfrac{s_2}{2}-p_2+c_1) \GC(p_2+\tfrac{\nu_1}{2}) \GC(p_2-\tfrac{\nu_1}{2})
\\
& \times 
 \frac{ \GC(s_1+s_2-p_2+\frac{\kappa_2-1}{2}+ c_2) \GR(2s_1+s_2-2p_2+c_3 ) }
   { \GC(s_1+s_2-p_2+\frac{\kappa_2-1}{2}+d_1) \GR(2s_1+s_2-2p_2+d_2) } \,dp_2.
\end{align*}
For $ \alpha_i, \gamma_j \in \R $ $(1\le i \le 2, 1 \le j \le 3) $, we set 
\begin{align*}
 L_1(s_1) & =  \GC(s_1+\tfrac{\kappa_2+\nu_1-1}{2}) \GC(s_1+\tfrac{\kappa_2-\nu_1-1}{2}), 
\\
 L_2(s_2; \alpha_1,\alpha_2) 
 &= \GR(s_2+\alpha_1)\GR(s_2+\nu_1+\alpha_2)\GR(s_2-\nu_1+\alpha_2) \GC(s_2+\kappa_2-1),
\\
 d(s_2;\gamma_1,\gamma_2,\gamma_3)  
& =2^{s_2} \GR(s_2+\gamma_1) \GR(s_2+\kappa_2+\gamma_2) \GR(s_2+\kappa_2+\gamma_3).
\end{align*}
Then we have the following.
\begin{enumthm}
\item 
Assume that $k_1 \in \{0,1\} $.
For $ V_{(\alpha_1,\alpha_2) } (p_1, p_2) $ defined in Proposition \ref{prop:EF_P1}, we have 
\begin{align*}
& Z(k_1,k_2, l_1,l_2; V_{(\alpha_1,\alpha_2)})
\\
& = (\sqrt{-1})^{\kappa_2+k_1-k_2} 
   I \left( \begin{array}{c|c}
  k_1+\alpha_1, \, \frac{l_1-k_1+\alpha_1}{2} & \frac{k_1+\alpha_2}{2}, \, l_2, \, l_1-k_1+\alpha_2 \\ 
  l_1, \, l_2-k_2 & \frac{l_1+\alpha_1+\alpha_2}{2}, \, l_2+k_2 \end{array} \right).
\end{align*}
\item 
If $ (c_1,c_2,c_3) =(a_2, d_1,d_2) $ and $ a_1 \in \{0,1\} $, then, for any $ e \in \R $, we have
\begin{align*}
 I \left( \begin{array}{c|c} a_1, \, a_2 & c_1, \, c_2, \, c_3 \\ b_1, \, b_2 & d_1, \, d_2 \end{array} \right) 
 & = 2^{1-2c_1} \cdot \frac { L_1(s_1) L_2(s_2; e, 2c_1) }{ \GR(2s_1+b_1+1) d(s_2; e,-a_1, b_2+1) }.
\end{align*} 
\end{enumthm}
\end{lem}

\bpf
By Mellin inversion and Lemmas \ref{lem:aux_I} and \ref{lem:aux_J}, we know
\begin{align*}
& Z(k_1,k_2,l_1,l_2; V_{(\alpha_1, \alpha_2)})
\\
& = \frac{1}{ (2\pi \sqrt{-1})^2} \int_{p_2} \int_{p_1}
    I( s_2-p_1; k_1, \tfrac{2s_1+l_1+1}{2}) 
\\
& \times 
    J( s_1-p_2+ \tfrac{\kappa_2-1}{2}; \tfrac{ s_2 - \kappa_2 + l_2+ k_2+1}{2}, \tfrac{s_2+\kappa_2 + l_2-k_2+1}{2})  
  V_{(\alpha_1, \alpha_2)}( p_1,p_2) \, dp_1 dp_2
\\
& =  (\sqrt{-1})^{\kappa_2+k_1-k_2} \cdot \frac{1}{ (4\pi \sqrt{-1})^2} \int_{p_2} \int_{p_1}
 \frac{ \GR(s_2-p_1+k_1) \GR(2s_1+s_2-p_1+l_1-k_1)}{ \GR(2s_1+l_1+1)} 
\\
& \times \frac{ \GC(s_1-p_2+\frac{\kappa_2-1}{2}) \GC(s_1+s_2-p_2+\frac{\kappa_2-1}{2}+l_2)}
 {  \GR(s_2+\kappa_2+l_2-k_2+1) \GR(2s_1+s_2-2p_2+l_2+ k_2)} 
\\
& \times \GR(p_1+\kappa_2-1+\alpha_1)\GR(p_1-2p_2+\alpha_2) \GC(p_2+\tfrac{\nu_1}{2}) \GC(p_2-\tfrac{\nu_1}{2}) \, dp_1dp_2.
\end{align*}
We apply Lemma \ref{lem:Barnes} (i) for $ \int_{p_1}$: 
\begin{align*}
& Z(k_1,k_2,l_1,l_2; V_{(\alpha_1, \alpha_2)})
\\
& =  (\sqrt{-1})^{\kappa_2+k_1-k_2} \cdot \frac{ \GR(s_2+\kappa_2-1+k_1+\alpha_1) \GR(2s_1+s_2+\kappa_2-1+l_1-k_1+\alpha_1)}
 { \GR(2s_1+l_1+1) \GR(s_2+\kappa_2+l_2-k_2+1)} 
\\
& \times 
   \frac{1}{ 4\pi \sqrt{-1}} \int_{p_2} 
   \GC(s_1-p_2+\tfrac{\kappa_2-1}{2}) \GR(s_2-2p_2+k_1+\alpha_2) \GC(p_2+\tfrac{\nu_1}{2}) \GC(p_2-\tfrac{\nu_1}{2}) 
\\
& \times 
  \frac{  \GC(s_1+s_2-p_2+\frac{\kappa_2-1}{2}+l_2) \GR(2s_1+s_2 -2p_2 +l_1-k_1+\alpha_2) }
 { \GR(2s_1+2s_2-2p_2 +\kappa_2-1 +l_1+\alpha_1+\alpha_2) \GR(2s_1+s_2-2p_2+l_2+k_2)}\, dp_2.
\end{align*}
In view of (\ref{eqn:Gamma3}), we know 
\begin{align*} 
&  \frac{ \GR(2s_1+s_2+\kappa_2-1+l_1-k_1+\alpha_1)\GR(s_2-2p_2 + k_1 +\alpha_2)  }{ \GR(2s_1+2s_2-2p_2 +\kappa_2-1 +l_1+\alpha_1+\alpha_2) }\\ 
& =  \frac{  \GC(s_1+\frac{s_2}{2} + \frac{\kappa_2-1}{2} + \frac{l_1-k_1+\alpha_1}{2}) \GC(\frac{s_2}{2}-p_2+\frac{k_1+\alpha_2}{2})}
  { 2 \GC(s_1+s_2-p_2+\frac{\kappa_2-1}{2}  + \frac{l_1+\alpha_1+\alpha_2}{2} ) },
\end{align*}
to get (i). 
The claim (ii) follows from Lemma \ref{lem:Barnes} (i) and (\ref{eqn:Gamma3}). 
\epf

\medskip 

Let us evaluate the integral $ Z(s_1,s_2) \equiv Z(s_1,s_2, \varphi(v_0) , \hat{\eta}_1(v_1), \hat{\eta}_2(v_2))  $.
The injective homomorphism $ I: V_{\tau_0^{\circ}} \to V_{\tau_1^{\circ}} \otimes V_{\tau_2^{\circ}} $  
preserving $ \langle \ , \ \rangle $ is given by (cf. Lemma \ref{lem:K0_injector}) 

\begin{align*}
 I(v_{(\kappa_2,\kappa_2),0}^{\circ} ) =
\begin{cases}  v_{(0,0),0}^{\circ} \otimes v_{(\kappa_2,\kappa_2),0}^{\circ} 
   & \text{case (i)-(a)}, \\
 \tfrac{1}{\sqrt{3}} 
  (v_{(1,-1),0}^{\circ} \otimes v_{(\kappa_2+1,\kappa_2-1),2}^{\circ}  
 - 2 v_{(1,-1),1}^{\circ}  \otimes v_{(\kappa_2+1,\kappa_2-1),1}^{\circ} 
 \\ \quad 
   + v_{(1,-1),2}^{\circ}  \otimes v_{(\kappa_2+1,\kappa_2-1),0}^{\circ} )
   & \text{case (i)-(b)}
\end{cases}
\end{align*}
and 
\begin{align*}
 I(v_{(\kappa_2,\kappa_2-1),i}^{\circ}) 
= \begin{cases}
  v_{(1,0),i}^{\circ} \otimes v_{(\kappa_2-1,\kappa_2-1),0}^{\circ}  & \text{case (ii)-(a)}, \\ 
  v_{(0,-1),i}^{\circ} \otimes v_{(\kappa_2,\kappa_2),0}^{\circ}  & \text{case (ii)-(b)} 
\end{cases}
\end{align*}
for $ i=0,1 $.
Since  
$ \varphi (\tau_0(\gamma_0) v_{0,i}) ({a}(y_1,y_2)) = 0 $, and 
\begin{align*}
& \sum_{0 \le i \le \la_1-\la_2} \tbinom{\la_1-\la_2}{i} 
  \langle \tau_1^{\circ}( \kappa_1(x_0)) v_{1,\la_1'}^{\circ} \otimes \tau_2^{\circ} (\kappa_2^+(x_3)) v_{2, (\la_1''-\la_2'')/2}^{\circ},  I(v_{0,i}^{\circ}) 
   \rangle v_{0,i}
\\
& =\begin{cases}
 \Bigl(\frac{ x_3+\sqrt{-1}}{\sqrt{x_3^2+1}} \Bigr)^{\kappa_2} v_{(\kappa_2,\kappa_2),0}  
  & \mbox{ case (i)-(a)}, \\
 -\frac{2\sqrt{-1}}{\sqrt{3}} \frac{x_0}{x_0^2+1} \frac{1}{\sqrt{x_3^2+1}} 
  \Bigl(\frac{ x_3+\sqrt{-1}}{\sqrt{x_3^2+1}} \Bigr)^{\kappa_2} v_{(\kappa_2,\kappa_2),0} 
  & \mbox{ case (i)-(b)}, \\
 \frac{1}{\sqrt{x_0^2+1}} \Bigl(\frac{ x_3+\sqrt{-1}}{\sqrt{x_3^2+1}} \Bigr)^{\kappa_2-1}
  (  v_{(\kappa_2,\kappa_2-1),0} - x_0 v_{(\kappa_2,\kappa_2-1),1}) 
  & \mbox{ case (ii)-(a)}, \\
 \frac{1}{\sqrt{x_0^2+1}} \Bigl(\frac{ x_3+\sqrt{-1}}{\sqrt{x_3^2+1}} \Bigr)^{\kappa_2}
  (x_0 v_{(\kappa_2,\kappa_2-1),0} + v_{(\kappa_2,\kappa_2-1),1}) 
  & \mbox{ case (ii)-(b)},
\end{cases}
\end{align*}
Proposition \ref{prop:EF_P1} implies that 
\begin{align*}
 Z(s_1,s_2) 
& = \gamma \cdot C(v_0,v_1,v_2) \\
& \times 
 \begin{cases}
 2^{-1} (\sqrt{-1})^{-\kappa_2} Z( 0,0,0,0; V_{(0,0)}) & \text{case (i)-(a)}, \\
 (\sqrt{-1})^{-\kappa_2-1} Z(1,0,2,1; V_{(0,0)} ) & \text{case (i)-(b)}, \\
 2^{-1} (\sqrt{-1})^{-\kappa_2+1} \{ Z(0,1,1,0; V_{(1,0)}) - \sqrt{-1} Z(1,1,1,0; V_{(0,1)} ) \} & \text{case (ii)-(a)}, \\
 2^{-1} (\sqrt{-1})^{-\kappa_2-1} \{ Z(1, 0,1,0; V_{(1,0)} ) + \sqrt{-1} Z(0,0,1,0; V_{(0,1)} ) \} & \text{case (ii)-(b)}.
 \end{cases}
\end{align*}
Then our claim for the case (i) readily follows from Lemma \ref{lem:mainP1}:
\begin{align*}
 2^{-1} (\sqrt{-1})^{-\kappa_2} Z(0,0, 0,0; V_{(0,0)}) 
& = \frac12  I \left( \begin{array}{c|c} 0, \, 0 & 0, \, 0, \, 0 \\ 0, \, 0 & 0, \, 0 \end{array} \right)
 = \frac{ L_1(s_1) L_2(s_2; e, 0) }{ \GR(2s_1+1) d(s_2; e, 0, 1) },
\\
 (\sqrt{-1})^{-\kappa_2-1}  Z(1,0, 2,1; V_{(0,0)}) 
& = I \left( \begin{array}{c|c} 1, \, \frac12 & \frac12, \, 1, \, 1 \\ 2, \, 1 & 1, \, 1 \end{array} \right)
 =  \frac{ L_1(s_1) L_2(s_2; e, 1) }{ \GR(2s_1+3) d(s_2; e, -1, 2) }. 
\end{align*}
As for the cases (ii)-(a) and (ii)-(b), we use (\ref{eqn:Gamma2}) to get 
\begin{align*}
& 2^{-1} (\sqrt{-1})^{-\kappa_2+1} \{  Z(0,1,1,0; V_{(1,0)}) - \sqrt{-1} Z(1,1,1,0; V_{(0,1)} ) \} \\
& =  \frac12 \bigg\{ I \left( \begin{array}{c|c} 1, \, 1 & 0, \, 0, \, 1 \\ 1, \, -1 & 1, \, 1 \end{array} \right) 
  +   I \left( \begin{array}{c|c} 1, \, 0 & 1, \, 0, \, 1 \\ 1, \, -1 & 1, \, 1 \end{array} \right)\biggr\}
\\
& =  \frac12 I \left( \begin{array}{c|c} 1, \, 0 & 0, \, 0, \, 1 \\ 1, \, -1 & 0, \, 1 \end{array} \right) 
  = \frac{ L_1(s_1) L_2(s_2; e, 0) }{ \GR(2s_1+2) d(s_2; e, -1, 0) }
\end{align*}
and 
\begin{align*}
&  2^{-1} (\sqrt{-1})^{-\kappa_2-1} \{ Z(1,0,1,0; V_{(1,0)}) + \sqrt{-1} Z(0,0,1,0; V_{(0,1)}) \}  \\
& =   \frac12 \bigg\{ I \left( \begin{array}{c|c} 2, \, \frac12 & \frac12, \, 0, \, 0 \\ 1, \, 0 & 1, \, 0 \end{array} \right) 
  +   I \left( \begin{array}{c|c} 0, \, \frac12 & \frac12, \, 0, \, 2 \\ 1, \, 0 & 1, \, 0 \end{array} \right)\biggr\}
\\
& =  I \left( \begin{array}{c|c} 0, \, \frac12 & \frac12, \, 0, \, 0 \\ 1, \, 0 & 0, \, 0 \end{array} \right) 
  = \frac{ L_1(s_1) L_2(s_2; e, 1) }{ \GR(2s_1+2) d(s_2; e, 0, 1) }.
\end{align*}

\section{Proof of  Theorem \ref{thm:mainP2}}
\label{sec:proof_mainP2}
Retain the notation in Proposition \ref{prop:EF_P2} and Theorem \ref{thm:mainP2}.

\begin{lem} \label{lem:mainP2}
For $ i  \in \Z $ and $ c \in \R $, let $ f_{i,c}(y_1,y_2; V) $ be a continuous function on $ (\R_+)^2 $ of the form
\begin{align*}
 f_{i,c}(y_1,y_2;V)
& = \frac{ y_1^{2+k}  y_2^{3/2+k}}{(2\pi \sqrt{-1})^2} \int_{p_2} \int_{p_1} \frac{ (p_2-i+c)_i}{ (2\pi)^i} 
  \, V(p_1,p_2-i) \, y_1^{-p_1} y_2^{-p_2} \,dp_1 dp_2.
\end{align*}
For $ \delta \in \{0,1\} $ with $ \delta \le k $, $ k_1 \in \Z_{\ge 0} $, $ k_2 \in \Z $ and $ l_1,l_2 \in \R$,
let  $ Z_{\delta, c}(k_1, k_2, l_1, l_2; V) $ be the integral
\begin{align*}
& \sum_{i = 0}^{k-\delta} (\sqrt{-1})^i \binom{k-\delta}{i} 
 \int_{(\R_+)^2} \int_{\R^2} f_{i,c}(y_1,y_2; V) \exp \{ 2\pi \sqrt{-1} (x_0y_1+x_3y_2) \} 
\\
& 
\times x_0^{k_1} x_3^{k-i+k_2}  (x_0^2+1)^{-(2s_1+l_1+1)/2} (x_3^2+1)^{-(s_2+l_2+k+1)/2} 
 y_1^{s_2-2} y_2^{s_1-3/2}  \, dx_0 dx_3 \frac{dy_1}{y_1} \frac{dy_2}{y_2}.
\end{align*} 
For $ a_i, b_j, c_k, d_l \in \R $ $(1 \le i,j,l \le 2, 1 \le k \le 6) $ and $ \beta_i \in \C $ $(1\le i \le 3) $, 
let 
\begin{align*}
& I_{c, (\beta_1,\beta_2,\beta_3)} \left( \begin{array}{c|c}
  a_1, \, a_2 & c_1, \, c_2, \, c_3, \, c_4, \, c_5, \, c_6 \\
  b_1, \, b_2 & d_1, \, d_2  \end{array} \right)
\end{align*}
be the integral 
\begin{align*}
&  \frac{  (s_1+c+1)_{k-1}}{ (2\pi)^{k-1} } \cdot 
  \frac{ \GR(s_2+k+a_1) \GR(2s_1+s_2+k+a_2) }{ \GR(2s_1+b_1+1) \GR(s_2+k+b_2+1)} 
\\
& \times 
  \frac{1}{ (4\pi \sqrt{-1})^2 } \int_{q_2} \int_{q_1} 
   \frac{ \GR(s_1-q_1+c_1) \GR(s_1-q_2+c_2) \GR(s_1+s_2 -q_1+k+c_3) }
 { \GR(2s_1+2s_2-q_1-q_2+2k+d_1) } 
\\
& \times 
  \frac{ \GR(s_1+s_2-q_2+k+c_4) \GR(s_2-q_1-q_2+k+c_5) \GR(2s_1+s_2-q_1-q_2+k+c_6)}{ \GR(2s_1+s_2-q_1-q_2+k+d_2)}
\\
& \times \GR(q_1+\nu_2+\beta_1) \GR(q_1-\nu_2+\beta_2) \GC(q_2+\beta_3) \,dq_1 dq_2.
\end{align*}
Here $ (s_1+c+1)_{k-1} = \Gamma(s_1+c+k)/\Gamma(s_1+c+1) $, and in particular
$ (s_1+c+1)_{-1} = (s_1+c)^{-1} $ when $ k=0 $.
For $ a_i, b_j, c_k, d_l \in \R $ $(1 \le i,k \le 3, 1 \le j,l \le 2) $ and $ \beta_i \in \C $ $(1\le i \le 2) $, 
let 
\begin{align*}
& J_{c, (\beta_1,\beta_2)} \left( \begin{array}{c|c}
  a_1, \, a_2, \, a_3 & c_1, \, c_2, \, c_3 \\
  b_1, \, b_2 & d_1, \, d_2  \end{array} \right)
\end{align*}
be the integral 
\begin{align*}
&  \frac{ (s_1+c+1)_{k-1}}{ (2\pi)^{k-1}} \cdot 
  \frac{ \GC(s_1+a_1) \GR(s_2+k+a_2) \GC(s_1+s_2+k+a_3) }{ \GR(2s_1+b_1+1) \GR(s_2+k+b_2+1)} 
\\
& \times \frac{1}{ 4\pi \sqrt{-1} } \int_{q_1} 
 \frac{ \GR(s_1-q_1+c_1) \GC(s_2-q_1+k+c_2) \GR(s_1+s_2-q_1+k+c_3)}{ 
  \GR(s_1+2s_2-q_1+2k+d_1) \GR(s_1+s_2-q_1+k+d_2)} \\ 
& \times  \GR(q_1+\nu_2+\beta_1) \GR(q_1-\nu_2+\beta_2)  \,dq_1.
\end{align*}
For $ \alpha_i,\beta_j,\gamma_k \in \C $ $(1\le i \le 2, 1\le j,k \le 3) $, we set
\begin{align*}
 L_1(s_1; \alpha_1,\alpha_2) & = \GC(s_1+\tfrac{\kappa_2-1}{2}) \GR(s_1+\nu_2+\alpha_1) \GR(s_1-\nu_2+\alpha_2) , 
\\
L_2(s_2; \beta_1,\beta_2, \beta_3) & = \GR(s_2+\beta_1) \GC(s_2+k+\nu_2+\beta_2) \GC(s_2+k-\nu_2+\beta_3), 
\\
d(s_2; \gamma_1, \gamma_2,\gamma_3) 
& = 2^{s_2} \GR(s_2+\gamma_1) \GR(s_2+k+\gamma_2) \GR(s_2+k+\gamma_3).
\end{align*}
Then we have the following:
\begin{enumthm}
\item
Assume that $ k_1, k_2+\delta \in \{0,1\} $. 
For $ V_{(\beta_1,\beta_2,\beta_3)}^{(\alpha_1,\alpha_2)} $ defined in Proposition \ref{prop:EF_P2}, we have 
\begin{align*}
&Z_{\delta,c}(k_1, k_2, l_1, l_2; V_{(\beta_1,\beta_2,\beta_3)}^{(\alpha_1,\alpha_2)})
 = (\sqrt{-1})^{k+k_1+k_2} \Bigl(\frac{s_1+c}{2\pi} \Bigr)_{1-\delta}
\\
& \times  I_{c, (\beta_1,\beta_2,\beta_3)} \left( \begin{array}{c|c}
  k_1+\alpha_1, \, l_1-k_1+\alpha_1 & c_1, \, c_2, \, c_3, \, c_4, \, c_5, \, c_6 \\
  l_1, \, l_2 & l_1+\alpha_1+\alpha_2, \, l_2+2\delta  \end{array} \right)
\end{align*}
with 
$ (c_1,c_2,c_3,c_4,c_5,c_6) = (k_2+2\delta,  k_2+2\delta,  l_2-k_2,  l_2-k_2,  k_1+\alpha_2,  l_1-k_1+\alpha_2) .$
\item 
If $ c_2+c_4+c_5+2\beta_3+1 = a_2+c_5 =d_1 $ and $ c_6 = d_2 $, then we have
\begin{align*}
& I_{c, (\beta_1,\beta_2,\beta_3)} \left( \begin{array}{c|c}
  a_1, \, a_2 & c_1, \, c_2, \, c_3, \, c_4, \, c_5, \, c_6 \\
  b_1, \, b_2 & d_1, \, d_2  \end{array} \right)
\\
& = J_{c, (\beta_1,\beta_2)} \left( \begin{array}{c|c}
  c_2+\beta_3, \, a_1, \, c_4+\beta_3 & c_1, \, c_5+\beta_3, \, c_3 \\
  b_1, \, b_2 & d_1-c_2, \, d_1-c_4  \end{array} \right).
\end{align*}
\item 
Assume that $ k_1, k_2+\delta \in \{0,1\} $ and $ \alpha_1-\alpha_2-2\beta_3= 1 $.
\begin{enumthmsub}
\item
If $ l_1-k_1+\alpha_2 = l_2+2\delta $ then we have 
\begin{align*}
Z_{\delta, c}(k_1, k_2, l_1, l_2; V_{(\beta_1,\beta_2,\beta_3)}^{(\alpha_1,\alpha_2)})
& = (\sqrt{-1})^{k+k_1+k_2}  \Bigl(\frac{s_1+c}{2\pi} \Bigr)_{1-\delta}
  \\
& \times J_{c,(\beta_1,\beta_2)}
 \left( \begin{array}{c|c} a_1, \, a_2, \, a_3 
 & c_1, \, c_2, \, c_3 \\ 
  l_1, \, l_2 & d_1, \,  d_2 \end{array} \right).
\end{align*}
\item
If $ l_1-k_1+\alpha_2 = l_2+2\delta+2 $ then we have 
\begin{align*}
 &Z_{\delta, c}(k_1, k_2, l_1, l_2; V_{(\beta_1,\beta_2,\beta_3)}^{(\alpha_1,\alpha_2)})
 = (\sqrt{-1})^{k+k_1+k_2}  \Bigl(\frac{s_1+c}{2\pi} \Bigr)_{1-\delta}  
\\
 & \times \biggl\{ J_{c,(\beta_1,\beta_2)}
 \left( \begin{array}{c|c} a_1, \, a_2+2, \, a_3 
 & c_1, \, c_2+2, \, c_3 \\ 
  l_1, \, l_2 & d_1, \,  d_2 \end{array} \right)
\\
 & + \frac{ 2s_1-k_1+l_2-\alpha_2+2\delta}{2\pi} \cdot J_{c,(\beta_1,\beta_2)}
 \left( \begin{array}{c|c} a_1, \, a_2, \, a_3 
 & c_1, \, c_2, \, c_3 \\ 
  l_1, \, l_2 & d_1-2, \,  d_2-2 \end{array} \right) \biggr\}.
\end{align*}
\end{enumthmsub}
Here we write 
\begin{align*}
 (a_1,a_2,a_3) &= (k_2+2\delta+\beta_3, k_1+\alpha_1, l_2-k_2+\beta_3), \\
 (c_1,c_2,c_3) &= (k_2+2\delta, k_1+\alpha_2+\beta_3, l_2-k_2), \\
 (d_1,d_2)  &=  (l_1-k_2+\alpha_1+\alpha_2-2\delta, l_1-l_2+k_2+\alpha_1+\alpha_2).
\end{align*}
\item 
If $ c_1= d_1 $, $c_3 = d_2 $, $ 2c_2+\beta_1+\beta_2+1 = 0 $, $ a_1= c+1 $, $ a_2 \in \{0,1\} $, $ a_3=c_1-c_2-1 $ and 
$ a_1+k-1 = (\kappa_2-1)/2 $, then, for any $ e \in \R $, we have
\begin{align*}
& J_{c, (\beta_1,\beta_2)} \left( \begin{array}{c|c}
  a_1, \, a_2, \, a_3 & c_1, \, c_2, \, c_3 \\
  b_1, \, b_2 & d_1, \, d_2  \end{array} \right)
 =  \frac{ 2^{1-k} L_1(s_1; c_1+\beta_1, c_1+ \beta_2) L_2(s_2; e, c_2+\beta_1, c_2+\beta_2)}{ \GR(2s_1+b_1+1) 
  d(s_2; e, 1-a_2, b_2+1)}.
\end{align*}
\end{enumthm}
\end{lem}

\bpf
By Mellin inversion, we have
\begin{align*}
& Z_{\delta, c}(k_1, k_2, l_1, l_2; V_{(\beta_1,\beta_2,\beta_3)}^{(\alpha_1,\alpha_2)})
\\
& = \frac{1}{(2\pi \sqrt{-1})^2} \int_{p_2} \int_{p_1} \sum_i (\sqrt{-1})^i \binom{k-\delta}{i} \frac{ (p_2+c)_i}{ (2\pi)^i} 
   V_{(\beta_1,\beta_2,\beta_3)}^{(\alpha_1,\alpha_2)} (p_1,p_2) 
\\
& \times I(s_2-p_1+k; k_1, \tfrac{2s_1+l_1+1}{2}) I(s_1-p_2+k-i; k+k_2-i, \tfrac{s_2+l_2+k+1}{2}) \,dp_1dp_2.
\end{align*}
Here, in the definition of $ f_{i,c} $, we changed the variable $ p_2 \to p_2+i $.
Since the integrand there is holomorphic on the right of the path of integration and decays exponentially
as $ |{\rm Im}(p_2)| \to \infty $, we can take a path of $ p_2 $ common to all $ 0 \le i \le k-\delta $. 
By Lemma \ref{lem:aux_I}, $ Z_{\delta, c}(k_1, k_2, l_1, l_2; V_{(\beta_1,\beta_2,\beta_3)}^{(\alpha_1,\alpha_2)}) $ becomes
\begin{align*}
& \frac{ (\sqrt{-1})^{k_1}}{ (2\pi \sqrt{-1})^{k+k_2}} 
  \cdot \frac{ 1}{ \GR(2s_1+l_1+1) \GR(s_2+k+l_2+1)} \\ 
& \times  \frac{1}{ (4\pi \sqrt{-1})^2}  \int_{p_2} \int_{p_1} 
  \GR(s_2-p_1+k+k_1) \GR(2s_1+s_2-p_1+k+l_1-k_1) \\
& \times  \GR(s_1-p_2-k_2) \GR(s_1+s_2-p_2+k+l_2-k_2) V_{(\beta_1,\beta_2,\beta_3)}^{(\alpha_1,\alpha_2)} (p_1,p_2)
\\
& \times 
  \sum_i (-1)^i \binom{k-\delta}{i} (p_2+c)_i (-s_1+p_2-k+i+1)_{k+k_2-i} \,dp_1dp_2. 
\end{align*}
From the formula 
$ \sum_{0 \le i \le m} (-1)^i \binom{m}{i} \Gamma(a+i)/\Gamma(b+i)  =(b-a)_m \Gamma(a) /\Gamma(b+m) $
$ (m \in \Z_{\ge 0}) $, 
we have 
\begin{align*}
&  \sum_i ({-1})^i \tbinom{k-\delta}{i} (p_2+c)_i (-s_1+p_2-k+i+1)_{k+k_2-i} 
\\
& =(-s_1-k-c+1)_{k-\delta} (-s_1+p_2+1-\delta)_{k_2+\delta}.
\end{align*}
In view of $ \delta, k_2+\delta \in \{0,1\} $ and
$ (-s_1-k-c+1)_{k-\delta} = (-1)^{k+\delta} (s_1+c+1)_{k-1} (s_1+c)_{1-\delta} $, we have
\begin{align*}
&  \GR(s_1-p_2-k_2)  \sum_i ({-1})^i \tbinom{k-\delta}{i} (p_2+c)_i (-s_1+p_2-k+i+1)_{k+k_2-i} 
\\
& = (-2\pi)^{k_2+\delta} \GR(s_1-p_2+k_2+2\delta) \cdot (-1)^{k+\delta}  (s_1+c+1)_{k-1}  (s_1+c)_{1-\delta}, 
\end{align*}
to get 
\begin{align} \label{eqn:Z_intermidiate}
\begin{split}
& Z_{\delta, c}(k_1, k_2, l_1, l_2; V_{(\beta_1,\beta_2,\beta_3)}^{(\alpha_1,\alpha_2)})
\\
& = (\sqrt{-1})^{k+k_1+k_2} \Bigl(\frac{s_1+c}{2\pi} \Bigr)_{1-\delta} \frac{ (s_1+c+1)_{k-1} }{ (2\pi)^{k-1} } 
  \cdot \frac{1}{ \GR(2s_1+l_1+1) \GR(s_2+k+l_2+1) } 
\\
& \times \frac{1}{(4\pi \sqrt{-1})^2} \int_{p_2} \int_{p_1} \GR(s_2-p_1+k+k_1) \GR(2s_1+s_2-p_1+k+l_1-k_1) 
\\
& \times \GR(s_1-p_2+k_2+2\delta) \GR(s_1+s_2-p_2+k+l_2-k_2) 
\\
& \times
  \frac{1}{(4\pi \sqrt{-1})^2} \int_{q_2} \int_{q_1} \GR(p_1+\alpha_1) \GR(p_1-q_1-q_2+\alpha_2) \GR(p_2-q_1) \GR(p_2-q_2) 
\\
& \times \GR(q_1+\nu_2+\beta_1) \GR(q_1-\nu_2+\beta_2) \GC(q_2+\beta_3) \,dq_1 dq_2 dp_1 dp_2.
\end{split}
\end{align}
We use Lemma \ref{lem:Barnes} (i) for $ \int_{p_1}  $ and $ \int_{p_2} $ to get the assertion (i). 
The claim (ii) is immediate from Lemma \ref{lem:Barnes} (ii), and (iii)-(a) follows from (i) and (ii). 
To show (iii)-(b), 
we use the identity
\begin{align*} 
& \GR(s_2-p_1+k+k_1) \GR(2s_1+s_2-p_1+k+l_1-k_1)
\\
& = \Bigl\{ \GR(s_2-p_1+k+k_1+2) + \frac{2s_1-k_1+l_2-\alpha_2+2\delta}{2\pi} \cdot \GR(s_2-p_1+k+k_1) \Bigr\} \\
& \quad \times \GR(2s_1+s_2-p_1+k+l_1-k_1-2) 
\end{align*}
in (\ref{eqn:Z_intermidiate}). 
Then we can perform the integrations over $ p_1, p_2 $ (Lemma \ref{lem:Barnes} (i)) and over 
$ q_2 $ (Lemma \ref{lem:Barnes} (ii)) to get the assertion.
The last claim (iv) is a consequence of Lemma \ref{lem:Barnes} (ii).
\epf

\medskip 

Let us evaluate the integral $ Z(s_1,s_2) \equiv Z(s_1,s_2, \varphi(v_0) , \hat{\eta}_1(v_1), \hat{\eta}_2(v_2))  $.
Here is the injective homomorphism $ I: V_{\tau_0^{\circ}} \to V_{\tau_1^{\circ}} \otimes V_{\tau_2^{\circ}} $  
preserving $ \langle \ , \ \rangle $ (cf. Lemma \ref{lem:K0_injector}).
Note that $ k = [\kappa_2/2] $. 
\medskip

\noindent
\underline{Case (i)}:  
$I(v_{(k,-k),i}^{\circ})$ $( 0 \le i \le 2k ) $ are given as follows.
\begin{enumerate}[(a)]
\item 
$  v_{(0,0),0}^{\circ} \otimes v_{(k,-k),i}^{\circ}.  $
\item 
$  \{ 8 k(k+1) \}^{-1/2} \{ 2i v_{(1,-1),2}^{\circ} \otimes v_{(k,-k),i-1}^{\circ} 
  +4(k-i) v_{(1,-1),1}^{\circ} \otimes  v_{(k,-k),i}^{\circ}  \\
  \quad  + (-4k+2i) v_{(1,-1),0}^{\circ} \otimes  v_{(k,-k),i+1}^{\circ} \}. $
\item 
$ \{ 2k(2k-1) \}^{-1} \{ i(i-1) v_{(1,-1),2}^{\circ} \otimes v_{(k-1,-k+1),i-2}^{\circ} 
 + 2i(2k-i)  v_{(1,-1),1}^{\circ} \otimes v_{(k-1,-k+1),i-1}^{\circ} \\
 \quad  + (2k-i)(2k-i-1) v_{(1,-1),0}^{\circ} \otimes v_{(k-1,-k+1),i}^{\circ} \}. $
\item 
$ \{ 8 k(k+1) \}^{-1/2} \{ 2i v_{(0,-2),2}^{\circ} \otimes v_{(k+1,-k+1),i-1}^{\circ} 
  +4(k-i) v_{(0,-2),1}^{\circ} \otimes  v_{(k+1,-k+1),i}^{\circ}  \\
 \quad + (-4k+2i) v_{(0,-2),0}^{\circ} \otimes  v_{(k+1,-k+1),i+1}^{\circ} \}. $
\end{enumerate}

\noindent
\underline{Case (ii)}:
$I(v_{(k+1,-k),i}^{\circ}) $ $( 0 \le i \le 2k+1 ) $ are given as follows.
\begin{enumerate}[(a)]
\item 
$ (2k+1)^{-1} \{  (2k+1-i) v_{(1,0),0}^{\circ} \otimes v_{(k,-k),i}^{\circ} + i v_{(1,0),1}^{\circ} \otimes v_{(k,-k),i-1}^{\circ}\}. $
\item 
$ (2k+1)^{-1} \{   (2k+1-i) v_{(0,-1),0}^{\circ} \otimes v_{(k+1,-k+1),i}^{\circ} + i v_{(0,-1),1}^{\circ} \otimes v_{(k+1,-k+1),i-1}^{\circ} \}. $
\end{enumerate}

\begin{lem} \label{lem:P2_X}
The sum 
\begin{align} \label{eqn:X_P2}
\begin{split}
 & \sum_{i=0}^{\kappa_2} \binom{\kappa_2}{i}
   \Bigl\{  \langle \tau_1^{\circ} (\kappa_1(x_0)) v_{1,\la_1'}^{\circ}  \otimes 
     \tau_2^{\circ} (\kappa_2^{+}(x_3)) v_{2,(\la_1''-\la_2'')/2}^{\circ},  I(v_{0,i}^{\circ} ) \rangle
      v_{0,i}  
\\
& + (-1)^{\delta_1'+\delta_2'} 
 \langle \tau_1^{\circ}(\kappa_1(x_0)) v_{1,\la_1'}^{\circ}  \otimes \tau_2^{\circ} (\kappa_2^{-}(x_3)) v_{2,(\la_1''-\la_2'')/2}^{\circ}, 
    I(v_{0,i}^{\circ}) \rangle
     \tau_0(\gamma_0)v_{0,i} \Bigr\}
\end{split}
\end{align}
can be written as follows.
\begin{itemthm}
\item Case (i)-(a): 
\begin{align*}
 2(-1)^k \sum_i  (\sqrt{-1})^i \tbinom{k}{i}  x_3^{k-i} (x_3^2+1)^{-k/2} w_{(k,-k),2i}^{\epsilon_0}.
\end{align*}
\item Case (i)-(b):
\begin{align*}
&  (-1)^k {\textstyle\sqrt{\frac{2k}{k+1}}}
    \{ -4x_0(x_0^2+1)^{-1}  \sum (\sqrt{-1})^i \tbinom{k-1}{i} x_3^{k-i} (x_3^2+1)^{-k/2} w_{(k,-k),2i+1}^{\epsilon_0}\\
& \quad  + \{ 2(x_0^2+1)^{-1} -1 \} \sum (\sqrt{-1})^{i-1} \tbinom{k}{i} x_3^{k-i+1} (x_3^2+1)^{-k/2} w_{(k,-k),2i}^{\epsilon_0}\\
& \quad  - \{ 2(x_0^2+1)^{-1} -1 \} \sum (\sqrt{-1})^{i-1} \tbinom{k-1}{i} x_3^{k-i-1} (x_3^2+1)^{-k/2+1} 
  w_{(k,-k),2i}^{\epsilon_0} \}.
 \end{align*}
\item Case (i)-(c):
\begin{align*}
& 2(-1)^{k-1} \{ x_0 (x_0^2+1)^{-1}  \sum (\sqrt{-1})^{i-1} \tbinom{k}{i} x_3^{k-i} (x_3^2+1)^{-(k-1)/2} w_{(k,-k),2i}^{\epsilon_0} \\
 & -x_0 (x_0^2+1)^{-1}  \sum (\sqrt{-1})^{i-1} \tbinom{k-1}{i} x_3^{k-i} (x_3^2+1)^{-(k-1)/2} w_{(k,-k),2i}^{\epsilon_0} \\
 & +2 (x_0^2+1)^{-1}  \sum (\sqrt{-1})^{i} \tbinom{k-1}{i} x_3^{k-i-1} (x_3^2+1)^{-(k-1)/2} w_{(k,-k),2i+1}^{\epsilon_0} \\
 & - \sum (\sqrt{-1})^{i} \tbinom{k-1}{i} x_3^{k-i-1} (x_3^2+1)^{-(k-1)/2} w_{(k,-k),2i+1}^{\epsilon_0} \}.
\end{align*}
\item Case (i)-(d):
\begin{align*}
& {\textstyle \sqrt{\frac{ 8k}{k+1} }} \{ x_0(x_0^2+1)^{-1} \sum \tbinom{k}{i} (\sqrt{-1})^i x_3^{k-i+1} (x_3^2+1)^{-(k+1)/2} 
   w_{(k,-k),2i}^{\epsilon_0} \\
& \quad -x_0 (x_0^2+1)^{-1} \sum \tbinom{k-1}{i} (\sqrt{-1})^i x_3^{k-i-1} (x_3^2+1)^{-(k-1)/2} w_{(k,-k),2i}^{\epsilon_0} \\
& \quad + 2(x_0^2+1)^{-1} \sum  \tbinom{k-1}{i} (\sqrt{-1})^{i+1} x_3^{k-i} (x_3^2+1)^{-(k+1)/2} w_{(k,-k),2i+1}^{\epsilon_0}  \}. 
\end{align*}
\item Case (ii)-(a):
\begin{align*}
& (-1)^k \{ -x_0(x_0^2+1)^{-1/2} \sum (\sqrt{-1})^i \tbinom{k}{i} x_3^{k-i} (x_3^2+1)^{-k/2}  w_{(k+1,-k), 2i+1}^+ \\
& \quad + (x_0^2+1)^{-1/2} \sum (\sqrt{-1})^i \tbinom{k}{i} x_3^{k-i} (x_3^2+1)^{-k/2} w_{(k+1,-k),2i}^+ \}.
\end{align*}
\item Case (ii)-(b):
\begin{align*}
 & (x_0^2+1)^{-1/2} \sum (\sqrt{-1})^i \tbinom{k}{i} x_3^{k-i+1} (x_3^2+1)^{-(k+1)/2} w_{(k+1,-k),2i+1}^+ \\
 & + (x_0^2+1)^{-1/2} \sum (\sqrt{-1})^{i+1} \tbinom{k}{i} x_3^{k-i} (x_3^2+1)^{-(k+1)/2} w_{(k+1,-k),2i+1}^- \\
 & + x_0(x_0^2+1)^{-1/2} \sum (\sqrt{-1})^i \tbinom{k}{i} x_3^{k-i+1} (x_3^2+1)^{-(k+1)/2} w_{(k+1,-k),2i}^+ \\
 & + x_0(x_0^2+1)^{-1/2} \sum (\sqrt{-1})^{i+1} \tbinom{k}{i} x_3^{k-i} (x_3^2+1)^{-(k+1)/2} w_{(k+1,-k),2i}^-. 
\end{align*}
\end{itemthm}
Here we write $ w_{(k+1,-k),2i+\delta}^{\pm} := w_{(k+1,-k),2i+\delta} \pm (-1)^{\delta_1'+\delta_2'+i} \overline{w_{(k+1,-k),2i+\delta}} $
$ (0 \le i \le k, \, \delta \in \{0,1\}) $ in case (ii).
\end{lem}

\bpf
Note that 
\begin{align*}
 \tau_1^{\circ} (\kappa_1(x_0)) v_{1,\la_1'}^{\circ}
& = \begin{cases}
  v_{(0,0),0}^{\circ} & \text{case (i)-(a)}, \\
 (x_0^2+1)^{-1} \{ x_0 v_{(1,-1),0}^{\circ} +(1-x_0^2) v_{(1,-1),1}^{\circ} - x_0 v_{(1,-1),2}^{\circ} \} & \text{cases (i)-(b),(c)}, \\
 (x_0^2+1)^{-1} \{ x_0^2 v_{(0,-2),0}^{\circ} + 2x_0 v_{(0,-2),1}^{\circ} + v_{(0,-2),2}^{\circ} \} & \text{case (i)-(d)}, \\
 (x_0^2+1)^{-1/2} ( -x_0 v_{(1,0),1}^{\circ} + v_{(1,0),0}^{\circ}  ) & \text{case (ii)-(a)}, \\
 (x_0^2+1)^{-1/2} (  v_{(0,-1),1}^{\circ} + x_0 v_{(0,-1),0}^{\circ}  ) & \text{case (ii)-(b)},
\end{cases}
\\
& \tau_2^{\circ} (\kappa_2^{\pm} (x_3) ) v_{2,(\la_1''-\la_2'')/2}^{\circ}
\\
& = \begin{cases}
   (-1)^k \sum \binom{k}{j} \Bigl( \frac{x_3 \pm \sqrt{-1}}{ \sqrt{x_3^2+1}} \Bigr)^{k-2j} v_{(k,-k),2j}^{\circ} 
  & \text{cases (i)-(a),(b), (ii)-(a)}, \smallskip \\
  (-1)^{k-1} \sum \binom{k-1}{j} \Bigl(\frac{ x_3 \pm \sqrt{-1} }{\sqrt{x_3^2+1}} \Bigr)^{k-2j-1} v_{(k-1,-k+1),2j}^{\circ} 
  & \text{case (i)-(c)}, \smallskip \\
  \sum \binom{k}{j} \Bigl(\frac{ x_3 \pm \sqrt{-1} }{\sqrt{x_3^2+1}} \Bigr)^{k-2j+1} v_{(k+1,-k+1),2j}^{\circ} 
  & \text{cases (i)-(d), (ii)-(b)}, 
\end{cases}
\end{align*}
and 
\begin{align*}
 (v_{0,i}, \tau_0(\gamma_0)v_{0,i})
& = \begin{cases}
   (v_{(k,-k),i}^{\epsilon_0}, (-1)^{i+\delta_1+\delta_2} v_{(k,-k),2k-i}^{\epsilon_0}) & \text{case (i)}, \\
   (v_{(k+1,-k),i}, \overline{v_{(k+1,-k),i}}) & \text{case (ii)}. \end{cases}
\end{align*}
In this proof, we write 
$ a = \frac{x_3}{\sqrt{x_3^2+1}},  b = \frac{\sqrt{-1}}{\sqrt{x_3^2+1}},  d  = a+b = \frac{x_3+\sqrt{-1}}{\sqrt{x_3^2+1}} $
to use Lemma \ref{lem:sum_vw}.

Let us consider the case (i)-(a).
For $ \la = (k,-k) $, $ \la' = (0,0) $ and $\la'' = (k,-k) $, 
we have 
\begin{align*}
 (\ref{eqn:X_P2})
& = \sum_i \tbinom{2k}{i} \langle v_{\la' ,0}^{\circ} \otimes (-1)^k \sum_j \tbinom{k}{j} d^{k-2j} v_{\la'',2j}^{\circ}, 
   v_{\la' ,0}^{\circ} \otimes v_{\la'',i}^{\circ} \rangle v_{\la,i}^{\epsilon_0} 
\\
& + (-1)^{\delta_1'+\delta_2'} 
   \sum_i \tbinom{2k}{i} \langle v_{\la' ,0}^{\circ} \otimes (-1)^k \sum_j \tbinom{k}{j} d^{-k+2j} v_{\la'',2j}^{\circ}, 
   v_{\la' ,0}^{\circ} \otimes v_{\la'',i}^{\circ} \rangle (-1)^{i+\delta_1+\delta_2} v_{\la ,2k-i}^{\epsilon_0} 
\\
& =(-1)^k \sum_{j}  \tbinom{2k}{2j} \tbinom{k}{j}   \langle v_{\la',0}^{\circ}, v_{\la',0}^{\circ} \rangle 
      \langle v_{\la'',2j}^{\circ}, v_{\la'',2j}^{\circ} \rangle d^{k-2j}  v_{\la,2j}^{\epsilon_0} 
\\
& + (-1)^k \sum_{j}  \tbinom{2k}{2j} \tbinom{k}{j}   \langle v_{\la',0}^{\circ}, v_{\la',0}^{\circ} \rangle 
      \langle v_{\la'',2j}^{\circ}, v_{\la'',2j}^{\circ} \rangle d^{-k+2j}  v_{\la ,2k-2j}^{\epsilon_0} 
\\
& = 2(-1)^k \sum_{j}  \tbinom{k}{j }   d^{k-2j}  v_{\la,2j}^{\epsilon_0}.
\end{align*}
Then Lemma \ref{lem:sum_vw} (i) leads to the assertion. 

\medskip 

We treat the case (i)-(b). 
For $ \la = (k,-k) $, $ \la' = (1,-1) $ and $ \la'' = (k,-k) $, we know
\begin{align*}
&  \langle (x_0 v_{\la',0}^{\circ} + (1-x_0^2) v_{\la',1}^{\circ} -x_0 v_{\la',2}^{\circ}) \otimes v_{\la'', 2j}^{\circ}, 
\\
& \quad 
  2i v_{\la',2}^{\circ} \otimes v_{\la'',i-1}^{\circ} +4(k-i) v_{\la',1}^{\circ}\otimes v_{\la'',i}^{\circ} 
 + (-4k+2i) v_{\la',0}^{\circ} \otimes v_{\la'',i+1}^{\circ} \rangle 
\\
& = \delta_{i,2j-1} x_0 \tbinom{2k}{2j}^{-1} (-4k+4j-2)  + \delta_{i,2j} (1-x_0^2) \tbinom{2k}{2j}^{-1} (2k-4j) 
 - \delta_{i,2j+1} x_0 \tbinom{2k}{2j}^{-1} (4j+2).  
\end{align*}
Then we have 
$ (\ref{eqn:X_P2}) =  (-1)^k \{ 8k(k+1) \}^{-1/2} \cdot (x_0^2+1)^{-1} \sum_{i=1}^6 X_i, $
where
\begin{align*}
 X_1 & = x_0 \sum_{j} \tbinom{2k}{2j-1} \tbinom{k}{j} \tbinom{2k}{2j}^{-1} (-4k+4j-2) d^{k-2j} v_{\la,2j-1}^{\epsilon_0} 
      = -4k x_0 \sum_{j} \tbinom{k-1}{j} d^{k-2j-2} v_{\la,2j+1}^{\epsilon_0},
\\
 X_2 & = (1-x_0^2) \sum_j  \tbinom{k}{j} (2k-4j) d^{k-2j} v_{\la,2j}^{\epsilon_0}, 
\\
 X_3 & = -x_0 \sum_{j} \tbinom{2k}{2j+1} \tbinom{k}{j} \tbinom{2k}{2j}^{-1} (4j+2) d^{k-2j} v_{\la,2j+1}^{\epsilon_0} 
    = -4k x_0 \sum_{j}  \tbinom{k-1}{j} d^{k-2j} v_{\la,2j+1}^{\epsilon_0},
\\
 X_4 & = x_0 \sum_j \tbinom{2k}{2j-1} \tbinom{k}{j} \tbinom{2k}{2j}^{-1}   (-4k+4j-2) d^{-k+2j} v_{\la,2k-2j+1}^{\epsilon_0} = X_3,
\\
 X_5 & = -(1-x_0^2) \sum_j \tbinom{k}{j} (2k-4j) d^{-k+2j} v_{\la, 2k-2j}^{\epsilon_0} = X_2, \\
 X_6 & = -x_0 \sum_j \tbinom{2k}{2j+1} \tbinom{k}{j} \tbinom{2k}{2j}^{-1} (4j+2) d^{-k+2j} v_{\la,2k-2j-1}^{\epsilon_0}  =X_1.
\end{align*}
Since 
$$ X_1+X_3 = -4kx_0 \sum_{j} \tbinom{k-1}{j} d^{k-2j-1} (d+d^{-1}) v_{\la,2j+1}^{\epsilon_0} 
  = -8k x_0 
 \sum_{j} \tbinom{k-1}{j} a d^{k-2j-1} v_{\la,2j+1}^{\epsilon_0}, $$ 
Lemma \ref{lem:sum_vw} (i), (ii) imply the assertion. The other cases can be similarly confirmed.
\epf

\bigskip 

\noindent
\underline{Case (i)-(a)} 
From Lemmas \ref{lem:P2_X} and \ref{lem:mainP2} (iii), (iv), we have
\begin{align*}
 Z(s_1,s_2)
 & = C(v_0,v_1,v_2) \cdot 2(-1)^k Z_{0, -\frac12}(0,0,0,0; V_{(0,0,-\frac12)}^{(0,0)} ) 
\\
 & = 2^{k-1} \gamma \cdot C(v_0, v_1, v_2) \cdot \frac{s_1-\frac12}{2\pi}  
      \cdot  J_{-\frac12, (0,0)} \left( \begin{array}{c|c}
     -\frac12, \, 0, \, -\frac12 & 0, \, -\frac12, \, 0 \\ 0, \, 0 &  0, \, 0 \end{array} \right)
\\
 & = 2^{k-1} \gamma \cdot C(v_0, v_1, v_2) \cdot J_{-\frac12, (0,0)} \left( \begin{array}{c|c}
     \frac12, \, 0, \, -\frac12  & 0, \, -\frac12, \, 0 \\ 0, \, 0 &  0, \, 0 \end{array} \right)
\\
 & = \gamma \cdot C(v_0,v_1,v_2) \cdot 
  \frac{ L_1(s_1; 0,0) L_2(s_2; e, -\frac12, -\frac12) }{ \GR(2s_1+1) d(s_2; e, 1,1) }.
\end{align*}

\noindent
\underline{Case (i)-(b)}
From Lemmas \ref{lem:P2_X} and \ref{lem:mainP2} (iii), we have
\begin{align*}
 Z(s_1,s_2)
& = C(v_0,v_1,v_2) \cdot (-1)^k  {\textstyle \sqrt{\frac{2k}{k+1}}  }
\\
& \times \{ -2 \sqrt{-1} Z_{1,-\frac12} (1,0,2,0;  V_{(-1,-1,-\frac12)}^{(1,1)})
   -  2 \sqrt{-1} Z_{0,-\frac12} (0,1,2,0;  V_{(0,0,-\frac12)}^{(0,0)})  \\
& + \sqrt{-1} Z_{0,-\frac12} (0,1,0,0; V_{(0,0,-\frac12)}^{(0,0)})  
   + 2\sqrt{-1} Z_{1,-\frac12} (0,-1,2,-2; V_{(0,0,-\frac12)}^{(0,0)}) \\
& - \sqrt{-1} Z_{1,-\frac12}(0,-1,0,-2; V_{(0,0,-\frac12)}^{(0,0)}) \} 
\\
& = 2^{k-1} \gamma \cdot C(v_0,v_1,v_2)  (I_1+I_{2,1}+I_{2,2}+I_3+I_{4,1}+I_{4,2}+I_5 )  
\end{align*}
where 
\begin{align*}
 I_1 & = J_{-\frac12, (-1,-1)} 
   \left( \begin{array}{c|c} \frac32, \, 2, \, -\frac12 & 2, \, \frac32, \, 0 \\ 2, \, 0 & 2, \, 4 \end{array} \right)
  =  J_{-\frac12, (0,0)} 
   \left( \begin{array}{c|c} \frac32, \, 2, \, -\frac12 & 1, \, \frac12, \, -1 \\ 2, \, 0 & 1, \, 3 \end{array} \right),
\\
 I_{2,1} & = \frac{s_1-\frac12}{2\pi}  \cdot J_{-\frac12, (0,0)}
   \left( \begin{array}{c|c} \frac12, \, 2, \, -\frac32 & 1, \, \frac32, \, -1 \\ 2, \, 0 & 1, \, 3 \end{array} \right),
\\
 I_{2,2} & = \frac{s_1-\frac12}{2\pi} \cdot \frac{s_1}{\pi} \cdot   J_{-\frac12, (0,0)}
   \left( \begin{array}{c|c} \frac12, \, 0, \, -\frac32 & 1, \, -\frac12, \, -1 \\ 2, \, 0 & -1, \,1 \end{array} \right) ,
\\
 I_3 & = -\frac12 \cdot \frac{s_1-\frac12}{2\pi} \cdot  J_{-1/2, (0,0)}
   \left( \begin{array}{c|c} \frac12, \, 0, \, -\frac32 & 1, \, -\frac12, \, -1 \\ 0, \, 0 & -1, \,1 \end{array} \right) ,
\\
 I_{4,1} & =  J_{-\frac12, (0,0)}
   \left( \begin{array}{c|c} \frac12, \, 2, \, -\frac32 & 1, \, \frac32, \, -1 \\ 2, \, -2 & 1, \,3 \end{array} \right) ,
\\
 I_{4,2} & = \frac{s_1}{\pi} \cdot J_{-1/2, (0,0)}
   \left( \begin{array}{c|c} \frac12, \, 0, \, -\frac32 & 1, \, -\frac12, \, -1 \\ 2, \, -2 & -1, \,1 \end{array} \right) ,
\\
 I_5  & = -\frac12  J_{-\frac12, (0,0)}
   \left( \begin{array}{c|c} \frac12, \, 0, \, -\frac32 & 1, \, -\frac12, \, -1 \\ 0, \, -2 & -1, \,1 \end{array} \right).
\end{align*}
By (\ref{eqn:Gamma2}), we have  
\begin{align*}
 I_{2,1}+I_{4,1}  & =   J_{-\frac12 , (0,0)}
   \left( \begin{array}{c|c} \frac12, \, 2, \, -\frac12 & 1, \, \frac32, \, -1 \\ 2, \, 0 & 1, \,3 \end{array} \right) ,
\\
 I_{2,2} +I_{4,2}  &= \frac{s_1}{\pi}  \cdot J_{-\frac12 , (0,0)}
   \left( \begin{array}{c|c} \frac12, \, 0, \, -\frac12 & 1, \, -\frac12, \, -1 \\ 2, \, 0 & -1, \,1 \end{array} \right) ,
\\
 I_{3} + I_5  & = -\frac12  J_{-\frac12 , (0,0)}
   \left( \begin{array}{c|c} \frac12, \, 0, \, -\frac12 & 1, \, -\frac12, \, -1 \\ 0, \, 0 & -1, \,1 \end{array} \right) ,
\end{align*}
and 
\begin{align*}
 I_1+I_{2,1}+I_{4,1} & = J_{-\frac12 , (0,0)}
   \left( \begin{array}{c|c} \frac12, \, 2, \, -\frac12 & 1, \, \frac12, \, -1 \\ 2, \, 0 & 1, \,1 \end{array} \right),\\
 I_{2,2}+I_{4,2} + I_3 + I_5 
& = \frac{s_1-\frac12 }{2\pi}  \cdot  J_{-\frac12 , (0,0)}
   \left( \begin{array}{c|c} \frac12, \, 0, \, -\frac12 & 1, \, -\frac12, \, -1 \\ 2, \, 0 & -1, \,1 \end{array} \right).
\end{align*}
Since 
$ (s_2+k)(s_2-q_1+k-\frac12 )+(s_1-\frac12 )(s_1+2s_2-q_1+2k-1) = (s_1+s_2-q_1+k-1)(s_1+s_2+k-\frac12 ), $ 
we get 
\begin{align*}
 Z(s_1,s_2)
& = 2^{k-1} \gamma \cdot C(v_0,v_1,v_2) \cdot J_{-\frac12 , (0,0)}
  \left( \begin{array}{c|c} \frac12, \, 0, \, \frac12 & 1, \, -\frac12, \, 1 \\ 2, \, 0 & 1, \,1 \end{array} \right)
\\
& = \gamma \cdot C(v_0,v_1,v_2) \cdot \frac{ L_1(s_1;1,1) L_2(s_2;e,-\frac12, -\frac12)}
 {\GR(2s_1+3) d(s_2;e,1,1)}.
\end{align*}

\noindent
\underline{Case (i)-(c)}
From Lemmas \ref{lem:P2_X} and \ref{lem:mainP2} (iii), we have
\begin{align*}
 Z(s_1,s_2) & = 
C(v_0,v_1,v_2) \cdot 2(-1)^{k-1} 
\{ -\sqrt{-1} Z_{0,-1/2}(1,0,2,-1; V_{(0,0,-1/2)}^{(0,0)} ) \\ 
& + \sqrt{-1} Z_{1,-1/2}(1,0,2,-1;  V_{(0,0,-1/2)}^{(0,0)} ) \\
& + \sqrt{-1}  Z_{1,-1/2}(0,-1,2,-1;  V_{(-1,-1,-1/2)}^{(1,1)} ) \\
&   -2^{-1} \sqrt{-1}   Z_{1,-1/2}(0,-1,0,-1;  V_{(-1,-1,-1/2)}^{(1,1)} ) \}
\\
& = 2^{k-1} \gamma \cdot C(v_0,v_1,v_2) ( I_{1,1}+I_{1,2} + I_2 + I_{3,1} + I_{3,2} + I_4 )
\end{align*}
where 
\begin{align*}
 I_{1,1} & = \frac{s_1-\frac12}{2\pi} \cdot  J_{-\frac12, (0,0)} 
    \left( \begin{array}{c|c} -\frac12, \, 3, \, -\frac32 & 0, \, \frac52, \, -1 \\ 2, \, -1 & 2, \, 3 \end{array} \right) 
=   J_{-\frac12, (0,0)} 
    \left( \begin{array}{c|c} \frac12, \, 3, \, -\frac32 & 0, \, \frac52, \, -1 \\ 2, \, -1 & 2, \, 3 \end{array} \right), 
\\
 I_{1,2} & = \frac{s_1-\frac12}{2\pi} \cdot \frac{s_1-1}{\pi} \cdot J_{-\frac12, (0,0)} 
    \left( \begin{array}{c|c} -\frac12, \, 1, \, -\frac32 & 0, \, \frac12, \, -1 \\ 2, \, -1 & 0, \, 1 \end{array} \right) 
\\
& 
  = \frac{s_1-1}{\pi} \cdot  J_{-\frac12, (0,0)} 
    \left( \begin{array}{c|c} \frac12, \, 1, \, -\frac32 & 0, \, \frac12, \, -1 \\ 2, \, -1 & 0, \, 1 \end{array} \right),
\\
 I_2 &= -  J_{-\frac12, (0,0)} 
    \left( \begin{array}{c|c} \frac32, \, 1, \, -\frac32 & 2, \, \frac12, \, -1 \\ 2, \, -1 & 0, \, 3 \end{array} \right), 
\\
 I_{3,1} & =  J_{-\frac12, (-1,-1)} 
    \left( \begin{array}{c|c} \frac12, \, 3, \, -\frac12 & 1, \, \frac52, \, 0 \\ 2, \, -1 & 3, \, 4 \end{array} \right)
 =  J_{-\frac12, (0,0)} 
    \left( \begin{array}{c|c} \frac12, \, 3, \, -\frac12 & 0, \, \frac32,  \, -1 \\ 2, \, -1 & 2, \, 3 \end{array} \right), 
\\
 I_{3,2} & = \frac{s_1}{\pi} \cdot  J_{-\frac12, (-1,-1)} 
    \left( \begin{array}{c|c} \frac12, \, 1, \, -\frac12 & 1, \, \frac12, \, 0 \\ 2, \, -1 & 1, \, 2 \end{array} \right)
= \frac{s_1}{\pi} \cdot   J_{-\frac12, (0,0)} 
    \left( \begin{array}{c|c} \frac12, \, 1, \, -\frac12 & 0, \, -\frac12, \, -1 \\ 2, \, -1 & 0, \, 1 \end{array} \right),  
\\
 I_4 & = -\frac12 J_{-\frac12, (0,0)} 
    \left( \begin{array}{c|c} \frac12, \, 1, \, -\frac12 & 0, \, -\frac12, \, -1 \\ 0, \, -1 & 0, \, 1 \end{array} \right).
\end{align*}
Since 
\begin{align*}
 I_{1,1} + I_{3,1}
& = J_{-\frac12, (0,0)} 
    \left( \begin{array}{c|c} \frac12, \, 3, \, -\frac32 & 0, \, \frac32, \, -1 \\ 2, \, -1 & 0, \, 3 \end{array} \right), 
\end{align*}
we know 
\begin{align*}
 I_{1,1} + I_{1,2} + I_{2} + I_{3,1}
& = I_{1,2} +  \frac{-s_1+s_2+k+\frac12}{2\pi} \cdot  J_{-\frac12, (0,0)} 
    \left( \begin{array}{c|c} \frac12, \, 1, \, -\frac32 & 0, \, \frac12, \, -1 \\ 2, \, -1 & 0, \, 1 \end{array} \right)
\\
& = J_{-\frac12, (0,0)}
 \left( \begin{array}{c|c} \frac12, \, 1, \, -\frac12 & 0, \, \frac12, \, -1 \\ 2, \, -1 & 0, \, 1 \end{array} \right).
\end{align*}
In view of 
\begin{align*}
  I_{3,2} + I_4 & = \frac{ s_1-\frac12}{2\pi} \cdot J_{-\frac12, (0,0)}
  \left( \begin{array}{c|c} \frac12, \, 1, \, -\frac12 & 0, \, -\frac12, \, -1 \\ 2, \, -1 & 0, \, 1 \end{array} \right), 
\end{align*}
we get 
\begin{align*}
Z(s_1,s_2) & = 2^{k-1} \gamma \cdot C(v_0,v_1,v_2) \cdot J_{-\frac12, (0,0)}
  \left( \begin{array}{c|c} \frac12, \, 1, \, -\frac12 & 0, \, -\frac12, \, 1 \\ 2, \, -1 & 0, \, 1 \end{array} \right) 
\\
& = \gamma \cdot C(v_0,v_1,v_2) 
  \cdot \frac{ L_1(s_1; 0,0) L_2(s_2; e,-\frac12, -\frac12)}{\GR(2s_1+3) d(s_2; e, 0,0) }.
\end{align*}

\bigskip

\noindent
\underline{Case (i)-(d)}
From Lemmas \ref{lem:P2_X} and \ref{lem:mainP2} (iii), we have
\begin{align*}
 Z(s_1,s_2) 
& = C(v_0,v_1,v_2) \cdot \tfrac{ 2\sqrt{2k} }{\sqrt{k+1}}  
  \{ Z_{0, -\frac12}(1,1,2,1; V_{(0,0,-\frac12)}^{(0,0)} )  \\
& - Z_{1,-\frac12}(1,-1,2,-1; V_{(0,0,-\frac12)}^{(0,0)} ) 
   - Z_{1,-\frac12}(0,0,2,1; V_{(-1,-1,-\frac12)}^{(1,1)}) \}
\\
& = 2^{k-1} \gamma \cdot C(v_0,v_1,v_2) \cdot  (I_1+I_2+I_3) 
\end{align*}
where
\begin{gather*}
 I_1  = \frac{s_1-\frac12}{2\pi} \cdot J_{-\frac12,(0,0)}
     \left( \begin{array}{c|c} \frac12, \, 1, \, -\frac12 & 1, \, \frac12, \, 0 \\ 2, \, 1 & 1, \, 2 \end{array} \right), 
\quad 
 I_2  =  J_{-\frac12,(0,0)}
     \left( \begin{array}{c|c} \frac12, \, 1, \, -\frac12 & 1, \, \frac12, \, 0 \\ 2, \, -1 & 1, \, 2 \end{array} \right), 
\\
 I_3  =   J_{-\frac12,(-1,-1)}
     \left( \begin{array}{c|c} \frac32, \, 1, \, \frac12 & 2, \, \frac12, \, 1 \\ 2, \, 1 & 2, \, 3 \end{array} \right)
 = J_{-\frac12,(0,0)}
     \left( \begin{array}{c|c} \frac32, \, 1, \, \frac12 & 1, \, -\frac12, \, 0 \\ 2, \, 1 & 1, \, 2 \end{array} \right).
\end{gather*}
Since 
\begin{align*}
 I_1 + I_2 & =   J_{-\frac12,(0,0)}
     \left( \begin{array}{c|c} \frac12, \, 1, \, \frac12 & 1, \, \frac12, \, 0 \\ 2, \, 1 & 1, \, 2 \end{array} \right), 
\end{align*}
Lemma \ref{lem:mainP2} (iv) implies that 
\begin{align*}
 Z(s_1,s_2) 
& = 2^{k-1} \gamma \cdot C(v_0,v_1,v_2) \cdot J_{-\frac12,(0,0)}
     \left( \begin{array}{c|c} \frac12, \, 1, \, \frac12 & 1, \, -\frac12, \, 0 \\ 2, \, 1 & 1, \, 0 \end{array} \right)
\\
& = \gamma\cdot  C(v_0,v_1,v_2)  \cdot  \frac{ L_1(s_1; 1,1) L_2(s_2; e, -\frac12, -\frac12)}{ \GR(2s_1+3) d(s_2; e, 0,2) }.
\end{align*}

\bigskip 

\noindent
\underline{Case (ii)-(a)}
By Proposition \ref{prop:EF_P2}, the zeta integral $ Z(s_1,s_2) $ in the case of $ \delta_1 \neq \delta_1' $ is obtained by 
$ Z(s_1,s_2) $ in the case of $ \delta_1 = \delta_1' $ with the replacement $ \nu_2 \to -\nu_2 $.
Thus we treat only the case of $\delta_1 = \delta_1' $.
From Lemmas \ref{lem:P2_X} and \ref{lem:mainP2} (i), we have
\begin{align*}
& Z(s_1,s_2) 
 = C(v_0,v_1,v_2) \cdot (-1)^k \\ 
& \times 
   \{-Z_{0,0}(1,0,1,0; V_{(0,1,0)}^{(1,0)} )  
  -\sqrt{-1} Z_{0,0}(0,0,1,0; V_{(0,1,0)}^{(0,1)} + V_{(2,1,0)}^{(0,-1)} + V_{(0,1,1)}^{(0,-1)} )\}  
\\
& = 2^{k-1} \gamma \cdot C(v_0,v_1,v_2) \cdot   \frac{s_1}{2\pi}  \sum_{i=1}^4  I_i 
\end{align*}
where 
\begin{align*}
 I_1 &= I_{0,(0,1,0)} \left( \begin{array}{c|c} 2, \, 1 & 0, \, 0, \, 0, \, 0, \, 1, \, 0 \\ 1, \, 0 & 2, \, 0 \end{array} \right),
&
 I_2 & = I_{0,(0,1,0)} \left( \begin{array}{c|c} 0, \, 1 & 0, \, 0, \, 0, \, 0, \, 1, \, 2 \\ 1, \, 0 & 2, \, 0 \end{array} \right),
\\
 I_3 & = I_{0,(2,1,0)} \left( \begin{array}{c|c} 0, \, 1 & 0, \, 0, \, 0, \, 0, \, -1, \, 0 \\ 1, \, 0 & 0, \, 0 \end{array} \right),
&
 I_4 & =  I_{0,(0,1,1)} \left( \begin{array}{c|c} 0, \, 1 & 0, \, 0, \, 0, \, 0, \, -1, \, 0 \\ 1, \, 0 & 0, \, 0 \end{array} \right).
\end{align*}
Since 
\begin{align*}
 I_1+ I_2 & = I_{0,(0,1,0)} \left( \begin{array}{c|c} 0, \, 1 & 0, \, 0, \, 0, \, 0, \, 1, \, 0 \\ 1, \, 0 & 0, \, 0 \end{array} \right),
\end{align*}
we know
\begin{align*}
 \sum_{i=1}^4 I_i = \frac{s_2+\nu_2+k-1}{2\pi} \cdot 
 I_{0,(0,1,0)} \left( \begin{array}{c|c} 0, \, 1 & 0, \, 0, \, 0, \, 0, \, -1, \, 0 \\ 1, \, 0 & 0, \, 0 \end{array} \right).
\end{align*}
By using Lemma \ref{lem:mainP2} (ii) and (iv) we find that
\begin{align*}
  Z(s_1,s_2) 
& = 2^{k-1} \gamma \cdot C(v_0,v_1,v_2) \cdot \frac{s_1}{2\pi}  \cdot \frac{s_2+\nu_2+k-1}{2\pi} \cdot 
    J_{0,(0,1)} \left(\begin{array}{c|c}
    0, \, 0, \, 0 & 0, \, -1, \, 0 \\ 1, \, 0 & 0, \, 0 \end{array} \right)
\\
& = 2^{k-1} \gamma \cdot C(v_0,v_1,v_2) \cdot \frac{ s_2+\nu_2+k-1}{2\pi}  
   \cdot  J_{0,(0,1)} \left(\begin{array}{c|c}
    1, \, 0, \, 0 & 0, \, -1, \, 0 \\ 1, \, 0 & 0, \, 0 \end{array} \right)
\\
& = \gamma \cdot C(v_0,v_1,v_2) \cdot \frac{ s_2+\nu_2+k-1}{2\pi}  
  \cdot  \frac{L_1(s_1;0,1) L_2(s_2; e,-1,0)}{ \GR(2s_1+2) d(s_2; e, 1, 1) } 
\\
& = \gamma \cdot C(v_0,v_1,v_2)  \cdot  \frac{L_1(s_1;0,1) L_2(s_2; e,0,0)}{ \GR(2s_1+2) d(s_2; e, 1, 1) }.
\end{align*}

\bigskip 

\noindent
\underline{Case (ii)-(b)}
As in the case (ii)-(a), we may assume that $ \delta_1 = \delta_1' $.
From Lemmas \ref{lem:P2_X} and \ref{lem:mainP2} (i), we have
\begin{align*}
 Z(s_1,s_2) 
& = C(v_0,v_1,v_2) 
 \{ Z_{0,0}(0,1,1,1; V_{(1,0,0)}^{(1,0)}) + \sqrt{-1} Z_{0,0}(0,0,1,1; V_{(0,1,0)}^{(1,0)})
\\
& - \sqrt{-1} Z_{0,0}(1,1,1,1;V_{(1,0,0)}^{(0,1)} + V_{(1,2,0)}^{(0,-1)} + V_{(1,0,1)}^{(0,-1)} ) 
\\
& + Z_{0,0}(1,0,1,1;  V_{(0,1,0)}^{(0,1)} + V_{(2,1,0)}^{(0,-1)} + V_{(0,1,1)}^{(0,-1)} )\}
\\
& = 2^{k-1} \gamma \cdot C(v_0,v_1,v_2) \cdot   \frac{s_1}{2\pi}  \sum_{i=1}^8  I_i 
\end{align*}
where 
\begin{align*}
 I_1 & = I_{0, (1,0,0)} \left(\begin{array}{c|c}  1, \, 2 & 1, \, 1, \, 0, \, 0, \, 0, \, 1 \\ 1, \, 1 & 2, \, 1 \end{array} \right)
  = I_{0,(2,1,0)} \left(\begin{array}{c|c}  1, \, 2 & 0, \, 1, \, -1, \, 0, \, -1, \, 0 \\ 1, \, 1 & 1, \, 0 \end{array} \right),
\\
 I_2 & =  I_{0, (0,1,0)} \left(\begin{array}{c|c}  1, \, 2 & 0, \, 0, \, 1, \, 1, \, 0, \, 1 \\ 1, \, 1 & 2, \, 1 \end{array} \right),
\\
 I_3 & =  I_{0, (1,0,0)} \left(\begin{array}{c|c}  1, \, 0 & 1, \, 1, \, 0, \, 0, \, 2, \, 1 \\ 1, \, 1 & 2, \, 1 \end{array} \right)
  = I_{0, (2,1,0)} \left(\begin{array}{c|c}  1, \, 0 & 0, \, 1, \, -1, \, 0, \, 1, \, 0 \\ 1, \, 1 & 1, \, 0 \end{array} \right),
\\
 I_4 & = I_{0, (1,2,0)} \left(\begin{array}{c|c}  1, \, 0 & 1, \, 1, \, 0, \, 0, \, 0, \, -1 \\ 1, \, 1 & 0, \, 1 \end{array} \right)
  = I_{0, (0,1,1)} \left(\begin{array}{c|c}  1, \, 0 & 2, \, 0, \, 1, \, -1, \, 0, \, -1 \\ 1, \, 1 & 0, \, 1 \end{array} \right),
\\
 I_5  & = I_{0, (1,0,1)} \left(\begin{array}{c|c}  1, \, 0 & 1, \, 1, \, 0, \, 0, \, 0, \, -1 \\ 1, \, 1 & 0, \, 1 \end{array} \right) 
  = I_{0, (2,1,1)} \left(\begin{array}{c|c}  1, \, 0 & 0, \, 1, \, -1, \, 0, \, -1, \, -2 \\ 1, \, 1 & -1, \, 0 \end{array} \right),
\\
 I_6 & = I_{0, (0,1,0)} \left(\begin{array}{c|c}  1, \, 0 & 0, \, 0, \, 1, \, 1, \, 2, \, 1 \\ 1, \, 1 & 2, \, 1 \end{array} \right),
\\
 I_7 & = I_{0, (2,1,0)} \left(\begin{array}{c|c}  1, \, 0 & 0, \, 0, \, 1, \, 1, \, 0, \, -1 \\ 1, \, 1 & 0, \, 1 \end{array} \right) 
 =  I_{0, (2,1,1)} \left(\begin{array}{c|c}  1, \, 0 & 0, \, -1, \, 1, \, 0, \, -1, \, -2 \\ 1, \, 1 & -1, \, 0 \end{array} \right),
\\
 I_8 & = I_{0, (0,1,1)} \left(\begin{array}{c|c}  1, \, 0 & 0, \, 0, \, 1, \, 1, \, 0, \, -1 \\ 1, \, 1 & 0, \, 1 \end{array} \right).
\end{align*}
By Lemma \ref{lem:mainP2} (ii), (iv), we have
\begin{align*}
& (I_1 + I_3) + (I_5+I_7)   \\
&  
 = I_{0, (2,1,0)} \left(\begin{array}{c|c}  1, \, 0 & 0, \, 1, \, -1, \, 0, \, -1, \, 0 \\ 1, \, 1 & -1, \, 0 \end{array} \right)
  + I_{0, (2,1,1)} \left(\begin{array}{c|c}  1, \, 0 & 0, \, -1, \, -1, \, 0, \, -1, \, 0 \\ 1, \, 1 & -1, \, 0 \end{array} \right)
\\
& = \frac{s_1-1}{2\pi } \cdot I_{0,(2,1,0)} \left(\begin{array}{c|c}  1, \, 0 & 0, \, -1, \, -1, \, 0, \, -1, \, 0 \\ 1, \, 1 & -1, \, 0 \end{array} \right)
\\
& = \frac{s_1-1}{2\pi } \cdot J_{0,(2,1)} \left( \begin{array}{c|c} -1, \, 1, \, 0 & 0, \, -1,  \, -1 \\ 
  1, \, 1 & 0, \, -1 \end{array} \right) 
\\
& = J_{0,(2,1)} \left( \begin{array}{c|c} 0, \, 1, \, 0 & 0, \, -1,  \, 0 \\ 
  1, \, 1 & 0, \, 0 \end{array} \right) 
\end{align*}
and 
\begin{align*}
& (I_2 + I_6) + (I_4+I_8)   \\
& = I_{0, (0,1,0)} \left(\begin{array}{c|c}  1, \, 0 & 0, \, 0, \, 1, \, 1, \, 0, \, 1 \\ 1, \, 1 & 0, \, 1 \end{array} \right)
   + I_{0, (0,1,1)} \left(\begin{array}{c|c}  1, \, 0 & 0, \, 0, \, 1, \, -1, \, 0, \, 1 \\ 1, \, 1 & 0, \, 1 \end{array} \right)
\\
& = \frac{s_1+s_2+k-1}{2\pi} \cdot 
     I_{0, (0,1,0)} \left(\begin{array}{c|c}  1, \, 0 & 0, \, 0, \, 1, \, -1, \, 0, \, 1 \\ 1, \, 1 & 0, \, 1 \end{array} \right)
\\
& = \frac{s_1+s_2+k-1}{2\pi} \cdot  J_{0,(0,1)} \left( \begin{array}{c|c} 0, \, 1, \, -1 & 0, \, 0, \, 1 \\ 
  1, \, 1 & 0, \, 1 \end{array} \right)
\\
& = J_{0,(0,1)} \left( \begin{array}{c|c} 0, \, 1, \, 0 & 0, \, 0,  \, 1  \\  1, \, 1 & 0, \, 1 \end{array} \right).
\end{align*}
Then we find that
\begin{align*}
 Z(s_1,s_2) 
& = 2^{k-1} \gamma \cdot C(v_0,v_1,v_2) \cdot \frac{s_1}{2\pi}
    \cdot \frac{ s_2+\nu_2+k-1}{2\pi} \cdot 
  J_{0,(0,1)} \left( \begin{array}{c|c} 0, \, 1, \, 0 & 0, \, -1, \, 0 \\  1, \, 1 & 0, \, 0 \end{array} \right)
\\
& = 2^{k-1} \gamma \cdot C(v_0,v_1,v_2) 
    \cdot \frac{ s_2+\nu_2+k-1}{2\pi} \cdot 
  J_{0,(0,1)} \left( \begin{array}{c|c} 1, \, 1, \, 0 & 0, \, -1, \, 0 \\  1, \, 1 & 0, \, 0 \end{array} \right)
\\
& =  \gamma \cdot  C(v_0,v_1,v_2) 
    \cdot \frac{ s_2+\nu_2+k-1}{2\pi} \cdot 
  \frac{ L_1(s_1;0,1) L_2(s_2; e,-1,0)}{ \GR(2s_1+2) d(s_2; e, 0,2)} 
\\
& =  \gamma \cdot C(v_0,v_1,v_2) \cdot  
  \frac{ L_1(s_1;0,1) L_2(s_2; e,0,0)}{ \GR(2s_1+2) d(s_2; e, 0,2)}.
\end{align*}
 

\end{document}